\documentclass[12pt,reqno]{amsart}

\usepackage{amsmath,amssymb,amsthm,mathrsfs}
\usepackage{xcolor}
\usepackage[colorlinks=true,linkcolor=red,citecolor=green]{hyperref}
\usepackage{geometry}
\usepackage{tikz}
\usetikzlibrary{decorations.markings,arrows.meta}
\numberwithin{equation}{section}
\usetikzlibrary{patterns}
\newtheorem{theorem}{Theorem}[section]

\newtheorem{proposition}[theorem]{Proposition}
\newtheorem{lemma}[theorem]{Lemma}
\theoremstyle{remark}
\newtheorem{remark}[theorem]{Remark}
\theoremstyle{definition}

\newcommand{\eps}{\varepsilon}
\newcommand{\R}{\mathbb R}
\newcommand{\Pb}{\mathbb P}
\newcommand{\Eb}{\mathbb E}
\newcommand{\dv}{\operatorname{div}}
\newcommand{\tr}{\operatorname{tr}}
\newcommand{\A}{\mathscr A_\eps}
\newcommand{\Lg}{\mathscr L_\eps}
\newcommand{\hyp}[1]{\textup{\textbf{#1}}}
\newcommand{\cp}{\operatorname{cap}_\eps}
\newcommand{\Hz}{\mathscr H_*}

\makeatletter
\def\@settitle{\begin{center}%
  \baselineskip20\p@\relax
  \Large\bfseries
  \@title
  \end{center}%
}
\makeatother

\title[Eyring-Kramers formula for non-Gibbsian diffusions]{The Eyring-Kramers formula for non-Gibbsian diffusions \\ in a double-well potential}

\author[B. Nectoux]{B. Nectoux}
\address{B. Nectoux, Laboratoire de Mathématiques Blaise Pascal}
\email{boris.nectoux@uca.fr}

\date{\today}

\begin{document}

\begin{abstract}
We consider the diffusion $dX_t=b(X_t)\,dt+\sqrt\varepsilon\,dB_t$ on $\mathbb R^n$, where $b=-\nabla f+\ell$, $\nabla f\cdot\ell=0$ and $f$ is a double-well potential. We do not assume that ${\rm div}\,\ell=0$. Therefore the invariant measure of the process is not explicit. We prove the Eyring-Kramers formula for the mean transition time between the two wells. This formula is important to understand the mechanism of transitions between metastable states in energy landscapes. It was predicted by Bouchet and Reygner in 2015, and it has remained open since then.
 \end{abstract}

\maketitle

\setcounter{tocdepth}{1}
 \tableofcontents

\section{Introduction}

\subsection{Setting}\label{sec.setting}

\subsubsection{The double-well setting}
Let $n\ge2$. Let $(B_t)_{t\ge0}$ be  a standard $n$-dimensional Brownian motion on $(\Omega,\mathcal F,\Pb)$, with its augmented filtration $(\mathcal F_t)_{t\ge0}$, which is complete and right-continuous (see e.g. \cite[Proposition~2.7.7]{KS}). For $\eps>0$, consider the diffusion process $(X_t)_{t\ge 0}$ on $\R^n$
\begin{equation}\label{eq.sde}
dX_t=b(X_t)\,dt+\sqrt\eps\,dB_t,\  \ \text{ where } \  b=-\nabla f+\ell.
\end{equation}
 The infinitesimal generator of \eqref{eq.sde} is:
\begin{equation}\label{eq.Lgen}
\Lg =\tfrac\eps2\Delta +b\cdot\nabla.
\end{equation}
We work under the following assumptions, as in \cite{Nec}.
\begin{enumerate}
\item[\hyp{(A1)}] The drift $b$ writes $b=-\nabla f+\ell$ where  for all $x\in\R^n$, $\nabla f(x)\cdot\ell(x)=0$.
\smallskip

\item[\hyp{(A2)}] $f,b\in C^\infty(\R^n)$, $\sup_x|D^\alpha f(x)|<\infty$ for $|\alpha|\ge2$, and $\sup_x|D^\alpha b(x)|<\infty$ for $|\alpha|\ge1$.
\smallskip

\item[\hyp{(A3)}] $f(x)\to+\infty$ as $|x|\to\infty$, and there are $R_\infty,\kappa_\infty>0$ with $|\nabla f(x)|\ge\kappa_\infty$ for $|x|\ge R_\infty$.
\smallskip

\item[\hyp{(A4)}] The function $f$ has exactly three critical points $x_1,x_2,z_*$ and they are all non-degenerate. The points $x_1,x_2$ are local minima and $z_*$ is a saddle point of index one. In addition, 
$$0=f(x_1)\le f(x_2)<f(z_*).$$
\end{enumerate}

In all this work, we simply write \hyp{(A)} for \hyp{(A1)}$\to$\hyp{(A4)}. Under \hyp{(A)}, the function $f$ is a double-well potential.   The geometric situation of \hyp{(A)} is schematically depicted  in Figure~\ref{fig.dw} (see also the next section for notation).  
\smallskip

 Assumption \hyp{(A1)} is the most demanding one on the drift $b$ in \hyp{(A)}.  It is discussed  in Remark~\ref{re.A1}.   The key feature of this work is that we do not assume that $\dv\ell=0$.  Therefore the invariant measure of the process is not explicit (and for that reason, we say that the process is \textit{non-Gibbsian}).
\smallskip

Note that since $b$ is globally Lipschitz by \hyp{(A2)}, \eqref{eq.sde} has a unique strong solution, which is adapted,  has continuous paths and satisfies the strong Markov property \cite[Corollary 8.8]{LeG}. In this work, we write $\Pb_x$ and $\Eb_x$ when $X_0=x$.   For $\mathscr E\subset\R^n$ open or closed, we denote by $ \tau_{\mathscr E}$ the hitting time of $\mathscr E$:
\begin{equation}\label{eq.hitt}
 \tau_{\mathscr E}:=\inf\{t\ge0,\ X_t\in \mathscr E\},
\end{equation}
with $\inf\emptyset=+\infty$. It is a stopping time, see e.g.  \cite[Problems~1.2.6 and 1.2.7]{KS}. The exit time of an open set $\mathscr U$ is thus $\tau_{\mathscr U^c}$. The same conventions apply to the other diffusions considered below.
\smallskip

In the companion paper \cite{Nec}, we proved that, for $\eps>0$ small enough, the process \eqref{eq.sde} has a unique invariant probability measure $\mu^\eps$, with a smooth positive density $p^\eps$ \cite[Proposition~11]{Nec}, and that
\begin{equation}\label{eq.pR}
p^\eps(x)=\eps^{-n/2}e^{-2f(x)/\eps}R^\eps(x), \quad R^\eps\to R_0\ \text{ uniformly on compact sets},
\end{equation}
with an explicit continuous function $R_0$ recalled in Theorem~\ref{th.input} below. Note that in particular  $R^\eps$ is smooth and $R^\eps>0$ on $\R^n$.

The purpose of this work is  to use this result as a starting point  to rigorously derive a sharp equivalent of the mean transition time of the process \eqref{eq.sde}  between the two wells,  when $\eps\to0$.  To state this result,  we need some geometric results.  These results  follow from \hyp{(A)}.  We also need some notation.   This is the purpose of the next section.

\subsubsection{The flows}
In this section, we state some results.  Their proofs can be found in the companion paper \cite[Section 2]{Nec}.  See also \cite{LPMN24}.

Let $(\phi_t)_{t\in\R}$ be the so-called  \emph{adjoint flow} of $b$, i.e.  for $x\in\R^n$, the curve   $t\mapsto\phi_t(x)$ it is the solution of the ordinary differential equation:
$$
\frac{d}{dt}\phi_t(x)=-(\nabla f+\ell)(\phi_t(x)),\ \,   \phi_0(x)=x .
$$
Note that, because $b$ is globally Lipschitz,  $\phi_t(x)$ is  defined for all $t\in\R$.  Let $x\in\R^n$.  In addition, since  $\nabla f\cdot\ell=0$, one has
$$\frac{d}{dt}f(\phi_t(x))=-|\nabla f(\phi_t(x))|^2\le0.$$
Therefore, one has that $f(\phi_t(x))\le f(x)$ for all $t\ge0$.  The set $\{f\le f(x)\}$ is compact by \hyp{(A3)}.  Consequently  the curve $(\phi_t(x))_{t\ge0}$ is bounded.  In addition, one has that:
$$\int_0^{+\infty}|\nabla f(\phi_t(x))|^2\,dt\le f(x)-\min f<\infty.$$
Then, the $\omega$-limit set of $x$ is non empty, compact and connected, and it is made of critical points of $f$.  The function $f$ has only three critical points.  Therefore, the $\omega$-limit set of $x$ is a reduced to a single point.  We deduce that $\phi_t(x)$ converges to $x_1$, to $x_2$ or to $z_*$,  as $t\to+\infty$.

For $i=1,2$, we denote by $\mathscr D_i$ the basin of attraction of $x_i$, i.e.
$$
\mathscr D_i:=\{x\in\R^n,\ \phi_t(x)\to x_i\ \text{as }t\to+\infty\}.
$$
We also set
$$
\Gamma:=\R^n\setminus(\mathscr D_1\cup\mathscr D_2)=\{x\in\R^n,\ \phi_t(x)\to z_*\ \text{as }t\to+\infty\}.
$$
The sets $\mathscr D_1$ and $\mathscr D_2$ are open.  They are disjoint.  The set $\Gamma$ is the stable  manifold of $z_*$.  It  is a smooth hypersurface, called the separatrix.  In addition,  one has $\partial\mathscr D_1=\partial\mathscr D_2=\Gamma$ (see \cite[Lemma~6]{Nec}).

\smallskip


In what follows, we denote by $\mathscr H(x)$ the Hessian matrix of $f$ at $x$. We also set $\Hz:=\mathscr H(z_*)$  and $L_*:={\rm Jac}\,\ell(z_*)$.  The matrix $\Hz+L_*$ has a unique eigenvalue $-\nu_*$ with negative real part \cite[Lemma~5(c)]{Nec}, see also Section~\ref{sec.Lalgb} below.   This eigenvalue is real and simple, and   $\nu_*>0$.  Furthermore, $\nu_*$ is also the unique positive eigenvalue of the Jacobian matrix  ${\rm Jac}\,b(z_*)=-\Hz+L_*$ of the drift $b$ at the saddle point, see indeed Lemma~\ref{le.gauss}(b).
\smallskip

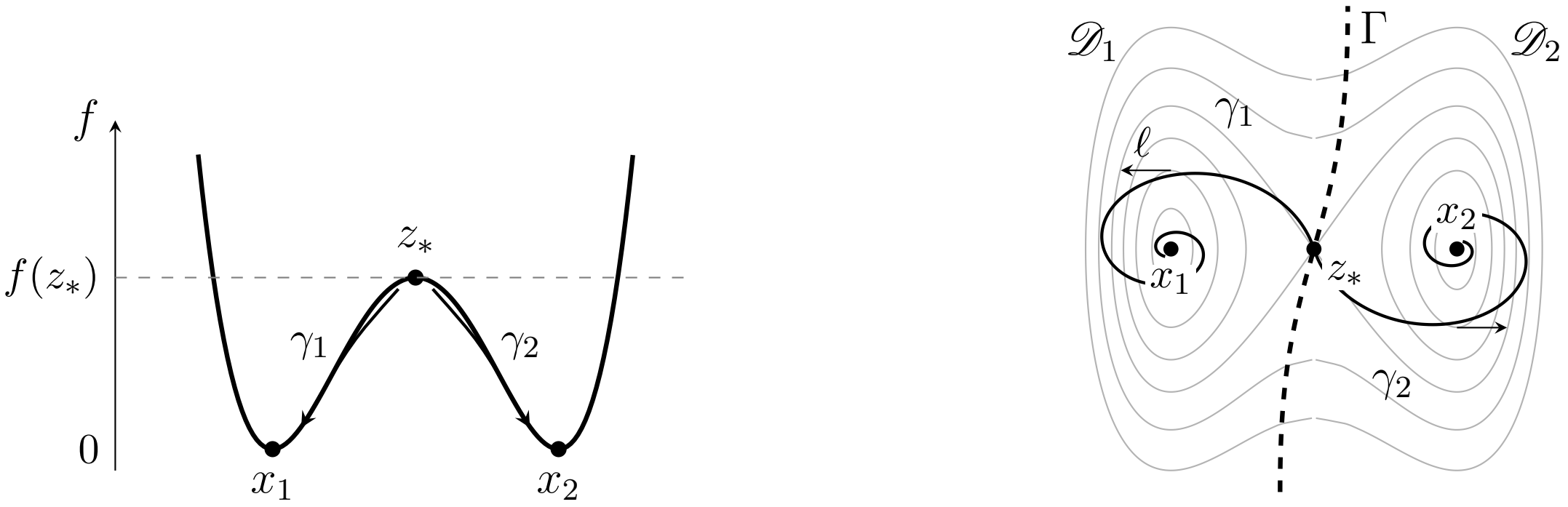
\begin{figure}[ht]
\centering
\begin{minipage}[b]{0.48\textwidth}
\centering
\begin{tikzpicture}[scale=1.3,>=stealth]
  \draw[->] (-2.1,-0.15) -- (-2.1,2.3) node[left] {$f$};
  \draw[very thick,black,domain=-1.52:1.52,samples=120]
     plot (\x,{1.2*(\x*\x-1)^2});
  \fill (-1,0) circle (1.6pt) node[below=2pt] {$x_1$};
  \fill ( 1,0) circle (1.6pt) node[below=2pt] {$x_2$};
  \fill ( 0,1.2) circle (1.6pt) node[above=2pt] {$z_*$};
  \draw[dashed,gray] (-2.1,1.2) node[left,black] {\small $f(z_*)$} -- (1.9,1.2);
  \draw[gray] (-2.1,0) node[left,black] {\small $0$};
  \draw[->,thick,black] (-0.12,1.12) .. controls (-0.45,0.75) .. (-0.8,0.15)
       node[midway,left=1pt] {\small $\gamma_1$};
  \draw[->,thick,black] (0.12,1.12) .. controls (0.45,0.75) .. (0.8,0.15)
       node[midway,right=1pt] {\small $\gamma_2$};
  \node at (0,-0.75) {\small (a) Profile of $f$ along $\gamma_1\cup\gamma_2$};
\end{tikzpicture}
\end{minipage}\hfill
\begin{minipage}[b]{0.48\textwidth}
\centering
\begin{tikzpicture}[scale=1.3,>=stealth]
  \foreach \c in {0.08,0.3,0.6}{
    \draw[gray!60,domain=0:360,samples=90,smooth,variable=\t]
      plot ({ sqrt(max(0,1+sqrt(\c)*cos(\t)))}, {sqrt(\c)*sin(\t)});
    \draw[gray!60,domain=0:360,samples=90,smooth,variable=\t]
      plot ({-sqrt(max(0,1+sqrt(\c)*cos(\t)))}, {sqrt(\c)*sin(\t)});
  }
  \foreach \c in {1,1.6,2.4}{
    \pgfmathsetmacro{\tz}{acos(-1/sqrt(\c))}
    \draw[gray!60,domain=-\tz:\tz,samples=120,smooth,variable=\t]
      plot ({ sqrt(max(0,1+sqrt(\c)*cos(\t)))}, {sqrt(\c)*sin(\t)});
    \draw[gray!60,domain=-\tz:\tz,samples=120,smooth,variable=\t]
      plot ({-sqrt(max(0,1+sqrt(\c)*cos(\t)))}, {sqrt(\c)*sin(\t)});
  }
  \draw[very thick,dashed,black,domain=-1.7:1.7,samples=60,smooth,variable=\y]
     plot ({0.28*\y/(1+0.35*\y*\y)},\y);
  \node[black] at (0.42,1.55) {$\Gamma$};
  \draw[thick,black,domain=0:600,samples=150,smooth,variable=\t]
     plot ({-1+exp(-0.0042*\t)*cos(\t)},{0.75*exp(-0.0042*\t)*sin(\t)});
  \draw[thick,black,domain=0:600,samples=150,smooth,variable=\t]
     plot ({1-exp(-0.0042*\t)*cos(\t)},{-0.75*exp(-0.0042*\t)*sin(\t)});
  \node[black] at (-0.55,0.95) {$\gamma_1$};
  \node[black] at (0.55,-0.95) {$\gamma_2$};
  \fill (-1,0) circle (1.5pt) node[fill=white,inner sep=1pt,below=4pt] {\small $x_1$};
  \fill ( 1,0) circle (1.5pt) node[fill=white,inner sep=1pt,above=4pt] {\small $x_2$};
  \fill ( 0,0) circle (1.5pt) node[fill=white,inner sep=1pt,below right=2pt] {\small $z_*$};
  \node at (-1.55,1.45) {$\mathscr D_1$};
  \node at ( 1.55,1.45) {$\mathscr D_2$};
  \draw[->,black] (-1,0.55) -- (-1.35,0.55);
  \draw[->,black] (1,-0.55) -- (1.35,-0.55);
  \node[black] at (-1.2,0.75) {\small $\ell$};
  \node at (0,-2.15) {\small (b) Level sets of $f$, basins, separatrix};
\end{tikzpicture}
\end{minipage}
\caption{
The double-well situation of \hyp{(A)}.   In (a), we schematically represent the profile of $f$ along the two heteroclinic orbits.  The points  $x_1$ and $x_2$ are the two minima of $f$.   Here, they have the same depth (i.e. $f(x_1)=f(x_2)=0$).  The point $z_*$ is the saddle point. The barrier is $h=f(z_*)$.   In (b), we represent some level sets of $f$ (thin grey lines).  We also represent the basins of attraction $\mathscr D_1$ and $\mathscr D_2$, and the separatrix $\Gamma$ (dashed line).  The separatrix  $\Gamma$ is the stable manifold of $z_*$ for the flow $(\phi_t)_{t\in\R}$.   Finally, we represent the heteroclinic orbits $\gamma_1$ and $\gamma_2$.  The curve $\gamma_i$ goes from the saddle $z_*$ to $x_i$.
}\label{fig.dw}
\end{figure}

For $i=1,2$, let  $\gamma_i:\R\to\R^n$ be the heteroclinic orbit of the flow from $z_*$ to $x_i$.  The curve $\gamma_i$ is the branch of the unstable manifold of $z_*$ which converges to $x_i$.  It exists by \cite[Proposition~2]{Nec}.  We then set (see Figure \ref{fig.dw}):
\begin{equation}\label{eq.Psistar}
\Psi_i^\star:=\exp\Big(-\int_{-\infty}^{+\infty}\dv\ell(\gamma_i(t))\,dt\Big),\ \  i=1,2 .
\end{equation}
This integral converges absolutely.  Indeed, $\dv\ell$ vanishes at the critical points of $f$ \cite[Lemma~4(c)]{Nec}.  In addition, $\dv\ell$ is Lipschitz by \hyp{(A2)}.  Finally, $\gamma_i(t)$ converges exponentially fast to $z_*$ as $t\to-\infty$, and $\gamma_i(t)$ converges exponentially fast to $x_i$ as  $t\to+\infty$.   Read  backwards in time, the curve $\gamma_i$  is the most likely path of the process from   $x_i$ to $z_*$.  The factor $\Psi_i^\star$ measures the \textit{non-Gibbsianness} of the process $X$ along this path.  Note that  $\Psi_i^\star=1$ when $\dv\ell=0$.

\smallskip

Finally, under  \hyp{(A)},  the  set  $\{f<f(z_*)\}$ has exactly two connected components.  One  contains $x_1$ and the other one contains $x_2$.  We denote by  $\mathscr W_1^*$ the one which contains $x_1$.  We denote by $\mathscr W_2^*$ the one which contains $x_2$.

\subsection{Main result}
 
\subsubsection{Eyring-Kramers formula for the mean transition time}

The main result of this work is the following.

\begin{theorem}\label{th.main}
Assume \hyp{(A)}. Let $\{i,j\}=\{1,2\}$. Let $\mathscr K$ be compact subset 
of the connected component  of $\{f<f(z_*)\}$ containing $x_i$.  Then, there exists $r_j>0$ such that  for all $r\in (0,r_j]$, it holds uniformly in $x\in \mathscr K$:
\begin{equation}\label{eq.EK}
\Eb_x\big[\tau_{\bar{\mathscr B}(x_j,r)}\big]= \frac{2\pi}{\nu_*}\sqrt{\frac{|\det\Hz|}{\det\mathscr H(x_i)}}\;\frac1{\Psi_i^\star}\;e^{2(f(z_*)-f(x_i))/\eps} (1+o(1)), \quad\text{as }\eps\to0 .
\end{equation}
\end{theorem} 
\noindent
Let us comment on Theorem~\ref{th.main}.
\begin{itemize}
\item[\textbf -] \emph{Relation with known results.} When $\dv\ell=0$, we have $\Psi_i^\star=1$, and \eqref{eq.EK} is the double-well case of \cite[Theorem~3.5]{LS}. When moreover $\ell=0$, it is the classical Eyring-Kramers formula \cite{BEGK}. In the general case $\dv\ell\neq0$, \eqref{eq.EK} coincides with the formula derived formally by Bouchet and Reygner \cite[(1.10)]{BR} for non-reversible diffusions, and Theorem~\ref{th.main} thus provides a rigorous proof of their formula in our setting.  We  refer to Section~\ref{sec.lit}  below for more details on the related literature.
\smallskip

 \item[\textbf -] \emph{The initial condition.} The asymptotics \eqref{eq.EK} holds uniformly in $x\in \mathscr K$, and not only for $x=x_i$. This is important to describe the exit of the process from the well $\mathscr W_i^*$ (see \eqref{eq.W_i} below), once it has been trapped there. Indeed, when $n\ge2$, a finite set of points is polar for \eqref{eq.sde}\footnote{This is classical for the Brownian motion \cite[Proposition~3.3.22]{KS}. It extends to \eqref{eq.sde} by the Girsanov theorem \cite[Theorem~3.5.1 and Corollary 3.5.16]{KS} or   \cite[Chapter~7, Theorems~1.1 and 3.1]{Fri75}, see also \cite{GLNW}.}. Consequently, for $\eps>0$ fixed and any $x\neq x_i$, the process started from $x$ never hits $x_i$ almost surely. For that reason,  a result for the initial condition $x_i$ only would not apply to the process once it has entered the well.

\smallskip

\item[\textbf -] \emph{Error term.} The error term $o(1)$ in \eqref{eq.EK} is not explicit, since no rate is known for the convergence of $R^\eps$ to $R_0$ near $z_*$ (see \cite{Nec}).
 \smallskip
 
\item[\textbf -] \emph{Acceleration or deceleration of the mean transition time.} 
Let $-\lambda_*<0$ be the negative eigenvalue of $\Hz$, so that $\nu_*=\lambda_*$ when $\ell=0$. Then, it known that $\nu_*\ge\lambda_*$, with equality if and only if $L_*e_*=0$, where $e_*$ is an eigenvector of $\Hz+L_*$ associated with $-\nu_*$ (see  \cite[Lemma~1.8(iii)]{LPM}, whose   proof only uses $\nabla f\cdot\ell=0$ near $z_*$, and not $\dv\ell=0$). Therefore, compared with the reversible case $\ell=0$ with the same potential function $f$, the mean transition time \eqref{eq.EK} is multiplied by $ {\lambda_* }/({\nu_*} \Psi_i^\star)$. 

When $\dv\ell=0$, we have $\Psi_i^\star=1$, and this factor is at most $1$. For that reason, in this case,  the non-reversible perturbation $\ell$ accelerates the transitions \cite{LPM,LMS,LS}. 

When $\dv\ell\neq0$, teh situation is different. The factor $1/\Psi_i^\star$ may indeed  be larger or smaller than $1$, depending on the sign of $\int_{\R}\dv\ell(\gamma_i(t))\,dt$. For that reason, both acceleration and deceleration may occur. This was already observed for the exit problem from a domain in \cite[Theorem~1 and the comments below it]{LPMN}, where an explicit example is given. In our setting, we give in Appendix~\ref{sec.example} an example where, for the same drift, the transitions from one well are accelerated, and those from the other well are decelerated.

\end{itemize}


\smallskip

\subsubsection{Related literature}
\label{sec.lit}
When $\dv\ell=0$, the Gibbs measure $Z_\eps^{-1}e^{-2f/\eps}dx$ is invariant for \eqref{eq.sde}.  In this case,  the Eyring-Kramers formula for the mean transition time between the two wells  was proved by Lee and Seo \cite{LS}.  It was proved before in \cite{LMS} for a particular class of vector fields $\ell$, and in \cite{BEGK}  in the reversible case $\ell=0$.   See also \cite{LRS} for the underdamped Langevin process, which is also Gibbsian, and the recent work \cite{AJT}.  At the spectral level, the small eigenvalues of the generator in $\mathbb R^n$ were described in \cite{Mi95,BGK,HKN,DLLN,LPN} in the reversible case.  They were described in \cite{LPM,HHS,BLM,Del} in the non-reversible  and kinetic cases.  In the reversible case, we also refer to~\cite{BG10,Eck05,Ne20,Ne21}.
At the logarithmic scale, a Kramers type law  for the exit time was also derived  for a class of non-Markov processes in  \cite{AKT}.

When $\dv\ell\ne0$, the invariant measure $\mu^\eps$ of \eqref{eq.sde} is not explicit.   The Eyring-Kramers formula  then remained an open problem.   At the logarithmic scale, the smallest eigenvalues of the infinitesimal generator and the mean exit times were described by Freidlin and Wentzell, in a very general setting \cite[Chapter~6]{FW}.  Their exponents are given by minima over graphs of sums of quasi-potentials.  Each quasi-potential is itself the minimum of an action functional over paths.  In general, these quantities are hard to compute explicitly.  In addition, the prefactors are out of reach of this approach.

Bouchet and Reygner \cite{BR} derived, by formal WKB expansions, a generalization of the Eyring-Kramers formula.  This formula contains an additional factor.   This factor is given by the integral of $\dv\ell$ along the instanton.  Note that the formal derivation of \cite[(1.10)]{BR} also relies on the orthogonality relation $\nabla f\cdot\ell=0$.  This relation is equivalent to the smoothness of the quasi-potential, through the Hamilton-Jacobi equation \cite[Section~2.2.3]{BR}.  In \cite{BR}, the quasi-potential is assumed to be smooth near the instanton \cite[Section~5, assumption~(ii)]{BR}.    When $\dv\ell\ne0$, rigorous results were obtained in \cite{LPMN24,LPMN}, for the exit from a domain whose boundary contains no critical point of $f$.  In this case, the integral of $\dv\ell$  runs from $t=-\infty$ to $t=0$.  The case of a saddle point has remained open so far.  This case requires a careful analysis of the invariant measure near $z_*$.

We also refer to \cite{GSV}.  There, the authors derive formally the sharp asymptotics of the invariant density for a diffusion with a unique stable equilibrium \cite[Proposition 3.3]{GSV}.   The prefactor is expressed in terms of the solution of a matrix Riccati equation along the instanton.  

Finally, we refer to \cite{Be13} for a review of the Eyring-Kramers law and of its generalisations up to the early 2010s.  Many works have been devoted to the subject since then.

\subsubsection{On  Assumption \hyp{(A1)}} \label{re.A1}
As explained in \cite[Section 6.2]{LPMN24}, see also \cite[Section 1.1]{Nec}, assumption \hyp{(A1)} is a regularity assumption on the Freidlin-Wentzell quasi-potential $V$, rather than a restriction on the drift. Indeed, where $V$ is $C^1$, $b$ writes $b=-\frac12\nabla V+\ell$ where  $\nabla V\cdot\ell=0$ \cite[Section~4.3]{FW}. In addition, it is known that $V$ is smooth on an open dense set of the basin of attraction of $x_i$ \cite{DD85,Day87}. The formal derivation of \cite[(1.10)]{BR} relies on the same decomposition, assuming that the quasi-potential with respect to $x_1$ is smooth near the instanton \cite[Sections~2.2 and 5]{BR}. Unfortunately, this quasi-potential is generically not smooth on the separatrix near $z_*$ \cite[Section~5.1]{BR}, whereas the one of the invariant measure is $2(f-\min f)$ under \hyp{(A1)}, and is thus smooth. 
Let us also emphasize that Assumption \hyp{(A1)} is, in a sense, necessary for an Eyring-Kramers formula of the type predicted in \cite{BR}. Indeed, when    \hyp{(A1)} holds,  $f$ decrease along the flow generated by $b$ (because $\frac{d}{dt}f(\psi_t)=-|\nabla f(\psi_t)|^2$ where $
\frac{d}{dt}\psi_t(x)=b(\psi_t(x))$,  $\psi_0(x)=x$).
This  excludes periodic orbits. Without \hyp{(A1)}, the dynamics can be more  complicated. For example, when the boundary of a domain of attraction is an unstable periodic orbit, the distribution of the exit point does not converge as $\eps\to0$, and it depends periodically on $|\log\eps|$ (this is the so-called cycling effect, see \cite{Day94,BG14}).


\subsection{Strategy}
\label{sec.strat}
We follow the potential-theoretic approach to metastability \cite{BEGK}, in the form developed by Lee and Seo \cite{LS} for non-reversible diffusions. Let $\mathscr A_i^\eps$ and $\mathscr B_j(r)$ be small neighborhoods of $x_i$ and $x_j$ (see more precisely \eqref{eq.AB} below). The starting point is the formula 
$$\Eb_{\nu}[\tau_{\mathscr B_j(r)}]=\int h^*_{\mathscr A_i^\eps,\mathscr B_j(r)}\,d\mu^\eps/\cp(\mathscr A_i^\eps,\mathscr B_j(r)),$$
 where $\nu$ is an equilibrium measure on $\partial\mathscr A_i^\eps$ and $h^*_{\mathscr A_i^\eps,\mathscr B_j(r)}$ is the equilibrium potential of the adjoint process. This reduces the problem to the sharp asymptotics of the capacity $\cp(\mathscr A_i^\eps,\mathscr B_j(r))$ and of the integral $\int h^*_{\mathscr A_i^\eps,\mathscr B_j(r)}\,d\mu^\eps$.
\smallskip

\underline{Splitting the generator $\Lg$}.
 \smallskip
 
In \cite{LS}, the potential theory relies on the splitting of $\Lg$ into a part which is symmetric in $L^2(e^{-2f/\eps}dx)$ and a transport part by $\ell$, which is antisymmetric in this space since $\dv(e^{-2f/\eps}\ell)=0$. We use the same splitting in $L^2(\mu^\eps)$. 
More precisely, we write $b=\frac\eps2\nabla\log p^\eps+c^\eps$. Since $\frac\eps2\nabla\log p^\eps=-\nabla f+\frac\eps2\nabla\log R^\eps$ (recall $p^\eps=\eps^{-n/2}e^{-2f/\eps}R^\eps$) and $b=-\nabla f+\ell$, we have that:
\begin{equation}\label{eq.ceps}
c^\eps:=\ell-\tfrac\eps2\nabla\log R^\eps .
\end{equation}
The invariance of $\mu^\eps$, i.e.  $\Lg^\dagger p^\eps=0$ where $\Lg^\dagger\rho:=\frac\eps2\Delta\rho-\dv(b\rho)$ is the formal adjoint of $\Lg$ in $L^2(dx)$, is then equivalent to $\dv(p^\eps c^\eps)=0$ (indeed,   $\Lg^\dagger p^\eps=\dv\big(\frac\eps2\nabla p^\eps-bp^\eps\big)=-\dv(p^\eps c^\eps)$ because $p^\eps c^\eps=p^\eps b-\frac\eps2\nabla p^\eps$).
In this case (see Lemma~\ref{le.div}), we have:
\begin{equation}\label{eq.splitL}
\Lg=\mathscr L^{\rm s}_\eps+\mathscr L^{\rm a}_\eps,\quad \mathscr L^{\rm s}_\eps\psi:=\frac\eps2\,\frac1{p^\eps}\dv\big(p^\eps\nabla\psi\big),\quad \mathscr L^{\rm a}_\eps\psi:=c^\eps\cdot\nabla\psi=\frac1{p^\eps}\dv\big(p^\eps\psi\,c^\eps\big).
\end{equation}
The operator $\mathscr L^{\rm s}_\eps$ is symmetric in $L^2(\mu^\eps)$, and $\mathscr L^{\rm a}_\eps$ is antisymmetric in $L^2(\mu^\eps)$, which gives $\Lg^*=\mathscr L^{\rm s}_\eps-\mathscr L^{\rm a}_\eps$ (the adjoint of $\mathscr L$ in $L^2(\mu^\eps)$). Thus $c^\eps$ plays the role of $\ell$, and $\dv(p^\eps c^\eps)=0$ replaces $\dv\ell=0$. In the Gibbsian case, $R^\eps$ is constant and $c^\eps=\ell$.
\smallskip

All the facts of potential theory that we use (Sections~\ref{sec.pot} and \ref{sec.level}) only rely on \eqref{eq.splitL} and on $\dv(p^\eps c^\eps)=0$, and we prove them in this setting. In particular, we never use $\dv\ell=0$, nor any result of \cite{LMS,LS} whose proof relies on it. The potential theory of \cite{LMS} cannot be applied as such either: although $\Lg$ can be written in the form considered there at fixed $\eps$, some of their global assumptions cannot be checked in our setting (see Remark~\ref{re.LMS}). Some of our proofs also differ from theirs. For instance, the capacity ratio bound of Proposition~\ref{pr.ratio} is obtained directly from a renewal type argument, the Harnack inequality and a comparison of normal derivatives on a small sphere.

 \smallskip

\underline{Sharp asymptotics of  $\cp(\mathscr A_i^\eps,\mathscr B_j(r))$}.
 \smallskip
 
Once the decomposition \eqref{eq.splitL} of $\Lg$  is available, the main difficulty in the proof of Theorem~\ref{th.main} is the sharp asymptotics of the capacity $\cp(\mathscr A_i^\eps,\mathscr B_j(r))$.
 It is estimated through the identity 
 $$\cp(\mathscr A_i^\eps,\mathscr B_j(r))=\int\Phi_{g }\cdot\nabla h_{\mathscr A_i^\eps,\mathscr B_j(r)}\,d\mu^\eps,$$
 which is valid for any admissible test function $g$, where $\Phi_{g }=\frac\eps2\nabla g-g\,c^\eps$ (see indeed Proposition~\ref{pr.captest} below).  
After an integration by parts, this identity splits into a main term and an error term:
\begin{equation}\label{eq.decompo}
\cp(\mathscr A_i^\eps,\mathscr B_j(r))=\frac\eps2\int_S h_{\mathscr A_i^\eps,\mathscr B_j(r)}\,[\partial_ng]\,d\sigma_{p^\eps}-\int h_{\mathscr A_i^\eps,\mathscr B_j(r)}\,\Lg^*g\,d\mu^\eps ,
\end{equation}
where $S$ is a hypersurface on which $g$ is continuous but $\nabla g$ is discontinuous, and $[\partial_ng]$ is the jump of the normal derivative of $g$ across $S$. 
The error term involves the adjoint $\Lg^*=\mathscr L^{\rm s}_\eps-\mathscr L^{\rm a}_\eps$ of $\Lg$ in $L^2(\mu^\eps)$ (see \eqref{eq.splitL}). By \eqref{eq.ceps}, we have that:
\begin{equation}\label{eq.Lstar}
\Lg^*g=\A g+\eps\,\nabla\log R^\eps\cdot\nabla g,\qquad \A:=\tfrac\eps2\Delta-(\nabla f+\ell)\cdot\nabla .
\end{equation}
The term $\eps\,\nabla\log R^\eps\cdot\nabla g$ involves the gradient of the unknown function $R^\eps$. In \cite{LPMN}, where $f$ has a unique minimum and no critical point on the boundary of the domain, this term is controlled thanks to an expansion of $R^\eps$ in all $C^k$ norms \cite[Theorem~2]{LPMN}. 
We did not prove such an expansion in the double-well case: \eqref{eq.pR} only gives the convergence of $R^\eps$ itself, and we only know that $\eps|\nabla\log R^\eps(x)|\le C(1+|x|)$ (Lemma~\ref{le.integr}(b)).
In \cite{LS}, where $\dv\ell=0$, $g$ is an explicit (one dimensional) gaussian  function of the unstable coordinate near $z_*$, as in the reversible case \cite{BEGK}.
In our setting, controlling the error term for this choice of $g$ would require that $R^\eps(x)-R^\eps(z_*)=o(1/\log(1/\eps))$ for $|x-z_*|=O(\sqrt{\eps\log(1/\eps)})$ (see  \cite[(6.1)]{LMS}), whereas \cite{Nec} only gives $R^\eps(x)-R^\eps(z_*)=o(1)$ for $|x-z_*|=O(\sqrt\eps)$.

 \smallskip

\underline{Choice of the test function}.
 \smallskip
 
In order not  to control the term $\eps\,\nabla\log R^\eps\cdot\nabla g$, we use   the identity 
\begin{equation}\label{eq.key}
R^\eps\Lg^*g=(\A-\dv\ell)(R^\eps g),
\end{equation}
  which follows from \eqref{eq.Req} below. We then  choose   (see indeed \eqref{eq.gtest}) the (non explicit) test function:
  $$g_\eps=\mathbf Q_1^\eps/R^\eps$$
   in a small cylinder $\mathscr C_*(\delta_t,\delta_w)$ around $z_*$ (see \eqref{eq.cylinder} and Figure~\ref{fig.cylinder} below). The function $\mathbf Q_1^\eps$ is constructed from $R_\eps$. More precisely, $\mathbf Q_1^\eps$ solves the same equation $(\A-\dv\ell)\mathbf Q_1^\eps=0$ as $R^\eps$ in $\mathscr C_*(\delta_t,\delta_w)$, with boundary values $R^\eps$ on the face $F_+$ of $\mathscr C_*(\delta_t,\delta_w)$ on the side of $x_1$ and $0$ on the face $F_-$  on the side of $x_2$, see Lemma~\ref{le.Q12}  and \eqref{eq.Q12}. Then,  $0\le g_\eps\le1$, $g_\eps=1$ and $g_\eps=0$ on these two faces, and $\Lg^*g_\eps=0$ in $\mathscr C_*(\delta_t,\delta_w)$ (Lemma~\ref{le.Q12} and \eqref{eq.key}).
Consequently, the gradient of $R^\eps$ disappears from the error term in $\mathscr C_*(\delta_t,\delta_w)$, and we do not need to control it. This is the key point of our approach, as detailed in Section~\ref{sec.idea}. The main term (i.e.  the first term in the right-hand side of \eqref{eq.decompo}) then reduces to a surface integral over the separatrix $\Gamma$ near $z_*$. We compute this surface integral   the scale $\sqrt\eps$ using the classification of the bounded harmonic solutions of $\frac12\Delta q-A_*y\cdot\nabla q=0$ on $\R^n$, where $A_*:=\Hz+L_*$, proved in \cite[Lemma~28]{Nec} (see \eqref{eq.Cliouville}). 

Nevertheless, because $\mathbf Q_1^\eps$ and $\mathbf Q_2^\eps$ are not explicit, the price to pay is a study of the functions $\mathbf Q_1^\eps$ and $\mathbf Q_2^\eps$, which are only known to solve an elliptic equation in the cylinder $\mathscr C_*(\delta_t,\delta_w)$   with (non explicit) Dirichlet boundary conditions (by Lemma \ref{le.Q12} (a)). In addition, since $\mathscr C_*(\delta_t,\delta_w)$ has edges (see Figure \ref{fig.cylinder}), the regularity of $\mathbf Q_1^\eps$ and $\mathbf Q_2^\eps$ up to the boundary is not  standard. We need it to justify the integrations by parts, and we also need sharp bounds on $\nabla\mathbf Q_1^\eps$ and $\nabla\mathbf Q_2^\eps$ near the boundary of $\mathscr C_*(\delta_t,\delta_w)$ (see Proposition~\ref{pr.gadm} and its proof, and Proposition~\ref{pr.gradQ} and Lemma~\ref{le.IPP}). Finally, we also need to show that $\mathbf Q_2^\eps$ has the right limit at the scale $\sqrt\eps$ near $z_*$ as $\eps\to0$ to derive  the (expected) asymptotics of the integral over the separatrix (see Proposition~\ref{pr.fluxSigma}).

\subsection{Organisation of the paper and general notation}
\smallskip

\subsubsection{Plan} 
In Section~\ref{sec.input}, we recall the results of \cite{Nec} on the invariant density, together with some preliminary properties of $R^\eps$ and of the dynamics near the saddle point. Section~\ref{sec.pot} is devoted to the potential theory of \eqref{eq.sde} without the divergence-free assumption. In Section~\ref{sec.level}, we prove rough capacity bounds and the leveling of the equilibrium potentials with respect to deterministic initial conditions. The sharp asymptotics of the capacity is proved in Section~\ref{sec.cap}, and Theorem~\ref{th.main} is proved in Section~\ref{sec.proof}.

\subsubsection{General notation} 
\label{sec.GNo}
  For $r>0$ and a set $\mathscr E\subset\R^n$, we denote by $\mathscr V_r(\mathscr E)$ the  closed $r$-neighborhood of $\mathscr E$: 
\begin{equation}\label{eq.Vr}
\mathscr V_r(\mathscr E):=\{x\in\R^n,\ {\rm dist}(x,\mathscr E)\le r\}.
\end{equation}
  For $x\in\R^n$ and $r>0$, we also denote by $\mathscr B(x,r)$ and $\bar{\mathscr B}(x,r)$ the open and closed  balls of center $x$ and radius $r$ in $\mathbb R^n$.
 We write $d\sigma$ for the surface measure on a hypersurface, and $d\sigma_{p^\eps}:=p^\eps d\sigma$. 
For the sake of brevity, we often write  integrals of the form $\int f \, dx$ (for the Lebesgue measure $dx$) over subsets of $\mathbb R^n$, instead of the more explicit notation $\int f(x)\, dx$. We also adopt the same convention for integrals with respect to the surface measure $d\sigma$.

Let $\mathscr U\subset\R^n$ be an open set or the closure of an open set, and let $m\in \mathbb N$. We denote by $C^m(\mathscr U)$ the space of functions $u$ whose partial derivatives $\partial^\beta u$, $|\beta|\le m$, exist and are continuous on $\mathscr U$. When $\mathscr U$ is closed, it means that these derivatives exist in its interior and extend continuously to $\mathscr U$. We set $\|u\|_{C^m(\mathscr U)}:=\sum_{|\beta|\le m}\sup_{\mathscr U}|\partial^\beta u|$. For $\gamma\in(0,1]$, $C^{m,\gamma}(\mathscr U)$ stands for  the (Hölder) space of $u\in C^m(\mathscr U)$ such that (see \cite[Section~4.1]{GT}):
$$
\|u\|_{C^{m,\gamma}(\mathscr U)}:=\|u\|_{C^m(\mathscr U)}+\sum_{|\beta|=m}\ \sup_{x,y\in\mathscr U,\ x\neq y}\frac{|\partial^\beta u(x)-\partial^\beta u(y)|}{|x-y|^\gamma}<+\infty.
$$
 We also say that $u\in C^{m,\gamma}_{\rm loc}(\mathscr U)$ if $u\in C^{m,\gamma}(K)$ for every compact set $K\subset\mathscr U$. The space $C^{0,0}(\mathscr U)=C^{0}(\mathscr U)$ is simply denoted by $C(\mathscr U)$.
 For a $C^1$ map $\Phi$ from an open set of $\R^n$ to $\R^k$, we denote by ${\rm Jac}\,\Phi(x)\in\R^{k\times n}$ its Jacobian matrix at $x$ (or simply $D\Phi(x)$, when no confusion is possible).
Furthermore, we denote by  $\Phi_0$  the standard normal distribution function and by $\varphi_0:=\Phi_0'$, namely:
\begin{equation}\label{eq.Phi0}
\Phi_0(s):=\frac1{\sqrt{2\pi}}\int_{-\infty}^se^{-r^2/2}\,dr,\qquad \varphi_0(s)=\frac1{\sqrt{2\pi}}\,e^{-s^2/2},\qquad s\in\R .
\end{equation}  
Finally, in all this work, we say that a set $\mathscr E\subset \mathbb R^n$ is a compact set with smooth (i.e. $C^\infty$) boundary if it is   the closure of a bounded open set with smooth boundary.

\smallskip

For the convenience of the reader, the main notation used in this work is listed in Appendix~\ref{sec.notation} below, at the whole end of this work.

\section{Invariant density and structure at the saddle point}\label{sec.input}

\subsection{The invariant density}
Recall that $\mathscr D_i:=\{x,\ \phi_t(x)\to x_i\ \text{as } t\to+\infty\}$ is the basin of attraction of $x_i$ for the flow $\phi_t$, and   $\Gamma:=\R^n\setminus(\mathscr D_1\cup\mathscr D_2)$ is  the separatrix, which is the stable manifold of $z_*$. For $x\in\mathscr D_i$ and $x\in\Gamma$ respectively, we define:
$$
\Psi_i(x):=\exp\Big(-\int_0^{+\infty}\dv\ell(\phi_t(x))\,dt\Big) \ \text{ and } \ \Psi_\Gamma(x):=\exp\Big(-\int_0^{+\infty}\dv\ell(\phi_t(x))\,dt\Big).
$$
For $i=1,2$,  we also define the constants $\mathscr N_i:=\int_{\R^n}e^{-y\cdot\mathscr H(x_i)y}\,dy=\pi^{n/2}(\det\mathscr H(x_i))^{-1/2}$.

We now recall the main results of \cite{Nec}, which are the starting points of our investigations on the mean transition time. 

\begin{theorem}[\cite{Nec}, Theorem~3 and Corollary~13]\label{th.input}
Assume \hyp{(A)}. Then,  for $\eps>0$ small enough, the process \eqref{eq.sde} has a unique invariant probability measure $\mu^\eps$, with a smooth positive density $p^\eps=\eps^{-n/2}e^{-2f/\eps}R^\eps$. In addition,  the following hold:
\begin{enumerate}
\item[(i)] For every $m\in(0,1)$, there exist  $C_m>0$ such that $\int_{\mathbb R^n} e^{2mf/\eps}\,d\mu^\eps\le C_m$ for all $\eps>0$ small enough.
\smallskip

\item[(ii)] When $\eps\to 0$, $R^\eps\to R_0$ uniformly on compact subsets of $\R^n$, where $R_0$ is the continuous positive function defined by:
\begin{equation}\label{eq.R0}
R_0=c_1\Psi_1\ \text{on }\mathscr D_1,\qquad R_0=c_2\Psi_2\ \text{on }\mathscr D_2,\qquad R_0=R_0(z_*)\Psi_\Gamma\ \text{on }\Gamma,
\end{equation}
with $c_1\Psi_1^\star=c_2\Psi_2^\star=R_0(z_*)$, and with explicit constants $c_1,c_2>0$.
\smallskip

\item[(iii)]  For every $r>0$ such that $\bar{\mathscr B}(x_i,r)\subset\mathscr D_i$, it holds that $e^{2f(x_i)/\eps}\mu^\eps(\mathscr B(x_i,r))\to c_i\mathscr N_i$ as $\eps\to0$, $i=1,2$. 
\end{enumerate}
\end{theorem}
\noindent

Observe that  $R_0(x_i)=c_i$ since $\Psi_i(x_i)=1$, and note also that:
\begin{equation}\label{eq.ratioR0}
\frac{R_0(x_i)}{R_0(z_*)}=\frac1{\Psi_i^\star},\qquad i=1,2 .
\end{equation}
We stress that the explicit values of the constants $c_1,c_2$ given in \cite[Theorem~3]{Nec} will play no role in the sequel. Indeed,  only the relation $c_1\Psi_1^\star=c_2\Psi_2^\star=R_0(z_*)$, i.e.  \eqref{eq.ratioR0}, will be used.  
Moreover, by \cite[Lemma~4(b)]{Nec}, the invariance of $\mu^\eps$ is equivalent to (recall \eqref{eq.Lstar}):
\begin{equation}\label{eq.Req}
\A R^\eps-(\dv\ell)R^\eps=0\quad\text{on }\R^n .
\end{equation}

\subsection{Divergence structure}
The following lemma sums up the algebraic facts we mentioned in Section \ref{sec.strat} about $\mathscr L_\eps$. 

\begin{lemma}\label{le.div} Assume \hyp{(A)}.
Let $c^\eps$ be defined by \eqref{eq.ceps}. Then,  we have $\dv(p^\eps c^\eps)=0$ on $\R^n$, and   \eqref{eq.splitL} holds. Moreover, for every $\psi,\varphi\in C^\infty_c(\R^n)$, it holds that:
\begin{equation}\label{eq.symanti}
\int_{\R^n}(\mathscr L^{\rm s}_\eps\psi)\,\varphi\,d\mu^\eps=-\frac\eps2\int_{\R^n}\nabla\psi\cdot\nabla\varphi\,d\mu^\eps,\qquad \int_{\R^n}(\mathscr L^{\rm a}_\eps\psi)\,\varphi\,d\mu^\eps=-\int_{\R^n}\psi\,(\mathscr L^{\rm a}_\eps\varphi)\,d\mu^\eps .
\end{equation}
Consequently, the adjoint of $\Lg$ in $L^2(\mu^\eps)$ is $\Lg^*=\mathscr L^{\rm s}_\eps-\mathscr L^{\rm a}_\eps$, which is given by \eqref{eq.Lstar}, and for every $\psi\in C^2(\R^n)$,
\begin{equation}\label{eq.symanti2}
\Lg\psi=\frac1{p^\eps}\dv\Big(p^\eps\big[\tfrac\eps2\nabla\psi+\psi\,c^\eps\big]\Big) \ \text{ and } \  \Lg^*\psi=\frac1{p^\eps}\dv\Big(p^\eps\big[\tfrac\eps2\nabla\psi-\psi\,c^\eps\big]\Big).
\end{equation}
\end{lemma}

\begin{proof}
Because we have  $c^\eps=b-\frac\eps2\nabla\log p^\eps$, we have $p^\eps c^\eps=p^\eps b-\frac\eps2\nabla p^\eps$. In addition, $\dv(p^\eps c^\eps)=0$ is  just the stationary Fokker-Planck equation $\mathscr L_\eps^\dagger p_\eps=0$ where $\mathscr L_\eps^\dagger$ is the (formal) adjoint of $\mathscr L_\eps$ in $L^2(\mathbb R^n,dx)$. Then,  one has $\frac1{p^\eps}\dv(p^\eps\psi c^\eps)=c^\eps\cdot\nabla\psi$ and $\mathscr L^{\rm s}_\eps\psi=\frac\eps2\Delta\psi+\frac\eps2\nabla\log p^\eps\cdot\nabla\psi$. This implies  \eqref{eq.splitL} and the two divergence formulas (note that \eqref{eq.symanti} follow from the divergence theorem, using $\dv(p^\eps c^\eps)=0$ for the second one). Finally, $\Lg^*\psi=\frac\eps2\Delta\psi+(\frac\eps2\nabla\log p^\eps-c^\eps)\cdot\nabla\psi$ is \eqref{eq.Lstar} by \eqref{eq.ceps}.
\end{proof}


\begin{remark}\label{re.LMS}
Recall   $b=\frac\varepsilon2\nabla\log p^\varepsilon+c^\varepsilon$, see \eqref{eq.ceps}. 
Then, by Lemma~\ref{le.div},  one can write: 
$$\Lg\psi=e^{V^\eps}\dv(e^{-V^\eps}\mathbb M^\eps\nabla\psi)$$
 whith  $V^\eps:=-\log p^\eps=2f/\eps-\log R^\eps+\frac n2\log\eps$ and $\mathbb M^\eps:=\frac\eps2{\rm Id}+\mathbb N^\eps/p^\eps$, and where $\mathbb N^\eps$ is any smooth antisymmetric matrix field with $\dv \mathbb N^\eps=p^\eps c^\eps$ (it exists by the Poincar\'e lemma, because one has $\dv(p^\eps c^\eps)=0$ on $\R^n$). therefore,  \eqref{eq.sde} fits in the framework of \cite[Section~2]{LMS}, at fixed $\eps$, with the non-explicit potential $V^\eps$. However, the global assumptions of \cite{LMS}, namely the boundedness of $\mathbb M^\eps$ on $\R^n$ and the Lyapunov condition $\Lg V^\eps\le-c$ outside a compact set, are not easy to check here, since we did not prove any bound on $\mathbb N^\eps$ and $\nabla\log R^\eps$ at infinity, and we do not know whether such bounds hold.  For that reason, we (only) prove the facts we need from the potential theoretic approach in our setting in Section~\ref{sec.pot}.   Let us observe that the transpose of $\mathbb M^\eps$ is $(\mathbb M^\eps)^T=\frac\eps2{\rm Id}-\mathbb N^\eps/p^\eps$. Thus, one has that $\Lg^*\psi=e^{V^\eps}\dv (e^{-V^\eps}(\mathbb M^\eps)^T\nabla\psi )$ is the operator associated with $(\mathbb M^\eps)^T$ in \cite{LMS}, which defines the adjoint process and the adjoint equilibrium potentials there.
\end{remark}

\subsection{Linear algebra at the saddle point}
\label{sec.Lalgb}
Let $A_*:=\Hz+L_*$ (recall that $L_*:={\rm Jac}\,\ell(z_*)$). By \cite[Lemma~5(c)]{Nec}, $A_*$ has a unique eigenvalue $-\nu_*$ with negative real part. It is real and simple, and we denote by $e_*$ and $u_*$ associated right and left eigenvectors, i.e. 
$$
A_*e_*=-\nu_*e_* \ \text{ and } \  A_*^Tu_*=-\nu_*u_*,\quad\text{normalised by } u_*\cdot e_*=1 .
$$
Up to changing $(e_*,u_*)$ into $(-e_*,-u_*)$, we assume that $u_*$ points towards $\mathscr D_1$, in the sense that the branch $\gamma_1$ leaves $z_*$ in the half-space $\{u_*\cdot(x-z_*)>0\}$. The vector $e_*$ spans the unstable direction of the linearised flow $\dot y=-A_*y$ at $z_*$. Let us define:
\begin{equation}\label{eq.xi}
\xi_*:=u_*/|u_*| \ \text{ and } \  T_*:=\xi_*^\perp=\ker u_*^T.
\end{equation}
 Then one has $\R^n=\R e_*\oplus T_*$. In addition, let $P_*:=\mathrm{Id}-e_*u_*^T$ be the projection onto $T_*$ along $e_*$, which will be used for the coordinates of the cylinder in Section~\ref{sec.cylinder}. We also denote by $\Pi_*:=\mathrm{Id}-\xi_*\xi_*^T$ the orthogonal projection onto $T_*$. For $y\in\R^n$ we write $y=s\xi_*+v$, with $s=\xi_*\cdot y$ and $v=\Pi_*y\in T_*$. We also define  $a_*:=\xi_*\cdot\Hz\xi_*$, $\beta_*:=\Pi_*\Hz\xi_*\in T_*$ and $\mathscr H_T:=\Pi_*\Hz|_{T_*}$. Then, one has:
\begin{equation}\label{eq.block}
y\cdot\Hz y=a_*s^2+2s\,\beta_*\cdot v+v\cdot \mathscr H_Tv .
\end{equation}


\begin{lemma}\label{le.gauss}
Assume \hyp{(A)}. Then:
\begin{enumerate}
\item[(a)] $\Hz L_*$ is antisymmetric, $\tr L_*=0$, and $\ell(c)=\dv\ell(c)=0$ at every critical point $c$ of the function $f$. 
\smallskip

\item[(b)] $\xi_*\cdot\Hz^{-1}\xi_*=-1/\nu_*$, and $\nu_*$ is the unique positive eigenvalue of ${\rm Jac}\,b(z_*)=-\Hz+L_*$.
\smallskip

\item[(c)] The matrix $\mathscr H_T$ is positive definite,  $\det \mathscr H_T=|\det\Hz|/\nu_*$, and we have $a_*-\beta_*\cdot \mathscr H_T^{-1}\beta_*=-\nu_*$.
\smallskip

\item[(d)] For $y=s\xi_*+v$, we have $y\cdot\Hz y+\nu_*s^2=(v+s\,\omega_*)\cdot \mathscr H_T(v+s\,\omega_*)$, with $\omega_*:=\mathscr H_T^{-1}\beta_*$. In particular, the symmetric matrix $\Hz+\nu_*\xi_*\xi_*^T$ is non-negative, with kernel spanned by $\Hz^{-1}\xi_*$.
\smallskip

\item[(e)] There exists a constant  $c_*>0$ such that,  for all $y\in\R^n$, $y\cdot\Hz y+2\nu_*s^2\ge c_*|y|^2$ and $y\cdot\Hz y\ge c_*|v|^2-c_*^{-1}s^2$.
\end{enumerate}
\end{lemma}

\begin{proof}
Item (a) is \cite[Lemma~4(a) and (c)]{Nec}.

(b) The first identity in (b)   is \cite[Lemma~1.8(iii)]{LPM}. For the second claim, Item (a) implies that  $L_*^T=-\Hz L_*\Hz^{-1}$. Thus, one has $\Hz^{-1}({\rm Jac}\,b(z_*))^T\Hz=-\Hz-L_*=-A_*$. In particular, ${\rm Jac}\,b(z_*)$ has the same spectrum as $-A_*$.

(c) The positivity of $\mathscr H_T$ is \cite[Lemma~5(c)]{Nec}. With the decomposition $\mathbb{R}\xi_* \oplus T_*$ (see \eqref{eq.block}), one has  that:
$$\mathscr {H}_* = \begin{pmatrix} a_* & \beta_*^T \\  \beta_* & \mathscr{H}_T \end{pmatrix}.$$
The Schur complement of $\mathscr H_T$ is the scalar $a_* - \beta_* \cdot \mathscr H_T^{-1} \beta_*$. Thus,  one has $\xi_*\cdot\Hz^{-1}\xi_*=  (\mathscr  H_*^{-1})_{11} =(a_*-\beta_*\cdot \mathscr H_T^{-1}\beta_*)^{-1}$ and $\det\Hz=(a_*-\beta_*\cdot \mathscr H_T^{-1}\beta_*)\det \mathscr H_T$.
 We then conclude with Item  (b).

(d) Completing the square in \eqref{eq.block} implies that: 
$$y\cdot\Hz y=(v+s\omega_*)\cdot \mathscr H_T(v+s\omega_*)+s^2(a_*-\beta_*\cdot \mathscr H_T^{-1}\beta_*).$$
We then  use Item (c) to deduce  the desired identity for $y\cdot\Hz y+\nu_*s^2$.  
The kernel of the non-negative quadratic form $y\mapsto y\cdot(\Hz+\nu_*\xi_*\xi_*^T)y=y\cdot\Hz y+\nu_*s^2$, where $y=s\xi_*+v$ with $s=\xi_*\cdot y$ and $v\in T_*$, is thus $\{v=-s\,\omega_*\}=\{s\,\xi_*-s\,\omega_*,\ s\in\R\}=\R\,(\xi_*-\omega_*)$, which is one-dimensional since $\omega_*\in T_*$. In addition, this kernel  contains $\Hz^{-1}\xi_*$, since $(\Hz+\nu_*\xi_*\xi_*^T)\Hz^{-1}\xi_*=\xi_*+\nu_*(\xi_*\cdot\Hz^{-1}\xi_*)\xi_*=0$ (by Item  (b)).

(e) By Item (d), we have $y\cdot\Hz y+2\nu_*s^2=|v+s\omega_*|_{\mathscr H_T}^2+\nu_*s^2$, which is a positive definite quadratic form of $(s,v)$. The second inequality also follows from Item (d) writing: 
$$y\cdot\Hz y\ \ge\ \lambda\Big(\tfrac12|v|^2-|\omega_*|^2s^2\Big)-\nu_*s^2=\frac\lambda2\,|v|^2-\big(\lambda|\omega_*|^2+\nu_*\big)s^2,$$
where $\lambda>0$ is such that $|v|_{\mathscr H_T}^2\ge\lambda|v|^2$ for every $v\in T_*$ (by Item  (c)). 
\end{proof}

\subsection{Bounds on $R^\eps$ and on the drift $c^\eps$}
Recall that $c^\eps=\ell-\frac{\eps}2 \nabla \log R_\eps$ (see \eqref{eq.ceps}). 
The following properties on $R^\eps$ and on  $c^\eps$ will be needed. 

\begin{lemma}\label{le.integr}
Assume \hyp{(A)}. Then,  the following hold:
\begin{enumerate}
\item[(a)] For every compact set $K\subset\R^n$, there exist  $C_K>0$ and $\eps_K\in(0,\eps_0]$ such that $C_K^{-1}\le R^\eps\le C_K$ on $K$ for every $\eps\in(0,\eps_K]$.
\smallskip

\item[(b)]  There exists $\epsilon_0,C>0$, for every $\eps\in (0,\eps_0]$ and  all $x\in\R^n$, $\eps|\nabla\log R^\eps(x)|\le C(1+|x|)$. In particular, one has $|c^\eps(x)|\le C(1+|x|)$ (recall \eqref{eq.ceps}). We emphasize that $C>0$ is independent of $\eps>0$. 
\smallskip
\item[(c)] For every $k\ge1$ and $\eps>0$ small enough, there is $C_{k,\eps}>0$ such that $\int_{\R^n}(1+|x|)^k\,d\mu^\eps\le C_{k,\eps}$.
\smallskip

\item[(d)] There exists $C>0$ such that for every $\epsilon>0$ small enough, every  $\rho_0>0$,  and every bounded solution $v$ of $\Lg v=0$ or $\Lg^*v=0$ in $\{|x|>\rho_0\}$, 
$$|\nabla v(x)|\le (C/\eps)\sup|v|\,(1+|x|), \ \text{ for } \, |x|\ge\rho_0+1.$$

\item[(e)]  For every compact set $\mathscr K\subset\R^n$ with smooth boundary,  the function $u(x):=\Eb_x[\tau_{\mathscr K}]$, which is smooth in $\R^n\setminus\mathscr K$ and up to $\partial\mathscr K$ (Lemma~\ref{le.appu}), satisfies $u(x)+|\nabla u(x)|\le C_{\eps,\mathscr K}(1+|x|)^3$ for all $x\in\R^n\setminus\partial\mathscr K$.
\end{enumerate}
Here, the constants  $C_{k,\eps}$ and $C_{\eps,\mathscr K}$ may depend on $\eps$, which explains the notation.   
\end{lemma}

Let us recall that   in this paper, a compact set with smooth boundary is (by definition)   the closure of a bounded open set with smooth boundary (see indeed the end of Section \ref{sec.GNo}).

\begin{proof}
We write $F:=\nabla f+\ell$. Note that by by Assumption \hyp{(A2)}, there exists $C>0$ such that for all $x\in \mathbb R^n$,  $|F(x)|\le C(1+|x|)$ and $\|{\rm Jac}\,F\|_\infty<\infty$.
\smallskip

(a).  This follows from Theorem~\ref{th.input}(ii) because the limit  function  $R_0$ is continuous and positive.
\smallskip

(b). Let $x_0\in\R^n$ and $\varrho_\eps:=\eps/(1+|x_0|)<1$ for $0<\eps< 1$. The function $\tilde R(y):=R^\eps(x_0+\varrho_\eps y)$ solves, by \eqref{eq.Req} multiplied by $2\varrho_\eps^2/\eps$, the equation:
$$
\Delta\tilde R-\tilde F\cdot\nabla\tilde R-\tilde c\,\tilde R=0\quad\text{on }\mathscr B(0,2),$$
where 
 $$\tilde F(y):=\frac{2\varrho_\eps}\eps F(x_0+\varrho_\eps y)\ \text{ and } \ \tilde c(y):=\frac{2\varrho_\eps^2}\eps\dv\ell(x_0+\varrho_\eps y).
$$
For $|y|\le2$, we have $|\tilde F(y)|\le\frac{2C(1+|x_0|+2)}{1+|x_0|}\le C$ and $|\tilde c(y)|\le2\eps\|\dv\ell\|_\infty$. Moreover, since $\varrho_\eps\le\eps$, one has:
$$
|\nabla\tilde F|\le\frac{2\varrho_\eps^2}\eps\|{\rm Jac}\,F\|_\infty\le2\eps\|{\rm Jac}\,F\|_\infty \ \text{ and } \  |\nabla\tilde c|\le\frac{2\varrho_\eps^3}\eps\|\nabla\dv\ell\|_\infty\le2\eps^2\|\nabla\dv\ell\|_\infty .
$$
Hence the coefficients of the equations satisfied by $\tilde R$ are bounded in $C^1(\mathscr B(0,2))$, uniformly in $x_0$ and $\eps\le1$. Because we have  $\tilde R>0$, the Harnack inequality \cite[Corollary~9.25]{GT} implies that  $\sup_{\mathscr B(0,1)}\tilde R\le C\tilde R(0)$, and the interior Schauder estimate \cite[Corollary~6.3]{GT} implies that  $|\nabla\tilde R(0)|\le C\sup_{\mathscr B(0,1)}\tilde R$. Thus, one deduces that  $\varrho_\eps|\nabla R^\eps(x_0)|\le CR^\eps(x_0)$, i.e.  $\eps|\nabla\log R^\eps(x_0)|\le C(1+|x_0|)$, where $C>0$ does not depend on $\eps$ nor on the point $x_0$. This shows the first claim in Item (b). The bound on $c^\eps=\ell-\frac\eps2\nabla\log R^\eps$ follows since $|\ell(x)|\le C(1+|x|)$ by \hyp{(A2)}.
\smallskip

(c).  We first note that $f(x)\ge\kappa_\infty|x|-C$ on $\R^n$. Indeed, the argument for that is very standard (it suffices to consider the curves  $\dot y=-\nabla f(y)/|\nabla f(y)|$ with  $y(0)=x$ and $|x|> R_\infty$, see  for example \cite{LPMN}). Consequently, with such an lower bound on $f$, one gets that $(1+|x|)^k\le C_{k,\eps} e^{f(x)/\eps}$, and the moment bound $\int_{\mathbb R^n}(1+|x|)^k\,d\mu^\eps<\infty$ follows from Theorem~\ref{th.input}(i) with $m=1/2$.
\smallskip

(d).  Let $0<\eps< 1$. By (b), the drifts $b$ of the operator $\Lg$ and $\eps\nabla\log p^\eps-b=-F+\eps\nabla\log R^\eps$ of $\Lg^*$ are bounded by $C(1+|x|)$, where $C>0$ is independent  of $\eps>0$ small enough and $x\in \mathbb R^n$. Let $v$ be a function as in the statement of Item (d). Consider  $|x_0|\ge\rho_0+1$ and recall that $\varrho_\eps= \eps/(1+|x_0|)$. Set $\tilde v(y):=v(x_0+\varrho_\eps y)$. Note that $\mathscr B(x_0,2\varrho_\eps)\subset\{|x|>\rho_0\}$ (because $2\varrho_\eps=2\eps/(1+|x_0|)\le\eps<1$ because $|x_0|\ge\rho_0+1\ge1$).  Thus, and as in the proof of Item (b), the function $\tilde v$ solves the equation $\Delta\tilde v+\tilde b\cdot\nabla\tilde v=0$ on $\mathscr B(0,2)$ with 
$$\tilde b(y)=\frac{2\varrho_\varepsilon}{\varepsilon}\,b(x_0+\varrho_\varepsilon y).$$
We have for every  $|y|\le2$:  
$$|\tilde b(y)|\le\frac{2}{1+|x_0|}\,C(1+|x_0|+2)\le3C,$$
where   $C>0$ does not depend on $x_0$, $\rho_0$, $v$ and $\eps>0$.
  By the $W^{2,p}$ interior estimates (see \cite[Theorem~9.11]{GT}) together with  the Sobolev embedding $W^{2,p}(\mathscr B(0,1))\subset C^{1}(\bar{\mathscr B}(0,1))$ valid for $p>1$ large enough, we get that  $|\nabla\tilde v(0)|\le C\sup|v|$, i.e.  $|\nabla v(x_0)|\le C \varrho_\eps^{-1}\sup|v|\le C \eps^{-1}(1+|x_0|)\sup|v|$.
\smallskip

(e).  By \hyp{(A1)}, $\Lg f=\frac\eps2\Delta f-|\nabla f|^2\le\frac\eps2\|\Delta f\|_\infty-\kappa_\infty^2\le-\frac12\kappa_\infty^2$ on $\{|x|\ge R_\infty\}$, for $\eps\le\kappa_\infty^2/\|\Delta f\|_\infty$. Let $\rho_1\ge R_\infty$ such that $\mathscr K\subset\mathscr B(0,\rho_1)$. Recall  $\tau_{\bar{\mathscr B}(0,\rho_1)}$ is  the first  hitting time of $\bar{\mathscr B}(0,\rho_1)$, see \eqref{eq.hitt}. By Dynkin's formula and since $f\ge0$, for $|x|\ge\rho_1$, one has:
$$
\Eb_x[\tau_{\bar{\mathscr B}(0,\rho_1)}]\le\frac2{\kappa_\infty^2}f(x)\le C(1+|x|^2),
$$
 where the last inequality follows from \hyp{(A2)}. By Lemma~\ref{le.appu}, $u$ is continuous on $\R^n$, and thus bounded on $\bar{\mathscr B}(0,\rho_1)$.

 By the strong Markov property at time $\tau_{\bar{\mathscr B}(0,\rho_1)}\le\tau_{\mathscr K}$, we have $u(x)=\Eb_x[\tau_{\bar{\mathscr B}(0,\rho_1)}]+\Eb_x[u(X_{\tau_{\bar{\mathscr B}(0,\rho_1)}})]$ with $X_{\tau_{\bar{\mathscr B}(0,\rho_1)}}\in\bar{\mathscr B}(0,\rho_1)$. 
Therefore, we get that (for some $C'_{\eps,\mathscr B}>0$):
$$
u(x)\le\Eb_x[\tau_{\bar{\mathscr B}(0,\rho_1)}]+\sup_{\bar{\mathscr B}(0,\rho_1)}u\le C'_{\eps,\mathscr K}(1+|x|^2), \ \ |x|\ge \rho_1.
$$
Let $x_0\in \mathbb R^n\setminus\partial\mathscr K$.
 Note that on $\bar{\mathscr B}(0,\rho_1+3)\setminus\partial\mathscr K$, $\nabla u$ is bounded, since $u=0$ on $\mathscr K$ and $u$ is smooth up to $\partial\mathscr K$ by Lemma~\ref{le.appu}. 
We thus  consider  $x_0\in\R^n$ with $|x_0| \ge \rho_1+3$. Then, one has  $\mathscr B(x_0,2\varrho_\eps)\subset\{|x|>\rho_1\}\subset\R^n\setminus\mathscr K$ since $\varrho_\eps\le1$.
 The rescaled function $\tilde u(y):=u(x_0+\varrho_\eps y)$ solves $\Delta\tilde u+\tilde b\cdot\nabla\tilde u=-2\varrho_\eps^2/\eps$ on $\mathscr B(0,2)$ (by Lemma~\ref{le.appu}). Then, as in the proof of Item (d), but now with the bounded right-hand side $-2\varrho_\eps^2/\eps$, we deduce that $|\nabla u(x_0)|\le C\varrho_\eps^{-1}\big(\sup_{\mathscr B(x_0,2\varrho_\eps)}u+1\big)\le C_{\eps,\mathscr B}(1+|x_0|)^3$ for all $|x_0|\ge\rho_1+3$. This ends the proof of Item (e).
\end{proof}

\subsection{The cylinder at the saddle point}\label{sec.cylinder}
We recall the objects of \cite[Sections~2 and 5]{Nec} which we use in Section~\ref{sec.cap}. Let $Z$ be the solution of the stochastic differential equation:
\begin{equation}\label{eq.Zproc}
dZ_s=-(\nabla f+\ell)(Z_s)\,ds+\sqrt\eps\,dB_s.
\end{equation}
The infinitesimal generator of $Z$   is the operator $\A$. Recall  \eqref{eq.Req}. recall also that   $e_*$ is the right eigenvector of $A_*=\Hz+L_*$ associated with $-\nu_*$, normalized by $u_*\cdot e_*=1$ (see indeed Section \ref{sec.Lalgb}). 

\begin{lemma}[\cite{Nec}, Lemmas~7 and 8, Remark 26,  and Section~5.2]\label{le.coord} Assume \hyp{(A)}.
There are a neighborhood $\mathscr V_*$ of $z_*$ and smooth coordinates $x\mapsto(t(x),w(x))\in\R\times T_*$ on $\mathscr V_*$, where $T_*=\ker u_*^T$, with $t(z_*)=0$, $w(z_*)=0$, $\nabla t(z_*)=u_*$, and $-(\nabla f+\ell)\cdot\nabla t=t\,(\nu_*+g_t)$ for a smooth function $g_t$ with $g_t(z_*)=0$. 
Moreover, setting $y:=x-z_*$,   for every $x\in\mathscr V_*$, it holds that:
\begin{equation}\label{eq.w(x)}
w(x)=y-(u_*\cdot y)\,e_*+O(|y|^2)\ \text{ and } \  y=t(x)\,e_*+w(x)+O(|y|^2).
\end{equation}
Furthermore, let $Q_*$ be the symmetric positive definite form on $T_*$ given by \eqref{eq.Q*} and \eqref{eq.Q*2} below, and let $|w|_{Q_*}:=\sqrt{w\cdot Q_*w}$ be the associated norm on $T_*$. For $\delta_t,\delta_w>0$, we define the cylinder (centered at $z_*$) and its three faces by
\begin{equation}\label{eq.cylinder}
\begin{aligned}
&\mathscr C_*(\delta_t,\delta_w):=\{x\in\mathscr V_*,\ |t|<\delta_t,\ |w|_{Q_*}<\delta_w\},\\
&F_\pm:=\{x\in\mathscr V_*,\ t=\pm\delta_t,\ |w|_{Q_*}\le\delta_w\},\qquad F_w:=\{x\in\mathscr V_*,\ |t|\le\delta_t,\ |w|_{Q_*}=\delta_w\}.
\end{aligned}
\end{equation}
We denote by $\tau_*$ the first  exit time of $\mathscr C_*(\delta_t,\delta_w)$ for the process $Z$. Finally, up to reducing the thresholds of \cite[Lemma~9]{Nec}, there exist  $\delta_0\in(0,1]$ and, for every $\delta_t\le\delta_0$, a number $\delta_1(\delta_t)\in(0,\delta_t]$ such that, for every $\delta_w\le\delta_1(\delta_t)$, the following hold.
\begin{enumerate}
\item[(a)]  Since $u_*$ points towards $\mathscr D_1$, 
\begin{equation*}
\left\{
\begin{aligned}
&\mathscr C_*(\delta_t,\delta_w)\cap\{t>0\}\subset\mathscr D_1,\\
&\mathscr C_*(\delta_t,\delta_w)\cap\{t<0\}\subset\mathscr D_2,\\
&\mathscr C_*(\delta_t,\delta_w)\cap\Gamma=\mathscr C_*(\delta_t,\delta_w)\cap\{t=0\}.
\end{aligned}
\right.
\end{equation*}

\item[(b)] There exist constants $\sigma_+\ge\sigma_->0$ such that  $\sigma_-^2\le|\nabla t|^2\le\sigma_+^2$ on $\bar{\mathscr C}_*(\delta_t,\delta_w)$. Furthermore,   $\nu_*+g_t\ge\nu_*/2$ on $\bar{\mathscr C}_*(\delta_t,\delta_w)$ and $\Delta t$ is bounded  over on $\bar{\mathscr C}_*(\delta_t,\delta_w)$. In addition, using  It\^o's formula, one has as long as $Z_s\in\mathscr C_*(\delta_t,\delta_w)$:
\begin{equation}\label{eq.itocoord}
d\,t(Z_s)=\Big[t(\nu_*+g_t)+\frac\eps2\Delta t\Big](Z_s)\,ds+\sqrt\eps\,\nabla t(Z_s)\cdot dB_s .
\end{equation}
\item[(c)] For every $p>0$ and $\eps>0$ small enough (depending on $p$), it holds that:
$$\sup_{x\in\mathscr C_*(\delta_t,\delta_w)}\Eb_x\big[\exp\big(p\int_0^{\tau_*}|Z_s-z_*|\,ds\big)\big]\le e^{C_p(\delta_t+\delta_w)}.$$
 In particular, because $|\dv\ell(x)|\le C|x-z_*|$, one has:
\begin{equation}\label{eq.Cmom}
\sup_{x\in\mathscr C_*(\delta_t,\delta_w)}\Eb_x\Big[\exp\Big(2\int_0^{\tau_*}|\dv\ell(Z_s)|\,ds\Big)\Big]\le C .
\end{equation}

\item[(d)] There is $c_w>0$ such that, for $\eps>0$ small enough (depending $\delta_t$):
\begin{equation}\label{eq.Cside}
\sup\big\{\Pb_x[Z_{\tau_*}\in F_w],\ x\in\mathscr C_*(\delta_t,\delta_w) \text{ s.t. }  |w(x)|_{Q_*}\le\delta_w/2\big\}\le e^{-c_w\delta_w^2/\eps}.
\end{equation}

\item[(e)] 
For every $\eps>0$ small enough, every $K\ge1$, and all  $x\in\mathscr C_*(\delta_t,\delta_w)$:
\begin{equation}\label{eq.Cwhich}
\left\{
\begin{aligned}
&t(x)\ge K\sqrt\eps\ \Rightarrow\ \Pb_x[Z_{\tau_*}\in F_-]\le\mathbf p(K),\\
&t(x)\le-K\sqrt\eps\ \Rightarrow\ \Pb_x[Z_{\tau_*}\in F_+]\le\mathbf p(K),
\end{aligned}
\right.
\end{equation}
where $\mathbf p(K):=\int_K^{+\infty}e^{-c_\star r^2}dr\big/\int_1^{+\infty}e^{-c_\star r^2}dr\to0$ as $K\to+\infty$, and $c_\star:=\nu_*/(4\sigma_+^2)$.
\smallskip

\item[(f)] Every bounded $C^2$ solution $q$ of $\frac12\Delta q-A_*y\cdot\nabla q=0$ on $\R^n$ is of the form (recall \eqref{eq.Phi0}):
\begin{equation}\label{eq.Cliouville}
q(y)=a_1+a_2\,\Phi_0(\kappa_*u_*\cdot y),\qquad a_1,a_2\in\R,\qquad\kappa_*:=\sqrt{2\nu_*}/|u_*| .
\end{equation}
\end{enumerate}
\end{lemma}
Let us mention that Eq. \eqref{eq.w(x)} is not written in this form in \cite{Nec}, but it is a consequence of \cite[Eq. (2.8)]{Nec}.
Let us also mention that one can take for $Q_*$ the symmetric positive definite form on $T_*$ given by
\begin{equation}\label{eq.Q*}
w\cdot Q_*w':=\int_0^{+\infty}e^{-sA_*}w\cdot e^{-sA_*}w'\,ds,\qquad w,w'\in T_*. 
\end{equation}
This form  is finite since $T_*$ is invariant under $A_*$ and $-A_*|_{T_*}$ is stable \cite[Lemma~5(c)]{Nec}. Then,  one has $|w|_{Q_*}^2=\int_0^{+\infty}|e^{-sA_*}w|^2ds$, and in addition, 
\begin{equation}\label{eq.Q*2}
w\cdot Q_*(-A_*)w=\frac12\int_0^{+\infty}\frac{d}{ds}|e^{-sA_*}w|^2ds=-\frac12|w|^2\le-2\mu_*|w|_{Q_*}^2,\qquad w\in T_*,
\end{equation}
with $\mu_*:=1/(4\|Q_*\|)$ (because  $|w|_{Q_*}^2\le\|Q_*\|\,|w|^2$).

\medskip

\noindent
 \textbf{Choice of $\mathscr V_*$}. Up to reducing $\mathscr V_*$, we now  assume that $x_1,x_2\notin\bar{\mathscr V}_*$ and:
\begin{equation}\label{eq.choice}
\mathscr V_*=\mathscr C_*(\delta_0^*,\delta_1(\delta_0^*)) \text{ for some } \delta_0^*\in(0,\delta_0].
\end{equation}  
 In the following, we  only consider cylinders $\mathscr C_*(\delta_t,\delta_w)$ with $\delta_t<\delta_0^*$ and $\delta_w<\delta_1(\delta_0^*)$, so that we have  $\bar{\mathscr C}_*(\delta_t,\delta_w)\subset\mathscr V_*$. 
 In particular Item (a)  applied to $\mathscr V_*$ itself  implies that: 
 \begin{equation}\label{eq.Vstar}
\mathscr V_*\cap\{t>0\}\subset\mathscr D_1,\qquad\mathscr V_*\cap\{t<0\}\subset\mathscr D_2,\qquad\Gamma\cap\mathscr V_*=\mathscr V_*\cap\{t=0\}.
\end{equation}
We also  assume that Item (b) now holds on $\mathscr V_*$ and in particular $\sigma_\pm$ do not depend on  $\delta_t<\delta_0^*$ and $\delta_w<\delta_1(\delta_0^*)$. 
\medskip

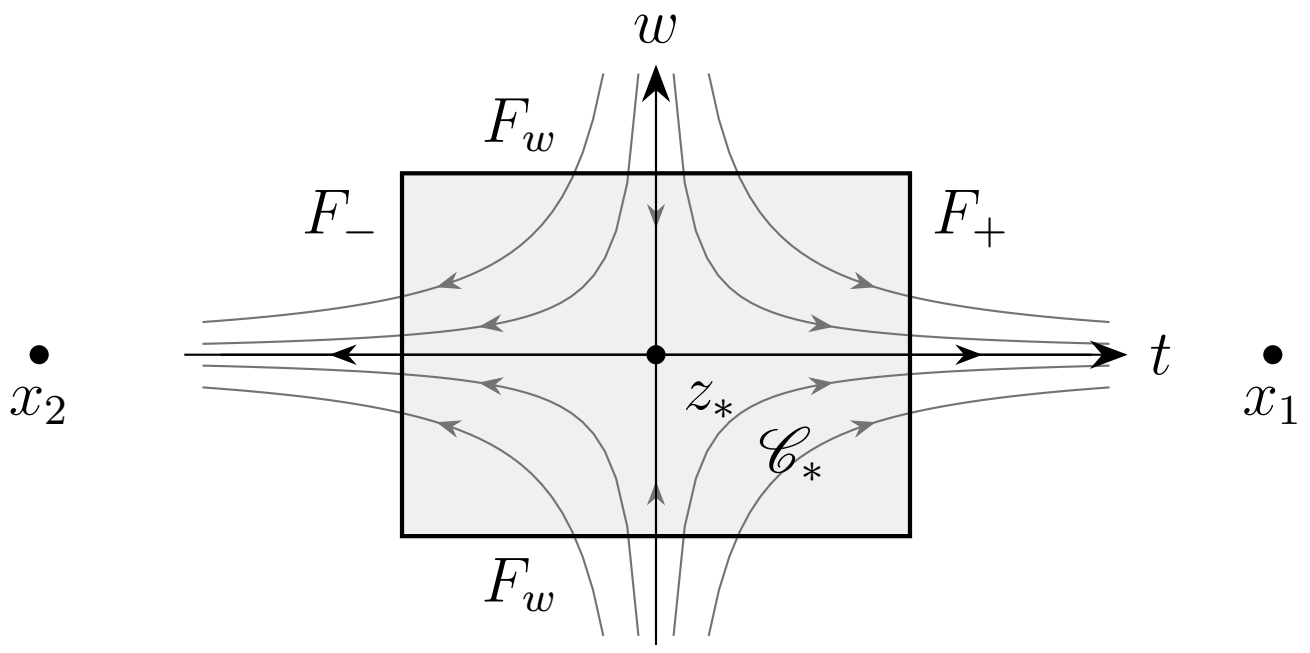
\begin{figure}[ht]
\centering
\begin{tikzpicture}[scale=1.2,
  flow/.style={gray!110,postaction={decorate},
    decoration={markings,mark=at position 0.55 with {\arrow{Stealth[length=1.6mm]}}}}]
  \fill[gray!12] (-1.4,-1) rectangle (1.4,1);
  \draw[flow,domain=0.0968:2.5,samples=40,variable=\u] plot ({\u},{0.15/\u});
  \draw[flow,domain=0.0968:2.5,samples=40,variable=\u] plot ({\u},{-0.15/\u});
  \draw[flow,domain=0.0968:2.5,samples=40,variable=\u] plot ({-\u},{0.15/\u});
  \draw[flow,domain=0.0968:2.5,samples=40,variable=\u] plot ({-\u},{-0.15/\u});
  \draw[flow,domain=0.2903:2.5,samples=40,variable=\u] plot ({\u},{0.45/\u});
  \draw[flow,domain=0.2903:2.5,samples=40,variable=\u] plot ({\u},{-0.45/\u});
  \draw[flow,domain=0.2903:2.5,samples=40,variable=\u] plot ({-\u},{0.45/\u});
  \draw[flow,domain=0.2903:2.5,samples=40,variable=\u] plot ({-\u},{-0.45/\u});
  \draw[flow] (0,1.55) -- (0,0);
  \draw[flow] (0,-1.55) -- (0,0);
  \draw[thick] (-1.4,-1) rectangle (1.4,1);
  \draw[-{Stealth[length=2.5mm]}] (-2.6,0) -- (2.6,0) node[right] {$t$};
  \draw[-{Stealth[length=2.5mm]}] (0,-1.6) -- (0,1.6) node[above] {$w$};
  \draw[black,postaction={decorate},decoration={markings,mark=at position 0.75 with {\arrow{Stealth[length=1.8mm]}}}] (0,0) -- (2.4,0);
  \draw[black,postaction={decorate},decoration={markings,mark=at position 0.75 with {\arrow{Stealth[length=1.8mm]}}}] (0,0) -- (-2.4,0);
  \fill (0,0) circle (1.5pt) node[below right=1pt] {$z_*$};
  \fill (3.4,0) circle (1.5pt) node[below=2pt] {$x_1$};
  \fill (-3.4,0) circle (1.5pt) node[below=2pt] {$x_2$};
  \node[right] at (1.4,0.75) {$F_+$};
  \node[left] at (-1.4,0.75) {$F_-$};
  \node[above] at (-0.75,1) {$F_w$};
  \node[below] at (-0.75,-1) {$F_w$};
  \node at (0.75,-0.55) {$\mathscr C_*$};
\end{tikzpicture}
\caption{The cylinder $\mathscr C_*(\delta_t,\delta_w)$ in the coordinates $(t,w)$ around $z_*$, with its faces $F_\pm=\{t=\pm\delta_t\}$ and $F_w=\{|w|_{Q_*}=\delta_w\}$, and some orbits of the flow $\phi_t$ (grey).}\label{fig.cylinder}
\end{figure}

 Further reductions of $\mathscr V_*$ (as in the proof of Lemma~\ref{le.geom}(a) or in \eqref{eq.fge}) thus only  amount  to reducing $\delta_0^*$. 
  We refer to Figure \ref{fig.cylinder} for a schematic representation of the cylinder $\mathscr C_*(\delta_t,\delta_w)$ in the coordinates $(t,w)$ around the saddle point $z_*$. 
  
  \smallskip


\section{Potential theory without the divergence-free assumption}\label{sec.pot}

In this section, we develop the potential theory of \eqref{eq.sde} that we need in the sequel, without assuming $\dv\ell=0$. We first define the equilibrium potentials and the capacity between two sets (Section~\ref{sec.Equili}). Then,  we prove the three facts we use later:
\begin{enumerate}
\item[$\mathfrak 1$.] The capacity is the same for the process and for the adjoint process, see $X^*$ just below. It is given by the Dirichlet form of the equilibrium potential (see Lemma~\ref{le.cap}).
\item[$\mathfrak 2$.]  The capacity can be computed with any admissible test function (see Proposition~\ref{pr.captest}).
\item[$\mathfrak 3$.]  The mean hitting time starting from the equilibrium measure is the ratio of $\int h^*\,d\mu^\eps$ and the capacity (see indeed Proposition~\ref{pr.magic}).
\end{enumerate}
Let us recall that  these results are proved in \cite[Section~2]{LMS} under global assumptions on the coefficients that we cannot check here, see  Remark~\ref{re.LMS}. We therefore give self-contained proofs, which only use the splitting \eqref{eq.splitL}, i.e.  the invariance of the probability measure $\mu^\eps$, and the positive recurrence of \eqref{eq.sde} \cite[Proposition~10]{Nec}. In all this section, $\eps\in(0,\eps_0]$ is fixed, where $\eps_0>0$ is such that the results of \cite{Nec} recalled in Theorem~\ref{th.input} hold.

\subsection{Adjoint process, equilibrium potentials and capacities}
\label{sec.Equili}
We call adjoint process the diffusion $X^*$ with generator $\Lg^*$ (see  \eqref{eq.Lstar} and Lemma \ref{le.div}), i.e.  the solution of the stochastic differential equation:
\begin{equation}\label{eq.X*}
dX^*_t=\big(\eps\nabla\log p^\eps-b\big)(X^*_t)\,dt+\sqrt\eps\,dB_t.
\end{equation}
We denote by $\Pb^*_x$ its law when $X^*_0=x$. Its drift is $-(\nabla f+\ell)+\eps\nabla\log R^\eps$, which  is smooth and has at most linear growth (by Lemma~\ref{le.integr}(b)). It thus has a unique non-explosive strong solution. Moreover, $\mu^\eps$ is invariant for $X^*$. Indeed,  to see this, note that its drift is smooth and that one has:
$$\int_{\R^n}\Lg^*\varphi\,d\mu^\eps=\int_{\R^n}\varphi\,\Lg1\,d\mu^\eps=0, \quad  \varphi\in C^\infty_c(\R^n).$$
In other words,  the  smooth positive density $p^\eps$ of $\mu^\eps$ solves the formal adjoint equation of $\Lg^*$ in $L^2(dx)$. Therefore, $\mu^\eps$ is invariant for $X^*$ by \cite[Section~31, Theorem p.~254]{Va80}. In addition, the process  $X^*$ is recurrent by \cite[Section~31, Proposition p.~253]{Va80}, i.e.  it hits every ball almost surely, whatever its starting point (see \cite[Section~30]{Va80}). Notice that the Lyapunov argument of \cite[Proposition~10]{Nec} that we used to prove the positive recurence of $X$ does not apply to $X^*$. This is because  we only know that $\eps|\nabla\log R^\eps(x)|\le C(1+|x|)$ (Lemma~\ref{le.integr}(b)) and we have no information on how the vector field  $\nabla\log R^\eps$ is oriented.
\smallskip


Let $\mathscr A,\mathscr B\subset\R^n$ be two  smooth compact sets, i.e. the closure of two bounded open sets with smooth boundary (see the end of Section \ref{sec.GNo}). 
We assume that $\mathscr A \cap \mathscr B=\emptyset$. In the sequel, $\mathscr A$ and $\mathscr B$ are closed balls, the sets $\mathscr A_i^\eps$ defined in \eqref{eq.AB} below, or finite disjoint unions of such sets.  
Define  also: 
$$\boldsymbol\Omega:=\R^n\setminus(\mathscr A\cup \mathscr B).$$ 
Adopting the terminology of \cite{BEGK}, the equilibrium potentials (or committor functions) are the functions  defined by:
$$
h_{\mathscr A,\mathscr B}(x):=\Pb_x[\tau_{\mathscr A}<\tau_{\mathscr B}],\qquad h^*_{\mathscr A,\mathscr B}(x):=\Pb^*_x[\tau_{\mathscr A}<\tau_{\mathscr B}],\qquad x\in\R^n .
$$
These two functions  are smooth in $\boldsymbol\Omega$ and up to $\partial\boldsymbol\Omega$, and solve $\Lg h_{\mathscr A,\mathscr B}=0$ and $\Lg^*h^*_{\mathscr A,\mathscr B}=0$ in $\boldsymbol\Omega$, with $h_{\mathscr A,\mathscr B}=h^*_{\mathscr A,\mathscr B}=1$ on $\mathscr A$ and $h_{\mathscr A,\mathscr B}=h^*_{\mathscr A,\mathscr B}=0$ on $\mathscr B$ (see Lemma~\ref{le.apph}).
 We denote by $n_{\boldsymbol\Omega}$ the outward unit normal to $\boldsymbol\Omega$. The capacities are defined by (recall that $d\sigma_{p^\eps}:=p^\eps d\sigma$, see Section \ref{sec.GNo}):
\begin{equation}\label{eq.Capp}
\cp(\mathscr A,\mathscr B):=\tfrac\eps2\int_{\partial\mathscr A}\partial_{n_{\boldsymbol\Omega}}h_{\mathscr A,\mathscr B}\,d\sigma_{p^\eps} \text{ and } \cp^*(\mathscr A,\mathscr B):=\tfrac\eps2\int_{\partial\mathscr A}\partial_{n_{\boldsymbol\Omega}}h^*_{\mathscr A,\mathscr B}\,d\sigma_{p^\eps} .
\end{equation}
This  definition of  $\cp(\mathscr A,\mathscr B)$ is the same as the one given in  \cite[(2.10)]{LMS}, where $\frac\eps2\partial_{n_{\boldsymbol\Omega}}h_{\mathscr A,\mathscr B}$ is replaced by $\mathbb M^\eps\nabla h_{\mathscr A,\mathscr B}\cdot n_{\boldsymbol\Omega}$, see Remark~\ref{re.LMS}. Note indeed that both coincide on $\partial\mathscr A$, since $\nabla h_{\mathscr A,\mathscr B}$ is collinear to $n_{\boldsymbol\Omega}$ on $\partial \mathscr A$ and the matrix $\mathbb N^\eps$ is antisymmetric.
Notice also that the capacities are non-negative. This is because $0\le h_{\mathscr A,\mathscr B}\le1$ and $h_{\mathscr A,\mathscr B}=1$ on $\partial\mathscr A$ and for that reason $\partial_{n_{\mathscr A}}h_{\mathscr A,\mathscr B}\le0$ on $\partial\mathscr A$ (the same holds for $h^*_{\mathscr A,\mathscr B}$).

\begin{lemma}\label{le.green} Assume \hyp{(A)}.
Let $\mathscr U$ be a bounded open set with smooth boundary, and let $\varphi,\psi\in C^2(\bar{\mathscr U})$. Then, we have:
$$
\int_{\mathscr U}\big(\varphi\,\Lg\psi-\psi\,\Lg^*\varphi\big)\,d\mu^\eps=\int_{\partial \mathscr  U}\Big(\tfrac\eps2\big(\varphi\,\partial_{n_{\mathscr U}}\psi-\psi\,\partial_{n_{\mathscr U}}\varphi\big)+\varphi\psi\,c^\eps\cdot n_{\mathscr U}\Big)\,d\sigma_{p^\eps} ,
$$
where $n_{\mathscr U}$ is the outward unit normal to $\mathscr U$.
\end{lemma}

\begin{proof}
By Lemma~\ref{le.div}, and using $\dv(p^\eps c^\eps)=0$, one deduces that:
$$
\begin{aligned}
p^\eps\big(\varphi\Lg\psi-\psi\Lg^*\varphi\big)=\dv\Big(p^\eps\big[\tfrac\eps2(\varphi\nabla\psi-\psi\nabla\varphi)+\varphi\psi\,c^\eps\big]\Big).
\end{aligned}
$$
 We conclude the proof with the divergence theorem.
\end{proof}

The following lemma is proved in \cite[Section~3, Lemmas~3.1 and 3.2]{LMS} under the global assumptions recalled in Remark~\ref{re.LMS}, and that we cannot check. We give a rather short  proof in our setting, which only uses Lemmata~\ref{le.div} and \ref{le.integr}.
 

\begin{lemma}\label{le.cap} 
 Assume \hyp{(A)}.
Let $\mathscr A,\mathscr B$ be as above. Then, we have that  $\nabla h_{\mathscr A,\mathscr B},\nabla h^*_{\mathscr A,\mathscr B}\in L^2(\boldsymbol\Omega,\mu^\eps)$. In addition, it holds that:
$$
\cp(\mathscr A,\mathscr B)=\cp^*(\mathscr A,\mathscr B)=\tfrac\eps2\int_{\boldsymbol\Omega}|\nabla h_{\mathscr A,\mathscr B}|^2\,d\mu^\eps=\tfrac\eps2\int_{\boldsymbol\Omega}|\nabla h^*_{\mathscr A,\mathscr B}|^2\,d\mu^\eps .
$$
\end{lemma}

\begin{proof}
We first note that thanks to  the divergence theorem on $\mathscr A$, we have  $\int_{\partial\mathscr A}p^\eps c^\eps\cdot n_{\boldsymbol\Omega}\,d\sigma=-\int_{\mathscr A}\dv(p^\eps c^\eps)\,dx=0$,  and similarly on $\partial\mathscr B$. Moreover, the functions $h_{\mathscr A,\mathscr B}$ and $h^*_{\mathscr A,\mathscr B}$ are bounded solutions of $\Lg v=0$ and $\Lg^*v=0$ outside a large ball containing $\mathscr A\cup\mathscr B$. Thus, using  Lemma~\ref{le.integr}(b) and (d), one obtains  the bound $|c^\eps|+|\nabla h_{\mathscr A,\mathscr B}|+|\nabla h^*_{\mathscr A,\mathscr B}|\le C_\eps(1+|x|)$ for every $|x|$ large enough.
Let us now consider $\rho_*>0$  such that $\mathscr A\cup\mathscr B\subset\mathscr B(0,\rho_*)$. For $\rho>\rho_*$, let $\mathscr  U_\rho:=\boldsymbol\Omega\cap\mathscr B(0,\rho)$, whose boundary is $\partial\mathscr A\cup\partial\mathscr B\cup\partial\mathscr B(0,\rho)$. Let $H^\eps:=|c^\eps|+|\nabla h_{\mathscr A,\mathscr B}|+|\nabla h^*_{\mathscr A,\mathscr B}|$ and $\Theta(\rho):=\int_{\partial\mathscr B(0,\rho)}g^\eps\,d\sigma_{p^\eps}$. Because  $\int_{\R^n}(1+|x|)\,d\mu^\eps<\infty$ (by Lemma~\ref{le.integr}(c)), one has by integrating in polar coordinates:
$$
\int_{\rho_*}^{+\infty}\Theta(\rho)\,d\rho=\int_{\{|x|>\rho_*\}}H^\eps\,d\mu^\eps\le C_\eps\int_{\R^n}(1+|x|)\,d\mu^\eps<\infty .
$$
Consequently, one has $\liminf_{\rho\to\infty}\Theta(\rho)=0$, and thus, there is a sequence $\rho_k\to\infty$ such that  $\Theta(\rho_k)\to0$.
In addition, because $h_{\mathscr A,\mathscr B},h^*_{\mathscr A,\mathscr B}\in[0,1]$, every boundary term of the form
$$
\int_{\partial\mathscr B(0,\rho_k)}\psi\,\Phi\cdot n_{\mathscr B(0,\rho_k)}\,d\sigma_{p^\eps},\quad |\psi|\le1,\  \Phi\in\{\nabla h_{\mathscr A,\mathscr B},\nabla h^*_{\mathscr A,\mathscr B},c^\eps\},
$$
where $n_{\mathscr B(0,\rho_k)}$ is the outward unit normal to $\mathscr B(0,\rho_k)$, is bounded by $\Theta(\rho_k)$, and thus tends to $0$ as $k\to\infty$. This is needed in what follows, since such terms appear when we integrate by parts on $\mathscr U_{\rho_k}$.
\smallskip

\emph{Equality of the capacities}. 
\smallskip

We prove $\cp(\mathscr A,\mathscr B)=\cp^*(\mathscr A,\mathscr B)$.  Applying Lemma~\ref{le.green} on $\mathscr  U_\rho$ with $\varphi=h^*_{\mathscr A,\mathscr B}$ and $\psi=h_{\mathscr A,\mathscr B}$, both terms on the left-hand side vanish because one has  $\Lg h_{\mathscr A,\mathscr B}=0$ and $\Lg^*h^*_{\mathscr A,\mathscr B}=0$ in $\mathscr  U_\rho$.  
Moreover, on $\partial\mathscr B$, $h_{\mathscr A,\mathscr B}=h^*_{\mathscr A,\mathscr B}=0$. On the other hand,  $\partial\mathscr A$, $h_{\mathscr A,\mathscr B}=h^*_{\mathscr A,\mathscr B}=1$, and the boundary term thus equals $\frac\eps2\int_{\partial\mathscr A}(\partial_{n_{\boldsymbol\Omega}}h_{\mathscr A,\mathscr B}-\partial_{n_{\boldsymbol\Omega}}h^*_{\mathscr A,\mathscr B})\,d\sigma_{p^\eps}$, because the flux of $p^\eps c^\eps$ through $\partial\mathscr A$ vanishes (as recalled at the beginning of this proof). Letting $\rho=\rho_k\to\infty$, the boundary term on $\partial\mathscr B(0,\rho_k)$ vanishes, and we get $\cp(\mathscr A,\mathscr B)=\cp^*(\mathscr A,\mathscr B)$, the desired result. 
\smallskip

\emph{Dirichlet form: $\cp(\mathscr A,\mathscr B)= \frac\eps2\int_{\boldsymbol\Omega}|\nabla h_{\mathscr A,\mathscr B}|^2\,d\mu^\eps$ }. \smallskip

Let $J:=p^\eps\big[\frac\eps2\nabla h_{\mathscr A,\mathscr B}+h_{\mathscr A,\mathscr B}\,c^\eps\big]$. Then, one has  $\dv J=p^\eps\Lg h_{\mathscr A,\mathscr B}=0$ in $\mathscr  U_\rho$ (by Lemma~\ref{le.div} and because $h_{\mathscr A,\mathscr B}$ is harmonic in $\boldsymbol\Omega$). Using also $\dv(p^\eps c^\eps)=0$, one then deduces that:
$$
\dv\big(h_{\mathscr A,\mathscr B}J\big)=\nabla h_{\mathscr A,\mathscr B}\cdot J=\tfrac\eps2|\nabla h_{\mathscr A,\mathscr B}|^2p^\eps+\tfrac12\dv\big(h_{\mathscr A,\mathscr B}^2p^\eps c^\eps\big).
$$
Integrating over $\mathscr  U_\rho$ and applying the divergence theorem to $h_{\mathscr A,\mathscr B}J$ and to $h_{\mathscr A,\mathscr B}^2p^\eps c^\eps$, one obtains that:
$$
\tfrac\eps2\int_{\mathscr  U_\rho}|\nabla h_{\mathscr A,\mathscr B}|^2\,d\mu^\eps+\tfrac12\int_{\partial \mathscr  U_\rho}h_{\mathscr A,\mathscr B}^2\,c^\eps\cdot n\,d\sigma_{p^\eps}=\int_{\partial \mathscr  U_\rho}h_{\mathscr A,\mathscr B}\big(\tfrac\eps2\partial_nh_{\mathscr A,\mathscr B}+h_{\mathscr A,\mathscr B}\,c^\eps\cdot n\big)\,d\sigma_{p^\eps} .
$$
On $\partial\mathscr A$, $h_{\mathscr A,\mathscr B}=1$ and the flux of $p^\eps c^\eps$ vanishes. Then, the contribution of $\partial\mathscr A$ in the r.h.s. of the previous equality  is $\cp(\mathscr A,\mathscr B)$. On $\partial\mathscr B$, $h_{\mathscr A,\mathscr B}=0$. Letting $\rho=\rho_k\to\infty$, the boundary terms on $\partial\mathscr B(0,\rho_k)$ vanish. In addition, by monotone convergence, one has $\frac\eps2\int_{\boldsymbol\Omega}|\nabla h_{\mathscr A,\mathscr B}|^2\,d\mu^\eps=\cp(\mathscr A,\mathscr B)<\infty$. In particular, one deduces  that $\nabla h_{\mathscr A,\mathscr B}\in L^2(\boldsymbol\Omega,\mu^\eps)$. The same argument applies to $h^*_{\mathscr A,\mathscr B}$, with $-c^\eps$ instead of $c^\eps$. The proof is complete. 
\end{proof}


\subsection{Capacity and test functions}
The (fully non explicit) test function $g_\eps$  we consider later to compute the asymptotic equivalent of the capacity is  not  $C^1$ on $\mathbb R^n$ (see \eqref{eq.gtest}). For that reason, we consider a smaller class of test functions than the one considered in \cite{LMS}.  More precisely, the one we take is the set of   Lipschitz with compact support over $\mathbb R^n$ with   boundary conditions those of $h_{\mathscr A,\mathscr B}$ , see $ C^{{\rm Lip}}_{\mathscr A,\mathscr B}$ just below.  
For a Lipschitz function $g$, we define the vector field
\begin{equation}\label{eq.Phig}
\Phi_g:=\tfrac\eps2\nabla g-g\,c^\eps. 
\end{equation}
Note that $\Phi_g$ is defined almost everywhere and bounded on compact sets. Note that such a choice   of functions  $\Phi_g$ is simply motivated by the fact that on every open set where $g$ is $C^2$, by Lemma~\ref{le.div} $\Lg^*g$ has a divergence form, because  $\Lg^*g=(p^\eps)^{-1}\dv(p^\eps\Phi_g)$.
 Let $ C^{{\rm Lip}}_{\mathscr A,\mathscr B}$ be the set of Lipschitz functions with compact support which are equal to $1$ on a neighborhood of $\mathscr A$ and to $0$ on a neighborhood of $\mathscr B$.

\begin{proposition}\label{pr.captest} Assume \hyp{(A)}.
For every $g\in C^{{\rm Lip}}_{\mathscr A,\mathscr B}$,
$$
\cp(\mathscr A,\mathscr B)=\int_{\boldsymbol\Omega}\Phi_g\cdot\nabla h_{\mathscr A,\mathscr B}\,d\mu^\eps .
$$
\end{proposition}

\begin{proof}
Using  the divergence theorem, because  $g$ has compact support and is Lipschitz together with the fact that $\Lg h_{\mathscr A,\mathscr B}=0$ in $\boldsymbol\Omega$, and by Lemma~\ref{le.div}, one has:
$$
0=-\int_{\boldsymbol\Omega} g\,\Lg h_{\mathscr A,\mathscr B}\,d\mu^\eps=\int_{\boldsymbol\Omega}\nabla g\cdot\big[\tfrac\eps2\nabla h_{\mathscr A,\mathscr B}+h_{\mathscr A,\mathscr B}\,c^\eps\big]\,d\mu^\eps-\int_{\partial\boldsymbol\Omega}g\big[\tfrac\eps2\partial_{n_{\boldsymbol\Omega}}h_{\mathscr A,\mathscr B}+h_{\mathscr A,\mathscr B}\,c^\eps\cdot n_{\boldsymbol\Omega}\big]\,d\sigma_{p^\eps} .
$$
Because $g=h_{\mathscr A,\mathscr B}=1$ on $\partial\mathscr A$, $g=0$ on $\partial\mathscr B$, and  $\int_{\partial\mathscr A}c^\varepsilon\cdot n_{\boldsymbol\Omega}\,d\sigma_{p^\varepsilon}=0$, the boundary term above  equals  $\cp(\mathscr A,\mathscr B)$. Moreover, since $\dv(p^\eps c^\eps)=0$, we have  by the divergence theorem,
$$
\int_{\boldsymbol\Omega} h_{\mathscr A,\mathscr B}\,c^\eps\cdot\nabla g\,d\mu^\eps=-\int_{\boldsymbol\Omega} g\,c^\eps\cdot\nabla h_{\mathscr A,\mathscr B}\,d\mu^\eps+\int_{\partial\boldsymbol\Omega}g\,h_{\mathscr A,\mathscr B}\,c^\eps\cdot n_{\boldsymbol\Omega}\,d\sigma_{p^\eps}=-\int_{\boldsymbol\Omega} g\,c^\eps\cdot\nabla h_{\mathscr A,\mathscr B}\,d\mu^\eps.
$$
Note that above,  the boundary term vanishes because  $g\,h_{\mathscr A,\mathscr B}=1$ on $\partial\mathscr A$,  the flux of $c^\eps$ vanishes, and  since $g=0$ on $\partial\mathscr B$. Then, one combining the two identities to get  $\cp(\mathscr A,\mathscr B)=\int_{\boldsymbol\Omega}\big(\frac\eps2\nabla g-g\,c^\eps\big)\cdot\nabla h_{\mathscr A,\mathscr B}\,d\mu^\eps=\int_{\boldsymbol\Omega}\Phi_g\cdot\nabla h_{\mathscr A,\mathscr B}\,d\mu^\eps$, the desired result. 
\end{proof}


\subsection{Mean hitting times}
The next proposition expresses the mean hitting time of $\mathscr B$, starting from the equilibrium measure on $\partial\mathscr A$, in terms of the capacity. This is the starting point of the potential-theoretic approach and  it reduces the study of $\Eb[\tau_{\mathscr B}]$ to the asymptotics of $\cp(\mathscr A,\mathscr B)$ and of $\int h^*_{\mathscr A,\mathscr B}\,d\mu^\eps$ in teh regime $\eps\to 0$. This was first observed in \cite{BEGK} in the reversible case and then extended to non-reversible elliptic operators in \cite[Proposition~4.2]{LMS}. Again, we give a proof in our setting, because the global assumptions of \cite{LMS} are not easy to check here (recall indeed Remark~\ref{re.LMS}).

 \begin{proposition}\label{pr.magic} Assume \hyp{(A)}.
 Let $\mathscr A,\mathscr B$ be as above (i.e. disjoint  and compact with smooth boundaries). Let $\nu^*_{\mathscr A,\mathscr B}$ be the probability measure on $\partial\mathscr A$ given by
$$
\nu^*_{\mathscr A,\mathscr B}(d\sigma):=\frac1{\cp(\mathscr A,\mathscr B)}\,\tfrac\eps2\,\partial_{n_{\boldsymbol\Omega}}h^*_{\mathscr A,\mathscr B}\,d\sigma_{p^\eps} .
$$
Then, it holds that: 
$$
\Eb_{\nu^*_{\mathscr A,\mathscr B}}[\tau_{\mathscr B}]=\frac1{\cp(\mathscr A,\mathscr B)}\int_{\R^n}h^*_{\mathscr A,\mathscr B}\,d\mu^\eps .
$$
\end{proposition}


\begin{proof}
By the first equality in Lemma~\ref{le.cap} together with  the definition of $\cp^*(\mathscr A,\mathscr B)$ (see \eqref{eq.Capp}), one deduces that $\nu^*_{\mathscr A,\mathscr B}$ is a probability measure. Let $u(x):=\Eb_x[\tau_{\mathscr B}]$, which is finite, $C^2$ in $\R^n\setminus\mathscr B$ and up to $\partial\mathscr B$, vanishes on $\partial\mathscr B$, and solves $\Lg u=-1$ in $\R^n\setminus\mathscr B$ (see Lemma~\ref{le.appu}).
We apply  Lemma~\ref{le.green} on ${\rm int}\,\mathscr A$ with $\varphi=1$ and $\psi=u$ to obtain  since $\Lg^*1=0$:
$$
-\mu^\eps(\mathscr A)=\int_{\partial\mathscr A}\big(\tfrac\eps2\partial_{n_{\mathscr A}}u+u\,c^\eps\cdot n_{\mathscr A}\big)\,d\sigma_{p^\eps} .
$$
On the other hand,  one has that  $|u|+|\nabla u|\le C(1+|x|)^3$, $|\nabla h^*_{\mathscr A,\mathscr B}|+|c^\eps|\le C(1+|x|)$, and $\int_{\R^n}(1+|x|)^4\,d\mu^\eps<\infty$ (Lemma~\ref{le.integr}(b) to (e)). 
We thus apply Lemma~\ref{le.green} on the set $\mathscr  U_\rho=\boldsymbol\Omega\cap\mathscr B(0,\rho)$ (for $\rho\gg1$) with $\varphi=h^*_{\mathscr A,\mathscr B}$ and $\psi=u$, and we  let  $\rho=\rho_k\to\infty$ along a sequence chosen as in the proof of Lemma~\ref{le.cap}  (taking moments of order $4$ for  $\mu_\eps$, recall indeed Lemma \ref{le.integr}), and we deduce that:
$$
-\int_{\boldsymbol\Omega}h^*_{\mathscr A,\mathscr B}\,d\mu^\eps=\int_{\partial\mathscr A}\Big(\tfrac\eps2\big(\partial_{n_{\boldsymbol\Omega}}u-u\,\partial_{n_{\boldsymbol\Omega}}h^*_{\mathscr A,\mathscr B}\big)+u\,c^\eps\cdot n_{\boldsymbol\Omega}\Big)\,d\sigma_{p^\eps}.
$$
Note that we used above that  $\Lg u=-1$ and $\Lg^*h^*_{\mathscr A,\mathscr B}=0$ in $\boldsymbol\Omega$ together with the boundary conditions  $h^*_{\mathscr A,\mathscr B}=1$ on $\partial\mathscr A$ and $h^*_{\mathscr A,\mathscr B}=u=0$ on $\partial\mathscr B$.  Since $n_{\boldsymbol\Omega}=-n_{\mathscr A}$ on $\partial\mathscr A$, one has by adding the two identities:
$$
\tfrac\eps2\int_{\partial\mathscr A}u\,\partial_{n_{\boldsymbol\Omega}}h^*_{\mathscr A,\mathscr B}\,d\sigma_{p^\eps}=\mu^\eps(\mathscr A)+\int_{\boldsymbol\Omega}h^*_{\mathscr A,\mathscr B}\,d\mu^\eps=\int_{\R^n}h^*_{\mathscr A,\mathscr B}\,d\mu^\eps ,
$$
since we have $h^*_{\mathscr A,\mathscr B}=1$ on $\mathscr A$ and $h^*_{\mathscr A,\mathscr B}=0$ on $\mathscr B$. The left-hand side equals $\cp(\mathscr A,\mathscr B)\,\Eb_{\nu^*_{\mathscr A,\mathscr B}}[\tau_{\mathscr B}]$, which is the claim.
\end{proof}

\section{Rough capacity estimates and leveling}\label{sec.level}

From now on, we assume \hyp{(A)}. 

Let us recall that by \hyp{(A4)}, we have that $\{f<f(z_*)\}$ ha stwo connected components, each of them containing one (and only one) of the two local minima of $f$. 
We define:
\begin{equation}\label{eq.W_i}
  \mathscr W_i^*:=\text{the connected component of }\{f<f(z_*)\}\text{ containing }x_i,\qquad i=1,2 .
\end{equation}
We then have 
$$\{f<f(z_*)\}=\mathscr W_1^*\sqcup \mathscr W_2^* \  \text{ and } \ \overline{\mathscr W}_1^*\cap\overline{\mathscr W}_2^*=\{z_*\}.$$
 Moreover, $\mathscr D_i\cap\{f<f(z_*)\}\subset \mathscr W_i^*$, since the orbit of $x\in\mathscr D_i$ under $\phi_t$ stays in $\{f\le f(x)\}$ (\cite[Lemma~6]{Nec}) and connects $x$ to $x_i$. Let 
\begin{equation}\label{eq.K*}
\mathscr K_*:=\{f\le f(z_*)+1\},
\end{equation}
 which is compact by \hyp{(A3)}.   

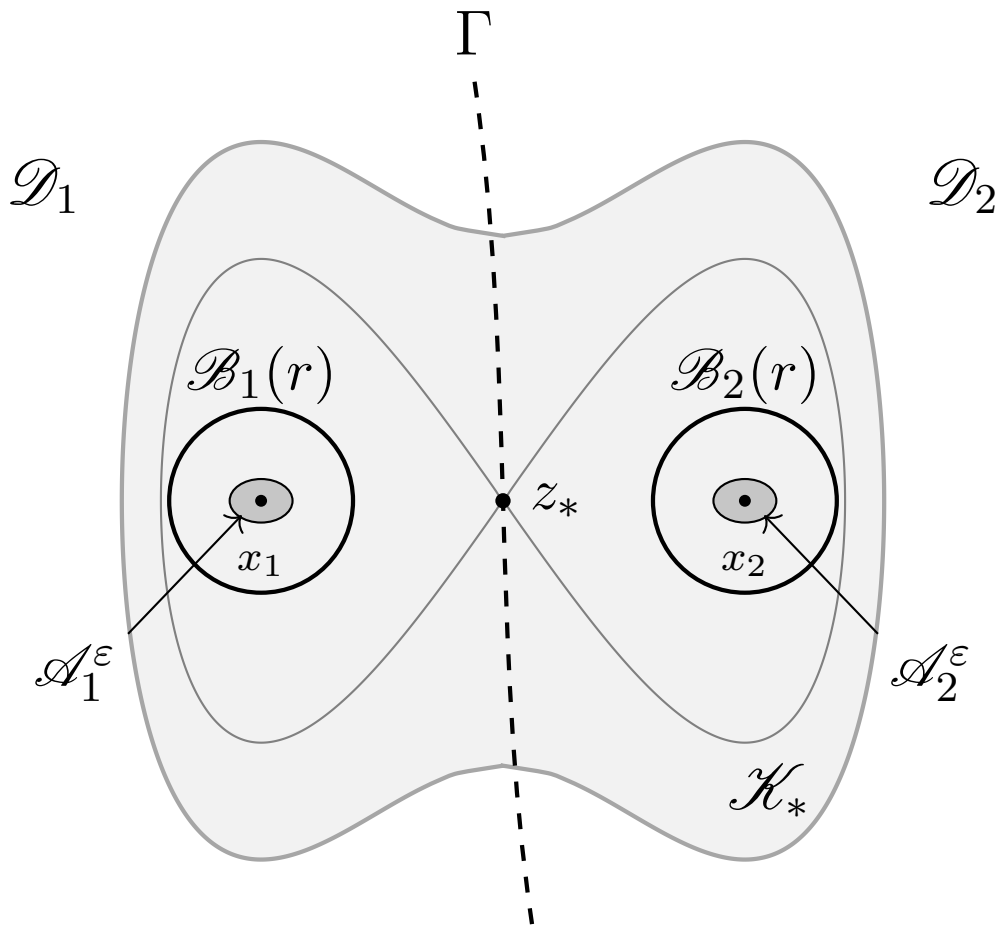
\begin{figure}[ht]
\centering
\begin{tikzpicture}[scale=1.6]
  \def\Kpath{plot[domain=-132.4:132.4,samples=150,smooth,variable=\t]
      ({sqrt(max(0,1+sqrt(2.2)*cos(\t)))},{sqrt(2.2)*sin(\t)})
    -- plot[domain=132.4:-132.4,samples=150,smooth,variable=\t]
      ({-sqrt(max(0,1+sqrt(2.2)*cos(\t)))},{sqrt(2.2)*sin(\t)}) -- cycle}
  \fill[gray!10] \Kpath;
  \draw[thick,gray!70] \Kpath;
  \draw[gray,domain=-179.5:179.5,samples=200,smooth,variable=\t]
    plot ({sqrt(max(0,1+cos(\t)))},{sin(\t)});
  \draw[gray,domain=-179.5:179.5,samples=200,smooth,variable=\t]
    plot ({-sqrt(max(0,1+cos(\t)))},{sin(\t)});
  \draw[thick,dashed] (0.12,-1.75) .. controls (-0.05,-0.6) and (0.05,0.6) .. (-0.12,1.75)
     node[above] {$\Gamma$};
  \foreach \s in {-1,1}{
    \draw[thick] (\s,0) circle (0.38);
    \fill[gray!45] (\s,0) ellipse (0.13 and 0.09);
    \draw (\s,0) ellipse (0.13 and 0.09);
    \fill (\s,0) circle (0.7pt);
  }
  \node at (-1,0.52) {\small $\mathscr B_1(r)$};
  \node at ( 1,0.52) {\small $\mathscr B_2(r)$};
  \draw[->] (-1.55,-0.55) node[below left=-2pt] {\small $\mathscr A_1^\eps$} -- (-1.08,-0.06);
  \draw[->] ( 1.55,-0.55) node[below right=-2pt] {\small $\mathscr A_2^\eps$} -- ( 1.08,-0.06);
  \node[below=1pt] at (-1,-0.1) {\tiny $x_1$};
  \node[below=1pt] at ( 1,-0.1) {\tiny $x_2$};
  \fill (0,0) circle (0.9pt) node[right=1pt] {\small $z_*$};
  \node at (-1.9,1.3) {$\mathscr D_1$};
  \node at ( 1.9,1.3) {$\mathscr D_2$};
  \node at (1.1,-1.2) {$\mathscr K_*$};
\end{tikzpicture}
\caption{The sets $\mathscr A_i^\eps\subset\mathscr B_i(r)$ around the minima $x_i$, the basins $\mathscr D_1,\mathscr D_2$ separated by $\Gamma$ (dashed), and the compact set $\mathscr K_*=\{f\le f(z_*)+1\}$ (shaded). The thin line is the level set $\{f=f(z_*)\}$.}\label{fig.sets}
\end{figure}

For $i=1,2$, we consider the two  sets
\begin{equation}\label{eq.AB}
\mathscr A_i^\eps:=\{x\in\bar{\mathscr B}(x_i,r_\star),\ f(x)-f(x_i)\le K_\star\eps\} \ \text{ and } \ \mathscr B_i(r):=\bar{\mathscr B}(x_i,r).
\end{equation}
Roughly speaking, the set $\mathscr A_i^\eps$ is  the starting set whereas $\mathscr B_i(r)$ is the   set to reach. These two  sets  depend the  parameters $K_\star$ and $r_\star>0$, which are   chosen in the following order. First,  the parameter $r_\star>0$ is small such that (recall \eqref{eq.W_i}): 
$$\bar{\mathscr B}(x_i,r_\star)\cap\bar{\mathscr V}_*=\emptyset  \ \text{ and } \ \bar{\mathscr B}(x_i,r_\star) \subset \mathscr W_i^*.$$
Note indeed that this is possible because $x_i\notin\bar{\mathscr V}_*$ (see indeed just before \eqref{eq.choice}).  
The parameter $r_\star>0$ will be reduced a finite number of times in what follows. 
Then, the parameter $K_\star\ge1$ is chosen large and independent of $\eps$. More precisely, it is fixed once and for all in the  first step of the proof of Proposition~\ref{pr.points}, see \eqref{eq.Kstar2} and  \eqref{eq.Kstar}.  Then, for every $\eps>0$ small enough (depending on $K_\star$),  $\mathscr A_i^\eps\subset \bar{\mathscr B}(x_i,r_\star)$. Since the two sets $\mathscr A_i^\eps$ and $\mathscr B_i(r)$ are contained in $\bar{\mathscr B}(x_i,r_\star)$, the choice of $r_\star>0$ above implies that:
\begin{equation}\label{eq.AB2}
[\mathscr A_i^\eps\cup\mathscr B_i(r)]\cap\bar{\mathscr V}_*=\emptyset \ \text{ and } \ [\mathscr A_i^\eps\cup\mathscr B_i(r)] \subset \mathscr W_i^*.
\end{equation}
Moreover, for $\eps>0$ small enough, $\mathscr A_i^\eps$ is a compact set with smooth boundary, and $\mathscr A_i^\eps\subset\mathscr B(x_i,C\sqrt{K_\star\eps})$. Indeed, thanks to  the Morse lemma at the non-degenerate minimum $x_i$ of the function $f$, the set $\mathscr A_i^\eps$ is the image of a closed ball of radius $\sqrt{K_\star\eps}$ by a smooth diffeomorphism defined in a neighborhood of  $0$.
We refer to Figure~\ref{fig.sets} for a schematic representation of these sets.

\subsection{Rough capacity bounds}

\begin{lemma}\label{le.capup} Assume \hyp{(A)}.
There is $C>0$ such that, for $\eps>0$ small enough, for $i\ne j$, and for every compact set $\mathscr D\subset\mathscr V_\eps(\mathscr W_i^*)$ with smooth boundary (see \eqref{eq.W_i} and \eqref{eq.Vr}):
$$
\cp(\mathscr D,\mathscr B_j(r))\le C\eps^{-n/2}e^{-2f(z_*)/\eps}\quad\text{and}\quad\cp(\mathscr D,\mathscr A_j^\eps)\le C\eps^{-n/2}e^{-2f(z_*)/\eps}.
$$
\end{lemma}

 \begin{proof}
We follow the proof of \cite[Lemma~9.3]{LS}, where the divergence-free condition used to integrate by parts is replaced here by $\dv(p^\eps c^\eps)=0$, and the boundedness of $\ell$ by that of $c^\eps$ on compact sets (see indeed Lemma~\ref{le.integr}(b)).

Let $\mathscr E\in\{\mathscr A_j^\eps,\mathscr B_j(r)\}$, $\boldsymbol\Omega_{\mathscr D,\mathscr E}:=\R^n\setminus(\mathscr D\cup\mathscr E)$, and let $q_\eps$ be smooth with $q_\eps=1$ on $\mathscr V_{2\eps}(\mathscr W_i^*)$, $q_\eps=0$ outside $\mathscr V_{3\eps}(\mathscr W_i^*)$ and $|\nabla q_\eps|\le C/\eps$. Since $\mathscr D\subset\mathscr V_\eps(\mathscr W_i^*)$ and ${\rm dist}(\mathscr E,\mathscr W_i^*)>0$, we have $q_\eps\in C^{{\rm Lip}}_{\mathscr D,\mathscr E}$ for $\eps>0$ small enough. Thanks to  Proposition~\ref{pr.captest} and using an integration by parts based on $\dv(p^\eps c^\eps)=0$ (the boundary terms vanish, since $q_\eps$ has compact support, $h_{\mathscr D,\mathscr E}=0$ on $\partial\mathscr E$, and $q_\eps=h_{\mathscr D,\mathscr E}=1$ on $\partial\mathscr D$, where the flux of $p^\eps c^\eps$ vanishes), we get $\cp(\mathscr D,\mathscr E)=I_1+I_2$ with
$$
I_1:=\tfrac\eps2\int_{\boldsymbol\Omega_{\mathscr D,\mathscr E}}\nabla q_\eps\cdot\nabla h_{\mathscr D,\mathscr E}\,d\mu^\eps \ \text{ and } \ I_2:=\int_{\boldsymbol\Omega_{\mathscr D,\mathscr E}}h_{\mathscr D,\mathscr E}\,c^\eps\cdot\nabla q_\eps\,d\mu^\eps .
$$
Both integrals above only involve $\nabla q_\eps$, supported in the shell $\mathscr \mathscr S_{2\eps}:=\mathscr V_{3\eps}(\mathscr W_i^*)\setminus\mathscr V_{2\eps}(\mathscr W_i^*)$.  Moreover, because $\nabla f$ is bounded on $\mathscr K_*$ and since  $\partial\mathscr W_i^*\subset\{f=f(z_*)\}$,     one has    $f\ge f(z_*)-C_{\mathscr K_*}\eps$  on this shell, for some $C_{\mathscr K_*}>0$ independend of $\eps>0$, and which can change from line to line in what follows.  
On the other hand,    for any $\eps>0$ small enough, we have $R^\eps\le C_{\mathscr K_*}$ and  $|c^\eps|\le C_{\mathscr K_*}$ on  $\mathscr K_*$ (Lemma \ref{le.integr}). For these reasons,   and because $|\mathscr \mathscr S_{2\eps}|\le C\eps$, one deduces that:
$$
\int_{\mathscr \mathscr S_{2\eps}}|\nabla q_\eps|^2\,d\mu^\eps\le C_{\mathscr K_*}\eps^{-1-n/2}e^{-2f(z_*)/\eps}  \ \text{ and } \   \int_{\mathscr \mathscr S_{2\eps}}|\nabla q_\eps|\,d\mu^\eps\le C_{\mathscr K_*}\eps^{-n/2}e^{-2f(z_*)/\eps}.
$$
From this, and thanks to Lemma Lemma~\ref{le.cap} together with   the Cauchy-Schwarz inequality   and  the fact that $\sqrt{ab}\le a/2+  b/2$, we get that:
$$I_1\le\frac12\cp(\mathscr D,\mathscr E)+C_{\mathscr K_*}\eps^{-n/2}e^{-2f(z_*)/\eps}.$$ Since $0\le h_{\mathscr D,\mathscr E}\le1$, we also have $|I_2|\le C\eps^{-n/2}e^{-2f(z_*)/\eps}$. Therefore, $\cp(\mathscr D,\mathscr E)\le\frac12\cp(\mathscr D,\mathscr E)+C_{\mathscr K_*}\eps^{-n/2}e^{-2f(z_*)/\eps}$, which gives the desired claim, since $\cp(\mathscr D,\mathscr E)<\infty$.
\end{proof}

 The following lemma gives lower bounds on capacities, which are used together with Lemma~\ref{le.capup} in the proof of Proposition~\ref{pr.level}.

\begin{lemma}\label{le.caplow} Assume \hyp{(A)}.
There are $C,k>0$ such that, for $\eps>0$ small enough, for every $y\in\mathscr W_i^*$ (see \eqref{eq.W_i}), we have
$$
\begin{aligned}
&\cp(\bar{\mathscr B}(y,\eps),\mathscr A_i^\eps)\ge C^{-1}\eps^{k}e^{-2f(y)/\eps}\quad\text{if }{\rm dist}(y,\mathscr A_i^\eps)\ge3\eps,\\
&\cp(\bar{\mathscr B}(y,\eps),\mathscr B_i(r))\ge C^{-1}\eps^{k}e^{-2f(y)/\eps}\quad\text{if }{\rm dist}(y,\mathscr B_i(r))\ge3\eps.
\end{aligned}
$$
\end{lemma}

The proof follows the strategy of \cite{BEGK} in the reversible case and \cite{LS} in the non-reversible Gibbsian case: we restrict the Dirichlet form to a thin tube around a path along which $f$ does not exceed the value $f(y)$. Because  $R^\eps$ is bounded from below on compact sets, only the Gibbs weight $e^{-2f/\eps}$ is involved in the computations. Moreover, since the constant $C>0$ and the threshold on $\eps>0$ must not depend on $y\in\mathscr W_i^*$ in the assertion of Proposition \ref{le.caplow}, and the path ends at distance $\eps$ from $x_i$, we use translates of the path instead of tubular coordinates, which only requires a uniform bound on its length.


\begin{proof}
Let $\mathscr E\in\{\mathscr A_i^\eps,\mathscr B_i(r)\}$ be such that ${\rm dist}(y,\mathscr E)\ge3\eps$. Then,  $\bar{\mathscr B}(y,\eps)\cap\mathscr E=\emptyset$. Set also $\boldsymbol\Omega_{y,\mathscr E}:=\R^n\setminus(\bar{\mathscr B}(y,\eps)\cup\mathscr E)$ and $h:=h_{\bar{\mathscr B}(y,\eps),\mathscr E}$.   Let $h:=h_{\bar{\mathscr B}(y,\eps),\mathscr E}$. By Lemma~\ref{le.cap}, one has:
$$
\cp(\bar{\mathscr B}(y,\eps),\mathscr E)=\frac\eps2\int_{\boldsymbol\Omega_{y,\mathscr E}}|\nabla h|^2\,d\mu^\eps .
$$

\underline{Step 1}. Choice of the curve.
\smallskip

Let $\varsigma^0$ be the solution of $\dot x=-\nabla f(x)$ with $\varsigma^0(0)=y$. Since $y\in\mathscr W_i^*$ and $x_i$ is the only critical point of $f$ in $\mathscr W_i^*$, the curve  $\varsigma^0$ stays in $\{f\le f(y)\}\cap\mathscr W_i^*\subset\mathscr K_*$ (see \eqref{eq.K*}) and converges to $x_i$ as $t\to +\infty$.   Consider  $T_\eps:=\inf\{t\ge0,\ |\varsigma^0(t)-x_i|\le\eps\}$   its first entrance time in $\bar{\mathscr B}(x_i,\eps)$, which is finite, and positive since $x_i\in\mathscr E$ and ${\rm dist}(y,\mathscr E)\ge3\eps$. Then, set:
$$
L:=\int_0^{T_\eps}|\nabla f(\varsigma^0(t))|\,dt
$$
be the length of $\varsigma^0$ on $[0,T_\eps]$.  
Note that $L$ depends on $y$ and $\eps>0$. 
We now parametrise $\varsigma^0([0,T_\eps])$ by arclength, i.e.  we set $\varsigma(s):=\varsigma^0(\mathbf t(s))$ for $s\in[0,L]$, where $\mathbf t:[0,L]\to[0,T_\eps]$ is the inverse of the map $\mathbf s\mapsto\int_0^{\mathbf s}|\nabla f(\varsigma^0(u))|\,du$, which is increasing since $\nabla f$ does not vanish along $\varsigma^0$. We thus get  $\varsigma:[0,L]\to\R^n$ with $|\dot\varsigma|=1$, $\varsigma(0)=y$ and $|\varsigma(L)-x_i|=\eps$.    Thus, we have $\bar{\mathscr B}(\varsigma(L),\eps)\subset\bar{\mathscr B}(x_i,2\eps)\subset\mathscr E$ for every   $\eps>0$ small  enough (depending on  the parameters $K_\star$, $r_\star$ and $r$, see \eqref{eq.AB}). Indeed, if $\mathscr E=\mathscr A_i^\eps$, this  just follows from $f(x)-f(x_i)\le C|x-x_i|^2\le4C\eps^2\le K_\star\eps$ on $\bar{\mathscr B}(x_i,2\eps)$. If $\mathscr E=\mathscr B_i(r)$, it only suffices that $2\eps\le r$.

 We now claim that $L$ is bounded uniformly in $y\in\mathscr W_i^*$ and $\eps>0$. Indeed, note first that 
 $$
 \frac{d}{ds}f(\varsigma(s))=-|\nabla f(\varsigma(s))| \quad \text{ and }  \quad   f(x_i)<f(\varsigma(s))<f(z_*)\  \text{ for } \ s\in[0,L].$$
Thanks to  \hyp{(A4)}, the only critical points of $f$ in $\overline{\mathscr W}_i^*$ are $x_i$ and $z_*$, and they are non-degenerate. We must be careful since $y$ can arbitrary close to $z_*$. 
Then, for $z\in\{x_i,z_*\}$, there is $\rho>0$ such that $|\nabla f|\ge c_0|f-f(z)|^{1/2}$ on $\mathscr B(z,\rho)$. The function $\varphi: s\mapsto|f(\varsigma(s))-f(z)|^{1/2}$ is then monotone (non-decreasing if $z=z_*$, non-increasing if $z=x_i$), with values in $[0,(f(z_*)-f(x_i))^{1/2}]$. In addition,  the derivative of $\varphi$ has modulus  at least $c_0/2$ when $\varsigma(s)\in\mathscr B(z,\rho)$. 
  Hence, the length of $\varsigma$ in $\mathscr B(z,\rho)$, i.e.  the Lebesgue measure of $S_z:=\{s\in[0,L],\ \varsigma(s)\in\mathscr B(z,\rho)\}$ (since $|\dot\varsigma|=1$), is at most $\frac2{c_0}(f(z_*)-f(x_i))^{1/2}$. To see this, note that by monotonicity:
\begin{align*}
 |S_z|=\int_{S_z}1\,ds\le\frac2{c_0}\int_{S_z}|\varphi'(s)|\,ds\le\frac2{c_0}\int_0^L|\varphi'(s)|\,ds &= \frac2{c_0} |\varphi(L)-\varphi(0)|\\
 & \le\frac2{c_0} (f(z_*)-f(x_i))^{1/2}.
\end{align*}
Outside these two balls $\mathscr B(z,\rho)$, we have that $|\nabla f|\ge c_1>0$ on $\overline{\mathscr W}_i^*$, and in addition, the length of $\varsigma$ there is at most $(f(z_*)-f(x_i))/c_1$. Indeed, one has:
$$
\big|[0,L]\setminus(S_{x_i}\cup S_{z_*})\big|\le\frac1{c_1}\int_0^L|\nabla f(\varsigma(s))|\,ds=\frac{f(y)-f(\varsigma(L))}{c_1}\le\frac{f(z_*)-f(x_i)}{c_1}.
$$
Therefore, one deduces that:
$$
L\le\frac4{c_0}\big(f(z_*)-f(x_i)\big)^{1/2}+\frac{f(z_*)-f(x_i)}{c_1}.
$$
 This proves the desired claim, i.e. $L$ is bounded uniformly in $y\in\mathscr W_i^*$ and in $\eps>0$. 
\smallskip

\underline{Step 2}. Lower bound along the translated curves.
\smallskip

Recall that $h=1$ on $\bar{\mathscr B}(y,\eps)$, $h=0$ on $\mathscr E$, and that $h$ is Lipschitz on compact sets, namely $h$ is locally Lipschitz over $\mathbb R^n$ (Lemma~\ref{le.apph} and its note). 
  For $v\in\mathscr B(0,\eps)$, the path $\varsigma+v$ (i.e. the map $s\in [0,L] \mapsto\varsigma(s)+v$) goes from $\bar{\mathscr B}(y,\eps)$ to $\bar{\mathscr B}(\varsigma(L),\eps)$, and $f\le f(y)+C_{\mathscr K_*}\eps$ along it (because $f\le f(y)$ on $\varsigma$ and $\nabla f$ is bounded on $\mathscr V_1(\mathscr K_*)$, recall \eqref{eq.Vr}). Since $h$ is locally Lipschitz over $\mathbb R^n$, 
we have:
$$1-0=h(y+v)-h(\varsigma(L)+v)=-\int_0^L\nabla h(\varsigma(s)+v)\cdot\dot\varsigma(s)\,ds\le\int_0^L|\nabla h(\varsigma(s)+v)|\,ds.$$
Thanks to the Cauchy-Schwarz inequality, for almost every $v\in\mathscr B(0,\eps)$, one then deduces that:
$$
1\le\Big(\int_0^L|\nabla h(\varsigma(s)+v)|\,ds\Big)^2\le L\,e^{2(f(y)+C\eps)/\eps}\int_0^L|\nabla h(\varsigma(s)+v)|^2e^{-2f(\varsigma(s)+v)/\eps}\,ds .
$$

\underline{Step 3}. End of the proof of the proposition.
\smallskip

We integrate over $v\in\mathscr B(0,\eps)$, and use $\int_0^L\int_{\mathscr B(0,\eps)}G(\varsigma(s)+v)\,dv\,ds\le L\int_{\mathscr V_\eps(\varsigma)}G\,dx$ for $G\ge0$ (see \eqref{eq.Vr}), which follows from the fact that  $$\int_{\mathscr B(0,\eps)}G(\varsigma(s)+v)\,dv=\int_{\mathscr B(\varsigma(s),\eps)}G(x)dx\le  \int_{\mathscr V_\eps(\varsigma)}G(x)dx.$$
 We integrate the inequality of Step 2 over $v\in\mathscr B(0,\eps)$  with $G=|\nabla h|^2e^{-2f/\eps}$. Since $|\mathscr B(0,\eps)|=\omega_n\eps^n$, where $\omega_n$ is the volume of the unit ball, and $L\le C$ by Step 1, we obtain:
$$
\omega_n\eps^n\le L^2e^{2C}e^{2f(y)/\eps}\int_{\mathscr V_\eps(\varsigma)}|\nabla h|^2e^{-2f/\eps}\,dx,\ \text{and thus}\ \int_{\mathscr V_\eps(\varsigma)}|\nabla h|^2e^{-2f/\eps}\,dx\ge C^{-1}\eps^{n}e^{-2f(y)/\eps}.
$$
Since $\mathscr V_\eps(\varsigma)\subset\mathscr V_1(\mathscr K_*)$ (see \eqref{eq.K*}), where $R^\eps\ge C^{-1}$ (Lemma~\ref{le.integr}(a)), we have $d\mu^\eps\ge C^{-1}\eps^{-n/2}e^{-2f/\eps}dx$ on $\mathscr V_\eps(\varsigma)$. Moreover $\nabla h=0$ almost everywhere on $\bar{\mathscr B}(y,\eps)\cup\mathscr E$, 
and thus
$$\int_{\boldsymbol\Omega_{y,\mathscr E}}|\nabla h|^2\,d\mu^\eps=\int_{\R^n}|\nabla h|^2\,d\mu^\eps\ge\int_{\mathscr V_\eps(\varsigma)}|\nabla h|^2\,d\mu^\eps.$$
This ends the proof of the proposition with $k:=\frac n2+1$.   
\end{proof}


\subsection{A capacity ratio bound}

\begin{proposition}\label{pr.ratio} Assume \hyp{(A)}.
There is $C>0$ such that, for $\eps>0$ small enough, for all smooth compact sets $\mathscr E,\mathscr F$   and every $y\in\mathscr K_*$ (recall \eqref{eq.K*}) with $\mathscr B(y,3\eps)\cap(\mathscr E\cup\mathscr F)=\emptyset$, it holds that:
$$
h_{\mathscr E,\mathscr F}(y)\le C\,\frac{\cp(\bar{\mathscr B}(y,\eps),\mathscr E)}{\cp(\bar{\mathscr B}(y,\eps),\mathscr F)}\qquad\text{and}\qquad h^*_{\mathscr E,\mathscr F}(y)\le C\,\frac{\cp(\bar{\mathscr B}(y,\eps),\mathscr E)}{\cp(\bar{\mathscr B}(y,\eps),\mathscr F)} .
$$
\end{proposition}

Let us mention that Proposition~\ref{pr.ratio} is the analogue of \cite[Proposition~7.9]{LMS} derived there when $\dv\ell  =0$ (see also \cite[Proposition~4.3]{BEGK} when $\ell=0$). Their proof relies on a representation of $h_{\mathscr A,\mathscr B}$ with  the Green function of the adjoint operator $/\mathscr L_\eps$ and on estimates on this Green function (similarly to what is done in \cite[Lemma 4.6]{BEGK}), which use the explicit form of the invariant measure (that we do not have). We do not use  the Green function in the proof of Proposition \ref{pr.ratio} (even though it this may be possible).  Instead, we use a renewal-type argument  together with  the Harnack inequality and the maximum principle on a thin annulus of width $2\varepsilon$ around $y$, where the drift is bounded.   
In the discussion at the beginning of \cite[Section~4]{BEGK}, it is stated that a renewal argument in the spirit of \cite[Lemma~1.5 and Corollary~1.6]{BEGK01} is rather hard to carry out for diffusions. Here, we carry out such an argument.

\begin{proof}
We prove the first bound. The second one follows in the same way with $\Lg^*$ instead of $\Lg$, since $\cp=\cp^*$ for every pair of sets by Lemma~\ref{le.cap}, and since the drift $-(\nabla f+\ell)+\eps\nabla\log R^\eps$ of $\Lg^*$ is bounded on $\mathscr V_1(\mathscr K_*)$ by Lemma~\ref{le.integr}(b) (recall  \eqref{eq.Vr}).
Let $y\in\mathscr K_*$. 
By the Harnack inequality \cite[Corollary~9.25]{GT} and the same chaining argument as in the proof of \cite[Lemma~4.6]{BEGK}, with $\rho=2\eps$ and $R=\eps/2$ there, one deduces that there exist $C_H>0$, independent of $y\in\mathscr K_*$ and $\eps>0$, such that every positive solution $v$ of $\Lg v=0$ in the (open) annulus $\mathscr B(y,3\eps)\setminus\bar{\mathscr B}(y,\eps)$ satisfies:
\begin{equation}\label{eq.harnack}
\sup_{\partial\mathscr B(y,2\eps)}v\le C_H\inf_{\partial\mathscr B(y,2\eps)}v .
\end{equation}
Set for ease of notation  $\mathscr B_\eps:=\bar{\mathscr B}(y,\eps)$ and $\mathscr S_{2\eps}:=\partial\mathscr B(y,2\eps)$. The four functions
$$
x\mapsto\Pb_x[\tau_{\mathscr E}<\tau_{\mathscr F\cup \mathscr B_\eps}],\quad x\mapsto\Pb_x[\tau_{\mathscr F}<\tau_{\mathscr E\cup \mathscr B_\eps}],\quad x\mapsto\Pb_x[\tau_{\mathscr E}<\tau_{\mathscr B_\eps}],\quad x\mapsto\Pb_x[\tau_{\mathscr F}<\tau_{\mathscr B_\eps}]
$$
are the equilibrium potentials $h_{\mathscr E,\mathscr F\cup \mathscr B_\eps}$, $h_{\mathscr F,\mathscr E\cup \mathscr B_\eps}$, $h_{\mathscr E,\mathscr B_\eps}$ and $h_{\mathscr F,\mathscr B_\eps}$, where $\mathscr E\cup \mathscr B_\eps$ and $\mathscr F\cup \mathscr B_\eps$ are compact sets with smooth boundaries. They are nonnegative and solve $\Lg v=0$ in the connected (recall $n\ge 2$) annulus $\mathscr B(y,3\eps)\setminus \mathscr B_\eps$ (Lemma~\ref{le.apph}).   Therefore, \eqref{eq.harnack} applies to each of them.
\smallskip

\emph{Step 1}.
A first bound on $h_{\mathscr E,\mathscr F}$. 
\smallskip

Let $X(y)$ be the solution of~\eqref{eq.sde} with $X_0=y$, where $y\in\mathscr K_*$ with $\mathscr B(y,3\eps)\cap(\mathscr E\cup\mathscr F)=\emptyset$. We define the successive passage times between $\mathscr S_{2\eps}$ and $\mathscr B_\eps$ by
$$
\left\{
\begin{aligned}
\sigma_0&:=\inf\{t\ge0,\ X_t(y)\in \mathscr S_{2\eps}\},\\
\theta_k&:=\inf\{t\ge\sigma_k,\ X_t(y)\in \mathscr B_\eps\},\\
\sigma_{k+1}&:=\inf\{t\ge\theta_k,\ X_t(y)\in \mathscr S_{2\eps}\},
\end{aligned}
\right.
$$
with the convention $\inf\emptyset=+\infty$. 
Note that because $X$ is recurrent (see \cite[Proposition~10]{Nec}),  all the times $\sigma_k$ and $\theta_k$ are finite almost surely.  
Note also that because  the paths of $X(y)$ are continuous and $\mathscr B(y,3\eps)\cap(\mathscr E\cup\mathscr F)=\emptyset$, $X(y)$ does not hit $\mathscr E\cup\mathscr F$ on $[0,\sigma_0]$, nor on any interval $[\theta_k,\sigma_{k+1}]$, for any $k\ge 0$ (indeed $X_s(y)\in \bar{ \mathscr B}(y,2\eps)$ for every  $s\in [0,\sigma_0]$  and  $s\in [\theta_k,\sigma_{k+1}]$). Thus, if $\tau_{\mathscr E}<\tau_{\mathscr F}$, there is $k\ge0$ such that $X(y)$ does not hit $\mathscr E\cup\mathscr F$ on $[0,\sigma_k]$, and hits $\mathscr E$ before $\mathscr F\cup \mathscr B_\eps$ after $\sigma_k$.

Starting from $x\in \mathscr S_{2\eps}$, there are three possibilities for the process $X(x)$: hitting $\mathscr E$ first, hitting $\mathscr F$ first, or hitting $\mathscr B_\eps$ first. The event $\{\tau_{\mathscr B_\eps}<\tau_{\mathscr E\cup\mathscr F}\}$ is thus disjoint from $\{\tau_{\mathscr F}<\tau_{\mathscr E\cup \mathscr B_\eps}\}$, and
$$
\Pb_x[\tau_{\mathscr B_\eps}<\tau_{\mathscr E\cup\mathscr F}]\le1-\Pb_x[\tau_{\mathscr F}<\tau_{\mathscr E\cup \mathscr B_\eps}]\le1-\inf_{z\in \mathscr S_{2\eps}}\Pb_z[\tau_{\mathscr F}<\tau_{\mathscr E\cup \mathscr B_\eps}] .
$$
Using this upper bound together with   the strong Markov property at $\sigma_j$, on $\{\sigma_j<\tau_{\mathscr E\cup\mathscr F}\}$, one has because $X_{\sigma_j}\in \mathscr S_{2\eps}$:
\begin{equation}\label{eq.cycle}
\Pb_y\big[\theta_j<\tau_{\mathscr E\cup\mathscr F}\,\big|\,\mathcal F_{\sigma_j}\big]=\Pb_{X_{\sigma_j}}\big[\tau_{\mathscr B_\eps}<\tau_{\mathscr E\cup\mathscr F}\big]\le1-\inf_{z\in \mathscr S_{2\eps}}\Pb_z[\tau_{\mathscr F}<\tau_{\mathscr E\cup \mathscr B_\eps}] .
\end{equation}
Let $G_k:=\{\sigma_k<\tau_{\mathscr E\cup\mathscr F}\}$. We have $\Pb_y[G_0]=1$ and $G_{k+1}\subset G_k\cap\{\theta_k<\tau_{\mathscr E\cup\mathscr F}\}$ (because $\sigma_k<\theta_k<\sigma_{k+1}$). Thus, we have $\mathbb P_y[G_{k+1}]\le\mathbb P_y\big[G_k\cap\{\theta_k<\tau_{\mathscr E\cup\mathscr F}\}\big]$. Since $G_k\in\mathcal F_{\sigma_k}$, \eqref{eq.cycle} implies that:
$$\mathbb P_y[G_{k+1}]\le\mathbb E_y\Big[\mathbf 1_{G_k}\,\mathbb P_{X_{\sigma_k}}[\tau_{\mathscr B_\varepsilon}<\tau_{\mathscr E\cup\mathscr F}]\Big]\le\big (1- \inf_{z\in\mathscr S_{2\varepsilon}}\mathbb P_z[\tau_{\mathscr F}<\tau_{\mathscr E\cup\mathscr B_\varepsilon}]\big) \mathbb P_y[G_k] .$$
Thus, one gets:
$$
\Pb_y[G_k]\le\Big(1-\inf_{z\in \mathscr S_{2\eps}}\Pb_z[\tau_{\mathscr F}<\tau_{\mathscr E\cup \mathscr B_\eps}]\Big)^k .
$$
Let $H_k$ be the event that  after $\sigma_k$, the process $X$ hits $\mathscr E$ before $\mathscr F\cup \mathscr B_\eps$. By the strong Markov property at $\sigma_k$, one deduces that:
$$
\Pb_y[G_k\cap H_k]=\Eb_y\Big[\mathbf 1_{G_k}\,\Pb_{X_{\sigma_k}}[\tau_{\mathscr E}<\tau_{\mathscr F\cup \mathscr B_\eps}]\Big]\le\sup_{z\in \mathscr S_{2\eps}}\Pb_z[\tau_{\mathscr E}<\tau_{\mathscr F\cup \mathscr B_\eps}]\ \Pb_y[G_k] .
$$
The sequence $(\sigma_k)_{k\ge0}$ is nondecreasing and $\sigma_k\to+\infty$. Indeed, if $T:=\sup_k\sigma_k<\infty$, then $\theta_k\le\sigma_{k+1}\le T$ with $\sigma_{k+1}-\theta_k\to0$. In addition, we have  $|X_{\sigma_{k+1}}-X_{\theta_k}|\ge\eps$ for all $k\ge 0$. This contradicts the uniform continuity of $t\mapsto X_t$ on $[0,T]$. Thus, when $X_0=y$, $\{\tau_{\mathscr E}<\tau_{\mathscr F}\}\subset\bigcup_{k\ge0}(G_k\cap H_k)$. Indeed, this is because  on this event, if $\sigma_k$ is the last passage time on $\mathscr S_{2\eps}$ before $\tau_{\mathscr E}$, the path then  hits $\mathscr E$ after $\sigma_k$ without coming back to $\mathscr B_\eps$ nor touching $\mathscr F$. Summing over $k\ge0$, one then deduces that for every $y\in\mathscr K_*$ such that  $\mathscr B(y,3\eps)\cap(\mathscr E\cup\mathscr F)=\emptyset$:
\begin{equation}\label{eq.ha}
h_{\mathscr E,\mathscr F}(y)\le\frac{\sup_{z\in \mathscr S_{2\eps}}\Pb_z[\tau_{\mathscr E}<\tau_{\mathscr F\cup \mathscr B_\eps}]}{\inf_{z\in \mathscr S_{2\eps}}\Pb_z[\tau_{\mathscr F}<\tau_{\mathscr E\cup \mathscr B_\eps}]} = \frac{\sup_{ \mathscr S_{2\eps}}h_{\mathscr E, \mathscr F\cup \mathscr B_\eps}}{\inf_{  \mathscr S_{2\eps}}h _{\mathscr F, \mathscr E\cup \mathscr B_\eps}} .
\end{equation}

\emph{Step 2}. We relate $h_{\mathscr E,\mathscr B_\eps}$ and $h_{\mathscr F,\mathscr B_\eps}$ on $\mathscr S_{2\eps}$ to capacities.

 \smallskip

  Let $\zeta$ be the unique solution in $C^{2,\alpha}(\bar{\mathscr B}(y,2\eps)\setminus\mathscr B(y,\eps))$ of $\Lg\zeta=0$ in $\mathscr B(y,2\eps)\setminus \mathscr B_\eps$, with $\zeta=0$ on $\partial\mathscr B(y,\eps)$ and $\zeta=1$ on $\mathscr S_{2\eps}$ (see \cite[Theorem~6.14]{GT}). It is $C^\infty$ up to the boundary by \cite[Theorem~6.19]{GT}. The function $h_{\mathscr E,\mathscr B_\eps}$ solves $\Lg v=0$ in this annulus, is smooth on its closure,  vanishes on $\partial\mathscr B(y,\eps)$, and lies between $\inf_{\mathscr S_{2\eps}}h_{\mathscr E,\mathscr B_\eps}$ and $\sup_{\mathscr S_{2\eps}}h_{\mathscr E,\mathscr B_\eps}$ on $\mathscr S_{2\eps}$ (see Lemma~\ref{le.apph}). By the maximum principle (see \cite[Theorem~3.1]{GT}), one then obtains that:
$$
\Big(\inf_{\mathscr S_{2\eps}}h_{\mathscr E,\mathscr B_\eps}\Big)\zeta\le h_{\mathscr E,\mathscr B_\eps}\le\Big(\sup_{\mathscr S_{2\eps}}h_{\mathscr E,\mathscr B_\eps}\Big)\zeta\qquad\text{in }\mathscr B(y,2\eps)\setminus \mathscr B_\eps .
$$
 Taking normal derivatives on $\partial\mathscr B(y,\eps)$, using $h_{\mathscr B_\eps,\mathscr E}=1-h_{\mathscr E,\mathscr B_\eps}$ and integrating against $\frac\eps2\,d\sigma_{p^\eps}$ (see \eqref{eq.Capp}), we obtain:
\begin{equation}\label{eq.capE}
\Big(\inf_{\mathscr S_{2\eps}}h_{\mathscr E,\mathscr B_\eps}\Big)\kappa_\eps\le\cp(\mathscr B_\eps,\mathscr E)\le\Big(\sup_{\mathscr S_{2\eps}}h_{\mathscr E,\mathscr B_\eps}\Big)\kappa_\eps,\qquad\kappa_\eps:=\frac\eps2\int_{\partial\mathscr B(y,\eps)}\partial_{n_{\mathscr B_\eps}}\zeta\,d\sigma_{p^\eps},
\end{equation}
where $n_{\mathscr B_\eps}$ is the unit outward normal to $\mathscr B(y,\eps)$. With the same arguments, we also have:
\begin{equation}\label{eq.capF}
\Big(\inf_{\mathscr S_{2\eps}}h_{\mathscr F,\mathscr B_\eps}\Big)\kappa_\eps\le\cp(\mathscr B_\eps,\mathscr F)\le\Big(\sup_{\mathscr S_{2\eps}}h_{\mathscr F,\mathscr B_\eps}\Big)\kappa_\eps .
\end{equation}

\emph{Step 3}. End of the proof of the proposition. \smallskip

We conclude by gathering the results of the two previous steps. On $ \mathscr S_{2\eps}$, we have
\begin{equation}\label{eq.bound<E}
h_{  \mathscr E, \mathscr F\cup \mathscr B_\eps}\le h_{\mathscr E,\mathscr B_\eps}\ \text{ and }\ h_{ \mathscr F, \mathscr E\cup \mathscr B_\eps} \ge h_{\mathscr F,\mathscr B_\eps}-h_{\mathscr E,\mathscr B_\eps} ,
\end{equation}
where we used that $\{\tau_{\mathscr F}<\tau_{\mathscr B_\varepsilon}\}\subset\{\tau_{\mathscr F}<\tau_{\mathscr E\cup\mathscr B_\varepsilon}\}\cup\{\tau_{\mathscr E}<\tau_{\mathscr B_\varepsilon}\}$ to get the second inequality. 
Assume first that $\sup_{\mathscr S_{2\eps}}h_{\mathscr E,\mathscr B_\eps}\le\frac12\inf_{\mathscr S_{2\eps}}h_{\mathscr F,\mathscr B_\eps}$. Then, one has  using  the second inequality in \eqref{eq.bound<E}, $\inf_{  \mathscr S_{2\eps}} h_{ \mathscr F, \mathscr E\cup \mathscr B_\eps} \ge\frac12\inf_{\mathscr S_{2\eps}}h_{\mathscr F,\mathscr B_\eps}$. Thus, in this case,  using  the first  inequality in \eqref{eq.bound<E}, we have for every $y\in\mathscr K_*$ such that  $\mathscr B(y,3\eps)\cap(\mathscr E\cup\mathscr F)=\emptyset$:
$$
h_{\mathscr E,\mathscr F}(y)\overset{\eqref{eq.ha}}{\le}\frac{2\sup_{\mathscr S_{2\eps}}h_{\mathscr E,\mathscr B_\eps}}{\inf_{\mathscr S_{2\eps}}h_{\mathscr F,\mathscr B_\eps}}\overset{\eqref{eq.harnack}}{\le}2C_H^2\,\frac{\inf_{\mathscr S_{2\eps}}h_{\mathscr E,\mathscr B_\eps}}{\sup_{\mathscr S_{2\eps}}h_{\mathscr F,\mathscr B_\eps}}\overset{\eqref{eq.capE},\eqref{eq.capF}}{\le}2C_H^2\,\frac{\cp(\mathscr B_\eps,\mathscr E)}{\cp(\mathscr B_\eps,\mathscr F)} .
$$
Otherwise, one has  $\sup_{\mathscr S_{2\eps}}h_{\mathscr E,\mathscr B_\eps}>\frac12\inf_{\mathscr S_{2\eps}}h_{\mathscr F,\mathscr B_\eps}$, and
in this case, for every such $y\in\mathscr K_*$:
$$
\frac{\cp(\mathscr B_\eps,\mathscr E)}{\cp(\mathscr B_\eps,\mathscr F)}\overset{\eqref{eq.capE},\eqref{eq.capF}}{\ge}\frac{\inf_{\mathscr S_{2\eps}}h_{\mathscr E,\mathscr B_\eps}}{\sup_{\mathscr S_{2\eps}}h_{\mathscr F,\mathscr B_\eps}}\overset{\eqref{eq.harnack}}{\ge}C_H^{-2}\,\frac{\sup_{\mathscr S_{2\eps}}h_{\mathscr E,\mathscr B_\eps}}{\inf_{\mathscr S_{2\eps}}h_{\mathscr F,\mathscr B_\eps}}\ge\frac{C_H^{-2}}2 \ge \frac{C_H^{-2}}2 \, h_{\mathscr E,\mathscr F}(y) .
$$
The claim then holds with $C=2C_H^2$. The proof is complete. 
\end{proof}


We end this section with pointwise    estimates  on the involved equilibrium potentials.

\begin{proposition}\label{pr.level} Assume \hyp{(A)}.
Let $\{i,j\}=\{1,2\}$. There are $C,k>0$ such that, for $\eps>0$ small enough, for every $y\in\mathscr K_*$ with $f(y)<f(z_*)$ and ${\rm dist}(y,\mathscr A_i^\eps\cup \mathscr B_j(r))\ge3\eps$:
\begin{enumerate}
\item[(a)] If $y\in \mathscr W_i^*$, then
$$
1-h_{\mathscr A_i^\eps,\mathscr B_j(r)}(y)\le C\eps^{-k}e^{-2(f(z_*)-f(y))/\eps}\ \text{and}\  1-h^*_{\mathscr A_i^\eps,\mathscr B_j(r)}(y)\le C\eps^{-k}e^{-2(f(z_*)-f(y))/\eps}.
$$
\item[(b)] If $y\in \mathscr W_j^*$, then
$$
h_{\mathscr A_i^\eps,\mathscr B_j(r)}(y)\le C\eps^{-k}e^{-2(f(z_*)-f(y))/\eps}\ \text{and}\  h^*_{\mathscr A_i^\eps,\mathscr B_j(r)}(y)\le C\eps^{-k}e^{-2(f(z_*)-f(y))/\eps}.
$$
\end{enumerate}
\end{proposition}


\begin{proof}
(a) Let $y\in\mathscr W_i^*$. Since $1-h_{\mathscr A_i^\eps,\mathscr B_j(r)}=h_{\mathscr B_j(r),\mathscr A_i^\eps}$ and $1-h^*_{\mathscr A_i^\eps,\mathscr B_j(r)}=h^*_{\mathscr B_j(r),\mathscr A_i^\eps}$,  thanks to Proposition~\ref{pr.ratio} we get  that:
$$
\max\big(1-h_{\mathscr A_i^\eps,\mathscr B_j(r)}(y),\,1-h^*_{\mathscr A_i^\eps,\mathscr B_j(r)}(y)\big)\le C\,\frac{\cp(\bar{\mathscr B}(y,\eps),\mathscr B_j(r))}{\cp(\bar{\mathscr B}(y,\eps),\mathscr A_i^\eps)} .
$$
Since $\bar{\mathscr B}(y,\eps)\subset\mathscr V_\eps(\mathscr W_i^*)$, by Lemma~\ref{le.capup} one has  $\cp(\bar{\mathscr B}(y,\eps),\mathscr B_j(r))\le C\eps^{-n/2}e^{-2f(z_*)/\eps}$. By Lemma~\ref{le.caplow}, one also has $\cp(\bar{\mathscr B}(y,\eps),\mathscr A_i^\eps)\ge C^{-1}\textcolor{red}{\eps^{n/2+1}}e^{-2f(y)/\eps}$. This proves (a) with \textcolor{red}{$k=n+1$}.

(b) Let $y\in\mathscr W_j^*$. In the same way, using Proposition~\ref{pr.ratio} one has:
$$
\max\big(h_{\mathscr A_i^\eps,\mathscr B_j(r)}(y),\,h^*_{\mathscr A_i^\eps,\mathscr B_j(r)}(y)\big)\le C\,\frac{\cp(\bar{\mathscr B}(y,\eps),\mathscr A_i^\eps)}{\cp(\bar{\mathscr B}(y,\eps),\mathscr B_j(r))} ,
$$
and we conclude with Lemmas~\ref{le.capup} and \ref{le.caplow}, with the roles of $i$ and $j$ exchanged.
\end{proof}

\section{Sharp asymptotics of the capacity}\label{sec.cap}

The aim of this section is the following result (recall  \eqref{eq.AB}).

\begin{theorem}\label{th.cap}
Assume \hyp{(A)}. Then, for $\{i,j\}=\{1,2\}$, it holds that:
$$
\cp(\mathscr A_i^\eps,\mathscr B_j(r))=(1+o(1))\,R_0(z_*)\,\frac{\nu_*\,\pi^{\frac n2-1}}{2\sqrt{|\det\Hz|}}\;e^{-2f(z_*)/\eps}\qquad\text{as }\eps\to0 .
$$
\end{theorem}
 
 The error term $o(1)$ in Theorem~\ref{th.cap} is not explicit, since we have no information on the rate of convergence of $R^\eps$ to $R_0$ near $z_*$ (see \cite{Nec}).
 
 By symmetry, we only treat the case $i=1$, $j=2$.

\subsection{Strategy}
\label{sec.idea}
By Proposition~\ref{pr.captest} applied with $\mathscr A=\mathscr A_1^\eps$ and $\mathscr B=\mathscr B_2(r)$ (and thus $\boldsymbol\Omega=\R^n\setminus(\mathscr A_1^\eps\cup\mathscr B_2(r))$), we have  (recall \eqref{eq.Phig}):
$$\cp(\mathscr A_1^\eps,\mathscr B_2(r))=\int_{\boldsymbol\Omega}\Phi_g\cdot\nabla h_{\mathscr A_1^\eps,\mathscr B_2(r)}\,d\mu^\eps, \ \  \forall g\in C^{{\rm Lip}}_{\mathscr A_1^\eps,\mathscr B_2(r)}.$$
 After an integration by parts, the integral over $\boldsymbol\Omega$ becomes $-\int_{\boldsymbol\Omega}h_{\mathscr A_1^\eps,\mathscr B_2(r)}\,\Lg^*g\,d\mu^\eps$, up to boundary terms (recall indeed \eqref{eq.symanti2}) that we must carefully treat. 
Recall  that, as we already explained in the introduction (see the last discussion in Section \ref{sec.strat}), the non explicit test function we take (see \eqref{eq.gtest} below) is Lipschitz with compact support but not  $C^2$ on $\boldsymbol\Omega$ so this integration by part is only allowed where it is smooth (and  it is indeed smooth  near $z_*$, because it is  on the open cylinder $\mathscr C_*(\delta_t,\delta_w)$  as we shall see). 
R \eqref{eq.Lstar}, $\Lg^*=\A+\eps\nabla\log R^\eps\cdot\nabla$ involves the unknown function $\nabla\log R^\eps$. 
 As explained in Section~\ref{sec.strat}, the key point is the identity \eqref{eq.key}, which removes the unknown function $\nabla\log R^\eps$ from the computation of the capacity.  It follows that $\Lg^*g=0$ if and only if $R^\eps g$ solves the same equation \eqref{eq.Req} as $R^\eps$. We therefore choose, near $z_*$, $g:=\mathbf Q_1^\eps/R^\eps$, where $\mathbf Q_1^\eps$ is the part of $R^\eps$ which comes from the side of global minimum point $x_1$ in the Feynman-Kac representation of $R^\eps$ in a cylinder around $z_*$. Then, we have  $\Lg^*g=0$ exactly near $z_*$, and the capacity reduces to boundary integrals, which we compute at the scale $\sqrt\eps$ on the separatrix $\Gamma=\R^n\setminus(\mathscr D_1\cup\mathscr D_2)$, which is the common boundary of the basins of attraction $\mathscr D_1$ and $\mathscr D_2$ of $x_1$ and $x_2$ for the flow of $-(\nabla f+\ell)$.


\subsection{The cylinder and the splitting of $R^\eps$}

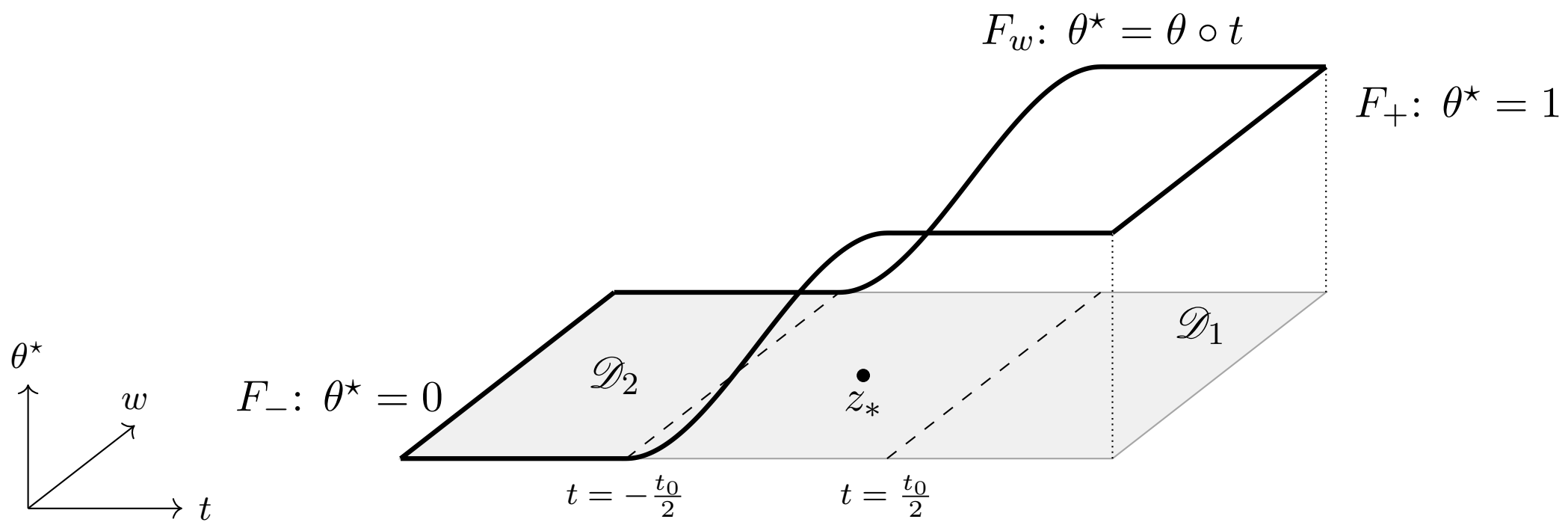
\begin{figure}[h]
\centering
\begin{tikzpicture}[scale=1.05,
  declare function={px(\t,\w)=\t+0.9*\w; py(\w,\z)=0.7*\w+1.9*\z;
    sstep(\x)=(\x<-1.1)*0+(\x>1.1)*1+(\x>=-1.1)*(\x<=1.1)*(3*((\x+1.1)/2.2)^2-2*((\x+1.1)/2.2)^3);}]
  \def\dt{3}\def\dw{1}\def\tz{1.1}
  \fill[gray!12] ({px(-\dt,-\dw)},{py(-\dw,0)}) -- ({px(\dt,-\dw)},{py(-\dw,0)}) -- ({px(\dt,\dw)},{py(\dw,0)}) -- ({px(-\dt,\dw)},{py(\dw,0)}) -- cycle;
  \draw[gray!70] ({px(-\dt,-\dw)},{py(-\dw,0)}) -- ({px(\dt,-\dw)},{py(-\dw,0)}) -- ({px(\dt,\dw)},{py(\dw,0)}) -- ({px(-\dt,\dw)},{py(\dw,0)}) -- cycle;
  \foreach \s/\lab in {-1/{-\frac{t_0}{2}},1/{\frac{t_0}{2}}}{
    \draw[dashed] ({px(\s*\tz,-\dw)},{py(-\dw,0)}) -- ({px(\s*\tz,\dw)},{py(\dw,0)});
    \node[below] at ({px(\s*\tz,-\dw)},{py(-\dw,0)}) {\tiny $t=\lab$};}
  \foreach \w in {-1,1}{
    \draw[very thick,black!70!black,domain=-3:3,samples=121,smooth] plot ({px(\x,\w)},{py(\w,sstep(\x))});}
  \draw[very thick,black!75!black] ({px(\dt,-\dw)},{py(-\dw,1)}) -- ({px(\dt,\dw)},{py(\dw,1)});
  \draw[very thick,black!75!black] ({px(-\dt,-\dw)},{py(-\dw,0)}) -- ({px(-\dt,\dw)},{py(\dw,0)});
    \foreach \w in {-1,1}{
    \draw[densely dotted] ({px(\dt,\w)},{py(\w,0)}) -- ({px(\dt,\w)},{py(\w,1)});}
  \node[right,black!75!black,xshift=3pt,yshift=-10pt] at ({px(\dt,\dw)},{py(\dw,1)}) {\small $F_+$: $\theta^\star=1$};
  \node[left,black!75!black,xshift=-4pt] at ({px(-\dt,-0.3)},{py(-0.3,0)}) {\small $F_-$: $\theta^\star=0$};
  \node[black!70!black,above] at ({px(1.2,1)},{py(1,1)}) {\small $F_w$: $\theta^\star=\theta\circ t$};
  \fill ({px(0,0)},{py(0,0)}) circle (1.6pt) node[below] {\small $z_*$};
  \node at ({px(2.3,0.6)},{py(0.6,0)}) {\small $\mathscr D_1$};
  \node at ({px(-2.1,0)},{py(0,0)}) {\small $\mathscr D_2$};
  \draw[->] ({px(-\dt-2.6,-\dw-0.6)},{py(-\dw-0.6,0)}) -- ({px(-\dt-1.3,-\dw-0.6)},{py(-\dw-0.6,0)}) node[right] {\scriptsize $t$};
  \draw[->] ({px(-\dt-2.6,-\dw-0.6)},{py(-\dw-0.6,0)}) -- ({px(-\dt-2.6,-\dw+0.4)},{py(-\dw+0.4,0)}) node[above] {\scriptsize $w$};
  \draw[->] ({px(-\dt-2.6,-\dw-0.6)},{py(-\dw-0.6,0)}) -- ({px(-\dt-2.6,-\dw-0.6)},{py(-\dw-0.6,0.55)}) node[above] {\scriptsize $\theta^\star$};
\end{tikzpicture}
\caption{Schematic representation of $\theta^\star$ over $\partial\mathscr C_*(\delta_t,\delta_w)$.}
\label{fig.thetastar}
\end{figure}

Recall the definition of the cylinder $\mathscr C_*(\delta_t,\delta_w)$ of \eqref{eq.cylinder}, with $\delta_t<\delta_0^*$ and $\delta_w<\min(\delta_1(\delta_t),\delta_1(\delta_0^*))$ fixed (see \eqref{eq.Vstar} and Lemma \ref{le.coord}), and its faces $F_\pm$ and $F_w$, see Figure~\ref{fig.cylinder}. Up to reducing $\delta_1(\delta_t)$, we assume that $\delta_w\le\delta_t$. Recall also that $t$ and $w$ are the smooth coordinates of Lemma~\ref{le.coord} in a neighborhood of $z_*$, and that $|\cdot|_{Q_*}$ is the norm of \eqref{eq.Q*} and \eqref{eq.Q*2}. Finally, as previously defined, $\tau_*$ is the exit time of $\mathscr C_*(\delta_t,\delta_w)$ by the process $Z$ (see \eqref{eq.Zproc}), where wher recall that it  generator is $\A$. We then set: 
\begin{equation}\label{eq.c3}
 \mathcal E_{\tau_*}:=\exp\Big(-\int_0^{\tau_*}\dv\ell(Z_s)\,ds\Big) \  \text{ and } \ t_0:=\mathsf c_0\delta_w, \ \mathsf c_0\in(0,1].
\end{equation}
The constant $\mathsf c_0$ will be reduced and fixed below. Note that in particular, we have $t_0\le\delta_w\le\delta_t$. Let $\theta\in C^\infty(\R)$ be non-decreasing with $\theta=0$ on $(-\infty,- {t_0}/2]$ and $\theta=1$ on $[ {t_0}/2,+\infty)$. We define the function $\theta^\star$ on $\partial\mathscr C_*(\delta_t,\delta_w)$ by (recall that $F_+\subset \mathscr D_1$ and $F_-\subset \mathscr D_2$):
$$
\theta^\star:=1\ \text{on }F_+,\qquad\theta^\star:=0\ \text{on }F_-,\qquad\theta^\star:=\theta\circ t \ \text{on }F_w .
$$
The function $\theta^\star$ is continuous over $\partial\mathscr C_*(\delta_t,\delta_w)$. In addition, one can easily check that:
\begin{equation}\label{eq.thetastar}
\theta^\star=\theta\circ t \text{ on } \partial\mathscr C_*(\delta_t,\delta_w).
\end{equation}
We refer to Figure \ref{fig.thetastar} for a schematic representation of $\theta^\star$ over $\partial\mathscr C_*(\delta_t,\delta_w)$. 
 For $x\in\bar{\mathscr C}_*(\delta_t,\delta_w)$, we set
\begin{equation}\label{eq.Q12}
\mathbf Q_1^\eps(x):=\Eb_x\big[\mathcal E_{\tau_*}\,\theta^\star(Z_{\tau_*})\,R^\eps(Z_{\tau_*})\big]\  \text{ and } \  \mathbf Q_2^\eps(x):=\Eb_x\big[\mathcal E_{\tau_*}\,(1-\theta^\star(Z_{\tau_*}))\,R^\eps(Z_{\tau_*})\big].
\end{equation}

\begin{lemma}\label{le.Q12} Assume \hyp{(A)}. 
Then,  the following hold.
\begin{enumerate}
\item[(a)] For $\eps>0$ small enough, the functions $\mathbf Q_1^\eps,\mathbf Q_2^\eps\ge0$ are smooth in ${\mathscr C}_*(\delta_t,\delta_w)$, continuous on $\bar{\mathscr C}_*(\delta_t,\delta_w)$, solve $(\A-\dv\ell)\mathbf Q_1^\eps=(\A-\dv\ell)\mathbf Q_2^\eps=0$ in $\mathscr C_*(\delta_t,\delta_w)$, and:
$$\mathbf Q_1^\eps+\mathbf Q_2^\eps=R^\eps \text{ on } \bar{\mathscr C}_*(\delta_t,\delta_w).$$
 Moreover,  one has:
 $$\mathbf Q_1^\eps=\theta^\star R^\eps \  \text{ and } \ \mathbf Q_2^\eps=(1-\theta^\star)R^\eps \text{ on } \partial {\mathscr C}_*(\delta_t,\delta_w).$$
 
\item[(b)] Set $\beta:=\nu_*/(4\sigma_+^2)$, where $\sigma_+$ is given by Lemma~\ref{le.coord}(b). Then, there exists  $C>0$, which only depend on $\mathscr V_*$, such that for $\eps>0$ small enough (depending also on $t_0$) and $x\in\mathscr C_*(\delta_t,\delta_w)$,
$$
\left\{
\begin{aligned}
&\mathbf Q_2^\eps(x)\le Ce^{-\beta t_0^2/(4\eps)}&&\text{if }t(x)\ge 7t_0/8,\\
&\mathbf Q_1^\eps(x)\le Ce^{-\beta t_0^2/(4\eps)}&&\text{if }t(x)\le-7t_0/8.
\end{aligned}
\right.
$$
\smallskip

\item[(c)] There exists $C>0$ such that for $\eps>0$ small enough, every $K\ge1$ and all $x\in\mathscr C_*(\delta_t,\delta_w)$ with $|w(x)|_{Q_*}\le\delta_w/2$:
$$
\left\{
\begin{aligned}
&\mathbf Q_2^\eps(x)\le C\big(\mathbf p(K)+e^{-c_w\delta_w^2/\eps}\big)^{1/2}&&\text{if }t(x)\ge K\sqrt\eps,\\
&\mathbf Q_1^\eps(x)\le C\big(\mathbf p(K)+e^{-c_w\delta_w^2/\eps}\big)^{1/2}&&\text{if }t(x)\le-K\sqrt\eps,
\end{aligned}
\right.
$$
where $\mathbf p(K)$ and $c_w$  are given by \eqref{eq.Cside} and \eqref{eq.Cwhich}.  
\end{enumerate}
\end{lemma}

It  is proved in the appendix (see Proposition \ref{pr.C1Q}) that  for every $i=1,2$, $\mathbf Q_i^\eps$ is $C^1$ on $\bar{\mathscr C}_*(\delta_t,\delta_w)$. 


 \begin{proof}
(a) 
Let $\mathscr M^\eps:=\A-\dv\ell$, and, for a continuous function $\varphi$ on $\partial\mathscr C_*(\delta_t,\delta_w)$, consider the Dirichlet problem
\begin{equation}\label{eq.dirQ}
\mathscr M^\eps u=0\ \text{ in }\mathscr C_*(\delta_t,\delta_w),\qquad u=\varphi\ \text{ on }\partial\mathscr C_*(\delta_t,\delta_w).
\end{equation}
For every continuous function $\varphi$ on $\partial\mathscr C_*(\delta_t,\delta_w)$, thanks to Proposition~\ref{pr.dirQ}, the function $x\mapsto\Eb_x[\mathcal E_{\tau_*}\varphi(Z_{\tau_*})]$ is the unique solution in $C^2(\mathscr C_*(\delta_t,\delta_w))\cap C(\bar{\mathscr C}_*(\delta_t,\delta_w))$ of \eqref{eq.dirQ} and it is smooth in $\mathscr C_*(\delta_t,\delta_w)$. We apply this with $\varphi=\theta^\star R^\eps$ and $\varphi=(1-\theta^\star)R^\eps$, which are continuous on $\partial\mathscr C_*(\delta_t,\delta_w)$. Hence, the functions  $\mathbf Q_1^\eps$ and $\mathbf Q_2^\eps$ are smooth in $\mathscr C_*(\delta_t,\delta_w)$, continuous on $\bar{\mathscr C}_*(\delta_t,\delta_w)$, solve $\mathscr M^\eps\mathbf Q_1^\eps=\mathscr M^\eps\mathbf Q_2^\eps=0$ in $\mathscr C_*(\delta_t,\delta_w)$, and are equal to $\theta^\star R^\eps$ and $(1-\theta^\star)R^\eps$ on $\partial\mathscr C_*(\delta_t,\delta_w)$. Note that they are non-negative since $0\le\theta^\star\le1$ and $R^\eps>0$. Finally, $R^\eps$ is smooth (because so are $p^\eps$ and $f$, see \eqref{eq.pR}) and solves \eqref{eq.Req} (see \cite[Lemma~4]{Nec}), i.e.  \eqref{eq.dirQ} with $\varphi=R^\eps$. By uniqueness, $R^\eps(x)=\Eb_x[\mathcal E_{\tau_*} R^\eps(Z_{\tau_*})]=\mathbf Q_1^\eps(x)+\mathbf Q_2^\eps(x)$.

(b) Since $1-\theta^\star=0$ on $\partial\mathscr C_*(\delta_t,\delta_w)\cap\{t\ge t_0/2\}$ (and thus $(1-\theta^\star)(Z_{\tau_*})\le\mathbf 1_{\{t(Z_{\tau_*})<t_0/2\}}$) and $R^\eps\le C$ on $\bar{\mathscr C}_*(\delta_t,\delta_w)$ (for $\eps>0$ small enough, see Lemma~\ref{le.integr}(a)), the Cauchy-Schwarz inequality and \eqref{eq.Cmom} imply that:
$$
\mathbf Q_2^\eps(x)\le C\,\Eb_x\big[\mathcal E_{\tau_*}\mathbf 1_{\{t(Z_{\tau_*})<\frac{t_0}2\}}\big]\le C\,\Eb_x\big[\mathcal E_{\tau_*}^2\big]^{\frac 12}\,\Pb_x\big[t(Z_{\tau_*})<\frac{t_0}2\big]^{\frac 12}\le C\,\Pb_x\big[t(Z_{\tau_*})<\frac{t_0}2\big]^{1/2}.
$$
Therefore, to  prove (b), it  suffices to estimate $\Pb_x[t(Z_{\tau_*})<t_0/2]$ for $x\in\mathscr C_*(\delta_t,\delta_w)$ with $t(x)\ge 7t_0/8$. Note that we indeed  expect this probability  to be exponentially small, since, by \eqref{eq.itocoord} and Lemma~\ref{le.coord}(b), the coordinate $t(Z)$ is pushed away from $0$ by the drift $t(\nu_*+g_t)$. Thus, going back from $\{t\ge 7t_0/8\}$ to $\{t=t_0/2\}$ requires the noise to overcome this drift. We use a Lyapunov function, a powerful technique we already used a lot in \cite{Nec} to estimate such kind of probabilities.  
Let $\psi(x):=e^{-\beta t(x)^2/\eps}$ and recall that $\beta=\nu_*/(4\sigma_+^2)$. We have $-(\nabla f+\ell)\cdot\nabla t=t\,(\nu_*+g_t)$ (see Lemma \ref{le.coord}) and thus $\A t=t(\nu_*+g_t)+\tfrac\varepsilon2\Delta t$, from which we get:
$$
\A\psi=\psi\Big[\tfrac\eps2|\nabla t|^2\Big(\tfrac{4\beta^2t^2}{\eps^2}-\tfrac{2\beta}\eps\Big)-\tfrac{2\beta t}\eps\Big(t(\nu_*+g_t)+\tfrac\eps2\Delta t\Big)\Big].
$$
Using $|\nabla t|^2\le\sigma_+^2$, $\nu_*+g_t\ge\nu_*/2$ and $|\Delta t|\le C$ (Lemma~\ref{le.coord}(b)), and $2\sigma_+^2\beta^2=\beta\nu_*/2$, we get
$$
\A\psi\le\beta\,\psi\Big[\frac{\nu_*t^2}{2\eps}-\frac{\nu_*t^2}{\eps}+C\Big]=\beta\,\psi\Big[-\frac{\nu_*t^2}{2\eps}+C\Big],
$$
which is non-positive on $\mathscr C_*(\delta_t,\delta_w)\cap\{t\ge t_0/2\}$ for $\eps>0$ small enough. Let $x\in\mathscr C_*(\delta_t,\delta_w)$ with $t(x)\ge 7t_0/8$, and let $T$ be the hitting time of $\{t\le t_0/2\}$ by $Z$. To exit $\mathscr C_*(\delta_t,\delta_w)$ through $\{t<t_0/2\}$, the process $Z$ has to hit $\{t=t_0/2\}$ first, and thus,  $\{t(Z_{\tau_*})<t_0/2\}\subset\{T\le\tau_*\}$, and $\psi(Z_T)=e^{-\beta t_0^2/(4\eps)}$ on this event. Since $\psi(Z_{s\wedge T\wedge\tau_*})$ is a bounded supermartingale and $\tau_*<\infty$ almost surely, letting $s\to\infty$ in $\Eb_x[\psi(Z_{s\wedge T\wedge\tau_*})]\le\psi(x)$ implies that  $e^{-\beta t_0^2/(4\eps)}\,\Pb_x[T\le\tau_*]\le\Eb_x[\psi(Z_{T\wedge\tau_*})]\le\psi(x)$.  Consequently, since $t(x)^2\ge\frac{49}{64}t_0^2$, one has: 
$$
\Pb_x\big[t(Z_{\tau_*})<t_0/2\big]\le\psi(x)\,e^{\beta t_0^2/(4\eps)}\le e^{-\beta(\frac{7^2}{8^2}-\frac{1}{4})t_0^2/\eps}\le e^{-\beta t_0^2/(2\eps)} .
$$
This gives the bound on $\mathbf Q_2^\eps$. The bound on $\mathbf Q_1^\eps$ is proved in the same way, changing $t$ in $-t$ and  $1-\theta^\star$ in $\theta^\star$.

(c) Let $x\in\mathscr C_*(\delta_t,\delta_w)$ with $|w(x)|_{Q_*}\le\delta_w/2$. Assume that $t(x)\ge K\sqrt\eps$. 
Since $t=\delta_t> t_0/2$ on $F_+$, the event $\{t(Z_{\tau_*})<t_0/2\}$ is contained in $\{Z_{\tau_*}\in F_w\}\cup\{Z_{\tau_*}\in F_-\}$. Thus, as in (b),
$$
\mathbf Q_2^\eps(x)\le C\big(\Pb_x[Z_{\tau_*}\in F_w]+\Pb_x[Z_{\tau_*}\in F_-]\big)^{1/2}.
$$
We conclude the proof of Item (c) for $\mathbf Q_2^\eps$ using \eqref{eq.Cside} and \eqref{eq.Cwhich}. The bound on $\mathbf Q_1^\eps$ is symmetric. The proof of the lemma is complete. 
\end{proof}


\subsection{The test function and the capacity identity}
In this section, we construct the test function $g_\eps$ to which we apply Proposition~\ref{pr.captest}.  
To perform the computations of the capacity, we first collect some geometric facts we will need on the cylinder and on the sublevel set $\{f<f(z_*)+a\}$ (Lemma~\ref{le.geom}), and we check that $g_\eps$ is an admissible test function (Proposition~\ref{pr.gadm}).  
By \eqref{eq.key}, one has $\Lg^*g_\eps=0$ in the cylinder $\mathscr C_*(\delta_t,\delta_w)$. Thanks to this identity, the capacity $\cp(\mathscr A_1^\eps,\mathscr B_2(r))$ is equal to a sum of two integrals over two parts $\Lambda_+$ and $\Lambda_-$ of $\partial\mathscr C_*(\delta_t,\delta_w)$, up to an error term $\mathbf e_{\chi_a}^\eps$ which comes from the cut-off (see Proposition~\ref{pr.capid} and Section~\ref{sec.idea}). We then compute these two integrals.

\subsubsection{Preliminary analysis} 
We set:
\begin{equation}\label{eq.ca}
a:=\mathsf c_a\delta_w^2 \ \text{ and } \ \eta:=\mathsf c_\eta\delta_w^2,
\end{equation}
where $\mathsf c_a,\mathsf c_\eta>0$ are small constants, which will  fixed below.  
Let $\chi_0\in C^\infty(\R)$ is non-increasing, $\chi_0=1$ on $(-\infty,1/2]$ and $\chi_0=0$ on $[3/4,+\infty)$. Then, set:
\begin{equation}\label{eq.chiT}
\mathscr O_a:=\{f<f(z_*)+a\} \  \, \text{ and } \,  \  \chi_a:=\chi_0((f-f(z_*))/a),
\end{equation}
 Note that $0\le\chi_a\le1$, that $\chi_a=1$ on $\{f\le f(z_*)+\frac a2\}$, and that $\chi_a=0$ on $\{f\ge f(z_*)+\frac34a\}$. In particular, $\chi_a$ vanishes on a neighborhood of $\R^n\setminus\mathscr O_a=\{f\ge f(z_*)+a\}$, and $\nabla\chi_a$ is supported in $\{f(z_*)+\frac a2\le f\le f(z_*)+\frac34a\}$.
  
  \begin{lemma}\label{le.geom}
Assume \hyp{(A)}. 
\begin{enumerate}
  \item[(a)] Up to reducing $\mathscr V_*$, for $\mathsf c_0>0$ (see \eqref{eq.c3}) and   $\mathsf c_a>0$ (see \eqref{eq.ca}) small enough, $\{|t|\le t_0,\ |w|_{Q_*}\ge\delta_w/2\}\cap\mathscr V_*\subset\{f\ge f(z_*)+2a\}$.
\smallskip

\item[(b)] Under the assumptions of {\rm (a)}, and up to reducing $\mathsf c_a>0$, $\Gamma\cap\mathscr O_a\subset\mathscr C_*(\delta_t,\delta_w)\cap\{|w|_{Q_*}<\delta_w/2\}$. In particular, $\mathscr O_a\setminus\bar{\mathscr C}_*(\delta_t,\delta_w)\subset\mathscr D_1\cup\mathscr D_2$.
\end{enumerate}
\end{lemma}

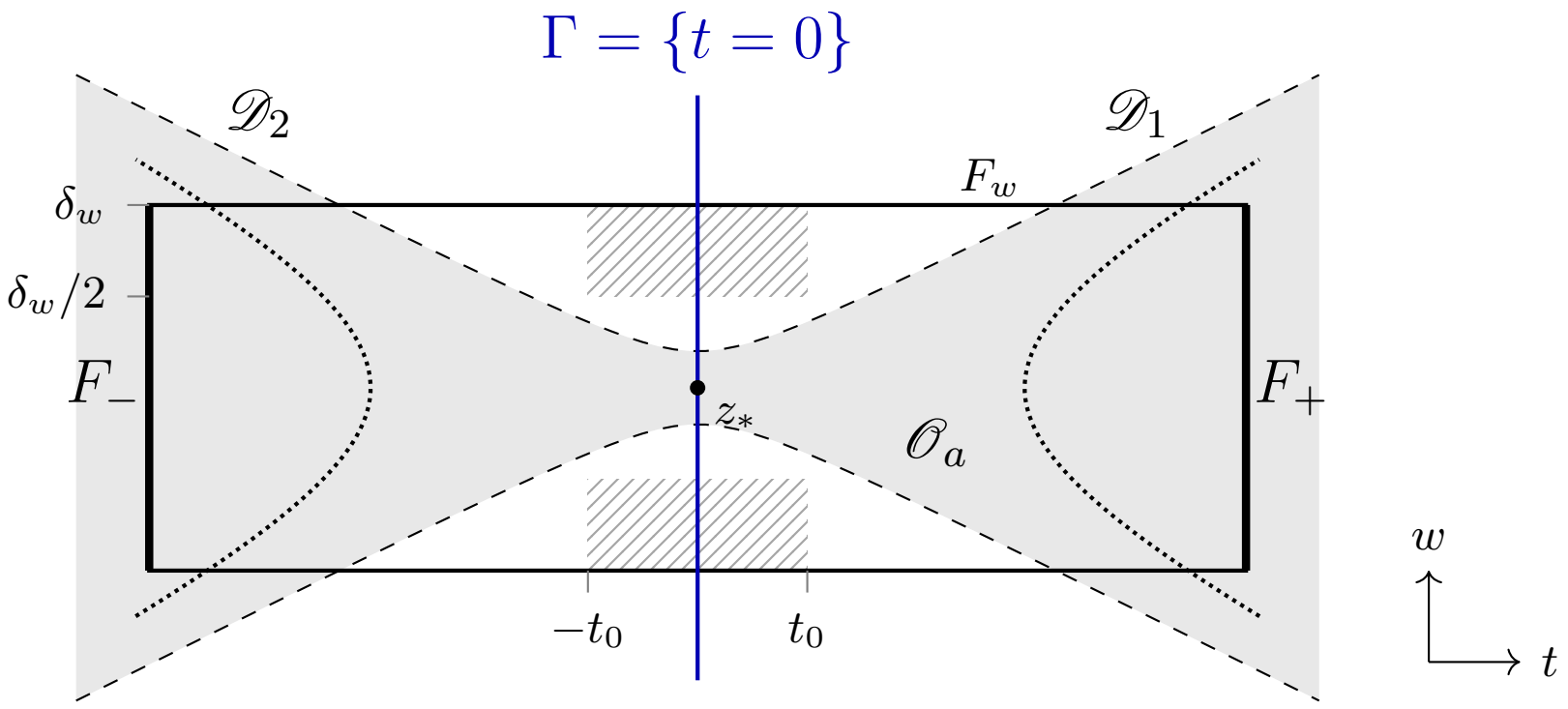
\begin{figure}[ht]
\centering
\begin{tikzpicture}[scale=1.25,
  declare function={hyp(\t)=sqrt(0.04+0.25*\t*\t);}]
  \fill[gray!18]
    plot[domain=-3.4:3.4,samples=80] (\x,{hyp(\x)})
    -- plot[domain=3.4:-3.4,samples=80] (\x,{-hyp(\x)}) -- cycle;
  \fill[pattern=north east lines,pattern color=gray!70] (-0.6,0.5) rectangle (0.6,1);
  \fill[pattern=north east lines,pattern color=gray!70] (-0.6,-1) rectangle (0.6,-0.5);
  \draw[thick] (-3,-1) rectangle (3,1);
  \draw[line width=1.6pt] (3,-1)--(3,1) (-3,-1)--(-3,1);
  \draw[dashed] plot[domain=-3.4:3.4,samples=80] (\x,{hyp(\x)});
  \draw[dashed] plot[domain=-3.4:3.4,samples=80] (\x,{-hyp(\x)});
  \draw[densely dotted,thick] plot[domain=-1.25:1.25,samples=60] ({2*sqrt(\x*\x+0.8)},\x);
  \draw[densely dotted,thick] plot[domain=-1.25:1.25,samples=60] ({-2*sqrt(\x*\x+0.8)},\x);
  \draw[thick,blue!70!black] (0,-1.6)--(0,1.6) node[above] {$\Gamma=\{t=0\}$};
  \draw[gray] (0.6,-1)--(0.6,-1.12) node[below,black] {\scriptsize $t_0$};
  \draw[gray] (-0.6,-1)--(-0.6,-1.12) node[below,black] {\scriptsize $-t_0$};
  \draw[gray] (-3,0.5)--(-3.12,0.5) node[left,black] {\scriptsize $\delta_w/2$};
  \draw[gray] (-3,1)--(-3.12,1) node[left,black] {\scriptsize $\delta_w$};
  \fill (0,0) circle (1.2pt) node[below right=-1pt] {\scriptsize $z_*$};
  \node at (3.25,0) {$F_+$};
  \node at (-3.25,0) {$F_-$};
  \node at (1.3,-0.3) {\small $\mathscr O_a$};
  \node at (2.4,1.5) {\small $\mathscr D_1$};
  \node at (-2.4,1.5) {\small $\mathscr D_2$};
  \node at (1.6,1.15) {\scriptsize $F_w$};
  \draw[->] (4.0,-1.5)--(4.5,-1.5) node[right] {\scriptsize $t$};
  \draw[->] (4.0,-1.5)--(4.0,-1.0) node[above] {\scriptsize $w$};
\end{tikzpicture}
\caption{Lemma~\ref{le.geom} in the coordinates $(t,w)$. Shaded: $\mathscr O_a$. Hatched: the regions of item (a) where $f\ge f(z_*)+2a$. Dotted: the level set $\{f=f(z_*)-2\eta\}$.}
\label{fig.geom}
\end{figure}

We refer to Figure~\ref{fig.geom} for a schematic representation of the geometric situation.

\begin{proof}
In this proof, we denote by $C>0$ a generic constant, and $c>0$ is the constant of \eqref{eq.geomTaylor} below. These constants only depend on $f$, $\mathscr V_*$, $Q_*$, and on the coordinates $(t,w)$ around the saddle $z_*$ introduced in Lemma~\ref{le.coord}. In particular, we emphasize that they do not depend on $\delta_t$, $\delta_w$ (which define the size  cylinder $\mathscr C_*(\delta_t,\delta_w)$), $\mathsf c_0$, $\mathsf c_a$, and $\mathsf c_\eta$.

Let $x\in\mathscr V_*$ and set $y:=x-z_*$. Because the coordinate  $t$ is smooth with $t(z_*)=0$ and $\nabla t(z_*)=u_*$ (see Lemma~\ref{le.coord}), thanks to  the Taylor's formula, one has  $t(x)=u_*\cdot y+O(|y|^2)$. Moreover,  recall that $w(x)=y-(u_*\cdot y)\,e_*+O(|y|^2)$ by \eqref{eq.w(x)}. Adding these two expansions, one deduces that:
$$
y=t(x)\,e_*+w(x)+O(|y|^2),\qquad w(x)\in T_*=\ker u_*^T .
$$
Note that because   $(t,w)$ is a diffeomorphism on a neighborhood of $\bar{\mathscr V}_*$ which maps $z_*$ to $(0,0)$, 
one has $|y|\le C(|t(x)|+|w(x)|)$ and $|t(x)|+|w(x)|\le C|y|$ in $\mathscr V_*$. Since $\nabla f(z_*)=0$, using the Taylor's formula, one gets that  $2(f(x)-f(z_*))=y\cdot\Hz y+O(|y|^3)$, with
$$
y\cdot\Hz y=w(x)\cdot\Hz w(x)+2t(x)\,e_*\cdot\Hz w(x)+t(x)^2\,e_*\cdot\Hz e_*+O(|y|^3).
$$
Because the matrix  $\Hz$ is positive definite on $T_*$ (see Lemma~\ref{le.gauss}(c)), the first term is at least $\lambda_0|w(x)|^2$ for some $\lambda_0>0$. By Young's inequality, the second one is at least $-\frac{\lambda_0}2|w(x)|^2-C\,t(x)^2$, and the third one is at least $-C\,t(x)^2$. This implies that:
$
2(f(x)-f(z_*))\ge\tfrac{\lambda_0}2|w(x)|^2-C\,t(x)^2-C|y|^3$.
Using $|y|\le C(|t(x)|+|w(x)|)$ and the equivalence of $|\cdot|$ and $|\cdot|_{Q_*}$ on $T_*$, we get
\begin{equation}\label{eq.geomTaylor}
2(f(x)-f(z_*))\ge c\,|w(x)|_{Q_*}^2-C\,t(x)^2-C\big(|t(x)|+|w(x)|_{Q_*}\big)^3 .
\end{equation}

(a) Let $r_{\mathscr V_*}:=\sup_{\mathscr V_*}(|t|+|w|_{Q_*})$. Since $(|t|+|w|_{Q_*})^3\le2r_{\mathscr V_*}\,(t^2+|w|_{Q_*}^2)$, the cubic term in \eqref{eq.geomTaylor} is at most $\frac c8|w(x)|_{Q_*}^2+C\,t(x)^2$, up to reducing $\mathscr V_*$ so that $2Cr_{\mathscr V_*}\le\frac c8$. This reduction only depends on $\mathscr V_*$. Thus it does not depend on $\delta_0$, $\delta_t$ and $\delta_w$, and it is done before choosing them.  Note that this reduction only amounts to reducing $\delta_0^*$ (see the remark after Lemma~\ref{le.coord}). Let now $x\in\mathscr V_*$ with $|t(x)|\le t_0=\mathsf c_0\delta_w$ and $|w(x)|_{Q_*}\ge\delta_w/2$. Choosing $\mathsf c_0^2\le\frac{3c}{64C}$ and $\mathsf c_a\le\frac c{32}$, we get
$$
2(f(x)-f(z_*))\ge\frac{7c}8|w(x)|_{Q_*}^2-2C\,t(x)^2\ge\frac{7c}{32}\,\delta_w^2-2C\mathsf c_0^2\delta_w^2=\frac c8\,\delta_w^2\ge4\mathsf c_a\delta_w^2=4a .
$$
This proves Item (a).
\smallskip

(b) Let $x\in\Gamma\cap\mathscr O_a\cap\mathscr V_*$. Since $\Gamma\cap\mathscr V_*=\{t=0\}\cap\mathscr V_*$  (see \eqref{eq.Vstar}), we have $t(x)=0\le t_0$ and $f(x)<f(z_*)+a$. Thus,    $|w(x)|_{Q_*}<\delta_w/2$ by (a) and  we have $x\in\mathscr C_*(\delta_t,\delta_w)\cap\{|w|_{Q_*}<\delta_w/2\}$, by \eqref{eq.cylinder}. Moreover, thanks to \cite[Lemma~6(c)]{Nec}, we have that $m:=\inf\{f(x),\ x\in\Gamma\setminus\mathscr V_*\}>f(z_*)$ (note that $m$ only depends on $f$ and $\mathscr V_*$). Since $\delta_w\le\delta_0\le1$, if moreover $\mathsf c_a<m-f(z_*)$, then,  for every $x\in\Gamma\cap\mathscr O_a$,  $f(x)<f(z_*)+a<m$. Since $f\ge m$ on $\Gamma\setminus\mathscr V_*$, we get $\Gamma\cap\mathscr O_a\subset\mathscr V_*$. This proves the first claim.
For the second one, let $x\in\mathscr O_a\setminus\bar{\mathscr C}_*(\delta_t,\delta_w)$. Then $x\notin\Gamma$, because otherwise $x\in\Gamma\cap\mathscr O_a\subset\mathscr C_*(\delta_t,\delta_w)$ by the first claim, which contradicts $x\notin\bar{\mathscr C}_*(\delta_t,\delta_w)$. Thus $x\in\mathscr D_1\cup\mathscr D_2$, since $\Gamma=\R^n\setminus(\mathscr D_1\cup\mathscr D_2)$.
\end{proof}

 \subsubsection{Definition of the test function $g_\eps$ and its properties}

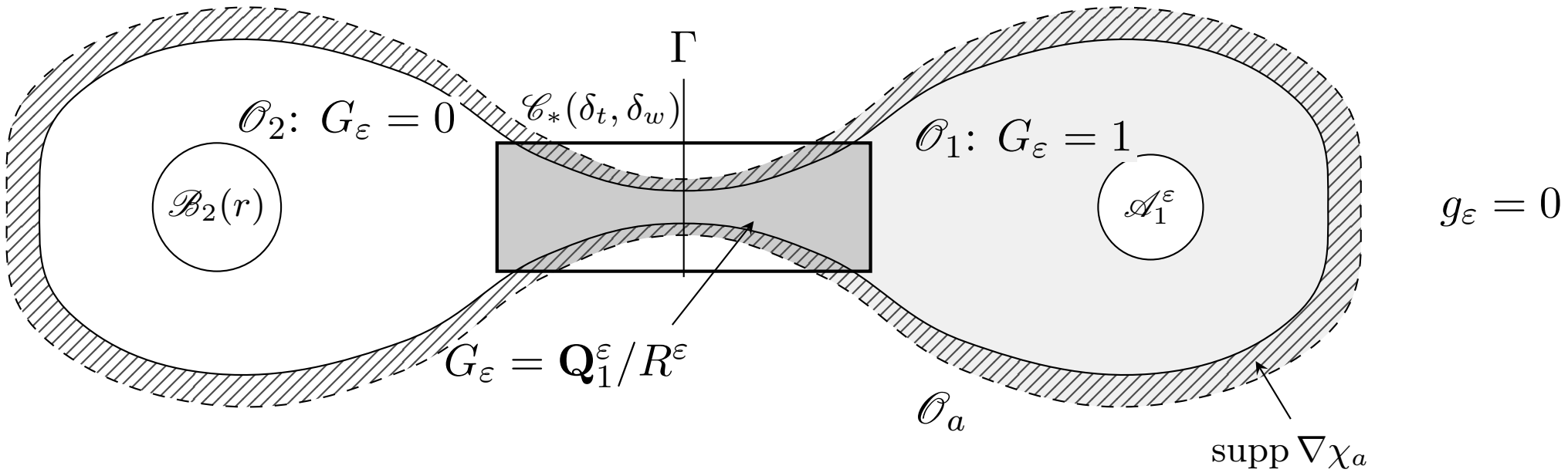
\begin{figure}[ht]
\centering
\begin{tikzpicture}[scale=1]
  \def\Ka{plot[smooth cycle,tension=0.7] coordinates {(0,0.24) (1.2,0.6) (2.4,1.4) (4,1.7) (5.5,1.1) (5.8,0) (5.5,-1.1) (4,-1.7) (2.4,-1.4) (1.2,-0.6) (0,-0.24) (-1.2,-0.6) (-2.4,-1.4) (-4,-1.7) (-5.5,-1.1) (-5.8,0) (-5.5,1.1) (-4,1.7) (-2.4,1.4) (-1.2,0.6)}}
  \def\Kb{plot[smooth cycle,tension=0.7] coordinates {(0,0.14) (1.2,0.42) (2.4,1.15) (4,1.43) (5.25,0.92) (5.52,0) (5.25,-0.92) (4,-1.43) (2.4,-1.15) (1.2,-0.42) (0,-0.14) (-1.2,-0.42) (-2.4,-1.15) (-4,-1.43) (-5.25,-0.92) (-5.52,0) (-5.25,0.92) (-4,1.43) (-2.4,1.15) (-1.2,0.42)}}
  \begin{scope}
    \clip \Ka;
    \fill[gray!12] (0,-2) rectangle (6,2);
    \fill[gray!40] (-1.6,-0.55) rectangle (1.6,0.55);
  \end{scope}
  \fill[pattern=north east lines,pattern color=black!70,even odd rule] \Ka \Kb;
  \draw[dashed] \Ka;
  \draw[thin] \Kb;
  \draw[thick] (-1.6,-0.55) rectangle (1.6,0.55);
  \draw (0,-0.6)--(0,1.1) node[above] {\small $\Gamma$};
  \fill[white] (4,0) circle (0.45); \draw (4,0) circle (0.45);
  \node at (4,0) {\scriptsize $\mathscr A_1^\eps$};
  \fill[white] (-4,0) circle (0.55); \draw (-4,0) circle (0.55);
  \node at (-4,0) {\scriptsize $\mathscr B_2(r)$};
  \node[fill=gray!12,inner sep=1pt] at (2.9,0.59) {\small $\mathscr O_1$: $G_\eps=1$};
  \node[fill=white,inner sep=1pt] at (-2.9,0.75) {\small $\mathscr O_2$: $G_\eps=0$};
  \node (lab) at (-1,-1.35) {\small $G_\eps=\mathbf Q_1^\eps/R^\eps$};
  \draw[->,>=stealth] (lab.north east)++(-0.3,0) -- (0.6,-0.12);
  \node at (-0.7,0.83) {\scriptsize $\mathscr C_*(\delta_t,\delta_w)$};
  \node at (7,0) {\small $g_\eps=0$};
  \node at (2.2,-1.75) {\small $\mathscr O_a$};
  \node (sup) at (5.2,-2.1) {\scriptsize ${\rm supp}\,\nabla\chi_a$};
  \draw[->,>=stealth] (sup.north) -- (4.9,-1.32);
\end{tikzpicture}
\caption{The function $G$ of \eqref{eq.gtest} on $\mathscr O_a$ (inside the dashed curve). The test function is $g_\eps=\chi_a G_\eps$ on $\mathscr O_a$ and $g_\eps=0$ outside. Hatched: the set $\{f(z_*)+\frac a2\le f\le f(z_*)+a\}$, which contains the support of $\nabla\chi_a$.}
\label{fig.gtest}
\end{figure}

We now turn to the definition of the test function $g_\eps$. 
Recall the definition of the open set $\mathscr O_a=\{f<f(z_*)+a\}$ in \eqref{eq.chiT}. For $i\in\{1,2\}$, one defines the open set
$$\mathscr O_i:=(\mathscr O_a\setminus\bar{\mathscr C}_*(\delta_t,\delta_w))\cap\mathscr D_i.$$
Thanks to  Lemma~\ref{le.geom}(b), one has $\mathscr O_a\subset\mathscr O_1\cup\bar{\mathscr C}_*(\delta_t,\delta_w)\cup\mathscr O_2$\footnote{Indeed, take $p\in\mathscr O_a$ with $p\notin\bar{\mathscr C}_*$. Then, $p\notin \Gamma$ by Lemma~\ref{le.geom}(b). The claim follows from the fact that $\Gamma=\mathbb R^n\setminus(\mathscr D_1\cup\mathscr D_2)$ (\cite[Lemma 6(a)]{Nec}), and the definition of $\mathscr O_i$.} and these three sets are pairwise disjoint. 
In particular, one has 
\begin{equation}\label{eq.Oai}
\mathscr O_a=\mathscr O_1\sqcup( \bar{\mathscr C}_*(\delta_t,\delta_w)\cap \mathscr O_a)\sqcup\mathscr O_2.
\end{equation}
We then set (recall \eqref{eq.chiT} and \eqref{eq.Q12}):
\begin{equation}\label{eq.gtest}
G_\eps:=\begin{cases}1&\text{on }\mathscr O_1,\\ \mathbf Q_1^\eps/R^\eps&\text{on }\bar{\mathscr C}_*(\delta_t,\delta_w),\\ 0&\text{on }\mathscr O_2,\end{cases}\qquad g_\eps:=\chi_a\,G_\eps\ \text{ on }\mathscr O_a,\quad g_\eps:=0\ \text{ outside }\mathscr O_a .
\end{equation}
We refer to Figure~\ref{fig.gtest} for a schematic representation of the sets $\mathscr O_i$ and of the function $G_\eps$.


\begin{proposition}\label{pr.gadm}
Assume \hyp{(A)}.
We have $g_\eps\in C^{{\rm Lip}}_{\mathscr A_1^\eps,\mathscr B_2(r)}$, $0\le g_\eps\le1$, and $\Lg^*G_\eps=0$ in $\mathscr C_*(\delta_t,\delta_w)\cup\mathscr O_1\cup\mathscr O_2$.
\end{proposition}
\begin{proof}
Note that the assertion of Proposition~\ref{pr.gadm} is a regularity result at $\eps>0$ small enough but fixed. By Lemma~\ref{le.Q12}(a), one has $0\le\mathbf Q_1^\eps/R^\eps\le1$ on $\bar{\mathscr C}_*(\delta_t,\delta_w)$ and $\mathbf Q_1^\eps/R^\eps=\theta^\star$ on $\partial\mathscr C_*(\delta_t,\delta_w)$. Thus, we have $0\le G_\eps\le1$ and $0\le g_\eps\le1$.

We now show that $g_\eps$ is Lipschitz on $\R^n$. Let us define the three functions:
$$
\Theta:= \theta\circ t \,   \text{ on }\bar{\mathscr C}_*(\delta_t,\delta_w),\quad \Theta:=G_\eps \,  \text{ on  }\mathscr O_1\cup\mathscr O_2, \text{ and } \quad h_\eps:=\frac{\mathbf Q_1^\eps}{R^\eps}-\theta\circ t  \, \text{ on }\bar{\mathscr C}_*(\delta_t,\delta_w).
$$
Recall that  $\theta^\star=\theta\circ t$ on $\partial\mathscr C_*(\delta_t,\delta_w)$ (see \eqref{eq.thetastar}).   Note that $h_\eps=0$ on $\partial\mathscr C_*(\delta_t,\delta_w)$. 
Define also  
$$\bar h_\eps:=h_\eps \text{ on  } \mathscr C_*(\delta_t,\delta_w)\  \text{ and } \ \bar h_\eps:=0  \text{ on  }  \R^n\setminus\mathscr C_*(\delta_t,\delta_w).$$
  Then,  one has $G_\eps=\Theta+\bar h_\eps$ on $\mathscr O_1\cup\mathscr O_2\cup\bar{\mathscr C}_*(\delta_t,\delta_w)$, which we recall  contains $\mathscr O_a$. Therefore, extending $\chi_a\Theta$ by $0$ outside $\mathscr O_a$, one has on $\R^n$:
\begin{equation}\label{eq.decg-}
g_\eps=\chi_a\Theta+\chi_a\bar h_\eps .
\end{equation}

\emph{Step 1}. The function $\chi_a\Theta$ is smooth on $\R^n$. 

\smallskip

 The function $\chi_a$ vanishes on a neighborhood of $\R^n\setminus\mathscr O_a$ (see \eqref{eq.chiT} and the lines below).    In addition,  each point of $\mathscr O_a$ lies in one of the open sets $\mathscr O_1$, $\mathscr O_2$ and $\mathscr C_*(\delta_t,\delta_w)$ (on which $\Theta$ is smooth) or in $\partial\mathscr C_*(\delta_t,\delta_w)\cap\mathscr O_a$. 
To see this, take  $p\in\mathscr O_a$. Then are two possibilities. 
Case $1$: $p\in\bar{\mathscr C}_*(\delta_t,\delta_w)$. Then,    $p\in\mathscr C_*(\delta_t,\delta_w)$ or $p\in\partial\mathscr C_*(\delta_t,\delta_w)\cap\mathscr O_a$. Case $2$: 
$p\notin\bar{\mathscr C}_*(\delta_t,\delta_w)$. Then  $p\in\mathscr O_a\setminus\bar{\mathscr C}_*(\delta_t,\delta_w)$. By  Lemma~\ref{le.geom}(b), $\mathscr O_a\setminus\bar{\mathscr C}_*(\delta_t,\delta_w)\subset\mathscr D_1\cup\mathscr D_2$. Thus,  $p\in(\mathscr O_a\setminus\bar{\mathscr C}_*(\delta_t,\delta_w))\cap\mathscr D_i$ for some  $i$, which is exactly  $\mathscr O_i$ by definition.

 It is thus enough to show that $\Theta$ is smooth near each point $p\in\partial\mathscr C_*(\delta_t,\delta_w)\cap\mathscr O_a$. We first claim that $|t(p)|>t_0$. If  $p\in F_\pm$, then this is clear because $|t(p)|=\delta_t>t_0$. If $p\in F_w$, then $|w(p)|_{Q_*}=\delta_w$, and if $|t(p)|\le t_0$ then we would have  $f(p)\ge f(z_*)+2a$ by Lemma~\ref{le.geom}(a), which is not possible because $p\in\mathscr O_a$. Thus, there  is a neighborhood   $\mathscr U_p\subset\mathscr O_a\cap\mathscr V_*$ of $p$ on which $|t|>t_0/2$ and such that $t$ has the sign of $t(p)$. Assume for instance that $t(p)>0$. Then, $\theta\circ t=1$ on $\mathscr U_p$ by definition of $\theta$ (see just after \eqref{eq.c3}). Moreover, the points of $\mathscr U_p\setminus\bar{\mathscr C}_*(\delta_t,\delta_w)$ satisfy $t>0$, and thus lie in $\mathscr D_1$ by \eqref{eq.Vstar}. Consequently, such points lie in $\mathscr O_1$, where $\Theta=1$. Therefore, $\Theta=1$ on $\mathscr U_p$. The case $t(p)<0$ is similar, with $\Theta=0$ on $\mathscr U_p$.
\smallskip

\emph{Step 2}. The function $\bar h_\eps$ is Lipschitz on $\R^n$.

\smallskip

By \eqref{eq.GC1} in Proposition~\ref{pr.C1Q}, $h_\eps\in C^1(\bar{\mathscr C}_*(\delta_t,\delta_w))$, and thus $L:=\sup_{\mathscr C_*(\delta_t,\delta_w)}|\nabla h_\eps|<\infty$. Let $x,y\in\R^n$. The set $\R^n\setminus\partial\mathscr C_*$  is the disjoint union of $\mathscr C_*$ et $\R^n\setminus\bar{\mathscr C}_*$. Moreover,  $[x,y]$ is connected. Therefore, if  $[x,y]$ does not meet $\partial\mathscr C_*(\delta_t,\delta_w)$, it is either contained in $\mathscr C_*(\delta_t,\delta_w)$ or disjoint from it\footnote{ If $[x,y]$ does not intersect $\partial\mathscr C_*(\delta_t,\delta_w)$, one has  $[x,y]= \big([x,y]\cap\mathscr C_*(\delta_t,\delta_w)\big) \sqcup\big([x,y]\cap(\R^n\setminus\bar{\mathscr C_*}(\delta_t,\delta_w))\big)$.   These are two disjoint relatively open subsets of $[x,y]$. Because the set  $[x,y]$ is connected, one of them must be  empty.}. In both cases,  one has $|\bar h_\eps(x)-\bar h_\eps(y)|\le L|x-y|$. Otherwise, we can consider  $z_1$ and $z_2$   the first and the last points of $[x,y]$ on $\partial\mathscr C_*(\delta_t,\delta_w)$. Then, the two segments $[x,z_1)$ and $(z_2,y]$ do not   meet  $\partial\mathscr C_*(\delta_t,\delta_w)$, and $\bar h_\eps(z_1)=\bar h_\eps(z_2)=0$. Thus, one deduces that:
$$
|\bar h_\eps(x)-\bar h_\eps(y)|\le|\bar h_\eps(x)-\bar h_\eps(z_1)|+|\bar h_\eps(z_2)-\bar h_\eps(y)|\le L(|x-z_1|+|z_2-y|)\le L|x-y| .
$$
As a result, $\bar h_\eps$ is Lipschitz on $\R^n$. 
Note that another way to prove that $ h_\eps$ is Lipschitz is to notice that $\bar h_\eps\in C(\mathbb R^n)$ (note that it is  $0$ on $\partial {\mathscr C}_*(\delta_t,\delta_w)$), has compact support, and $h_\eps\in C^1(\bar{\mathscr C}_*(\delta_t,\delta_w))$. Hence, since $\mathscr C_*(\delta_t,\delta_w)$ is a bounded Lipschitz domain (see the proof of  Item  (b) in Lemma \ref{le.IPP}),    the distributional gradient of $\bar h_\eps$ is the bounded function $\mathbf 1_{\mathscr C_*(\delta_t,\delta_w)}\nabla h_\eps$.  
\smallskip

\emph{Step 3}. conclusion. 

\smallskip

 To prove the regularity of $g_\eps$, we use \eqref{eq.decg-}. The function $\chi_a\Theta$ is smooth with compact support (because the set  $\mathscr O_a$ is bounded). It is  thus Lipschitz. In addition,  $\chi_a\bar h_\eps$ is Lipschitz   because  $\chi_a\in C^\infty_c(\mathbb R^n)$  and $\bar h_\eps$ is bounded and Lipschitz. Therefore, $g_\eps$ is Lipschitz on $\R^n$. 

In addition, we have $g_\eps=1$ near  $\mathscr A_1^\eps\subset\mathscr O_1$ and $g_\eps=0$ near $\mathscr B_2(r)\subset\mathscr O_2$. Thus, we have that $g_\eps\in C^{{\rm Lip}}_{\mathscr A_1^\eps,\mathscr B_2(r)}$. Finally, $\Lg^*G_\eps=0$ in $\mathscr C_*(\delta_t,\delta_w)$ by \eqref{eq.key} and Lemma~\ref{le.Q12}(a), and $G_\eps$ is constant on the two sets  $\mathscr O_1$ and $\mathscr O_2$. The proof is complete. 
\end{proof}


\subsubsection{Integration by parts on the capacity}

 Let $n_{\mathscr C_*}$ be the outward unit normal to $\mathscr C_*(\delta_t,\delta_w)$. Consider also the following two disjoint closed parts of $\mathscr C_*(\delta_t,\delta_w)$:
\begin{equation}\label{eq.Landapm}
\Lambda_+:=F_+\cup\big(F_w\cap\{t\ge t_0\}\big) \ \text{ and } \ \Lambda_-:=F_-\cup\big(F_w\cap\{t\le-t_0\}\big).
\end{equation}

\begin{proposition}\label{pr.capid}
Assume \hyp{(A)}. 
Then, we have
$$
\begin{aligned}
\cp(\mathscr A_1^\eps,\mathscr B_2(r))={}&-\tfrac\eps2\,\eps^{-n/2}\int_{\Lambda_+}h_{\mathscr A_1^\eps,\mathscr B_2(r)}\,\chi_a\,\partial_{n_{\mathscr C_*}}\mathbf Q_2^\eps\,e^{-2f/\eps}\,d\sigma\\
&+\tfrac\eps2\,\eps^{-n/2}\int_{\Lambda_-}h_{\mathscr A_1^\eps,\mathscr B_2(r)}\,\chi_a\,\partial_{n_{\mathscr C_*}}\mathbf Q_1^\eps\,e^{-2f/\eps}\,d\sigma-\mathbf e_{\chi_a}^\eps ,
\end{aligned}
$$
where
 $
\mathbf e_{\chi_a}^\eps:=\int_{\mathscr O_a\setminus(\mathscr A_1^\eps\cup \mathscr B_2(r))}h_{\mathscr A_1^\eps,\mathscr B_2(r)}\,\big(G_\eps\,\Lg^*\chi_a+\eps\nabla\chi_a\cdot\nabla G_\eps\big)\,d\mu^\eps$ (recall  \eqref{eq.AB}). 
\end{proposition}


 \begin{proof}
 Recall that $\mathscr O_a=\{f<f(z_*)+a\}$ and $\mathscr O_i:=(\mathscr O_a\setminus\bar{\mathscr C}_*(\delta_t,\delta_w))\cap\mathscr D_i$. 
By Proposition~\ref{pr.captest} and Proposition~\ref{pr.gadm}, we have (recall \eqref{eq.Phig}):
\begin{equation}\label{eq.cap-a}
\cp(\mathscr A_1^\eps,\mathscr B_2(r))=\int_{\boldsymbol\Omega}\Phi_{g_\eps}\cdot\nabla h_{\mathscr A_1^\eps,\mathscr B_2(r)}\,d\mu^\eps,\quad\text{where }\boldsymbol\Omega:=\R^n\setminus(\mathscr A_1^\eps\cup\mathscr B_2(r)).
\end{equation}

Since $g_\eps=0$ outside $\mathscr O_a$, we have $\Phi_{g_\eps}=0$ almost everywhere on $\R^n\setminus\mathscr O_a$, and the integral reduces to the three open sets
$$
\mathscr U_1:=\mathscr O_1\setminus\mathscr A_1^\eps,\quad\mathscr U_*:=\mathscr C_*(\delta_t,\delta_w)\cap\mathscr O_a,\quad\mathscr U_2:=\mathscr O_2\setminus\mathscr B_2(r) .
$$
Because the boundary of an intersection or of a difference of two sets is contained in the union of their boundaries, one has:
$$
\partial\mathscr U_1\subset\partial\mathscr O_a\cup\partial\mathscr C_*(\delta_t,\delta_w)\cup\partial\mathscr D_1\cup\partial\mathscr A_1^\eps\text{ and }  \partial\mathscr U_2\subset\partial\mathscr O_a\cup\partial\mathscr C_*(\delta_t,\delta_w)\cup\partial\mathscr D_2\cup\partial\mathscr B_2(r).
$$
Take $x\in\partial\mathscr U_1\cap\partial\mathscr D_1$. Then, $x\in\Gamma$ (\cite[Lemma 6(a)]{Nec}) and $x\in\bar{\mathscr O}_a$. If $x\in\mathscr O_a$, then $x\in\Gamma\cap\mathscr O_a\subset\mathscr C_*$ (Lemma~\ref{le.geom}(b)) which is impossible because $\mathscr U_1\cap \mathscr C_*(\delta_t,\delta_w)=\emptyset$ (by definition of $\mathscr U_1$). Thus, $x\in\partial\mathscr O_a$.  The same holds for $\mathscr U_2$. 
Consequently, one  actually has:
\begin{equation}\label{eq.BoundU}
\partial\mathscr U_1\subset\partial\mathscr O_a\cup\partial\mathscr C_*(\delta_t,\delta_w) \cup\partial\mathscr A_1^\eps\text{ and }  \partial\mathscr U_2\subset\partial\mathscr O_a\cup\partial\mathscr C_*(\delta_t,\delta_w) \cup\partial\mathscr B_2(r).
\end{equation}
 Moreover, thanks to \eqref{eq.Oai}, $\mathscr O_a\setminus(\mathscr A_1^\eps\cup\mathscr B_2(r))$ is the (disjoint) union of $\mathscr U_1$, $\mathscr U_*$, $\mathscr U_2$ and of $\mathscr O_a\cap\partial\mathscr C_*(\delta_t,\delta_w)$. Note that the latter set has zero Lebesgue measure, since it lies in the Lipschitz hypersurface $\partial\mathscr C_*(\delta_t,\delta_w)$ (the fact that it is Lipschitz is shown  in the proof of Item  (b) in Lemma \ref{le.IPP}).
 We want to perform an integration by parts in \eqref{eq.cap-a}, which writes thanks to the previous discussion:
 \begin{equation}\label{eq.cap-a2}
\cp(\mathscr A_1^\eps,\mathscr B_2(r))= \sum _{\mathscr U\in \{\mathscr U_1,\mathscr U_*,\mathscr U_2\}} \int_{\mathscr U}\Big[\underbrace{ \frac{\eps}2 \nabla g_\eps-g_\eps c_\eps}_{\Phi_{g_\eps}}\Big] \cdot\nabla h_{\mathscr A_1^\eps,\mathscr B_2(r)}p^\eps\,  dx. 
\end{equation}

\underline{Step 1.} Validity of the integration by parts   in \eqref{eq.cap-a2}.
\smallskip

In this step, we check that we can   can integrate by parts on each of the three sets in \eqref{eq.cap-a2} in order to  put the gradient of $h_{\mathscr A_1^\eps,\mathscr B_2(r)}$ on the other side. 

\smallskip

  Let $\mathscr U\in \{\mathscr U_1,\mathscr U_*,\mathscr U_2\}$.   
\smallskip

We first discuss the regularity of the involved functions in the r.h.s. of \eqref{eq.cap-a2}.  First recall that $c^\eps$  and $p^\eps$ are smooth over $\mathbb R^n$, and that $h_{\mathscr A_1^\eps,\mathscr B_2(r)}$ is smooth on each $\mathscr U$ up to their boundaries (see Lemma \ref{le.apph}).

\begin{itemize}
\item[(i)] The vector field $\Phi_{g_\eps}$ is $C^\infty$ in each (open set) $\mathscr U$ and continuous up to $\partial\mathscr U$. Indeed,  $g_\eps=\chi_a$ on $\mathscr U_1$, $g_\eps=0$ on $\mathscr U_2$, and $g_\eps=\chi_a\,\mathbf Q_1^\eps/R^\eps$ on $\mathscr U_*$ (recall that by  \eqref{eq.GC1}, $\mathbf Q_i^\eps/R^\eps \in C^\infty( {\mathscr C}_*(\delta_t,\delta_w))$ and $\mathbf Q_i^\eps/R^\eps \in C^1(\bar{\mathscr C}_*(\delta_t,\delta_w))$).
\smallskip

\item[(ii)] The function $\Lg^*g_\eps$ is bounded on each $\mathscr U$. Indeed, on $\mathscr U$, by Proposition~\ref{pr.gadm}, $\Lg^*G_\eps=0$ there and thus one  deduces   that on $\mathscr U$:
\begin{equation}\label{eq.Lgchi}
\Lg^*g_\eps=\chi_a\,\Lg^*G_\eps+G_\eps\,\Lg^*\chi_a+\eps\nabla\chi_a\cdot\nabla G_\eps=G_\eps\,\Lg^*\chi_a+\eps\nabla\chi_a\cdot\nabla G_\eps.
\end{equation}
Thus, $\Lg^*g_\eps$ is bounded on $\mathscr U$ because $G_\eps\in [0,1]$   and $\nabla G_\eps$ is bounded on $\mathscr U$ (see also (i)).
\smallskip

\item[(iii)] The function $\Phi_{g_\eps}$ vanishes  over $\{f>f(z_*)+\frac34a\}$ (which is a neighborhood of $\partial\mathscr O_a$) since $\chi_a=0$ there (see just below \eqref{eq.chiT}).
\end{itemize}

We now discuss the    regularity of $\partial \mathscr U$. 
For the discussion to come and for  ease of notation, we define:
$$
\mathbf F:=h_{\mathscr A_1^\eps,\mathscr B_2(r)}\,p^\eps\,\Phi_{g_\eps}= h_{\mathscr A_1^\eps,\mathscr B_2(r)}\,p^\eps\, \Big [ \frac{\eps}2 \nabla g_\eps-g_\eps c_\eps\Big].
$$  
Note that the  sets $\mathscr U$ are bounded, but they are not Lipschitz in general since $\partial\mathscr O_a$ may be tangent to $\partial\mathscr C_*(\delta_t,\delta_w)$. There are two ways to overcome this difficulty. 
The first one is to replace $\mathscr O_a$ by $\mathscr O_{a'}=\{f<f(z_*)+a'\}$ for some $a'\in(\frac34a,a)$ such that $\{f=f(z_*)+a'\}$ meets the faces and the edges of $\mathscr C_*(\delta_t,\delta_w)$ transversally. By Sard's theorem \cite[Chapter~2]{Mil},  this holds  for almost every $a'\in(\frac34a,a)$.
This is an argument we already used in an other (but similar) context in \cite{LLPN22}. 
The second one, which is more  ad hoc but avoids any (rather technical)  transversality argument, and which we follow, is to use  Lemma~\ref{le.IPP} below, together with the fact that $\mathbf F=0$ on $\{f>f(z_*)+\frac34a\}$ by  Item  (iii). Near the points of $\partial\mathscr U$ where $\mathbf F\neq0$, we check below that $\mathscr U$ then coincides with a Lipschitz domain, which is all me need to use an integration by parts.
We now perform the integration by parts on each $\mathscr U$. 
\smallskip

\underline{Step 1a}. The set $\mathscr U_*$. 
\smallskip

The goal is to show that $\int_{\mathscr U_*}\dv \mathbf F\,dx=\int_{\partial\mathscr U_*}\mathbf F\cdot n_{\mathscr U_*}\,d\sigma$. 

\smallskip

\emph{We show \eqref{eq.=FF}}. 

\smallskip
By  Item  (iii), $\mathbf F=0$ on $\mathscr C_*(\delta_t,\delta_w)\cap\{f>f(z_*)+\frac34a\}$, which contains a neighborhood of $\mathscr C_*(\delta_t,\delta_w)\setminus\mathscr O_a$ in $\mathscr C_*(\delta_t,\delta_w)$. 
Thus $\mathbf F$, extended by $0$, belongs to $C^1(\mathscr C_*(\delta_t,\delta_w))\cap C^0(\bar{\mathscr C}_*(\delta_t,\delta_w))$ by   Item  (i). We thus have with such an extension: 
\begin{equation}\label{eq.=FF}
\int_{\mathscr U_*}\dv \mathbf F\,dx=\int_{\mathscr C_*(\delta_t,\delta_w)}\dv \mathbf F\,dx \   \text{ and } \  \int_{\partial\mathscr U_*}\mathbf F\cdot n_{\mathscr U_*}\,d\sigma=\int_{\partial\mathscr C_*(\delta_t,\delta_w)}\mathbf F\cdot n_{\mathscr C_*}\,d\sigma .
\end{equation}
Let us nevertheless  justify the second equality in \eqref{eq.=FF}. The following hold  (recall $\mathscr U_*= \mathscr C_*(\delta_t,\delta_w)\cap \mathscr O_a$):
\begin{itemize}
\item[$\mathfrak 1$.] The two sets $\mathscr C_*(\delta_t,\delta_w)$ and $\mathscr O_a$ are open. For that reason,   we have 
$\partial\mathscr U_*\subset(\partial\mathscr C_*(\delta_t,\delta_w)\cap\bar{\mathscr O}_a)\cup(\partial\mathscr O_a\cap\bar{\mathscr C}_*(\delta_t,\delta_w))$. 
\smallskip

\item[$\mathfrak 2$.] $\mathbf F=0$ near  $\partial\mathscr O_a$.
\smallskip

\item[$\mathfrak 3$.] Near a point $p \in \partial\mathscr C_*(\delta_t,\delta_w)\cap\mathscr O_a$, the set $\mathscr U_*$ coincides with  $\mathscr C_*(\delta_t,\delta_w)$. To see this, take  a small open ball  $\mathscr B(p,r_p)\subset \mathscr O_a$ centered at   $p$. Then, $\mathscr B(p,r_p)\cap\mathscr U_*=\mathscr B(p,r_p)\cap\mathscr C_*\cap\mathscr O_a=\mathscr B(p,r_p)\cap\mathscr C_*(\delta_t,\delta_w)$ (i.e. the  two open sets coincide in  $\mathscr B(p,r_p)$, as claimed). 
Thus, near such a $p$,   $\mathscr U_*$ and   $\mathscr C_*(\delta_t,\delta_w)$ have the same boundary    and the same outward unit normal. In particular,  $p\in \partial\mathscr U_*$. 
\smallskip

\item[$\mathfrak 4$.]
 $\mathbf F=0$ on  $\partial\mathscr C_*(\delta_t,\delta_w)\setminus\mathscr O_a$ (because $f\ge f(z_*)+a>f(z_*)+\frac34a$ on $\partial\mathscr C_*(\delta_t,\delta_w)\setminus\mathscr O_a$, where $g_\eps$ vanishes, see \eqref{eq.gtest}, and see also Item (iii)). 
 \end{itemize}
By  Item $\mathfrak 1$, and since $\partial\mathscr U_*=(\partial\mathscr U_*\cap \mathscr O_a) \cup (\partial\mathscr U_* \cap \partial \mathscr O_a)$ (because  $\partial\mathscr U_*\subset \bar{\mathscr O}_a$) we have     $\partial\mathscr U_*\subset (\partial\mathscr C_*\cap\mathscr O_a)\ \cup\ (\partial\mathscr U_*\cap\partial\mathscr O_a)$. By   Item  $\mathfrak 3$, $\partial\mathscr C_*\cap\mathscr O_a\subset \partial\mathscr U_*$ and thus 
the reverse inclusion holds, and we get that 
$$
\partial\mathscr U_*=(\partial\mathscr C_*\cap\mathscr O_a)\ \cup\ (\partial\mathscr U_*\cap\partial\mathscr O_a).
$$ 
  Then, by  Item $\mathfrak 2$,  one has (use also  Item  $\mathfrak 3$ for the equality between the  outward unit normals of $\mathscr C_*$ and $\mathscr U_*$ at point $p\in \partial\mathscr C_*\cap\mathscr O_a$):
\begin{equation}\label{eq.Bo=}
\int_{\partial\mathscr U_*}\mathbf F\cdot n_{\mathscr U_*}\,d\sigma=\int_{\partial\mathscr C_*\cap\mathscr O_a}\mathbf F\cdot n_{\mathscr C_*}\,d\sigma .
\end{equation}
 Similarly,  because $\partial\mathscr C_*=(\partial\mathscr C_*\cap\mathscr O_a)\cup(\partial\mathscr C_*\setminus\mathscr O_a)$, and using  Item  $\mathfrak 4$, one obtains that:
 $$\int_{\partial\mathscr C_*}\mathbf F\cdot n_{\mathscr C_*}\,d\sigma=\int_{\partial\mathscr C_*\cap\mathscr O_a}\mathbf F\cdot n_{\mathscr C_*}\,d\sigma.$$  This shows  the second equality in \eqref{eq.=FF}. 
 \smallskip

\emph{We show that $\int_{\mathscr U_*}\dv \mathbf F\,dx=\int_{\partial\mathscr U_*}\mathbf F\cdot n_{\mathscr U_*}\,d\sigma$}. 

\smallskip

Thanks to  \eqref{eq.symanti2}, we have $\dv(p^\eps\Phi_{g_\eps})=p^\eps\,\Lg^*g_\eps$. Thus,  
\begin{equation}\label{eq.Lipp}
\dv \mathbf F=p^\eps\big(\Phi_{g_\eps}\cdot\nabla h_{\mathscr A_1^\eps,\mathscr B_2(r)}+h_{\mathscr A_1^\eps,\mathscr B_2(r)}\,\Lg^*g_\eps\big),
\end{equation}
 which is bounded on $\mathscr C_*(\delta_t,\delta_w)$ by  Items (i) and (ii).
Thus, we have
$$
\int_{\mathscr U_*}\dv \mathbf F\,dx\overset{\eqref{eq.=FF}}{=}\int_{\mathscr C_*(\delta_t,\delta_w)}\dv \mathbf F\,dx\overset{\text{Lemma~\ref{le.IPP}(b)}}{=}\int_{\partial\mathscr C_*(\delta_t,\delta_w)}\mathbf F\cdot n_{\mathscr C_*}\,d\sigma\overset{\eqref{eq.=FF}}{=}\int_{\partial\mathscr U_*}\mathbf F\cdot n_{\mathscr U_*}\,d\sigma .
$$

\underline{Step 2a.} The sets $\mathscr U_1$ and $\mathscr U_2$. 
\smallskip

The goal is to show that $\int_{\mathscr U_i}\dv \mathbf F\,dx=\int_{\partial\mathscr U_i}\mathbf F\cdot n_{\mathscr U_i}\,d\sigma$, for every $i=1,2$.  To this end, we use Lemma~\ref{le.IPP}(a). 

\smallskip
  By  Item (i), $\mathbf F$ is smooth in $\mathscr U$ up to the its boundary. To apply  Lemma~\ref{le.IPP}(a) we thus only  need to prove that near each $x\in\partial\mathscr U\cap\mathrm{supp}\,\mathbf F$, the boundary of $\mathscr U$ is Lipschitz.  Let $x\in\partial\mathscr U\cap\mathrm{supp}\,\mathbf F$. Then, $f(x)\le f(z_*)+\frac34a$ by  Item  (iii). Furthermore, using   \eqref{eq.BoundU},    $x\in\partial\mathscr A_1^\eps\cup\partial\mathscr B_2(r)$ or $x\in\partial\mathscr C_*(\delta_t,\delta_w)$ (indeed,  $x\notin\partial\mathscr O_a$ because  $f(x)\le f(z_*)+\frac34a$). 
   If $x\in\partial\mathscr A_1^\eps\cup\partial\mathscr B_2(r)$, then,  near $x$, $\mathscr U$ coincides with $\R^n\setminus\mathscr A_1^\eps$ or with $\R^n\setminus\mathscr B_2(r)$, whose boundaries are smooth. 
   Assume now that $x\in\partial\mathscr C_*(\delta_t,\delta_w)$ and let us prove that near such $x$, the  boundary of $\mathscr U$ is Lipschitz. 
  Then, one has   $|t(x)|\ge t_0$ (if $x\in F_\pm$ this is trivial, and if $x\in F_w$, one uses  Lemma~\ref{le.geom}(a)). Assume that $t(x)>0$ (the case $t(x)<0$ is symmetric, with $\mathscr D_2$ and $\mathscr U_2$). Let $r'>0$ be small enough such that:
\begin{enumerate}
\item[1.] $\mathscr B(x,r')\subset\mathscr V_*$, which is possible since $x\in\bar{\mathscr C}_*(\delta_t,\delta_w)\subset\mathscr V_*$ and $\mathscr V_*$ is open.
\item[2.] $\mathscr B(x,r')\subset\{t>0\}$ (because $t(x)\ge t_0>0$ and $t$ is continuous). 
\item[3.] $\mathscr B(x,r')\subset\mathscr O_a$, since $f(x)\le f(z_*)+\frac34a<f(z_*)+a$ and $f$ is continuous.
\item[4.] $\mathscr B(x,r')\cap(\mathscr A_1^\eps\cup\mathscr B_2(r))=\emptyset$, because these sets do not meet $\bar{\mathscr V}_*$ (see indeed the condition  \eqref{eq.AB2}).
\end{enumerate}
By Items 1, 2 together with   \eqref{eq.Vstar}, $\mathscr B(x,r')\subset\mathscr D_1$. Since $\mathscr O_1= \mathscr O_a\cap [\R^n\setminus\bar{\mathscr C}_*(\delta_t,\delta_w)] \cap\mathscr D_1$ and $\mathscr O_2\subset\mathscr D_2$, we deduce from Items 3 and 4 that for every $x\in\partial\mathscr C_*(\delta_t,\delta_w)\cap \partial \mathscr U_1\cap\mathrm{supp}\,\mathbf F$:
\begin{equation}\label{eq.nor-Bx}
\mathscr U_1\cap\mathscr B(x,r')=\mathscr B(x,r')\cap [\R^n\setminus\bar{\mathscr C}_*(\delta_t,\delta_w)]  \ \text{ and } \  \mathscr U_2\cap\mathscr B(x,r')=\emptyset .
\end{equation}
Since $\mathscr C_*(\delta_t,\delta_w)$ is a Lipschitz domain, so is $\R^n\setminus\bar{\mathscr C}_*(\delta_t,\delta_w)$ near such $x$. Note also \eqref{eq.nor-Bx} implies that for every $x\in\partial\mathscr C_*(\delta_t,\delta_w)\cap \partial \mathscr U_1\cap\mathrm{supp}\,\mathbf F$,  $n_{\mathscr U_*}(x)=- n_{\mathscr C_*}(x)$. Thus Lemma~\ref{le.IPP}(a) applies and yields, for $\mathscr U\in\{\mathscr U_1,\mathscr U_2\}$,
$$
\int_{\mathscr U}\dv \mathbf F\,dx=\int_{\partial\mathscr U}\mathbf F\cdot n_{\mathscr U}\,d\sigma .
$$

\underline{Conclusion}.
\smallskip

 By \eqref{eq.Lipp} and all the previous steps,  one has  every  $\mathscr U\in\{\mathscr U_1,\mathscr U_*,\mathscr U_2\}$, with $n_{\mathscr U}$ the outward unit normal to $\mathscr U$:
$$
\int_{\mathscr U}\Phi_{g_\eps}\cdot\nabla h_{\mathscr A_1^\eps,\mathscr B_2(r)}\,d\mu^\eps=\int_{\partial\mathscr U}h_{\mathscr A_1^\eps,\mathscr B_2(r)}\,\Phi_{g_\eps}\cdot n_{\mathscr U}\,d\sigma_{p^\eps}-\int_{\mathscr U}h_{\mathscr A_1^\eps,\mathscr B_2(r)}\,\Lg^*g_\eps\,d\mu^\eps .
$$

\underline{Step 2.} The volume integrals $\int_{\mathscr U}h_{\mathscr A_1^\eps,\mathscr B_2(r)}\,\Lg^*g_\eps\,d\mu^\eps$.
\smallskip

Since $\mathscr U_1\cup\mathscr U_*\cup\mathscr U_2$ is equal to $\mathscr O_a\setminus(\mathscr A_1^\eps\cup\mathscr B_2(r))$ up to the Lebesgue null set $\partial\mathscr C_*(\delta_t,\delta_w)$, we get by \eqref{eq.Lgchi}:
\begin{align*}
-\sum_{\mathscr U\in\{\mathscr U_1,\mathscr U_*,\mathscr U_2\}}\int_{\mathscr U}h_{\mathscr A_1^\eps,\mathscr B_2(r)}\,\Lg^*g_\eps\,d\mu^\eps&=-\int_{\mathscr O_a\setminus(\mathscr A_1^\eps\cup\mathscr B_2(r))}h_{\mathscr A_1^\eps,\mathscr B_2(r)}\,\big(G_\eps\,\Lg^*\chi_a+\eps\nabla\chi_a\cdot\nabla G_\eps\big)\,d\mu^\eps\\
&=-\mathbf e_{\chi_a}^\eps .
\end{align*}

 \underline{Step 3.} The boundary integrals $\int_{\partial\mathscr U}h_{\mathscr A_1^\eps,\mathscr B_2(r)}\,\Phi_{g_\eps}\cdot n_{\mathscr U}\,d\sigma_{p^\eps}$.
\smallskip

Recall that $\Phi_{g_\eps}=0$ near $\partial\mathscr O_a$ by Item (iii). Moreover, recall also that $\Gamma\cap\mathscr O_a\subset\mathscr C_*(\delta_t,\delta_w)$ by Lemma~\ref{le.geom}(b). Thus,  $\partial\mathscr U_1$ and $\partial\mathscr U_2$ do not meet outside $\bar{\mathscr C}_*(\delta_t,\delta_w)$. We consider the three boundary sets one by one.
\begin{itemize}
\item[\textbf -] On $\partial\mathscr U_1$ (recall \eqref{eq.BoundU}). Besides $\partial\mathscr O_a$, the boundary consists of $\partial\mathscr A_1^\eps$ and of a part of $\partial\mathscr C_*(\delta_t,\delta_w)$.
 
On the one hand, on $\partial\mathscr A_1^\eps$, we  have  that $g=h_{\mathscr A_1^\eps,\mathscr B_2(r)}=1$ and $\nabla g_\eps=0$  (recall that $g_\eps=1$ near $\mathscr A_1^\eps$). Therefore,  $\Phi_{g_\eps}=-c^\eps$ there. Since $n_{\mathscr U_1}=n_{\boldsymbol\Omega}$ on $\partial\mathscr A_1^\eps$, we get because $\dv(p^\varepsilon c^\varepsilon)=0$:
$$
\int_{\partial\mathscr A_1^\eps}h_{\mathscr A_1^\eps,\mathscr B_2(r)}\,\Phi_{g_\eps}\cdot n_{\mathscr U_1}\,d\sigma_{p^\eps}=-\int_{\partial\mathscr A_1^\eps}c^\eps\cdot n_{\boldsymbol\Omega}\,d\sigma_{p^\eps}=0.
$$ 

On the other hand, on $\partial\mathscr C_*(\delta_t,\delta_w)$, we have $n_{\mathscr U_1}=-n_{\mathscr C_*}$ (see indeed \eqref{eq.nor-Bx} and the discussion after it).

Thus,  one deduces that:
\begin{align*}
\int_{\partial\mathscr U_1} h_{\mathscr A_1^\eps,\mathscr B_2(r)}\,\Phi_{g_\eps}\cdot n_{\mathscr U_1} d\sigma_{p^\eps}&= -\int_{\partial\mathscr U_1\cap\partial\mathscr C_*(\delta_t,\delta_w)}  h_{\mathscr A_1^\eps,\mathscr B_2(r)}\,\Phi_{g_\eps}\cdot n_{\mathscr C_*}\,d\sigma_{p^\eps}\\
&= -\int_{\partial\mathscr U_1\cap\partial\mathscr C_*(\delta_t,\delta_w)\cap \mathscr O_a}  h_{\mathscr A_1^\eps,\mathscr B_2(r)}\,\Phi_{g_\eps}\cdot n_{\mathscr C_*}\,d\sigma_{p^\eps}.
\end{align*}
Note that we used above that $\Phi_{g_\eps}=0$ near $\partial\mathscr O_a$ (see Item (iii)) and that $\partial \mathscr U_1\subset \bar{\mathscr O}_a$. 
\smallskip

\item[\textbf -]  On $\partial\mathscr U_2$ (recall \eqref{eq.BoundU}). Besides $\partial\mathscr O_a$, the boundary consists of $\partial\mathscr B_2(r)$, where $h_{\mathscr A_1^\eps,\mathscr B_2(r)}=0$, and of a part of $\partial\mathscr C_*(\delta_t,\delta_w)$, where $n_{\mathscr U_2}=-n_{\mathscr C_*}$.
Thus,  one deduces that:
\begin{align*}
\int_{\partial\mathscr U_2} h_{\mathscr A_1^\eps,\mathscr B_2(r)}\,\Phi_{g_\eps}\cdot n_{\mathscr U_1} d\sigma_{p^\eps}&= -\int_{\partial\mathscr U_2\cap\partial\mathscr C_*(\delta_t,\delta_w)}  h_{\mathscr A_1^\eps,\mathscr B_2(r)}\,\Phi_{g_\eps}\cdot n_{\mathscr C_*}\,d\sigma_{p^\eps}\\
&= -\int_{\partial\mathscr U_2\cap\partial\mathscr C_*(\delta_t,\delta_w)\cap \mathscr O_a}  h_{\mathscr A_1^\eps,\mathscr B_2(r)}\,\Phi_{g_\eps}\cdot n_{\mathscr C_*}\,d\sigma_{p^\eps}.
\end{align*}

\item[\textbf -]  On $\partial\mathscr U_*$. We have using \eqref{eq.Bo=}:
$$\int_{\partial\mathscr U_*}h_{\mathscr A_1^\eps,\mathscr B_2(r)}\,\Phi_{g_\eps}\cdot n_{\mathscr U}\,d\sigma_{p^\eps}= \int_{\partial\mathscr C_*(\delta_t,\delta_w)\cap\mathscr O_a}h_{\mathscr A_1^\eps,\mathscr B_2(r)}\,\Phi_{g_\eps}\cdot n_{\mathscr C_*} d\sigma_{p^\eps}.$$

\end{itemize}

Denote by $\Phi_{g_\eps}^{\rm in}$ and $\Phi_{g_\eps}^{\rm out}$   the traces of $\Phi_{g_\eps}$ from inside and from outside $\mathscr C_*(\delta_t,\delta_w)$. Then, the sum of the three  boundary integrals is:
\begin{align*}
&-\int_{\partial\mathscr U_1\cap\partial\mathscr C_*(\delta_t,\delta_w)\cap \mathscr O_a}h_{\mathscr A_1^\eps,\mathscr B_2(r)}\,\Phi^{\rm out}\cdot n_{\mathscr C_*}\,d\sigma_{p^\eps}-\int_{\partial\mathscr U_2\cap\partial\mathscr C_*(\delta_t,\delta_w)\cap \mathscr O_a}h_{\mathscr A_1^\eps,\mathscr B_2(r)}\,\Phi^{\rm out}\cdot n_{\mathscr C_*}\,d\sigma_{p^\eps}\\
&\quad +\int_{\partial\mathscr C_*(\delta_t,\delta_w)\cap\mathscr O_a}h_{\mathscr A_1^\eps,\mathscr B_2(r)}\,\Phi^{\rm in}\cdot n_{\mathscr C_*}\,d\sigma_{p^\eps}\\
&= \int_{\partial\mathscr C_*(\delta_t,\delta_w)\cap\mathscr O_a}h_{\mathscr A_1^\eps,\mathscr B_2(r)}\,\big(\Phi_{g_\eps}^{\rm in}-\Phi_{g_\eps}^{\rm out}\big)\cdot n_{\mathscr C_*}\,d\sigma_{p^\eps}.
\end{align*}
Note that we used above that 
\begin{equation}\label{eq.U1=}
\partial\mathscr C_*(\delta_t,\delta_w)\cap\mathscr O_a=\big[\partial\mathscr U_1\cap\partial\mathscr C_*(\delta_t,\delta_w)\cap\mathscr O_a\big] \sqcup \big[\partial\mathscr U_2\cap\partial\mathscr C_*(\delta_t,\delta_w)\cap\mathscr O_a\big].
\end{equation}
This claim follows from the following arguments. 
Note that we only have to prove  $\subset$ (the reverse inclusion is obvious). Consider for that $x\in\partial\mathscr C_*(\delta_t,\delta_w)\cap\mathscr O_a$. Then, one has $|t(x)|\ge t_0$   (again this is trivial if  $x\in F_\pm$, and if $x\in F_w$, one uses  Lemma~\ref{le.geom}(a)).  Assume e.g.   that $t(x)>0$. As in the proof of \eqref{eq.nor-Bx},  there exists $r'>0$ such that Items 1, 2, 3, and 4 above hold   (note that Item 3 holds in this case  because $x\in\mathscr O_a$, which is open). Thus, \eqref{eq.nor-Bx} holds. In particular, near such $x$, $\mathscr U_1$ coincides locally with $\R^n\setminus\bar{\mathscr C}_*(\delta_t,\delta_w)$ (and thus $x\in \partial \mathscr U_1$) and $x\notin \bar{\mathscr U}_2$. This proves the claim \eqref{eq.U1=}.  
\smallskip

We now compute the integral above involving $\Phi_{g_\eps}^{\rm in}-\Phi_{g_\eps}^{\rm out}$. 
\smallskip

Because $g_\eps=\chi_a G_\eps$ is smooth  in each $\mathscr U$ up to its  boundary of every (see Item (i)),  we have  in each $\mathscr U$ , $\Phi_{g_\eps}=\frac\eps2(\chi_a\nabla G_\eps+G_\eps\nabla\chi_a)-g_\eps\,c^\eps$.
In addition,  $g_\eps=\chi_a G_\eps$ is continuous over $\mathbb R^n$ (because it is Lipschitz by Proposition \ref{pr.gadm}). 

Furthermore,  $G_\eps$ is continuous at every point of $\partial\mathscr C_*(\delta_t,\delta_w)\cap\mathscr O_a$.  Indeed, to this,  consider   $x\in\partial\mathscr C_*(\delta_t,\delta_w)\cap\mathscr O_a$.  Recall that $|t(x)|\ge t_0$ (see the proof of \eqref{eq.U1=}).  Let us assume that $t(x)\ge t_0$ (the case $t(x)\le -t_0$ is treated in the same way by just exchanging the roles of $\mathscr U_1$ and $\mathscr U_2$).  By the proof of \eqref{eq.U1=}, there exists a radius   $r_x>0$ such that $t>t_0/2$ on $\mathscr B(x,r_x)$ and
$$\mathscr U_1\cap \mathscr B(x,r_x)=[\R^n\setminus\bar{\mathscr C}_*(\delta_t,\delta_w)]\cap  \mathscr B(x,r_x).$$
Therefore, one has:
$$\mathscr B(x,r_x)\cap  \partial {\mathscr U}_1 =    \mathscr B(x,r_x)\cap \partial {\mathscr C}_*(\delta_t,\delta_w)\ \text{ and } \, \mathscr B(x,r_x)\setminus \bar{\mathscr U}_1 =  \mathscr B(x,r_x)\cap {\mathscr C}_*(\delta_t,\delta_w).$$
On $\mathscr B(x,r_x)\setminus\bar{\mathscr C}_*(\delta_t,\delta_w)$, it holds that  $G_\eps=1$ by definition (see \eqref{eq.gtest}).  On $\mathscr B(x,r_x)\cap\bar{\mathscr C}_*(\delta_t,\delta_w)$, one has $G_\eps=\mathbf Q_1^\eps/R^\eps$.  This function is continuous up to the boundary of the cylinder, and it is equal to $\theta^\star$ on $\partial\mathscr C_*(\delta_t,\delta_w)$.  In addition,  because $t>t_0/2$ there (recall \eqref{eq.thetastar} and see Figure~\ref{fig.thetastar}), we have that $\theta^\star=\theta\circ t=1$ on $\mathscr B(x,r_x)\cap\partial\mathscr C_*(\delta_t,\delta_w)$.  Consequently,  the two restrictions of $G_\eps$ are continuous on two closed subsets of $\mathscr B(x,r_x)$  and they coincide on their intersection.  Therefore, we deduce that the function  $G_\eps$ is continuous on $\mathscr B(x,r_x)$, and in particular at $x$, as we  claimed.

By the above analysis, the functions $G_\eps\nabla\chi_a$ and $g_\eps\,c^\eps$  do not introduce jumps on $\partial\mathscr C_*(\delta_t,\delta_w)\cap\mathscr O_a$. They thus have no contribution in $\Phi_{g_\eps}^{\rm in}-\Phi_{g_\eps}^{\rm out}$. 
  In addition,  $\nabla G_\eps=0$ in $\mathscr U_i$ for $i=1,2$. Thus,   the sum of the three  boundary integrals is:
$$
 \int_{\partial\mathscr C_*(\delta_t,\delta_w) \cap \mathscr O_a}h_{\mathscr A_1^\eps,\mathscr B_2(r)}\,\chi_a\,\nabla G_\eps^{\rm in}\cdot n_{\mathscr C_*}\,d\sigma_{p^\eps}=  \int_{\Lambda_+\cup\Lambda_-}h_{\mathscr A_1^\eps,\mathscr B_2(r)}\,\chi_a\,\partial_{n_{\mathscr C_*}}G_\eps\,d\sigma_{p^\eps},
$$
where $\partial_{n_{\mathscr C_*}}G_\eps:=\nabla G_\eps^{\rm in}\cdot n_{\mathscr C_*}$ is the normal derivative of $G_\eps$ from inside $\mathscr C_*(\delta_t,\delta_w)$.  Note that we have used above that $\chi_a=0$ on $\partial\mathscr C_*(\delta_t,\delta_w)\setminus\mathscr O_a$,  and also  on $F_w\cap\{|t|\le t_0\}$ because $f\ge f(z_*)+2a$ on this set (see Lemma~\ref{le.geom}(a)).
It then just remains to compute $\partial_{n_{\mathscr C_*}}G_\eps$. 
\smallskip


 \underline{Step 4.} Computation of $\partial_{n_{\mathscr C_*}}G_\eps$ on $\Lambda_\pm$. 
\smallskip

On $\Lambda_+$, one has $\mathbf Q_1^\eps=R^\eps$ by Lemma~\ref{le.Q12}(a), and thus, one deduces that:
$$
\partial_{n_{\mathscr C_*}}G_\eps=\frac{\partial_{n_{\mathscr C_*}}\mathbf Q_1^\eps-\partial_{n_{\mathscr C_*}}R^\eps}{R^\eps}=-\frac{\partial_{n_{\mathscr C_*}}\mathbf Q_2^\eps}{R^\eps} .
$$
On $\Lambda_-$, one has $\mathbf Q_1^\eps=0$ and thus,  $\partial_{n_{\mathscr C_*}}G_\eps=\partial_{n_{\mathscr C_*}}\mathbf Q_1^\eps/R^\eps$. We conclude since $d\sigma_{p^\eps}=\eps^{-n/2}e^{-2f/\eps}R^\eps\,d\sigma$. The proof of the proposition is complete. 
\end{proof}


\subsection{From the boundary integrals to an integral on the separatrix}
The aim of this section is to express the boundary integrals of Proposition~\ref{pr.capid} as an integral over the part $\Gamma\cap\mathscr C_*(\delta_t,\delta_w)$ of the separatrix $\Gamma$ (see Lemma~\ref{le.bdry} below)  in order  to perform asymptotic as $\eps\to 0$. To this end, we introduce the vector field
\begin{equation}\label{eq.J2}
\mathbf J_2^\eps:=e^{-2f/\eps}\Big[\tfrac\eps2\nabla\mathbf Q_2^\eps-\ell\,\mathbf Q_2^\eps\Big], \  \text{on }\bar{\mathscr C}_*(\delta_t,\delta_w).
\end{equation}
Since $\nabla f\cdot\ell=0$ (see \hyp{(A1)}), we have in  $\mathscr C_*(\delta_t,\delta_w)$:
$$
\dv \mathbf J_2^\eps=e^{-2f/\eps}\Big(\tfrac\eps2\Delta \mathbf Q_2^\eps-\nabla f\cdot\nabla \mathbf Q_2^\eps-\ell\cdot\nabla \mathbf Q_2^\eps-(\dv\ell)\mathbf Q_2^\eps\Big)=e^{-2f/\eps}(\A-\dv\ell)\mathbf Q_2^\eps=0 .
$$
 Let $\Sigma_*:=\Gamma\cap\mathscr C_*(\delta_t,\delta_w)=\{t=0\}\cap\mathscr C_*(\delta_t,\delta_w)$, and let $n_\Gamma$ be the unit normal to $\Gamma$ pointing towards $\{t>0\}$.

\begin{lemma}\label{le.bdry}
Assume \hyp{(A)}. Let $\mathsf c_\eta>0$ be such that $2\mathsf c_\eta<\beta\mathsf c_0^2/4$ (recall \eqref{eq.ca} and \eqref{eq.c3}). Set  $\kappa:=\min\big(a,\ \beta t_0^2/4-2\eta\big)>0$. Then, there are $C,k>0$ such that, for $\eps>0$ small enough,
$$
\cp(\mathscr A_1^\eps,\mathscr B_2(r))=\big(1+O(\eps^{-k}e^{-2\eta/\eps})\big)\,\eps^{-n/2}\Big[-\int_{\Sigma_*}\mathbf J_2^\eps\cdot n_\Gamma\,d\sigma\Big]+O\big(\eps^{-k-n/2}e^{-(2f(z_*)+\kappa)/\eps}\big).
$$
\end{lemma}

\begin{proof}
By Proposition~\ref{pr.capid}, we have
\begin{equation}\label{eq.capT}
\cp(\mathscr A_1^\eps,\mathscr B_2(r))=\mathbf T_+^\eps+\mathbf T_-^\eps-\mathbf e_{\chi_a}^\eps ,
\end{equation}
where (recall \eqref{eq.Landapm}):
$$
\left\{
\begin{aligned}
\mathbf T_+^\eps&:=-\tfrac\eps2\,\eps^{-n/2}\int_{\Lambda_+}h_{\mathscr A_1^\eps,\mathscr B_2(r)}\,\chi_a\,\partial_{n_{\mathscr C_*}}\mathbf Q_2^\eps\,e^{-2f/\eps}\,d\sigma ,\\
\mathbf T_-^\eps&:=\tfrac\eps2\,\eps^{-n/2}\int_{\Lambda_-}h_{\mathscr A_1^\eps,\mathscr B_2(r)}\,\chi_a\,\partial_{n_{\mathscr C_*}}\mathbf Q_1^\eps\,e^{-2f/\eps}\,d\sigma .
\end{aligned}
\right.
$$
We first give the bounds on $\nabla\mathbf Q_1^\eps$ and $\nabla\mathbf Q_2^\eps$ that we use. Then, we estimate $\mathbf e_{\chi_a}^\eps$, $\mathbf T_-^\eps$ and $\mathbf T_+^\eps$. We finally relate $\mathbf T_+^\eps$ to the integral over $\Sigma_*$. Below, $C>0$ and $k$ denote positive constants which do not depend on $\eps>0$, and which may change from one occurence to another. Recall that $\Lambda_\pm$ is compact, so that its surface measure is finite.
\medskip

\underline{Step 1: bounds on the gradients}.
\smallskip

 By Proposition~\ref{pr.gradQ}(a), we have:
\begin{equation}\label{eq.gradQ}
|\nabla\mathbf Q_1^\eps|+|\nabla\mathbf Q_2^\eps|\le C\eps^{-1}\quad\text{on }\bar{\mathscr C}_*(\delta_t,\delta_w).
\end{equation}
We now improve this bound on $\Lambda_\pm$. This is needed because $f$ may be close to $f(z_*)$, or even below $f(z_*)$, on $\Lambda_\pm$. There, the weight $e^{-2f/\eps}$ gives no exponential gain with respect to $e^{-2f(z_*)/\eps}$, which is needed to make the corresponding terms negligible.  This gain must therefore come from the gradients of $\mathbf Q_1^\eps$, and for that we combine Proposition~\ref{pr.gradQ}(b)  and  Lemma~\ref{le.Q12}(b) as follows. 
 Let $x_0\in\Lambda_-$. Then,  $t(x_0)\le-t_0$. Since $t$ is smooth on a neighborhood of $\bar{\mathscr C}_*(\delta_t,\delta_w)$, every $x\in\bar{\mathscr C}_*(\delta_t,\delta_w)\cap\mathscr B(x_0,5\eps)$ satisfies, for $\eps>0$ small enough,
$$
t(x)\le-t_0+5C\eps\le-\tfrac78\,t_0 .
$$
Consequently:
\begin{itemize}
\item[\textbf -] $\mathbf Q_1^\eps=\theta^\star R^\eps=0$ on $\partial\mathscr C_*(\delta_t,\delta_w)\cap\mathscr B(x_0,5\eps)$. This follows from  Lemma~\ref{le.Q12}(a) and teh fact that  $\theta^\star=0$ on $\partial\mathscr C_*(\delta_t,\delta_w)\cap\{t\le-t_0/2\}$ (recall \eqref{eq.thetastar}).
\smallskip
\item[\textbf -] $\mathbf Q_1^\eps\le Ce^{-\beta t_0^2/(4\eps)}$ on $\mathscr C_*(\delta_t,\delta_w)\cap\mathscr B(x_0,5\eps)$, by Lemma~\ref{le.Q12}(b).
\end{itemize}
Hence,  one can apply Proposition~\ref{pr.gradQ}(b) to deduce that  $|\nabla\mathbf Q_1^\eps|\le C\eps^{-1}e^{-\beta t_0^2/(4\eps)} $ on $ \Lambda_-$. We similarly obtain $|\nabla\mathbf Q_2^\eps|\le C\eps^{-1}e^{-\beta t_0^2/(4\eps)}$ on $\Lambda_+$  reasoning with $\mathbf Q_2^\eps$, $\Lambda_+$ and $1-\theta^\star$ instead of $\mathbf Q_1^\eps$, $\Lambda_-$ and $\theta^\star$. Thus, we get that:
\begin{equation}\label{eq.gradQexp}
|\nabla\mathbf Q_1^\eps|\le C\eps^{-1}e^{-\beta t_0^2/(4\eps)}\ \text{ on }\Lambda_- \ \text{ and } \ |\nabla\mathbf Q_2^\eps|\le C\eps^{-1}e^{-\beta t_0^2/(4\eps)}\ \text{ on }\Lambda_+ .
\end{equation}

\underline{Step 2: the term $\mathbf e_{\chi_a}^\eps$}. 
\smallskip

Since $\chi_a=1$ on $\{f\le f(z_*)+\frac a2\}$ and $\chi_a=0$ on $\{f\ge f(z_*)+a\}$, the functions $\nabla\chi_a$ and $\Lg^*\chi_a$ vanish outside the compact set
$$
\mathscr S_a:=\{f(z_*)+\tfrac a2\le f\le f(z_*)+a\}.
$$
By definition of $\mathbf e_{\chi_a}^\eps$ (see Proposition~\ref{pr.capid}), we thus get that:
$$
\mathbf e_{\chi_a}^\eps=\int_{\mathscr S_a}h_{\mathscr A_1^\eps,\mathscr B_2(r)}\,\big(G_\eps\,\Lg^*\chi_a+\eps\nabla\chi_a\cdot\nabla G_\eps\big)\,d\mu^\eps .
$$
On $\mathscr S_a$,  one has:
\begin{itemize}
\item[\textbf -]  By \eqref{eq.Lstar} and   Lemma~\ref{le.integr}(b), $|\Lg^*\chi_a|\le C$ on $\mathscr S_a$ (for say $\eps\in (0,1]$). 
\smallskip

\item[\textbf -]  $G_\eps$  is constant outside $\bar{\mathscr C}_*(\delta_t,\delta_w)$, and,  inside, one has:
$$
\nabla G_\eps=\frac{\nabla\mathbf Q_1^\eps}{R^\eps}-\frac{\mathbf Q_1^\eps\,\nabla R^\eps}{(R^\eps)^2}.
$$
Since $0\le\mathbf Q_1^\eps\le R^\eps$, $R^\eps\ge C^{-1}$ on $\bar{\mathscr C}_*(\delta_t,\delta_w)$ and $|\nabla R^\eps|\le C\eps^{-1}R^\eps$ fro $\eps>0$ small enough (Lemma~\ref{le.integr}(a),(b)),  teh estimate \eqref{eq.gradQ} implies $|\nabla G_\eps|\le C\eps^{-1}$, and thus $|\eps\nabla\chi_a\cdot\nabla  G_\eps|\le C$.
\smallskip

\item[\textbf -]  $0\le h_{\mathscr A_1^\eps,\mathscr B_2(r)}\le1$ and $0\le G_\eps\le1$ (see the beginning of the proof of Proposition~\ref{pr.gadm}).
\end{itemize}
Finally, $f\ge f(z_*)+\frac a2$ on $\mathscr S_a$, and thus $p^\eps=\eps^{-n/2}e^{-2f/\eps}R^\eps\le C\eps^{-n/2}e^{-(2f(z_*)+a)/\eps}$ there, by Lemma~\ref{le.integr}(a). Hence, we get that:
\begin{equation}\label{eq.echi}
|\mathbf e_{\chi_a}^\eps|\le C\int _{\mathscr S_a} p^\eps\,dx\le C\eps^{-n/2}\,e^{-(2f(z_*)+a)/\eps} .
\end{equation}

\underline{Step 3: the integral $\mathbf T_-^\eps$}.   
\smallskip

 By \eqref{eq.gradQexp} and $0\le\chi_a\le1$,
$$
|\mathbf T_-^\eps|\le C\eps^{-n/2}e^{-\beta t_0^2/(4\eps)}\int_{\Lambda_-}h_{\mathscr A_1^\eps,\mathscr B_2(r)}\,e^{-2f/\eps}\,d\sigma .
$$
To study the above integral, we  split $\Lambda_-$ into two parts as follows:
\begin{itemize}
\item[\textbf -]   On $\Lambda_-\cap\{f<f(z_*)-\eta\}$. On this set, since $\Lambda_-\subset\mathscr V_*\cap\{t<0\}\subset\mathscr D_2$ (see \eqref{eq.Vstar}) and $\mathscr D_2\cap\{f<f(z_*)\}\subset\mathscr W_2^*$ (note actually that these two sets are equal), we have $\Lambda_-\cap\{f<f(z_*)-\eta\}\subset\mathscr W_2^*$.  Moreover, it lies at distance at least $3\eps$ from $\mathscr A_1^\eps\cup\mathscr B_2(r)$ for $\eps>0$ small enough. Then, Proposition~\ref{pr.level}(b) implies that  $h_{\mathscr A_1^\eps,\mathscr B_2(r)}\le C\eps^{-k}e^{-2(f(z_*)-f)/\eps}$. Therefore, one has:
$$
h_{\mathscr A_1^\eps,\mathscr B_2(r)}\,e^{-2f/\eps}\le C\eps^{-k}e^{-2f(z_*)/\eps}\  \text{ on } \Lambda_-\cap\{f<f(z_*)-\eta\}.
$$
\item[\textbf -]  On $\Lambda_-\cap\{f\ge f(z_*)-\eta\}$. On this set, we just use that   $h_{\mathscr A_1^\eps,\mathscr B_2(r)}\le1$. Therefore:
$$
h_{\mathscr A_1^\eps,\mathscr B_2(r)}\,e^{-2f/\eps}\le e^{-(2f(z_*)-2\eta)/\eps}.
$$
\end{itemize}
As a result, we deduce that  for all $\eps>0$ small enough:
\begin{equation}\label{eq.Tm}
|\mathbf T_-^\eps|\le C\eps^{-k-n/2}e^{-(2f(z_*)+\beta t_0^2/4-2\eta)/\eps}.
\end{equation}

\underline{Step 4: the integral $\mathbf T_+^\eps$}. 
\smallskip

 Since $\mathbf Q_2^\eps\ge0$ in $\mathscr C_*(\delta_t,\delta_w)$ and $\mathbf Q_2^\eps=0$ on $\Lambda_+$, we have $\partial_{n_{\mathscr C_*}}\mathbf Q_2^\eps\le0$ on $\Lambda_+$.  
For ease of notation, one sets:
$$
\mathbf M_+^\eps:=-\tfrac\eps2\,\eps^{-n/2}\int_{\Lambda_+}\partial_{n_{\mathscr C_*}}\mathbf Q_2^\eps\,e^{-2f/\eps}\,d\sigma\ \ge0 .
$$
Since $0\le h_{\mathscr A_1^\eps,\mathscr B_2(r)}\chi_a\le1$, we have
$$
0\le \mathbf M_+^\eps-\mathbf T_+^\eps=-\tfrac\eps2\,\eps^{-n/2}\int_{\Lambda_+}\big(1-h_{\mathscr A_1^\eps,\mathscr B_2(r)}\chi_a\big)\,\partial_{n_{\mathscr C_*}}\mathbf Q_2^\eps\,e^{-2f/\eps}\,d\sigma .
$$
We split $\Lambda_+$ into two parts, according to the value of $f$.
\begin{itemize}
\item[\textbf -] On $\Lambda_+\cap\{f<f(z_*)-\eta\}$. On this set, we have $\chi_a=1$. Moreover, $\Lambda_+\subset\mathscr V_*\cap\{t>0\}\subset\mathscr D_1$ (see \eqref{eq.Vstar}). Therefore,  $\Lambda_+\cap\{f<f(z_*)-\eta\}\subset \mathscr W_1^*$. In addition,  $\Lambda_+\cap\{f<f(z_*)-\eta\}$  lies at distance at least $3\eps$ from $\mathscr A_1^\eps\cup\mathscr B_2(r)$ for $\eps>0$ small enough. Thus,  thanks to Proposition~\ref{pr.level}(a) on $ \Lambda_+\cap\{f<f(z_*)-\eta\}$, one has:
$$
0\le1-h_{\mathscr A_1^\eps,\mathscr B_2(r)}\chi_a=1-h_{\mathscr A_1^\eps,\mathscr B_2(r)}\le C\eps^{-k}e^{-2(f(z_*)-f)/\eps}\le C\eps^{-k}e^{-2\eta/\eps}.
$$
Since $-\partial_{n_{\mathscr C_*}}\mathbf Q_2^\eps\ge0$ on $\Lambda_+$, the contribution of this part to $\mathbf M_+^\eps-\mathbf T_+^\eps$ satisfies
\begin{align*}
0&\le-\tfrac\eps2\,\eps^{-n/2}\int_{\Lambda_+\cap\{f<f(z_*)-\eta\}}\big(1-h_{\mathscr A_1^\eps,\mathscr B_2(r)}\big)\,\partial_{n_{\mathscr C_*}}\mathbf Q_2^\eps\,e^{-2f/\eps}\,d\sigma \\
&\le C\eps^{-k}e^{-2\eta/\eps}\Big(-\tfrac\eps2\,\eps^{-n/2}\int_{\Lambda_+}\partial_{n_{\mathscr C_*}}\mathbf Q_2^\eps\,e^{-2f/\eps}\,d\sigma\Big) =C\eps^{-k}e^{-2\eta/\eps}\mathbf M_+^\eps .
\end{align*}
\item[\textbf -] On $\Lambda_+\cap\{f\ge f(z_*)-\eta\}$. We use \eqref{eq.gradQexp} and $e^{-2f/\eps}\le e^{-(2f(z_*)-2\eta)/\eps}$ together with  the bounds $0\le1-h_{\mathscr A_1^\eps,\mathscr B_2(r)}\,\chi_a\le1$. The contribution of this part to $\mathbf M_+^\eps-\mathbf T_+^\eps$ is thus at most $C\eps^{-n/2}e^{-(2f(z_*)+\beta t_0^2/4-2\eta)/\eps}$.
\end{itemize}
Consequently, we deduce that  for all $\eps>0$ small enough:
\begin{equation}\label{eq.Tp}
\mathbf T_+^\eps=\big(1+O(\eps^{-k}e^{-2\eta/\eps})\big)\,\mathbf M_+^\eps+O\big(\eps^{-n/2}e^{-(2f(z_*)+\beta t_0^2/4-2\eta)/\eps}\big).
\end{equation}

\underline{Step 5: from $\mathbf M_+^\eps$ to the integral over $\Sigma_*$}. 
\smallskip

 On $\Lambda_+$,  we have $\mathbf Q_2^\eps=0$. Therefore, thanks to \eqref{eq.J2}, one has $\mathbf J_2^\eps\cdot n_{\mathscr C_*}=\tfrac\eps2\,e^{-2f/\eps}\,\partial_{n_{\mathscr C_*}}\mathbf Q_2^\eps$ on $ \Lambda_+$ and thus:
$$ 
\mathbf M_+^\eps=-\eps^{-n/2}\int_{\Lambda_+}\mathbf J_2^\eps\cdot n_{\mathscr C_*}\,d\sigma .
$$
Let $\mathscr C_*^+:=\mathscr C_*(\delta_t,\delta_w)\cap\{t>0\}$. Its boundary is the union of three parts:
$$
\partial\mathscr C_*^+=\Lambda_+\ \cup\ \big(F_w\cap\{0<t<t_0\}\big)\ \cup\ \bar\Sigma_* .
$$
Its outward   unit normal is  $n_{\mathscr C_*}$ on the first two parts and $-n_\Gamma$ on $\Sigma_*$.   Recall that $\dv \mathbf J_2^\eps=0$ in $\mathscr C_*(\delta_t,\delta_w)$, and that $\mathbf J_2^\eps$ is continuous on $\bar{\mathscr C}_*(\delta_t,\delta_w)$ (because $\mathbf Q_2^\eps$ is $C^1$ up to the boundary, see  Proposition~\ref{pr.C1Q}). For $s>0$ small,  consider the set $\mathscr C_s^+:=\{s<t<\delta_t-s,\ |w|_{Q_*}<\delta_w-s\}$, which is a Lipschitz domain and  whose closure is contained in $\mathscr C_*(\delta_t,\delta_w)$. Using   the divergence theorem, one deduces that: 
$$
\int_{\partial\mathscr C_s^+}\mathbf J_2^\eps\cdot n_{\mathscr C_s^+}\,d\sigma=\int_{\mathscr C_s^+}\dv\mathbf J_2^\eps\,dx=0 .
$$
As in the proof of Lemma~\ref{le.IPP}(b), the uniform continuity of the vector field $\mathbf J_2^\eps$ on $\bar{\mathscr C}_*(\delta_t,\delta_w)$  implies that the left-hand side tends to $\int_{\partial\mathscr C_*^+}\mathbf J_2^\eps\cdot n_{\mathscr C_*^+}\,d\sigma$ as $s\to0$. We thus get:
$$
\int_{\Lambda_+}\mathbf J_2^\eps\cdot n_{\mathscr C_*}\,d\sigma+\int_{F_w\cap\{0<t<t_0\}}\mathbf J_2^\eps\cdot n_{\mathscr C_*}\,d\sigma-\int_{\Sigma_*}\mathbf J_2^\eps\cdot n_\Gamma\,d\sigma=0 .
$$
We bound the middle term. On $F_w\cap\{0<t<t_0\}$, we have $|w|_{Q_*}=\delta_w\ge\delta_w/2$ and $|t|\le t_0$. Thus on this set, thanks to  Lemma~\ref{le.geom}(a), we have $f\ge f(z_*)+2a$. Using  \eqref{eq.gradQ}  the middle term is $O(e^{-(2f(z_*)+4a)/\eps})$, and therefore:
\begin{equation}\label{eq.MSigma}
\mathbf M_+^\eps=\eps^{-n/2}\Big[-\int_{\Sigma_*}\mathbf J_2^\eps\cdot n_\Gamma\,d\sigma\Big]+O\big(\eps^{-n/2}e^{-(2f(z_*)+4a)/\eps}\big).
\end{equation}

\underline{Step 6: conclusion}. 
\smallskip

 We insert  the equations  \eqref{eq.echi}, \eqref{eq.Tm}, \eqref{eq.Tp}, and \eqref{eq.MSigma} into \eqref{eq.capT}. Since $\kappa=\min(a,\beta t_0^2/4-2\eta)$, each of the error terms
$$
\eps^{-n/2}e^{-(2f(z_*)+a)/\eps},\qquad\eps^{-k-n/2}e^{-(2f(z_*)+\beta t_0^2/4-2\eta)/\eps},\qquad\eps^{-n/2}e^{-(2f(z_*)+4a)/\eps}
$$
is $O(\eps^{-k-n/2}e^{-(2f(z_*)+\kappa)/\eps})$. Finally, the error term $O(\eps^{-k}e^{-2\eta/\eps})\cdot O(\eps^{-n/2}e^{-(2f(z_*)+4a)/\eps})$ coming from \eqref{eq.Tp} and \eqref{eq.MSigma} is of the same order. This gives the  desired claim and ends the proof of the lemma.
\end{proof}
   

\subsection{The integral on the separatrix and proof of Theorem~\ref{th.cap}}

\begin{proposition}\label{pr.fluxSigma}
Assume \hyp{(A)}. Then, in the limit $\eps\to0$:
$$
-\int_{\Sigma_*}\mathbf J_2^\eps\cdot n_\Gamma\,d\sigma=(1+o(1))\,\eps^{n/2}\,R_0(z_*)\,\frac{\nu_*\,\pi^{\frac n2-1}}{2\sqrt{|\det\Hz|}}\,e^{-2f(z_*)/\eps}.
$$
\end{proposition}

\begin{proof}
The scheme proof is as follows. 
We work at the scale $\sqrt\eps$ around $z_*$, and we write $x=z_*+\sqrt\eps\,y$. We first identify the limit of $\mathbf Q_2^\eps$ at this scale (this is Step 1),  then compute the integral over the part of $\Sigma_*$ at distance $O(\sqrt\eps)$ from $z_*$ (this is Step 2), and finally show that the rest of $\Sigma_*$ gives a negligible contribution (see Step 3).
In this proof, we sometimes write the error terms explicitly, e.g.  $O(\sqrt\eps)$ or $O(\eps)$, but keep in mind that the final error term is only $o(1)$, since \eqref{eq.Qlim}, which relies on the convergence of $R^\eps$ to $R_0$ near $z_*$ (see \cite{Nec}), comes unfortunately without a rate of convergence (it is obtained with a compactness argument).
\smallskip

\underline{Step 1: the limit of $\mathbf Q_2^\eps$ at the scale $\sqrt\eps$}. 
\smallskip

Consider 
$$
\tilde{\mathbf Q}_2^\eps(y):=\mathbf Q_2^\eps(z_*+\sqrt\eps y),\ \text{ for } \,  y\in\big\{y',\ z_*+\sqrt\eps\,  y'\in\mathscr C_*(\delta_t,\delta_w)\big\}.
$$
Note that the  domains $\{y',\, z_*+\sqrt\eps\,  y'\in\mathscr C_*(\delta_t,\delta_w)\}$ exhausts $\R^n$ as $\eps\to0$. We have $0\le\tilde{\mathbf Q}_2^\eps\le C$ because  $0\le\mathbf Q_2^\eps\le R^\eps$ (Lemma~\ref{le.Q12}(a)) and $R^\eps\le C$ near $z_*$ (Lemma~\ref{le.integr}(a)). After the change of variables $x=z_*+\sqrt\eps y$, the equation $(\A-\dv\ell)\mathbf Q_2^\eps=0$ becomes an equation for $\tilde{\mathbf Q}_2^\eps$ whose coefficients converge in $C^k_{\rm loc}(\R^n)$ to those of $\frac12\Delta-A_*y\cdot\nabla$, where $A_*=\Hz+L_*$.
Since the function $\tilde{\mathbf Q}_2^\eps$ is bounded uniformly in $\eps$ and because the coefficients of its equation are bounded in $C^1(\bar{\mathscr B}(0,2\rho))$ uniformly in $\eps$, thanks to the  interior Schauder estimates \cite[Theorem~6.2]{GT}, we deduce that for every $\rho>0$, there exist constants  $C_\rho>0$ and $\eps_\rho>0$ such that:
$$
\|\tilde{\mathbf Q}_2^\eps\|_{C^{2,\alpha}(\bar{\mathscr B}(0,\rho))}\le C_\rho\qquad\text{for all }\eps\in(0,\eps_\rho].
$$
Then by  the Arzel\`a-Ascoli theorem and a standard   diagonal argument, every sequence $\eps_k\to0$ has a subsequence along which $\tilde{\mathbf Q}_2^{\eps_k}\to q$ in $C^2_{\rm loc}(\R^n)$. Passing to the limit in the rescaled  equation, one deduces that the function $q$ is bounded and solves teh equation $\frac12\Delta q-A_*y\cdot\nabla q=0$ on $\R^n$.
By \eqref{eq.Cliouville}, we then deduce that for some $a_1,a_2\in \mathbb R$ and for every $y\in \mathbb R^n$:
$$
q(y)=a_1+a_2\,\Phi_0(\kappa_*u_*\cdot y),  \ \ \text{ where } \kappa_*:=\sqrt{2\nu_*}/|u_*| .
$$
We now identify the constants $a_1$ and $a_2$ above. Let $K\ge2$. Since $t(z_*+\sqrt\eps y)=\sqrt\eps\,u_*\cdot y+O(\eps|y|^2)$ and $w(z_*+\sqrt\eps y)=O(\sqrt\eps|y|)$, Lemma~\ref{le.Q12}(c) applies at the points $z_*+\sqrt\eps y$ with $y$ fixed, for $\eps>0$ small enough (depending on $y$ but this is not important for the argument to follow).
\begin{itemize}
\item[\textbf -] If $u_*\cdot y\ge K$, then $t(z_*+\sqrt\eps y)\ge\frac K2\sqrt\eps$. Then, thanks to Lemma~\ref{le.Q12}(c),   $q(y)\le C\mathbf p(K/2)^{1/2}$. Letting $u_*\cdot y\to+\infty$, we thus get $0\le a_1+a_2\le C\mathbf p(K/2)^{1/2}$.
\smallskip

\item[\textbf -] If $u_*\cdot y\le-K$, then $\mathbf Q_2^\eps=R^\eps-\mathbf Q_1^\eps$ (see Lemma~\ref{le.Q12}(a)), $R^\eps\to R_0$ uniformly near $z_*$, and Lemma~\ref{le.Q12}(c) implies that  $R_0(z_*)-C\mathbf p(K/2)^{1/2}\le q(y)\le R_0(z_*)$. Letting $u_*\cdot y\to-\infty$, we get $R_0(z_*)-C\mathbf p(K/2)^{1/2}\le a_1\le R_0(z_*)$.
\end{itemize}
Finally, letting $K\to\infty$, we get $a_1=R_0(z_*)$ and $a_2=-R_0(z_*)$. Therefore, the limit of $\tilde{\mathbf Q}_2^\eps$ does not depend on the subsequence, and we have when $\eps\to 0$:
\begin{equation}\label{eq.Qlim}
\tilde{\mathbf Q}_2^\eps\to R_0(z_*)\big(1-\Phi_0(\kappa_*u_*\cdot y)\big)\quad\text{in } C^1_{\rm loc}(\R^n).
\end{equation}

\underline{Step 2: the integral near $z_*$}.
\smallskip

  Let $K>0$ and $\Sigma_K:=\Sigma_*\cap\mathscr B(z_*,K\sqrt\eps)$. Recall from \cite[proof of Lemma~7]{Nec} that, near the saddle point $z_*$, $\Gamma=\{t=0\}$ is the local stable manifold of $z_*$, which is the graph
$$
\Gamma=\big\{z_*+v+\zeta_s(v)\,e_*,\ v\in T_*,\ |v|<r\big\},
$$
where the function $\zeta_s$ is smooth, $\zeta_s(0)=0$ and $\nabla\zeta_s(0)=0$. In particular, the surface measure on $\Gamma$ is $(1+O(|v|))\,dv$ in this parametrization, where $dv$ is the Lebesgue measure on $T_*$. To see this,  note that the surface measure is $\sqrt{\det G(v)}\,dv$, where $G(v)$ is the Gram matrix of $D\Phi(v)h=h+(\nabla\zeta_s(v)\cdot h)\,e_*$, $h\in T_*$, for $\Phi(v):=z_*+v+\zeta_s(v)e_*$, and $G(v)=I_{n-1}+O(|v|)$ since $\nabla\zeta_s(v)=O(|v|)$.
We now claim that
\begin{equation}\label{eq.SigmaKchange}
\begin{aligned}
-\int_{\Sigma_K}\mathbf J_2^\eps\cdot n_\Gamma\,d\sigma={}&\eps^{\frac{n-1}2}\int_{T_*\cap\mathscr B(0,K)}\big(-\mathbf J_2^\eps\cdot n_\Gamma\big)\big(z_*+\sqrt\eps\,v'+O(\eps)\big)\,\big(1+O(\sqrt\eps)\big)\,dv'\\
&+O\big(\eps^{\frac n2+\frac12}e^{-2f(z_*)/\eps}\big),
\end{aligned}
\end{equation}
where the terms $O(\eps)$ and $O(\sqrt\eps)$ in the integrand are uniform in $v'\in T_*\cap\mathscr B(0,K)$, for fixed $K$. We prove this claim. First, because  $\Phi(v)=z_*+v+\zeta_s(v)e_*$, we have 
$$\Sigma_K=\{\Phi(v),\ v\in \mathscr D_\eps\}, \text{ where } \mathscr D_\eps:=\{v\in T_*,\ |v+\zeta_s(v)e_*|<K\sqrt\eps\}.$$ We use the change of variables $v=\sqrt\eps\,v'$ (and thus $dv=\eps^{\frac{n-1}2}dv'$). In addition:
\begin{itemize}
\item[\textbf -]  Since $\zeta_s(0)=0$ and $\nabla\zeta_s(0)=0$, we have $\zeta_s(\sqrt\eps v')=O(\eps)$, and thus $\Phi(\sqrt\eps v')=z_*+\sqrt\eps\,v'+O(\eps)$.
\smallskip

\item[\textbf -]  The surface measure is $\sqrt{\det G(\sqrt\eps v')}\,dv=(1+O(\sqrt\eps))\,dv$, by the above discussion.
\smallskip

\item[\textbf -]  The domain of $v'$ is $\{v'\in T_*,\ |v'+\eps^{-1/2}\zeta_s(\sqrt\eps v')e_*|<K\}$. Moreover, because $\eps^{-1/2}\zeta_s(\sqrt\eps v')=O(\sqrt\eps)$, it differs from $T_*\cap\mathscr B(0,K)$ only in an annulus $\{K-C\sqrt\eps\le|v'|\le K+C\sqrt\eps\}$, of measure $O(\sqrt\eps)$. On this annulus,  one has:
$$|\mathbf J_2^\eps\cdot n_\Gamma|\le C\sqrt\eps\,e^{-2f(z_*)/\eps}.$$
Indeed, there, thanks to   \eqref{eq.Qlim}, $|\nabla\mathbf Q_2^\eps|\le C\eps^{-1/2}$ by the convergence $\tilde{\mathbf Q}_2^\eps\to q$ in $C^1(\bar{\mathscr B}(0,K+1))$ (note that $\nabla\mathbf Q_2^\eps(x)=\eps^{-1/2}\nabla\tilde{\mathbf Q}_2^\eps(y)$ and $\nabla\tilde{\mathbf Q}_2^\eps$ is bounded over $\bar{\mathscr B}(0,K+1)$). In addition, one has $0\le\mathbf Q_2^\eps\le C$ by Lemmas~\ref{le.Q12}(a) and \ref{le.integr}(a), $|\ell|\le C\sqrt\eps$ since $\ell(z_*)=0$ (recall Section~\ref{sec.input}), and $f\ge f(z_*)-C\eps$ since $\nabla f(z_*)=0$.
The contribution of this annulus to the left-hand side of \eqref{eq.SigmaKchange} is thus at most 
$$C\,\eps^{\frac{n-1}2}\cdot\sqrt\eps\cdot\sqrt\eps\,e^{-2f(z_*)/\eps}=O\big(\eps^{\frac n2+\frac12}e^{-2f(z_*)/\eps}\big),$$
where the factors come respectively from the change of variables, the measure of the annulus and the bound on $\mathbf J_2^\eps\cdot n_\Gamma$. 
Note that the bound $|\nabla\mathbf Q_2^\eps|\le C\eps^{-1}$ of Proposition~\ref{pr.gradQ}(a) is too rough for what we need here. 
\end{itemize} 
This proves the claim \eqref{eq.SigmaKchange}.
Let us mention that this step follows Laplace's method, except that the integrand $\mathbf J_2^\eps$ depends on $\eps$. This is why we use the limit \eqref{eq.Qlim}.
\smallskip

We now expand the integrand in the r.h.s. of \eqref{eq.SigmaKchange} at the points $x=z_*+\sqrt\eps\,v'+O(\eps)$, uniformly for $v'\in T_*\cap\mathscr B(0,K)$. Below, the error terms are uniform in $v'$ as $\eps\to0$, for fixed $K$.
\begin{itemize}
\item[\textbf -]  Since $n_\Gamma=\nabla t/|\nabla t|$ and $\nabla t(z_*)=u_*$, we have $n_\Gamma=\xi_*+O(\sqrt\eps)$.
\smallskip

\item[\textbf -]  By \eqref{eq.Qlim}, $\mathbf Q_2^\eps=\frac12R_0(z_*)+o(1)$. Moreover, due to the facts that $\nabla_x\mathbf Q_2^\eps=\eps^{-1/2}\nabla_y\tilde{\mathbf Q}_2^\eps$, $\varphi_0(0)=(2\pi)^{-1/2}$ and $\kappa_*|u_*|=\sqrt{2\nu_*}$, one deduces with \eqref{eq.Qlim} that:
$$
-\tfrac\eps2\,\partial_{n_\Gamma}\mathbf Q_2^\eps=\tfrac{\sqrt\eps}2\,R_0(z_*)\sqrt{\nu_*/\pi}+o(\sqrt\eps).
$$
\item[\textbf -] Since $\ell(z_*)=0$ and $D\ell(z_*)=L_*$, we have $\ell\cdot n_\Gamma=\sqrt\eps\,(L_*v')\cdot\xi_*+O(\eps)$.
\smallskip

\item[\textbf -]  Since $\nabla f(z_*)=0$, Taylor's formula gives $2f=2f(z_*)+\eps\,v'\cdot\Hz v'+O(\eps^{3/2})$, so that we have $e^{-2f/\eps}=e^{-2f(z_*)/\eps}\,e^{-v'\cdot\Hz v'}\big(1+O(\sqrt\eps)\big)$.
\end{itemize}
We thus get, as $\eps\to 0$:
$$
-\mathbf J_2^\eps\cdot n_\Gamma=\sqrt\eps\,e^{-2f(z_*)/\eps}\,e^{-v'\cdot\Hz v'}\,\tfrac12R_0(z_*)\Big[\sqrt{\nu_*/\pi}+(L_*v')\cdot\xi_*+o(1)\Big].
$$
We insert this in \eqref{eq.SigmaKchange}. Since $v'\mapsto e^{-v'\cdot\Hz v'}(L_*v')\cdot\xi_*$ is an odd function, its integral over $T_*\cap\mathscr B(0,K)$ vanishes. We thus  finally get:
$$
-\int_{\Sigma_K}\mathbf J_2^\eps\cdot n_\Gamma\,d\sigma=\eps^{\frac n2}\,e^{-2f(z_*)/\eps}\Big[\tfrac12R_0(z_*)\sqrt{\nu_*/\pi}\int_{T_*\cap\mathscr B(0,K)}e^{-v'\cdot\Hz v'}\,dv'+o_K(1)\Big],
$$
where $o_K(1)\to0$ as $\eps\to0$ (for fixed $K$).
\smallskip


\underline{Step 3: the integral far from $z_*$}. 
\smallskip

 We bound $|\mathbf J_2^\eps|$ on $\Sigma_*\setminus\Sigma_K=\big\{x\in\Sigma_*,\ |x-z_*|\ge K\sqrt\eps\big\}$.
\begin{itemize}
\item[\textbf a.] Since $\Sigma_*$ is tangent to $T_*$ at $z_*$, and since $\Hz$ is positive definite on $T_*$ (Lemma~\ref{le.gauss}(c)), the restriction of $f$ to $\Sigma_*$ has a non-degenerate minimum at $z_*$. More precisely, writing $x=z_*+v+\zeta_s(v)e_*\in\Sigma_*$ with $v\in T_*$, we have $\zeta_s(v)=O(|v|^2)$, and thus, since $\nabla f(z_*)=0$ and $x-z_*=v+O(|v|^2)$, we get that:
\begin{equation}\label{eq.fge}
2(f(x)-f(z_*))=v\cdot\Hz v+O(|v|^3)\ge c\,|v|^2\ge c'\,|x-z_*|^2.
\end{equation}
Note that we used that  up to reducing $\mathscr V_*$, one has $|x-z_*|\le C|v|$.
Moreover, we have  $0\le\mathbf Q_2^\eps\le C$ and $|\ell(x)|\le C|x-z_*|$.
\smallskip

\item[\textbf b.]  Let $x\in\Sigma_*\setminus\Sigma_K$, and let $\varrho^\eps_x:=\min\big(\sqrt\eps,\eps/|x-z_*|\big)$. Assume that 
$${\rm dist}(x,\partial\mathscr C_*(\delta_t,\delta_w))\ge\varrho^\eps_x.$$
Consider  $u(z):=\mathbf Q_2^\eps(x+\varrho^\eps_xz)$ for $z\in\bar{\mathscr B}(0,1)$. Thanks to  Lemma \ref{le.Q12}(a) (recall $\mathscr M^\eps=\A-\dv\ell$) one has multiplying $\mathscr M^\eps\mathbf Q_2^\eps=0$ by $(\varrho^\eps_x)^2/\eps$:
$$
\tfrac12\Delta_zu+\tfrac{\varrho^\eps_x}{\eps}\,\hat b(x+\varrho^\eps_xz)\cdot\nabla_zu-\tfrac{(\varrho^\eps_x)^2}{\eps}\,(\dv\ell)(x+\varrho^\eps_xz)\,u=0\qquad\text{in }\mathscr B(0,1),
$$
where $\hat b:=-(\nabla f+\ell)$ is the drift of the operator $\A$. Because  $\hat b(z_*)=0$,  we have, for $|z|\le1$, $|\hat b(x+\varrho^\eps_xz)|\le C|x+\varrho^\eps_xz-z_*|\le   C(|x-z_*|+\varrho^\eps_x)$.  By definition of $\varrho^\eps_x$, it holds   $\varrho^\eps_x\,|x-z_*|\le\eps$ and $\varrho^\eps_x\le\sqrt\eps$, and thus, one has:
$$
\tfrac{\varrho^\eps_x}{\eps}\,|\hat b(x+\varrho^\eps_xz)|\le C\,\tfrac{\varrho^\eps_x|x-z_*|+(\varrho^\eps_x)^2}{\eps}\le2C  .
$$
With the same arguments, the derivatives in $z$ of these coefficients are bounded, since each of them  comes with  a factor $\varrho^\eps_x\le\sqrt\eps$. Therefore, by the interior Schauder estimate \cite[Theorem~6.2]{GT} together with the fact that  $0\le u\le C$, we obtain that  $|\nabla_zu(0)|\le C$, i.e.  $|\nabla\mathbf Q_2^\eps(x)|\le C(\varrho^\eps_x)^{-1}$. Since $\eps(\varrho^\eps_x)^{-1}=\max(\sqrt\eps,|x-z_*|)$ and $|\ell(x)|\le C|x-z_*|$, we get, by \eqref{eq.J2}, for every $x\in\Sigma_*\setminus\Sigma_K$ such that ${\rm dist}(x,\partial\mathscr C_*(\delta_t,\delta_w))\ge\varrho^\eps_x$:
\begin{equation}\label{eq.Fkind}
|\mathbf J_2^\eps(x)|\le e^{-2f(x)/\eps}\Big(\tfrac\eps2|\nabla\mathbf Q_2^\eps(x)|+|\ell(x)|\,\mathbf Q_2^\eps(x)\Big)\le C\,e^{-2f(x)/\eps}\big(\sqrt\eps+|x-z_*|\big).
\end{equation}

\item[\textbf c.] It remains to consider the points $x\in\Sigma_*\setminus\Sigma_K$ with ${\rm dist}(x,\partial\mathscr C_*(\delta_t,\delta_w))<\varrho^\eps_x$. Such a point lies at distance at most $\varrho^\eps_x\le\sqrt\eps$ from a point $x_b\in\partial\mathscr C_*(\delta_t,\delta_w)$. 
Note that  $x_b\notin F_\pm$. Indeed, otherwise we have $|t(x_b)|=\delta_t$, and, since $t(x)=0$, we would get $\delta_t=|t(x)-t(x_b)|\le C|x-x_b|\le C\sqrt\eps$, which is impossible for $\eps>0$ small enough.   Hence, $x_b\in F_w$, i.e.  $|w(x_b)|_{Q_*}=\delta_w$. Because the function $w$ is Lipschitz over $\bar{\mathscr V}_*$, $|w(x)|_{Q_*}\ge\delta_w-C\sqrt\eps\ge\delta_w/2$ for $\eps>0$ small enough.   
Therefore, we have  $f(x)\ge f(z_*)+2a$ by Lemma~\ref{le.geom}(a). By Proposition~\ref{pr.gradQ}(a), $|\nabla\mathbf Q_2^\eps|\le C\eps^{-1}$ on $\bar{\mathscr C}_*(\delta_t,\delta_w)$, which gives $|\mathbf J_2^\eps|\le Ce^{-2f/\eps}$ there. Since $f\ge f(z_*)+2a$ at the above points, we get $|\mathbf J_2^\eps(x)|\le Ce^{-2(f(z_*)+2a)/\eps}$ at these points.

\end{itemize}

We now integrate these bounds. We parametrize $\Sigma_*$ by $x=z_*+v+\zeta_s(v)e_*$, $v\in T_*$, as in Step~2, so that $d\sigma\le C\,dv$ and $c|v|\le|x-z_*|\le C|v|$. On the points of the first kind, namely the points $x\in\Sigma_*\setminus\Sigma_K$ with ${\rm dist}(x,\partial\mathscr C_*(\delta_t,\delta_w))\ge\varrho^\eps_x$ 
 (Item \textbf b just above), \eqref{eq.Fkind}  and  Item \textbf a just above imply that  $|\mathbf J_2^\eps(x)|\le Ce^{-2f(z_*)/\eps}e^{-c|v|^2/\eps}(\sqrt\eps+|v|)$. In addition, thanks to Item \textbf a, note that for every  $x\in\Sigma_*\setminus\Sigma_K$, we have  $|v|\ge K\sqrt\eps/C$ on $\Sigma_*\setminus\Sigma_K$. 
 The  contribution in the integral of the points of the first kind is then at most
 $$Ce^{-2f(z_*)/\eps}\int_{\{v\in T_*,\ |v|\ge K\sqrt\eps/C\}}e^{-c|v|^2/\eps}\,\big(\sqrt\eps+|v|\big)\,dv .$$
 With the change of variables $v=\sqrt\eps\,v'$, the  contribution in the integral of the points of the first kind is thus at most
$$
C\eps^{\frac n2}e^{-2f(z_*)/\eps} c_K, \ \text{ where } \  c_K:=\int_{\{v'\in T_*,\ |v'|\ge K/C\}}(1+|v'|)\,e^{-c|v'|^2}\,dv'.
$$
Note that $c_K$  does not depend on $\eps$ and tends to $0$ as $K\to\infty$. Since $\Sigma_*$ has finite area, the contribution of the points of the second kind is at most $Ce^{-2(f(z_*)+2a)/\eps}=o(\eps^{\frac n2}e^{-2f(z_*)/\eps})$.
\smallskip

\underline{Conclusion}. 
\smallskip

  Set $\mathbf I^\eps:=-\int_{\Sigma_*}\mathbf J_2^\eps\cdot n_\Gamma\,d\sigma$, $\mathbf n^\eps:=\eps^{\frac n2}e^{-2f(z_*)/\eps}$ and $a_*:=\tfrac12R_0(z_*)\sqrt{\nu_*/\pi}$. 
Write  
$$\mathbf I^\eps =-\int_{\Sigma_K}\mathbf J_2^\eps\cdot n_\Gamma\,d\sigma-\int_{\Sigma_*\setminus\Sigma_K}\mathbf J_2^\eps\cdot n_\Gamma\,d\sigma.$$
 By Step 2, the first integral is $\mathbf n^\eps\big(A\int_{T_*\cap\mathscr B(0,K)}e^{-v\cdot\Hz v}dv+o_K(1)\big)$. By Step 3, the second one is bounded by 
 $C\,c_K\,\mathbf n^\eps+o(\mathbf n^\eps)$. 
 Therefore,  we have, for every $K>0$: 
$$\limsup_{\eps\to0}\Big|\frac{\mathbf I^\eps}{\mathbf n^\eps}-a_*\,  \int_{T_*}e^{-v\cdot\Hz v}dv\Big|\le C(c_K+d_K),  \quad d_K:=\int_{T_*\setminus\mathscr B(0,K)}e^{-v\cdot\Hz v}\,dv.$$ Since $c_K+d_K\to0$ as $K\to\infty$, one has:
$$
-\int_{\Sigma_*}\mathbf J_2^\eps\cdot n_\Gamma\,d\sigma=(1+o(1))\,\eps^{\frac n2}\,e^{-2f(z_*)/\eps}\,\tfrac12R_0(z_*)\sqrt{\nu_*/\pi}\int_{T_*}e^{-v\cdot\Hz v}\,dv .
$$
Thanks to  Lemma~\ref{le.gauss}(c), we have 
$$
\int_{T_*}e^{-v\cdot\Hz v}\,dv=\pi^{\frac{n-1}2}(\det\mathscr H_T)^{-1/2}=\pi^{\frac{n-1}2}\sqrt{\nu_*/|\det\Hz|}.$$
 We therefore get the desired claim, because $
\tfrac12\sqrt{\nu_*/\pi}\;\pi^{\frac{n-1}2}\sqrt{\nu_*/|\det\Hz|}= {\nu_*\,\pi^{\frac n2-1}}/({2\sqrt{|\det\Hz|}})$. 
The proof of the proposition  is complete. 
\end{proof}

We are now in position to prove Theorem~\ref{th.cap}.

\begin{proof}[Proof of Theorem~\ref{th.cap}]
The proof of Theorem \ref{th.cap} is almost done. We just need to check carefully  how one choses the involved  constants. 
More precisely, the  constants are chosen in the following  order.
\begin{itemize}
\item[\textbf -] The neighborhood $\mathscr V_*$ as well as   the coordinates $(t,w)$ and $Q_*$ introduced in  Lemma~\ref{le.coord} only depend on the functions $f$ and $\ell$ (see \cite[(2.8)]{Nec}). Recall \eqref{eq.choice}. Up to reducing $\mathscr V_*$ such a for instance  in the proof of Lemma~\ref{le.geom}(a), this reduction only depending on $f$, $\mathscr V_*$, $Q_*$ and $(t,w)$,   we fix them first. Up to reducing $\mathscr V_*$, we also have $2(f(x)-f(z_*))\ge c|x-z_*|^2$ on $\Gamma\cap\mathscr V_*$, which is used in Step~3\textbf{a} of the proof of Proposition~\ref{pr.fluxSigma} (see more precisely just after \eqref{eq.fge}).
\smallskip

\item[\textbf -] We then fix $\delta_t<\delta_0^*$, and then $\delta_w<\min(\delta_1(\delta_t),\delta_1(\delta_0^*))$, where we recall that $\delta_0^*>0$ is used to define $\mathscr V_*$ (see   \eqref{eq.choice}). This fixes the cylinder $\mathscr C_*(\delta_t,\delta_w)$. Note that the constants $\sigma_\pm$ of Lemma~\ref{le.coord}(b) and $\beta=\nu_*/(4\sigma_+^2)$ of Lemma~\ref{le.Q12}(b) only depend on $\mathscr V_*$, and are thus fixed before  (see  the discussion after \eqref{eq.choice}).

\smallskip

\item[\textbf -] We then choose $\mathsf c_0>0$  and $\mathsf c_a>0$ (see \eqref{eq.c3} and \eqref{eq.ca}) small enough such that Lemma~\ref{le.geom}(a),(b) hold. This choice is possible since the constants $c,C>0$ and $m$ of the proof of Lemma~\ref{le.geom} only depend on $f$, $\mathscr V_*$, $Q_*$ and $(t,w)$, and not on $\delta_t$ and $\delta_w$ (see the beginning of the proof of Lemma~\ref{le.geom}).
\smallskip

\item[\textbf -] Finally, we choose $\mathsf c_\eta>0$ with $2\mathsf c_\eta<\beta\mathsf c_0^2/4$. Then,  $\kappa=\min(a,\beta t_0^2/4-2\eta)=\delta_w^2\min(\mathsf c_a,\beta\mathsf c_0^2/4-2\mathsf c_\eta)>0$ in Lemma~\ref{le.bdry}.
\end{itemize}
With these choices, thanks to Lemma~\ref{le.bdry} and Proposition~\ref{pr.fluxSigma}, $\cp(\mathscr A_1^\eps,\mathscr B_2(r))$ is equal to  
$$
\big(1+O(\eps^{-k}e^{-2\eta/\eps})\big)(1+o(1))\,R_0(z_*)\,\frac{\nu_*\,\pi^{\frac n2-1}}{2\sqrt{|\det\Hz|}}\,e^{-2f(z_*)/\eps}+O\big(\eps^{-k-\frac n2}e^{-(2f(z_*)+\kappa)/\eps}\big).
$$
Since $\eta>0$ and $\kappa>0$, the factor $O(\eps^{-k}e^{-2\eta/\eps})$ tends to $0$ when $\eps\to 0$. In addition, the last term is $o(e^{-2f(z_*)/\eps})$. This proves Theorem~\ref{th.cap}.
\end{proof}

\section{Proof of the main results}\label{sec.proof}

At this stage, Theorem~\ref{th.cap} gives the sharp asymptotics of the capacity $\cp(\mathscr A_1^\eps,\mathscr B_2(r))$, and, exchanging the roles of the two wells, of $\cp(\mathscr A_2^\eps,\mathscr B_1(r))$ as well. We recall that by  Proposition \ref{pr.magic}, we have:
$$
\Eb_{\nu^*_{\mathscr A_i^\eps,\mathscr B_j(r)}}[\tau_{\mathscr B_j(r)}]=\frac{\int_{\R^n}h^*_{\mathscr A_i^\eps,\mathscr B_j(r)}\,d\mu^\eps}{\cp(\mathscr A_i^\eps,\mathscr B_j(r))}. \quad\{i,j\}=\{1,2\}.
$$
It thus  remains to replace the equilibrium measure between $\mathscr A_i^\eps$ and $\mathscr B_j(r)$ above  by a starting point $x\in \mathscr W_i^*$  and to compute a sharp asymptotic equivalent of the numerator when $\eps\to 0$. 
These are the purposes of  Propositions~\ref{pr.points}  which is then extended to any initial conditions in $\mathscr W_i^*$ in  Proposition \ref{pr.pointsK}. These two proposition provide 
 a so-called \textit{leveling results} as $\eps\to 0$  (a terminology introduced in \cite{Day82,Day83}) on the function 
\begin{equation}\label{eq.uu}
x\mapsto u(x):=\Eb_x[\tau_{\mathscr B_j(r)}].
 \end{equation}
Sharp asymptotic equivalent of the numerator is derived in  Proposition~\ref{pr.mass}. 
We finally prove Theorem~\ref{th.main} in Section~\ref{sec.proofmain}.
\medskip

 We first need some definitions. 
Recall \eqref{eq.AB}.   Let $J_i:=f-f(x_i)$ and, for $r\in(0,r_\star]$,
\begin{equation}\label{eq.Cistar}
\mathscr C_i(r):=\{x\in\mathscr W_i^*,\ J_i(x)<r\} \quad(\text{see \eqref{eq.W_i}}),
\end{equation}
where $r_\star>0$ is  the parameters introduced in  \eqref{eq.AB}. For $r_\star>0$ small enough, the set $\bar{\mathscr C}_i(r)=\{x\in\mathscr W_i^*,\ J_i(x)\le r\}$ is a small neighborhood of $x_i$, is included in $\mathscr W_i^*$,  and $\partial\mathscr C_i(r)=\{x\in\mathscr W_i^*,\ J_i(x)=r\}$.
Moreover, for all  $K_\star\ge1$, $r\in(0,r_\star]$, and every $\eps>0$ small enough (depending on $K_\star$ and $r$), one has 
$$\mathscr A_i^\eps\subset\mathscr C_i(r/2).$$
 To see this   recall that (see the discussion below \eqref{eq.AB}) $\mathscr A_i^\eps\subset\mathscr B(x_i,C\sqrt{K_\star\eps})\subset\mathscr W_i^*$ and $J_i\le K_\star\eps<r/2$ on $\mathscr A_i^\eps$.


 \subsection{Leveling results on $\Eb_x[\tau_{\mathscr B_j(r)}]$  in a fixed neighborhood of $x_i$}

The following proposition shows that the mean transition time $\Eb_x[\tau_{\mathscr B_j(r)}]$ does not depend, at least at  first order, on the   initial condition $x$ in a fixed (namely independent of $\eps>0$) neighborhood of  $x_i$.

\begin{proposition}\label{pr.points}
Assume \hyp{(A)}. Let $\{i,j\}=\{1,2\}$. Recall the definitions of $u$ in \eqref{eq.uu} and of  $\mathscr C_i(r_\star/2)$  in \eqref{eq.Cistar}. Then, as $\eps\to0$, ones has:
$$
\sup_{x\in\bar{\mathscr C}_i(r_\star/2)}\Big|\frac{u(x)}{\Eb_{\nu^*_{\mathscr A_i^\eps,\mathscr B_j(r)}}[\tau_{\mathscr B_j(r)}]}-1\Big|\to0 .
$$
\end{proposition}

Proposition   \ref{pr.points} is  extended in the next section to initial conditions in $\mathscr W_i^*$, see indeed  Proposition  \ref{pr.pointsK}. 
Note that the result of Proposition \ref{pr.points} is expected as the starting point $x$ lies in the potential well $W_i^*$ where the process converges to $x_i$ long before exiting it (because of the energetic barrier it has to cross) to reach the neighborhood $\mathscr B_j(r)$ located in  $\mathscr W_j^*$. 
Leveling results on fixed neighborhood of a local minimum of $f$ have been studied   for equilibrium potentials and exit times  in  reversible case in \cite{Ne21} (see Theorem 2 and Proposition 5 there). In the non Gibbsian case, we must use different arguments.

\begin{proof}
Recall also that $\tau_{\mathscr E}$ stands for the hitting time of the open or closed set $\mathscr E\subset\R^n$, see \eqref{eq.hitt}.
The proof is divided into several steps. 
\smallskip

\underline{Step 1.} Preliminary estimates.
\smallskip

We will need the following three  facts.
\begin{enumerate}
\item[(F1)] For $x\in\bar{\mathscr C}_i(r_\star/2)$,
$$
\Eb_x[\tau_{\mathscr A_i^\eps}\wedge\tau_{\partial\mathscr C_i(r_\star)}]\le C/\eps\quad\text{and}\quad\Pb_x[\tau_{\partial\mathscr C_i(r_\star)}<\tau_{\mathscr A_i^\eps}]\le e^{-r_\star/(2\eps)}.
$$
Moreover, for every $r_1\in(0,r_\star]$, $x\in\mathscr C_i(r_1)$ and $T>0$, $\Pb_x[\tau_{\partial\mathscr C_i(r_1)}\le T]\le e^{C_0T}e^{-(r_1-J_i(x))/\eps}$, where $C_0:=\tfrac12\sup_{\R^n}|\Delta f|$.
\smallskip

\item[(F2)] $\sup_{x\in\bar{\mathscr C}_i(r_\star)}\Eb_x[\tau_{\mathscr A_i^\eps\cup\mathscr B_j(r)}]\le e^{r_\star/(4\eps)}$ for $\eps>0$ small enough.
\smallskip

\item[(F3)] There is $c>0$ such that $\Eb_{\nu^*_{\mathscr A_i^\eps,\mathscr B_j(r)}}[\tau_{\mathscr B_j(r)}]\ge e^{c/\eps}$ for $\eps>0$ small enough.
\end{enumerate}

We now justify these facts. Recall that $\Lg=\frac\eps2\Delta+b\cdot\nabla$ and that by Assumption  \hyp{(A1)}, we have $b\cdot\nabla J_i=-|\nabla f|^2$. Therefore, we get:
$$
\Lg J_i=\tfrac\eps2\Delta f-|\nabla f|^2 \ \text{ and } \ \Lg e^{J_i/\eps}=\eps^{-1}e^{J_i/\eps}\big[\frac\eps2\Delta f-\tfrac12|\nabla f|^2\big].
$$
Moreover, $\mathscr C_i(r_\star)$ is contained in a small ball centered at the non-degenerate minimum $x_i$ (for $r_\star$ small enough), on which, for some constants $c_f,C_f>0$ which only depend on $f$:
$$
|\nabla f(x)|^2\ge c_f|x-x_i|^2\quad\text{and}\quad c_f|x-x_i|^2\le J_i(x)\le C_f|x-x_i|^2,
$$
 Consequently, setting $c_1:=c_f/C_f$, one has $|\nabla f|^2\ge c_1J_i$ on the set $\mathscr C_i(r_\star)$. In addition, $J_i\ge K_\star \eps$ on $\mathscr C_i(r_\star)\setminus\mathscr A_i^\eps$ for $\eps>0$ small enough. Indeed, on $\mathscr C_i(r_\star)\setminus\mathscr A_i^\eps$, either $J_i> K_\star \eps$ by \eqref{eq.AB}, or $|x-x_i|>r_\star$ (and thus $J_i\ge c_f\,r_\star^2\ge K_\star \eps$ for $\eps>0$ small enough). Thus, since $|\Delta f|\le2C_0$ on $\mathbb R^n$ (recall the definition of $C_0$ in (F1)), we get:
\begin{equation}\label{eq.LJi}
\Lg J_i\le C_0\eps-c_1 K_\star \eps\le-\eps\ \text{and}\ \Lg e^{J_i/\eps}\le\eps^{-1}e^{J_i/\eps}\big[C_0\eps-\tfrac{c_1}2 K_\star \eps ]\le0\quad\text{on }\mathscr C_i(r_\star)\setminus\mathscr A_i^\eps,
\end{equation}
for $ K_\star $ large enough, namely:
\begin{equation}\label{eq.Kstar2}
 K_\star \ge(2C_0+1)/c_1 .
\end{equation}
With these results at hand, we can prove the three facts above.
\begin{itemize}
\item[\textbf -] \emph{Fact } (F1).  Let $x\in\bar{\mathscr C}_i(r_\star/2)$. By Dynkin's formula applied to $J_i$ at the bounded stopping time $\sigma_t:=\tau_{\mathscr A_i^\eps}\wedge\tau_{\partial\mathscr C_i(r_\star)}\wedge t$, $t>0$, and since $X_s\in\mathscr C_i(r_\star)\setminus\mathscr A_i^\eps$ for $s<\sigma_t$, we have using  \eqref{eq.LJi}:
$$
0\le\Eb_x\big[J_i(X_{\sigma_t})\big]=J_i(x)+\Eb_x\Big[\int_0^{\sigma_t}\Lg J_i(X_s)\,ds\Big]\le J_i(x)-\eps\,\Eb_x[\sigma_t].
$$
Letting $t\to+\infty$, we get by monotone convergence $\eps\,\Eb_x[\tau_{\mathscr A_i^\eps}\wedge\tau_{\partial\mathscr C_i(r_\star)}]\le J_i(x)\le C_*$ (take for instance $C=2\sup_{\mathscr K_*}|f|$, see \eqref{eq.K*}). In particular, $\sigma:=\tau_{\mathscr A_i^\eps}\wedge\tau_{\partial\mathscr C_i(r_\star)}$ is finite almost surely. In addition, thanks to  \eqref{eq.LJi} and by It\^o's formula, the process $  e^{J_i(X_{t\wedge\sigma})/\eps}$ is a supermartingale. This supermartingale  is bounded since $0\le J_i\le C_*$ on $\bar{\mathscr C}_i(r_\star)$. Since $X_\sigma\in\partial\mathscr C_i(r_\star)$, where $J_i=r_\star$, on $\{\tau_{\partial\mathscr C_i(r_\star)}<\tau_{\mathscr A_i^\eps}\}$, we get
$$
e^{r_\star/\eps}\,\Pb_x[\tau_{\partial\mathscr C_i(r_\star)}<\tau_{\mathscr A_i^\eps}]\le\Eb_x\big[e^{J_i(X_\sigma)/\eps}\big]\le e^{J_i(x)/\eps}\le e^{r_\star/(2\eps)}.
$$
Let us also mention \cite[Theorem~2]{Day82} for a similar bound, with a non-explicit exponential rate, under weaker assumptions.

Finally, for the last bound in (F1), we consider   $r_1\in(0,r_\star]$. We have 
$$\Lg e^{J_i/\eps}=\eps^{-1}e^{J_i/\eps}(\frac\eps2\Delta f-\frac12|\nabla f|^2)\le C_0\,e^{J_i/\eps} \text{ on } \mathscr C_i(r_1).$$
 Hence, the process  $e^{-C_0(t\wedge\tau_{\partial\mathscr C_i(r_1)})}e^{J_i(X_{t\wedge\tau_{\partial\mathscr C_i(r_1)}})/\eps}$ is a supermartingale. Keeping only the event $\{\tau_{\partial\mathscr C_i(r_1)}\le T\}$, on which $J_i(X_{\tau_{\partial\mathscr C_i(r_1)}})=r_1$, we get
$$
\Pb_x[\tau_{\partial\mathscr C_i(r_1)}\le T]\le e^{C_0T}\,e^{-(r_1-J_i(x))/\eps},\qquad x\in\mathscr C_i(r_1),\ T>0 .
$$

\item[\textbf -] \emph{Fact } (F2).  Let $m_\star\in(0,1)$ be fixed and such that 
$$2{m_\star}\,(f(x_i)+r_\star)\le r_\star/8.$$
Consider  $m'\in(0,m_\star)$, and let $\hat f$, $W=e^{2m_\star\hat f/\eps}$, $\alpha$ and $K_{m_\star}$ be given by \cite[Proposition~11]{Nec}, applied with $m'$ and $m_\star$. Since $W\ge e^{2m'f/\eps}\ge1$, we have $\Lg W\le-\alpha$ outside $\mathscr B(x_1,K_{m_\star}\sqrt\eps)\cup\mathscr B(x_2,K_{m_\star}\sqrt\eps)$. Then, thanks to the Dynkin's formula, one deduces that  for all $x\in\R^n$:
$$
\Eb_x\big[\tau_{\mathscr B(x_1,K_{m_\star}\sqrt\eps)\cup\mathscr B(x_2,K_{m_\star}\sqrt\eps)}\big] \le  W(x)/\alpha .
$$
Since $J_i\le C_f|x-x_i|^2\le C_fK_{m_\star}^2\eps$ on $\mathscr B(x_i,K_m\sqrt\eps)$, we have that $\mathscr B(x_i,K_{m_\star}\sqrt\eps)\subset\mathscr A_i^\eps$ once if 
\begin{equation}
\label{eq.Kstar}
 K_\star \ge C_fK_{m_\star}^2 \text{ in \eqref{eq.AB}}.
\end{equation}
 In addition, $\mathscr B(x_j,K_{m_\star}\sqrt\eps)\subset\mathscr B_j(r)$ for $\eps>0$ small enough. Thus,  $\Pb_x$-almost surely for every $x\in\R^n$, it hold sthat:
$$
\tau_{\mathscr A_i^\eps\cup\mathscr B_j(r)}\le\tau_{\mathscr B(x_1,K_m\sqrt\eps)\cup\mathscr B(x_2,K_{m_\star}\sqrt\eps)} .
$$
Moreover, by construction, $\hat f=f$ outside a small ball centered at $z_*$ (see the proof of \cite[Proposition~11]{Nec}), and thus on $\bar{\mathscr C}_i(r_\star)$ for every $r_\star>0$ small enough. For that reason and by choice of $m_\star$, one has:  $W\le e^{2m(f(x_i)+r_\star)/\eps}\le e^{r_\star/(8\eps)}$ on $\bar{\mathscr C}_i(r_\star)$. Therefore, $\sup_{x\in\bar{\mathscr C}_i(r_\star)}\Eb_x[\tau_{\mathscr A_i^\eps\cup\mathscr B_j(r)}]\le\alpha^{-1}e^{r_\star/(8\eps)}\le e^{r_\star/(4\eps)}$ for $\eps>0$ small enough.
\smallskip

\item[\textbf -] \emph{Fact } (F3).  The set $\mathscr C_i(r_\star)$ is a smooth neighborhood of $x_i$, disjoint from $\mathscr B_j(r)$, whose boundary is the level set $\{J_i=r_\star\}\cap\mathscr W_i^*$. In addition,  $b\cdot\nabla f=-|\nabla f|^2$, the drift $b$ points inwards on $\partial\mathscr C_i(r_\star)$, and every trajectory of the dynamical system $\dot x=b(x)$ starting in $\bar{\mathscr C}_i(r_\star)$ converges to $x_i$. Thus, we can apply  \cite[Lemma~1]{FW73} (see also \cite[Lemma~4]{Day83}), to deduce that  there exist constants $M,c>0$ such that $\Eb_x[\tau_{\mathscr B_j(r)}]\ge\Eb_x[\tau_{\partial\mathscr C_i(r_\star)}]\ge Me^{c/\eps}$ uniformly in $x\in\mathscr A_i^\eps$. Then, the condition (F3) follows by integrating against the probability measure $\nu^*_{\mathscr A_i^\eps,\mathscr B_j(r)}$, which we recall  is supported on $\partial\mathscr A_i^\eps\subset\mathscr C_i(r_\star)$.
\end{itemize}

\noindent
Note that the parameters are chosen in the following order. We first fix $r_\star>0$ small enough, depending only on the function $f$. We then fix $m_\star\in(0,1)$ such that $2m_\star\,(f(x_i)+r_\star)\le r_\star/8$, and $ K_\star \ge1$ large enough in \eqref{eq.AB} such that \eqref{eq.Kstar2} and  \eqref{eq.Kstar} hold.  This fixes $K_\star$ once and for all.
 The parameters $\rho_0$, $r_1$ and $C_2$ of Step~3 below only depend on $f$ and $r_\star$. Finally, $\eps>0$ is small enough, depending on all these parameters.  \smallskip

\underline{Step 2.} Comparison of $u(x)=\Eb_x[\tau_{\mathscr B_j(r)}]$ with its values on $\mathscr A_i^\eps$.
\smallskip

Let $x\in\bar{\mathscr C}_i(r_\star/2)$. Set  $\sigma_{i,j}:=\tau_{\mathscr A_i^\eps}\wedge\tau_{\mathscr B_j(r)}=\tau_{\mathscr A_i^\eps\cup\mathscr B_j(r)}$, which is finite almost surely by (F2). Since $\tau_{\mathscr B_j(r)}=\sigma_{i,j}+\tau_{\mathscr B_j(r)}\circ\theta_{\sigma_{i,j}}$, using the strong Markov property at ${\sigma_{i,j}}$, we have $u(x)=\Eb_x[\sigma_{i,j}]+\Eb_x[u(X_{\sigma_{i,j}})]$. Moreover, since $\mathscr A_i^\eps$ and $\mathscr B_j(r)$ are closed and disjoint, $u(X_{\sigma_{i,j}})=0$ on $\{\tau_{\mathscr B_j(r)}<\tau_{\mathscr A_i^\eps}\}$ (because in this case $X_\sigma\in\mathscr B_j(r)$), and $\inf_{\mathscr A_i^\eps}u\le u(X_{\sigma_{i,j}})\le\sup_{\mathscr A_i^\eps}u$ on $\{\tau_{\mathscr A_i^\eps}<\tau_{\mathscr B_j(r)}\}$ (because in this event $X_{\sigma_{i,j}}\in\mathscr A_i^\eps$). Hence, one has: 
\begin{equation}\label{eq.u<}
\inf_{\mathscr A_i^\eps}u\,\big(1-\Pb_x[\tau_{\mathscr B_j(r)}<\tau_{\mathscr A_i^\eps}]\big)\le u(x)\le\Eb_x[{\sigma_{i,j}}]+\sup_{\mathscr A_i^\eps}u .
\end{equation}
Let $\sigma_i:=\tau_{\mathscr A_i^\eps}\wedge\tau_{\partial\mathscr C_i(r_\star)}$. Since $\mathscr B_j(r)\cap\bar{\mathscr C}_i(r_\star)=\emptyset$, the process started from $x$ has to cross $\partial\mathscr C_i(r_\star)$ before reaching $\mathscr B_j(r)$. For that reason, we have when $X_0=x\in\bar{\mathscr C}_i(r_\star/2)$:
$$
\{\tau_{\mathscr B_j(r)}<\tau_{\mathscr A_i^\eps}\}\subset\{\tau_{\partial\mathscr C_i(r_\star)}<\tau_{\mathscr A_i^\eps}\}\qquad\text{and}\qquad \sigma_i\le {\sigma_{i,j}}.
$$
In particular, by (F1), $\Pb_x[\tau_{\mathscr B_j(r)}<\tau_{\mathscr A_i^\eps}]\le e^{-r_\star/(2\eps)}$. Moreover, on $\{\tau_{\mathscr A_i^\eps}<\tau_{\partial\mathscr C_i(r_\star)}\}$, we have $X_{\sigma_i}\in\mathscr A_i^\eps$, and thus a.s.  $\Eb_{X_{\sigma_i}}[{\sigma_{i,j}}]=0$. Therefore, thanks to  the strong Markov property at $\sigma_i$ (note that ${\sigma_{i,j}}=\sigma_i+{\sigma_{i,j}}\circ\theta_{\sigma_i}$), using  (F1) and (F2), and because  $\partial\mathscr C_i(r_\star)\subset\bar{\mathscr C}_i(r_\star)$, we obtain for all $x\in\bar{\mathscr C}_i(r_\star/2)$:
$$
\begin{aligned}
\Eb_x[{\sigma_{i,j}}]
&=\Eb_x[\sigma_i]+\Eb_x\Big[\mathbf 1_{\{\tau_{\partial\mathscr C_i(r_\star)}<\tau_{\mathscr A_i^\eps}\}}\,\Eb_{X_{\sigma_i}}[\sigma]\Big]\\
&\le\frac C\eps+\Pb_x[\tau_{\partial\mathscr C_i(r_\star)}<\tau_{\mathscr A_i^\eps}]\,\sup_{y\in\bar{\mathscr C}_i(r_\star)}\Eb_y\big[\tau_{\mathscr A_i^\eps\cup\mathscr B_j(r)}\big]\\
&\le\frac C\eps+e^{-r_\star/(2\eps)}\,e^{r_\star/(4\eps)}\le\frac C\eps .
\end{aligned}
$$ 
Set
\begin{equation}\label{eq.Mme}
M_\eps:=\sup_{\mathscr A_i^\eps}u \quad \text{ and } \quad m_\eps:=\inf_{\mathscr A_i^\eps}u.
\end{equation}
Coming back to \eqref{eq.u<}, we get using again (F1):
\begin{equation}\label{eq.Mu}
(1-e^{-r_\star/(2\eps)})\,m_\eps\le u(x)\le M_\eps+C/\eps\qquad\text{uniformly in }x\in\bar{\mathscr C}_i(r_\star/2).
\end{equation}

\underline{Step 3.} Oscillation of $u$ on $\mathscr A_i^\eps$.
\smallskip

The goal of this  step is  to bound  $u(x)-u(x')$ for $x,x'\in\mathscr A_i^\eps$. 
To this end, define for ease of notation $H_i:=\mathscr H(x_i)$. This matrix   is positive definite. Set also $L_i:={\rm Jac}\,\ell(x_i)$. Differentiating twice the identity $\nabla f\cdot\ell=0$ at the critical point $x_i$ shows that $H_iL_i$ is antisymmetric (see also \cite[Lemma~4]{Nec}). Consequently, with the scalar product $\langle v,w\rangle_Q:=v\cdot H_iw$ and because ${\rm Jac}\,b(x_i)=-H_i+L_i$, one has that   for some $\kappa>0$:
$$
\langle{\rm Jac}\,b(x_i)v,v\rangle_Q=-|H_iv|^2+v\cdot H_iL_iv=-|H_iv|^2\le-2\kappa|v|_Q^2,\qquad v\in\R^n.
$$
 By continuity of ${\rm Jac}\,b$, there exists  $\rho_0>0$ such that $\langle{\rm Jac}\,b(y)v,v\rangle_Q\le-\kappa|v|_Q^2$ for all $v\in\R^n$ and $y\in\bar{\mathscr B}(x_i,2\rho_0)$. We   assume that $\mathscr B(x_i,2\rho_0)\subset\bar{\mathscr C}_i(r_\star/2)$. We  then fix $r_1\in(0,r_\star]$ such that $\mathscr C_i(r_1)\subset\mathscr B(x_i,\rho_0)$.

Let $x,x'\in\mathscr A_i^\eps$, and let $X,X'$ be the solutions of \eqref{eq.sde} driven by the same Brownian motion, with $X_0=x$ and $X'_0=x'$ (this is the classical synchronous coupling, see e.g. \cite{BGG12,Ebe16} which is a standard to tool when the drift is contracting). For a set $\mathscr E\subset\R^n$, $\tau'_{\mathscr E}:=\inf\{t\ge0,\ X'_t\in\mathscr E\}$ denotes the hitting time of $\mathscr E$ by $X'$. Let us now consider $T_\eps:=C_2\log(1/\eps)$, $\sigma_\eps:=T_\eps\wedge\tau_{\partial\mathscr B(x_i,\rho_0)}$ and $\sigma'_\eps:=T_\eps\wedge\tau'_{\partial\mathscr B(x_i,\rho_0)}$. Consider also the event $\Omega_0^\eps$ that both $X$ and $X'$ stay in $\mathscr B(x_i,\rho_0)$ up to time $T_\eps$, i.e.
\begin{align*}
\Omega_0^\eps:&=\big\{X_t\in\mathscr B(x_i,\rho_0)\ \text{and}\ X'_t\in\mathscr B(x_i,\rho_0),\ \forall t\in[0,T_\eps]\big\}\\
&=\{\tau_{\partial\mathscr B(x_i,\rho_0)}>T_\eps\}\cap\{\tau'_{\partial\mathscr B(x_i,\rho_0)}>T_\eps\}.
\end{align*}
\begin{itemize}
\item[\textbf -] \emph{Contraction on $\Omega_0^\eps$.} Since the noise is additive, $\frac{d}{dt}(X_t-X'_t)=b(X_t)-b(X'_t)=\int_0^1{\rm Jac}\,b\big(X'_t+s(X_t-X'_t)\big)\,ds\,(X_t-X'_t)$. Thus, on $\Omega_0^\eps$, since $\mathscr B(x_i,\rho_0)$ is convex, $\frac{d}{dt}|X_t-X'_t|_Q^2\le-2\kappa|X_t-X'_t|_Q^2$ for $t\le T_\eps$. Moreover, $|x-x'|_Q\le C\sqrt\eps$, since $\mathscr A_i^\eps\subset\mathscr B(x_i,C\sqrt\eps)$. Thus, using Gronwall's lemma and since $e^{-\kappa T_\eps}=\eps^{\kappa C_2}$, one deduces that for $C_2\ge3/\kappa$ and every $\eps>0$ small enough:
\begin{equation}\label{eq.XX'}
|X_{T_\eps} -X'_{T_\eps}|_Q\le e^{-\kappa T_\eps}|x-x'|_Q\le C\sqrt\eps\,\eps^{\kappa C_2}\le\eps^3, \ \ \text{ on } \Omega_0^\eps, \ \text{for all } x,x'\in\mathscr A_i^\eps.
\end{equation} 
  Moreover, $\sigma_\eps=\sigma'_\eps=T_\eps$ on $\Omega_0^\eps$.
\smallskip

\item[\textbf -] \emph{The complementary $(\Omega_0^\eps)^c$ of $\Omega_0^\eps$ is unlikely.} Because  $J_i\le  K_\star \eps<r_1$ on $\mathscr A_i^\eps$ for $\eps>0$ small enough, we have that  $\mathscr A_i^\eps\subset\mathscr C_i(r_1)\subset\mathscr B(x_i,\rho_0)$. Thus, starting from $\mathscr A_i^\eps$, a continuous process has to cross $\partial\mathscr C_i(r_1)$ before leaving $\mathscr B(x_i,\rho_0)$. Therefore, thanks to the last bound of (F1), one deduces that for every $x,x'\in\mathscr A_i^\eps$:
\begin{align}
\Pb[(\Omega_0^\eps)^c]
\nonumber
&\le\Pb_x\big[\tau_{\partial\mathscr B(x_i,\rho_0)}\le T_\eps\big]+\Pb_{x'}\big[\tau_{\partial\mathscr B(x_i,\rho_0)}\le T_\eps\big]\\
\nonumber
&\le2\sup_{y\in\mathscr A_i^\eps}\Pb_y\big[\tau_{\partial\mathscr C_i(r_1)}\le T_\eps\big]\le2\sup_{y\in\mathscr A_i^\eps}e^{C_0T_\eps}\,e^{-(r_1-J_i(y))/\eps}\\
\label{eq.Gcomp}
&\le2\,e^{C_0T_\eps}\,e^{-(r_1- K_\star \eps)/\eps}=2e^{ K_\star }\,\eps^{-C_0C_2}\,e^{-r_1/\eps}.
\end{align}

\item[\textbf -] \emph{Gradient bound.} Recall that  $\Lg u=-1$ in $\mathscr B(x_i,2\rho_0)$ (see indeed Lemma~\ref{le.appu}. Let  $x_0\in\mathscr B(x_i,\rho_0)$ and $\eps\le\rho_0/2$. Then,  the function $\tilde u(y):=u(x_0+\eps y)$ solves:
$$
\tfrac12\Delta\tilde u+b(x_0+\eps y)\cdot\nabla\tilde u=-\eps\qquad\text{in }\mathscr B(0,2),
$$
The coefficient $b(x_0+\eps y)$ above  is  bounded in $C^1(\bar{\mathscr B}(0,2))$, uniformly in $\eps$ and $x_0$. Recall that $\mathscr B(x_i,2\rho_0)\subset\bar{\mathscr C}_i(r_\star/2)$. Thus, using the   interior Schauder estimates \cite[Theorem~6.2]{GT}, and since  $u\ge0$, we have using  \eqref{eq.Mu}, for all $x_0\in\mathscr B(x_i,\rho_0)$,
\begin{equation}\label{eq.nab'}
|\nabla u(x_0)|\le C\eps^{-1}\Big(\sup_{\mathscr B(x_i,2\rho_0)}u+1\Big)\le C\eps^{-1}(M_\eps+C/\eps).
\end{equation} 
\end{itemize}
We are now in position to bound $u(x)-u(x')$ for $x,x'\in\mathscr A_i^\eps$. 
Since $\mathscr B(x_i,\rho_0)$ does not meet $\mathscr B_j(r)$, we have $\sigma_\eps\le\tau_{\mathscr B_j(r)}$ and $\sigma'_\eps\le\tau'_{\mathscr B_j(r)}$. Therefore, using the strong Markov property at $\sigma_\eps$ and $\sigma'_\eps$, one has:
$$
u(x)=\Eb[\sigma_\eps]+\Eb[u(X_{\sigma_\eps})] \ \text{ and } \  u(x')=\Eb[\sigma'_\eps]+\Eb[u(X'_{\sigma'_\eps})].
$$
On $\Omega_0^\eps$, the segment between $X_{T_\eps}$ and $X'_{T_\eps}$ lies in $\mathscr B(x_i,\rho_0)$, on which we use the previous  gradient bounds \eqref{eq.nab'} and  \eqref{eq.XX'}. On $(\Omega_0^\eps)^c$, $X_{\sigma_\eps},X'_{\sigma'_\eps}\in\bar{\mathscr B}(x_i,\rho_0)\subset\bar{\mathscr C}_i(r_\star/2)$, on which we use \eqref{eq.Mu}. Since $\sigma_\eps,\sigma'_\eps\le T_\eps$, we thus get using also  \eqref{eq.Gcomp}:
\begin{align}
\nonumber
|u(x)-u(x')|&\le2T_\eps+\Eb\big[|u(X_{T_\eps})-u(X'_{T_\eps})|\,\cdot \mathbf 1_{\Omega_0^\eps}\big]+\Eb\big[(u(X_{\sigma_\eps})+u(X'_{\sigma'_\eps}))\,\cdot  \mathbf 1_{(\Omega_0^\eps)^c}\big]\\
\nonumber
&\le2T_\eps+C\eps^{-1}(M_\eps+C/\eps)\,\eps^3+2(M_\eps+C/\eps)\,\Pb[(\Omega_0^\eps)^c]\\
\label{eq.osc}
&\le C\log(1/\eps)+o(1)\,M_\eps ,
\end{align}
where $C$ and $o(1)$ do not depend on $x,x'\in\mathscr A_i^\eps$.
\smallskip

\underline{Step 4.} Conclusion.
\smallskip

Recall \eqref{eq.Mme}. 
By Step 3, taking the supremum over $x,x'\in\mathscr A_i^\eps$ in \eqref{eq.osc}, we get $M_\eps-m_\eps\le C\log(1/\eps)+o(1)\,M_\eps$. On the other hand, since $\nu^*_{\mathscr A_i^\eps,\mathscr B_j(r)}$ is a probability measure on $\partial\mathscr A_i^\eps\subset\mathscr A_i^\eps$, we have
$$
m_\eps\le \mathbf E^\eps_{i,j}:=\Eb_{\nu^*_{\mathscr A_i^\eps,\mathscr B_j(r)}}[\tau_{\mathscr B_j(r)}]\le M_\eps .
$$
In particular, using (F3), we deduce that  $M_\eps\ge \mathbf E^\eps_{i,j}\ge e^{c/\eps}$. Therefore,  $C\log(1/\eps)+C/\eps=o(M_\eps)$. Consequently, when $\eps\to 0$,  $M_\eps-m_\eps=o(M_\eps)$, i.e.  $m_\eps=(1+o(1))M_\eps$. As a result, because we have  $\mathbf E^\eps_{i,j}\in[m_\eps,M_\eps]$, we obtain  as $\eps\to 0$:
$$
m_\eps=(1+o(1))\,\mathbf E^\eps_{i,j} \ \text{ and } M_\eps=(1+o(1))\,\mathbf E^\eps_{i,j} .
$$
Coming back to \eqref{eq.Mu}, one deduces that uniformly in $x\in\bar{\mathscr C}_i(r_\star/2)$:
$$
(1-e^{-r_\star/(2\eps)}) m_\eps\le u(x)\le M_\eps+C/\eps.
$$
Because  both bounds above are $(1+o(1))\,\mathbf E^\eps_{i,j}$, we deduce that  $u(x)=(1+o(1))\,\mathbf E^\eps_{i,j}$  uniformly in $x\in\bar{\mathscr C}_i(r_\star/2)$, the desired assertion. 
 This proves the proposition.
\end{proof}


\subsection{The integral of the adjoint equilibrium potential}

Recall that $h^*_{\mathscr A_i^\eps,\mathscr B_j(r)}(x)=\Pb^*_x[\tau_{\mathscr A_i^\eps}<\tau_{\mathscr B_j(r)}]$. It solves the equation  $\Lg^*h^*_{\mathscr A_i^\eps,\mathscr B_j(r)}=0$ in $\boldsymbol\Omega=\R^n\setminus(\mathscr A_i^\eps\cup\mathscr B_j(r))$, with $h^*_{\mathscr A_i^\eps,\mathscr B_j(r)}=1$ on $\mathscr A_i^\eps$ and $h^*_{\mathscr A_i^\eps,\mathscr B_j(r)}=0$ on $\mathscr B_j(r)$ (see   Lemma \ref{le.apph}).

\begin{proposition}\label{pr.mass}
Assume \hyp{(A)}. 
Let $\{i,j\}=\{1,2\}$. Then, it holds that:
$$
\int_{\R^n}h^*_{\mathscr A_i^\eps,\mathscr B_j(r)}\,d\mu^\eps=(1+o(1))\,c_i\,\mathscr N_i\,e^{-2f(x_i)/\eps} \  \ \text{ as }\eps\to0 .
$$
\end{proposition}

\begin{proof}
Let $\rho>0$ be small and $\eta>0$ such that $f<f(z_*)-2\eta$ on $\mathscr B(x_i,\rho)$. Recall also that by  Theorem~\ref{th.input}(iii), one has $\mu^\eps(\mathscr B(x_i,\rho))=(1+o(1))c_i\mathscr N_ie^{-2f(x_i)/\eps}$.
\smallskip

\underline{Lower bound}.
\smallskip

Since $h^*_{\mathscr A_i^\eps,\mathscr B_j(r)}\ge0$, we have $\int_{\R^n} h^*_{\mathscr A_i^\eps,\mathscr B_j(r)}\,d\mu^\eps\ge\int_{\mathscr B(x_i,\rho)}h^*_{\mathscr A_i^\eps,\mathscr B_j(r)}\,d\mu^\eps$. We split $\mathscr B(x_i,\rho)$ into three parts.
\begin{itemize}
\item[\textbf -] On $\mathscr A_i^\eps$, we have $h^*_{\mathscr A_i^\eps,\mathscr B_j(r)}=1$.
\smallskip

\item[\textbf -] On $\mathscr B(x_i,\rho)\setminus\mathscr V_{3\eps}(\mathscr A_i^\eps)$ (recall \eqref{eq.Vr}), one has  $f<f(z_*)-2\eta$. Moreover,  $\mathscr B(x_i,\rho)\setminus\mathscr V_{3\eps}(\mathscr A_i^\eps)$ is contained in $\mathscr W_i^*$ and lies at distance at least $3\eps$ from $\mathscr A_i^\eps\cup\mathscr B_j(r)$. Therefore, by Proposition~\ref{pr.level}(a), one deduces that:
$$
h^*_{\mathscr A_i^\eps,\mathscr B_j(r)}\ge1-C\eps^{-k}e^{-4\eta/\eps}=1-o(1).
$$
\item[\textbf -] The remaining set $\mathscr V_{3\eps}(\mathscr A_i^\eps)\setminus\mathscr A_i^\eps$ is sufficiently small. 
Indeed, thanks  the Morse lemma (see below \eqref{eq.AB}), $\mathscr A_i^\eps$ is the image of the ball $\bar{\mathscr B}(0,\sqrt{K_\star\eps})$ by a fixed (namely independent of $\eps>0$) smooth diffeomorphism. For that reason,  the set  $\mathscr V_{3\eps}(\mathscr A_i^\eps)\setminus\mathscr A_i^\eps$ is contained in the image of an annulus of width $C\eps$ around the sphere of radius $\sqrt{K_\star\eps}$. It therefore has   Lebesgue measure $O(\eps\cdot\eps^{\frac{n-1}2})=O(\eps^{\frac{n+1}2})$. Note that $O$ here depends on $K_\star>0$ which has been fixed in the proof of Proposition~\ref{pr.points} above. 
 Since $p^\eps\le C\eps^{-n/2}e^{-2f(x_i)/\eps}$  near $x_i$ by Lemma~\ref{le.integr}(a),  one deduces that the  $\mu^\eps$-measure of $\mathscr V_{3\eps}(\mathscr A_i^\eps)\setminus\mathscr A_i^\eps$ is $O(\sqrt\eps\,e^{-2f(x_i)/\eps})=o(\mu^\eps(\mathscr B(x_i,\rho)))$.
\end{itemize}
As a result, we finally get the desired  lower bound:
\begin{align*}
\int_{\R^n}h^*_{\mathscr A_i^\eps,\mathscr B_j(r)}\,d\mu^\eps
&\ge\mu^\eps(\mathscr A_i^\eps)+ (1-C\eps^{-k}e^{-4\eta/\eps} )\, \mu^\eps\big(\mathscr B(x_i,\rho)\setminus\mathscr V_{3\eps}(\mathscr A_i^\eps)\big)\\
&\ge (1-C\eps^{-k}e^{-4\eta/\eps} )\, \Big[  \mu^\eps(\mathscr B(x_i,\rho))-\mu^\eps\big(\mathscr V_{3\eps}(\mathscr A_i^\eps)\setminus\mathscr A_i^\eps\big)  \Big] \\
&\ge\big(1-C\eps^{-k}e^{-4\eta/\eps}\big)\big[1-C\sqrt\eps\big]\,\mu^\eps(\mathscr B(x_i,\rho))\\ 
&=(1-o(1))\,\mu^\eps(\mathscr B(x_i,\rho)).
\end{align*}

 \underline{Upper bound}.
\smallskip

Since $\{f<f(z_*)\}=\mathscr W_1^*\cup\mathscr W_2^*$ (see \eqref{eq.W_i}), we have the following decomposition of $\R^n$:
$$
\R^n=\{f\ge f(z_*)-\eta\}\ \cup\ \mathscr B(x_i,\rho)\ \cup\ \mathscr Y_i\ \cup\ \mathscr B_j(r)\ \cup\ \mathscr Z_j\ \cup\ \mathscr Y_j ,
$$
where
$$
\left\{
\begin{aligned}
\mathscr Y_i&:= ( \mathscr W_i^*\cap\{f<f(z_*)-\eta\} ) \setminus\mathscr B(x_i,\rho),\\
\mathscr Z_j &:= \mathscr V_{3\eps}(\mathscr B_j(r))\setminus\mathscr B_j(r),\\
\mathscr Y_j&:=  (\mathscr W_j^*\cap\{f<f(z_*)-\eta\} ) \setminus\mathscr V_{3\eps}(\mathscr B_j(r)) .
\end{aligned}
\right.
$$
On $\mathscr B(x_i,\rho)$, we just use $h^*_{\mathscr A_i^\eps,\mathscr B_j(r)}\le1$. On $\mathscr B_j(r)$, we have $h^*_{\mathscr A_i^\eps,\mathscr B_j(r)}=0$. We now show that the integral of $h^*_{\mathscr A_i^\eps,\mathscr B_j(r)}$ with respect to the probability measure $\mu^\eps$ over each of the four remaining sets in the above decomposition of $\mathbb R^n$ is $o(e^{-2f(x_i)/\eps})$.
\begin{itemize}
\item[\textbf -] \emph{On the set $\{f\ge f(z_*)-\eta\}$.} We use $h^*_{\mathscr A_i^\eps,\mathscr B_j(r)}\le1$.  Thanks to  Theorem~\ref{th.input}(i) (see also \cite[Corollary~13]{Nec}), one has:
$$
\mu^\eps(\{f\ge f(z_*)-\eta\}) \le    C_m\,e^{-2m(f(z_*)-\eta)/\eps}.
$$
This term is  $o(e^{-2f(x_i)/\eps})$ for $m\in (0,1)$ close to $1$ and for $\eta>0$ small enough (because $f(x_i)<f(z_*)$).
\smallskip

\item[\textbf -] \emph{On the set $\mathscr Y_i$.} 
We just use $h^*_{\mathscr A_i^\eps,\mathscr B_j(r)}\le1$. The set $\mathscr Y_i$ is bounded  and $f\ge f(x_i)+c_\rho$ on $\mathscr Y_i$ for some $c_\rho>0$, because $x_i$ is the only minimum of $f$ over  $\bar{\mathscr W}_i^*$. Thanks to  Lemma~\ref{le.integr}(a), one deduces  that its  $\mu^\eps$-measure is $O(\eps^{-n/2}e^{-2(f(x_i)+c_\rho)/\eps})$.
\smallskip

\item[\textbf -] \emph{On the set $\mathscr Y_j$.} The points of $\mathscr Y_j$ lie in $\mathscr W_j^*$, at distance at least $3\eps$ from $\mathscr B_j(r)$. By Proposition~\ref{pr.level}(b) and Lemma~\ref{le.integr}(a), we then have on $\mathscr Y_j$:
$$
h^*_{\mathscr A_i^\eps,\mathscr B_j(r)}\,p^\eps\le C\eps^{-k}\,e^{-2(f(z_*)-f)/\eps}\,\eps^{-\frac n2}\,   e^{-2f/\eps} R^\eps\le C\eps^{-k-\frac n2}\,e^{-2f(z_*)/\eps}.
$$
The set $\mathscr Y_j$ is bounded. Hence,  its  $\mu^\eps$-measure is
$$O(\eps^{-k-n/2}e^{-2f(z_*)/\eps})=o(e^{-2f(x_i)/\eps}).$$

\item[\textbf -] \emph{On the set $\mathscr Z_j$.} Because $\mathscr B_j(r)=\bar{\mathscr B}(x_j,r)$, the set $\mathscr Z_j$ is just the annulus $\{r<|x-x_j|\le r+3\eps\}$. In addition, we recall that the operator $\Lg^*$ has no zeroth order term (see \eqref{eq.Lstar}) and $\Lg^*h^*_{\mathscr A_i^\eps,\mathscr B_j(r)}=0$ in this annulus. For that reason, by the weak maximum principle \cite[Theorem~3.1]{GT}, $h^*_{\mathscr A_i^\eps,\mathscr B_j(r)}$ is bounded on $\mathscr Z_j$ by its maximum on the boundary of the annulus. This maximum must be  reached on $\partial\mathscr V_{3\eps}(\mathscr B_j(r))$ because $h^*_{\mathscr A_i^\eps,\mathscr B_j(r)}=0$ on $\partial\mathscr B_j(r)$ whereas  $h^*_{\mathscr A_i^\eps,\mathscr B_j(r)}>0$ on this annulus\footnote{To see that 
$$h^*_{\mathscr A_i^\eps,\mathscr B_j(r)}>0 \text{ on } \boldsymbol\Omega,$$
 one can use the fact that the adjoint process  $X_*$ (see \eqref{eq.X*}) has, starting at any point in $\boldsymbol \Omega$, a positive probability to reach $\mathscr A_i^\eps$ before $\mathscr B_j(r)$, by the support theorem \cite{SV72}. Note that  we have not proved that  the drift   of $X_*$ is Lipschitz nor bounded, but it  is smooth and has at most linear growth and thus this    is very standard using a localization argument, see e.g. \cite{MSH02,GLNW24}.}.
 The points of $\partial\mathscr V_{3\eps}(\mathscr B_j(r))$ lie in $\mathscr W_j^*$, at distance $3\eps$ from $\mathscr B_j(r)$. In addition, thanks to by Taylor's formula, they satisfy  $f\le f(x_j)+Cr^2<f(z_*)$ for every $r_\star>0$ small enough and all $\eps>0$ small enough (depending on $r_\star$). Consequently, by Proposition~\ref{pr.level}(b), for all $y\in\mathscr Z_j$,
$$
h^*_{\mathscr A_i^\eps,\mathscr B_j(r)}(y)\le\max_{\partial\mathscr V_{3\eps}(\mathscr B_j(r))}h^*_{\mathscr A_i^\eps,\mathscr B_j(r)}\le C\eps^{-k}e^{-2(f(z_*)-f(x_j)-Cr^2)/\eps}.
$$
Moreover, since $\bar{\mathscr B}_j(r)\subset \mathscr W_i  \subset \mathscr D_i$ (see \eqref{eq.AB2}), we have   for any  $\eps>0$ small enough (depending on $r_\star$),  $f\ge f(x_j)$ on $\mathscr Z_j$. Thus, by Lemma~\ref{le.integr}(a), $p^\eps\le C\eps^{-n/2}e^{-2f(x_j)/\eps}$ on $\mathscr Z_j$ for $\eps>0$ small enough. In addition, $\mathscr Z_j$ has Lebesgue measure $O(\eps)$. Therefore, we obtain that    for any $c_r\in\big(0,2(f(z_*)-f(x_i)-Cr^2)\big)$:
$$
\int_{\mathscr Z_j}h^*_{\mathscr A_i^\eps,\mathscr B_j(r)}\,d\mu^\eps\le C\eps^{1-k-\frac n2}e^{-2(f(z_*)-Cr^2)/\eps}=O\big(e^{-c_r/\eps}\big)\,e^{-2f(x_i)/\eps},
$$
For  $r_\star>0$ small enough such that $Cr_\star^2<f(z_*)-f(x_i)$, one has $c_r>0$.
\end{itemize}
Gathering all these previous bounds, we finally get that as $\eps\to 0$:  
$$\int_{\R^n} h^*_{\mathscr A_i^\eps,\mathscr B_j(r)}\,d\mu^\eps\le(1+o(1))\, \mu^\eps(\mathscr B(x_i,\rho)).$$
The proof of the proposition is thus complete using the lower bound of the first step above. 
\end{proof}



 \subsection{Leveling results on $\Eb_x[\tau_{\mathscr B_j(r)}]$   in $\mathscr W_i^*$}
 In this section we extend of Proposition \ref{pr.points} to initial conditions in $\mathscr W_i^*$. 
 
 \begin{proposition}\label{pr.pointsK}
Assume \hyp{(A)}. Let $\{i,j\}=\{1,2\}$. Recall the definition of the function $u$   in \eqref{eq.uu}. Let $\mathscr K$ be a compact subset of $\mathscr W_i^*$. Then, as $\eps\to0$, one has:
$$
\sup_{x\in\mathscr K} \Big|\frac{u(x)}{\Eb_{\nu^*_{\mathscr A_i^\eps,\mathscr B_j(r)}}[\tau_{\mathscr B_j(r)}]}-1\Big|\to0 .
$$
\end{proposition}

The proof we use is inspired from techniques already employed  in~\cite{Ne21} or \cite[Section 4.2]{LLPN25} in the reversible case $\ell=0$ but adapted to the (more general) present setting.  It  uses the fact that the process has much higher probability to reach a neighborhood of $x_i$ (where Proposition \ref{pr.points} holds) before passing through   saddle $z_*$. It combines   the strong Markov property  and rough estimates, obtained with Large deviation results on suitable domaines,  of the mean transition time.   

\begin{proof}
Set, as in the last step of the proof of Proposition \ref{pr.points},  $$\mathbf E^\eps_{i,j}:=\Eb_{\nu^*_{\mathscr A_i^\eps,\mathscr B_j(r)}}[\tau_{\mathscr B_j(r)}].$$
 Set also $H_i:=f(z_*)-f(x_i)$. The proof of Proposition~\ref{pr.pointsK} relies on Proposition~\ref{pr.points} and on the following two facts.
\begin{enumerate}
\item[(G1)] As $\eps>0$ small enough:
$$
\mathbf E^\eps_{i,j} =(1+o(1))\,\frac{2\pi}{\nu_*}\sqrt{\frac{|\det\Hz|}{\det\mathscr H(x_i)}}\;\frac{c_i}{R_0(z_*)}\;e^{2(f(z_*)-f(x_i))/\eps}.
$$
 This claim follows from Proposition~\ref{pr.magic}, Proposition~\ref{pr.mass} below together with  Theorem~\ref{th.cap}.  
\smallskip

\item[(G2)] For every compact subset $\mathscr K'$ of $\mathscr W_i^*$ and every $\delta>0$, one has $\sup_{y\in\mathscr K'}u(y)\le e^{(2H_i+\delta)/\eps}$ for $\eps>0$ small enough. This a consequence of  \cite[Chapter~4, Theorem 4.1]{FW} applied on the  connected component $\mathscr U'$ of $\{f<f(z_*)-\iota'\}$ which contains $x_i$ and $\mathscr K'$ (for $\iota'>0$ small enough, say $\iota'\in (0,f(z_*)-\max_{\mathscr K'}f)$). Take indeed $\mathscr U':=\mathscr W_i^*\cap\{f<f(z_*)-\iota\}$.  See the first step below for more details when the set $\mathscr K$ is considered instead of an arbitrary compact set $\mathscr K'$ of $\mathscr W_i^*$. 
\end{enumerate}

\underline{Step 1.} The domain $\mathscr U$.
\smallskip

We argue as in (G2) above to construct a suitable domain $\mathscr U$ with closure included in $\mathscr W_i^*$ and which  contains $\mathscr K$. 
Because $\mathscr K$ is a compact subset of $\mathscr W_i^*$, one has $\max_{\mathscr K}f<f(z_*)$. Let $\iota>0$ be such that $\max_{\mathscr K}f\le f(z_*)-2\iota$ and $r_\star<f(z_*)-\iota-f(x_i)$. Then, we define:
$$
\mathscr U:=\mathscr W_i^*\cap\{f<f(z_*)-\iota\}.
$$
Then, we have  $\mathscr K\subset\mathscr U$ and $\bar{\mathscr C}_i(r_\star)\subset\mathscr U$ (recall \eqref{eq.Cistar}). Moreover, $f\le f(z_*)-\iota$ on $\bar{\mathscr U}$, and $\mathscr W_i^*$ is relatively closed in $\{f<f(z_*)\}$. Thus, $\bar{\mathscr U}\subset\mathscr W_i^*$ and $\partial\mathscr U\subset\{f=f(z_*)-\iota\}$ (note that $\partial\mathscr U= \mathscr W_i^*\cap\{f=f(z_*)-\iota\}$). In particular, $x_i$ is the only critical point of $f$ in $\bar{\mathscr U}$, and $\bar{\mathscr U}\cap\mathscr B_j(r)=\emptyset$ because $\mathscr B_j(r)\subset\mathscr W_j^*$.
\smallskip

\underline{Step 2.} A Lyapunov estimate in $\mathscr U\setminus\mathscr C_i(r_\star/2)$.
\smallskip

The compact set $\bar{\mathscr U}\setminus\mathscr C_i(r_\star/2)$ contains no critical point of $f$. Thus, there is $c_\iota>0$ such that $|\nabla f|^2\ge c_\iota$ on this set. Recall that by definition, we have $J_i=f-f(x_i)$. Recall also  $|\Delta f|\le2C_0$ on $\R^n$ (see (F1) above). Arguing as  in \eqref{eq.LJi}, one has, for all $\eps>0$ small enough:
$$
\Lg J_i\le C_0\eps-c_\iota\le-\tfrac{c_\iota}2 \ \text{and}\ \Lg e^{J_i/\eps}\le\eps^{-1}e^{J_i/\eps}\big(C_0\eps-\tfrac{c_\iota}2\big)\le0\quad\text{on }\mathscr U\setminus\mathscr C_i(r_\star/2).
$$
Let $\sigma^\star_i:=\tau_{\bar{\mathscr C}_i(r_\star/2)}\wedge\tau_{\partial\mathscr U}$ and $x\in\mathscr K$. Then, as in the proof of (F1), we get that (recall \eqref{eq.K*}):
$$
\left\{
\begin{aligned}
&\Eb_x[\sigma^\star_i]\le\frac{2\sup_{\mathscr K_*}J_i}{c_\iota}=:C_\iota,\\
&e^{(f(z_*)-\iota-f(x_i))/\eps}\,\Pb_x\big[\tau_{\partial\mathscr U}<\tau_{\bar{\mathscr C}_i(r_\star/2)}\big]\le e^{J_i(x)/\eps}\le e^{(f(z_*)-2\iota-f(x_i))/\eps}.
\end{aligned}
\right.
$$
Consequently, one deduces that for all $x\in\mathscr K$:
$$
\mathbf p(x):=\Pb_x\big[\tau_{\partial\mathscr U}<\tau_{\bar{\mathscr C}_i(r_\star/2)}\big]\le e^{-\iota/\eps}.
$$
Let us mention that  a very similar bound was obtained  in the proof of \cite[Proposition 5]{Ne21} in the reversible case $\ell=0$, with a different method based on integrations by parts and Gagliardo-Nirenberg interpolation inequalities (see also \cite{DF78}). Here, the Lyapunov techniques give it directly, without assuming reversibility of the process.
\smallskip

\underline{Step 3.} End of the proof of Proposition \ref{pr.pointsK}. 
\smallskip

By Step~1, the continuous process $X$ started from $x\in\mathscr K$ has to cross $\partial\mathscr U$ before reaching the closed ball $\mathscr B_j(r)$. Thus,  we have $\sigma^\star_i\le\tau_{\partial\mathscr U}<\tau_{\mathscr B_j(r)}$ and $\tau_{\mathscr B_j(r)}=\sigma^\star_i+\tau_{\mathscr B_j(r)}\circ\theta_{\sigma^\star_i}$. By the strong Markov property at $\sigma$, one has
$$
u(x)=\Eb_x[{\sigma^\star_i}]+\Eb_x\big[u(X_{\sigma^\star_i})\,\mathbf 1_{\{X_{\sigma^\star_i}\in\bar{\mathscr C}_i(r_\star/2)\}}\big]+\Eb_x\big[u(X_{\sigma^\star_i})\,\mathbf 1_{\{X_{\sigma^\star_i}\in\partial\mathscr U\}}\big].
$$
We now consider the three terms above:
\begin{itemize}
\item[\textbf -] By Step~2 and (G1), we have that $0\le\Eb_x[\sigma^\star_i]\le C_\iota=o(\mathbf E^\eps_{i,j})$ as $\eps\to 0$.
\smallskip

\item[\textbf -] The event $\{X_{\sigma^\star_i}\in\bar{\mathscr C}_i(r_\star/2)\}$ has probability $1-\mathbf p(x)\ge1-e^{-\iota/\eps}$ by Step 2. In addition,  on  this event, $u(X_{\sigma^\star_i})=(1+o(1))\mathbf E^\eps_{i,j}$ thanks to  Proposition~\ref{pr.points}.
\smallskip

\item[\textbf -] The event $\{X_{\sigma^\star_i}\in\partial\mathscr U\}$ is very unlikely and has indeed  probability $\mathbf p(x)\le e^{-\iota/\eps}$ by Step 2. 

Let $\delta\in(0,\iota/2)$. By (G2) with $\mathscr K'  =\partial\mathscr U$ together with  (G1), one then has $u(X_{\sigma^\star_i})\le e^{(2H_i+\delta)/\eps}\le e^{2\delta/\eps}\mathbf E^\eps_{i,j}$ on this event, for $\eps>0$ small enough. Thus, the last term $\Eb_x[u(X_{\sigma^\star_i})\,\mathbf 1_{\{X_{\sigma^\star_i}\in\partial\mathscr U\}}]$ is at most $e^{(2\delta-\iota)/\eps}\mathbf E^\eps_{i,j}=o(\mathbf E^\eps_{i,j})$.
\end{itemize}
Therefore, one has  uniformly in $x\in\mathscr K$ and in teh limit $ \eps\to 0$:
$$
(1-e^{-\iota/\eps})(1+o(1))\mathbf E^\eps_{i,j}\le u(x)\le C_\iota+(1+o(1))\mathbf E^\eps_{i,j}+e^{(2\delta-\iota)/\eps}\mathbf E^\eps_{i,j}. 
$$
Both   bounds above are $(1+o(1))\mathbf E^\eps_{i,j}$. This end the proof of   the proposition.
\end{proof}


\subsection{Proof of Theorem~\ref{th.main}}\label{sec.proofmain}

\begin{proof}[Proof of Theorem~\ref{th.main}]
Let $\{i,j\}=\{1,2\}$. By (G1) in the proof of Proposition \ref{pr.pointsK}, one has: $$
\begin{aligned}
\Eb_{\nu^*_{\mathscr A_i^\eps,\mathscr B_j(r)}}[\tau_{\mathscr B_j(r)}]
&=(1+o(1))\,\frac{2\pi}{\nu_*}\sqrt{\frac{|\det\Hz|}{\det\mathscr H(x_i)}}\;\frac{c_i}{R_0(z_*)}\;e^{2(f(z_*)-f(x_i))/\eps}.
\end{aligned}
$$
 By \eqref{eq.ratioR0}, we have that $c_i/R_0(z_*)=1/\Psi_i^\star$. Finally,  thanks to  Proposition~\ref{pr.pointsK}, one has   uniformly in $x\in\mathscr  K\subset \mathscr W_i^*$ and when $\eps\to 0$: 
$$\Eb_x[\tau_{\mathscr B_j(r)}]=(1+o(1))\,\Eb_{\nu^*_{\mathscr A_i^\eps,\mathscr B_j(r)}}[\tau_{\mathscr B_j(r)}].$$ 
This gives \eqref{eq.EK}. The proof of the  Theorem~\ref{th.main} is complete. 
\end{proof}



\appendix
\section{Technical results on the cylinder}\label{sec.app}


We prove here technical results used in the proofs of Proposition~\ref{pr.capid} and Lemmas~\ref{le.Q12} and \ref{le.bdry}, in order not to disturb the reading. We use the notation of Section~\ref{sec.cylinder}. Recall that $\mathscr M^\eps=\A-\dv\ell$ (see above \eqref{eq.dirQ}), that $\tau_*$ is the exit time of $\mathscr C_*(\delta_t,\delta_w)$ by $Z$ (see \eqref{eq.Zproc} and \eqref{eq.cylinder}), and that $\mathcal E_s:=\exp(-\int_0^s\dv\ell(Z_r)\,dr)$ (see \eqref{eq.c3}).  
In Lemma~\ref{le.ballDir}, Proposition~\ref{pr.dirQ} and \ref{pr.C1Q}, $\eps>0$ is fixed. In Proposition~\ref{pr.gradQ}, which provides bounds on $\nabla\mathbf Q_1^\eps$ and $\nabla\mathbf Q_2^\eps$ up to the boundary of $\mathscr C_*(\delta_t,\delta_w)$, including its edges, the constants are uniform in $\eps$. Lemma~\ref{le.extsphere} states that $\mathscr C_*(\delta_t,\delta_w)$ satisfies a uniform exterior sphere condition, including  its edges. Finally, Lemma~\ref{le.IPP} justifies the integrations by parts in the proof of Proposition~\ref{pr.capid}, on domains which are not Lipschitz in general.


\subsection{Solvability of the Dirichlet problem in the cylinder}


\begin{lemma}\label{le.ballDir}
Assume \hyp{(A)} and fix $\eps>0$.
For every $x\in\R^n$, there is $r_x>0$ such that, for every $r\in(0,r_x]$ and every continuous function $\phi$ on $\partial\mathscr B(x,r)$, there is a solution $v\in C^\infty(\mathscr B(x,r))\cap C(\bar{\mathscr B}(x,r))$ of
\begin{equation}\label{eq.ballDir}
\mathscr M^\eps v=0\ \text{ in }\mathscr B(x,r),\qquad v=\phi\ \text{ on }\partial\mathscr B(x,r).
\end{equation}
\end{lemma}

\begin{proof}
When $-\dv\ell\le0$, this is \cite[Theorems~6.13 and 6.17]{GT}. We remove this sign condition by a classical change of unknown function (in the spirit of \cite[p.~48, Item (ii)]{BNV}, see also \cite[p. 72-73]{PW}). Let $\psi(y):=1-K|y-x|^2$, with $K>0$ to be chosen. For $v=\psi w$, we have $\A(\psi w)=\psi\,\A w+w\,\A\psi+\eps\nabla\psi\cdot\nabla w$. Thus, if $\psi>0$, one has:
$$
\mathscr M^\eps(\psi w)=\psi\,\tilde{\mathscr M}^\eps w \ \text{ and } \    \tilde{\mathscr M}^\eps w:=\A w+\eps\nabla\log\psi\cdot\nabla w+\frac{\mathscr M^\eps\psi}{\psi}\,w .
$$
Moreover, because $\nabla\psi=-2K(y-x)$ and $\Delta\psi=-2Kn$, we have on $\bar{\mathscr B}(x,r)$:
$$
\mathscr M^\eps\psi=-K\eps n+2K(\nabla f+\ell)\cdot(y-x)-(\dv\ell)\psi\le-K\eps n+CKr+C .
$$
Choosing $K>0$ large (e.g. $K\varepsilon n=4C$) and then $r>0$ small (e.g. $Cr\le {\varepsilon n}/{2}$ and $Kr^2\le 1/2$), one obtains that  $\psi\ge\frac12$ and $\mathscr M^\eps\psi<0$ on $\bar{\mathscr B}(x,r)$. Then, because  $\tilde{\mathscr M}^\eps$ is uniformly elliptic, with smooth coefficients on $\bar{\mathscr B}(x,r)$ and a negative zeroth order coefficient $\mathscr M^\eps\psi/\psi$. By \cite[Theorems~6.13 and 6.17]{GT}, there is $w\in C^\infty(\mathscr B(x,r))\cap C(\bar{\mathscr B}(x,r))$ with $\tilde{\mathscr M}^\eps w=0$ in $\mathscr B(x,r)$ and $w=\phi/\psi$ on $\partial\mathscr B(x,r)$. Then,   $v:=\psi w$ solves \eqref{eq.ballDir}.
\end{proof}

\begin{proposition}\label{pr.dirQ}
Assume \hyp{(A)}, and let $\eps>0$ be small enough so that \eqref{eq.Cmom} holds.
Let $\varphi$ be a continuous function on $\partial\mathscr C_*(\delta_t,\delta_w)$, and let $u(x):=\Eb_x[\mathcal E_{\tau_*}\varphi(Z_{\tau_*})]$ for $x\in\bar{\mathscr C}_*(\delta_t,\delta_w)$. Then, $u$ is the unique solution in $C^2(\mathscr C_*(\delta_t,\delta_w))\cap C(\bar{\mathscr C}_*(\delta_t,\delta_w))$ of \eqref{eq.dirQ}, and it is smooth in $\mathscr C_*(\delta_t,\delta_w)$.
\end{proposition}

Proposition \ref{pr.dirQ} is the analogue of \cite[Theorems~4.7 and 4.9]{CZ}, where the case of the Brownian motion is treated and when  the  Schr\"odinger  potential is H\"older continuous.
For the Brownian motion and without zeroth order term, we refer to~\cite[Chapter 4]{KS} and \cite[Section 7]{LeG}, see also   \cite[Theorem~2.3.1]{Fre}.   
We  provide a  the proof of Proposition \ref{pr.dirQ} because the process $Z$ has a   drift and the zeroth order term $-\dv\ell$ has no sign, which is not covered by these references.

\begin{proof} 
 Recall that $\tau_*<\infty$ almost surely and that, by \eqref{eq.Cmom}, one has:
\begin{equation}\label{eq.appmom}
\sup_{x\in\mathscr C_*(\delta_t,\delta_w)}\Eb_x\Big[e^{2\int_0^{\tau_*}|\dv\ell(Z_s)|\,ds}\Big]\le C .  
\end{equation}
Note that  this implies in particular that $u$ is bounded because $|u|\le C\sup|\varphi|$. We emphasize that \eqref{eq.appmom} is needed here, since $-\dv\ell$ has no sign.
\smallskip

\underline{Step 1.} $u$ solves the equation.
\smallskip

  We first show that $u$ is continuous in $\mathscr C_*(\delta_t,\delta_w)$. Let $K$ be a compact subset of $\mathscr C_*(\delta_t,\delta_w)$ and $s>0$. By the Markov property at time $s$, for $y\in K$, one has:
\begin{equation}\label{eq.decu}
u(y)=\Eb_y\big[\mathcal E_s\,u(Z_s)\,\mathbf 1_{\{s<\tau_*\}}\big]+\Eb_y\big[\mathcal E_{\tau_*}\varphi(Z_{\tau_*})\,\mathbf 1_{\{\tau_*\le s\}}\big].
\end{equation}
By the Cauchy-Schwarz inequality and \eqref{eq.appmom}, we deduce that he second term in \eqref{eq.decu} is bounded by $C\sup|\varphi|\,\Pb_y[\tau_*\le s]^{1/2}\le C\sup|\varphi|\Pb_y[\sup_{r\le s}|Z_r-y|\ge{\rm dist}(K,\partial\mathscr C_*)]^{1/2}$, which tends to $0$ as $s\to0$, uniformly in $y\in K$, since the drift of $Z$ is globally Lipschitz\footnote{There are many ways to prove it, such as e.g. a Lyapnuov type argument as in \cite{GLNW} or with Gronwall's lemma and Doob's inequality.}. Moreover, because the function  $u$ is bounded and $\dv\ell$ is bounded on $\bar{\mathscr C}_*(\delta_t,\delta_w)$, the first term  in \eqref{eq.decu} is continuous in $y$, by the strong Feller property of the semigroup of $Z$ killed at $\tau_*$, with the bounded Feynman-Kac weight $\mathcal E_s$  (see \cite[Section~2.1]{GLNW}, and \cite[Theorem~2.2]{CZ} for the Brownian motion).  Therefore, $u$ is a uniform limit on $K$ of continuous functions, and is thus continuous on $K$.
\smallskip

Let now $x\in\mathscr C_*(\delta_t,\delta_w)$, let $r\in(0,r_x]$ be such that $\bar{\mathscr B}(x,r)\subset\mathscr C_*(\delta_t,\delta_w)$, where $r_x>0$
 is given by Lemma~\ref{le.ballDir}, and let $\sigma_r$ be the exit time of $\mathscr B(x,r)$ for the process  $Z$. Let $v$ be the solution of \eqref{eq.ballDir} with $\phi=u$ on $\partial\mathscr B(x,r)$, which is continuous, by the previous analysis. 
Consider $y\in\mathscr B(x,r)$. Note that a.s. $u(Z_{\sigma_r})=v(Z_{\sigma_r})$ since $Z_{\sigma_r}\in\partial\mathscr B(x,r)$. Thanks to  the strong Markov property at $\sigma_r$,  we have $u(y)=\Eb_y[\mathcal E_{\sigma_r} u(Z_{\sigma_r})]$. In addition, for $r'\in(|y-x|,r)$ and $t\ge0$, using It\^o's formula, one deduces $v(y)=\Eb_y[\mathcal E_{\sigma_{r'}\wedge t}\,v(Z_{\sigma_{r'}\wedge t})]$. We  let $t\to+\infty$ and then $r'\uparrow r$. Note that one can use the dominated convergence theorem because $\sigma_{r'}\le\tau_*<\infty$ a.s. and $|\mathcal E_{\sigma_{r'}\wedge t}\,v(Z_{\sigma_{r'}\wedge t})|\le\|v\|_\infty\,e^{\int_0^{\tau_*}|\dv\ell(Z_s)|\,ds}$, which is integrable by \eqref{eq.appmom}. We therefore get
$$
u(y)=\Eb_y\big[\mathcal E_{\sigma_r}\,u(Z_{\sigma_r})\big]=\Eb_y\big[\mathcal E_{\sigma_r}\,v(Z_{\sigma_r})\big]=v(y).
$$
Thus $u=v$ on $\mathscr B(x,r)$. Consequently, $u$ is smooth  in $\mathscr B(x,r)$ and solves $\mathscr M^\eps u=0$ in $\mathscr B(x,r)$.
\smallskip

\underline{Step 2.} Regularity of the boundary points. 
\smallskip

The open set  $\mathscr C_*(\delta_t,\delta_w)$ satisfies the Zaremba's cone condition~\cite[Definition 4.2.18 and Remark 4.2.20]{KS}. For that reason,   all its boundary points are regular, that is, $\Pb_x\big[\inf\{t>0,\ Z_t\notin\bar{\mathscr C}_*(\delta_t,\delta_w)\}=0\big]=1$ for every $x\in\partial\mathscr C_*(\delta_t,\delta_w)$. For the   Brownian motion, this follows from \cite[Theorem~4.2.19]{KS}  or~\cite[Theorem Lemma 7.9]{LeG}. This extends to the process $Z$, since, for every $T>0$, the laws of $Z(x)$ and of $x+\sqrt\eps B$ on $C([0,T], \mathbb R^n)$ are equivalent by the Girsanov theorem\footnote{See \cite[Theorem~3.5.1 and Corollary 3.5.16]{KS} or \cite[Chapter~7, Theorems~1.1 and 3.1]{Fri75}.}, the drift of $Z$ being globally Lipschitz by \hyp{(A2)}. 
Indeed, by Girsanov's formula, $\Pb_x\big[\inf\{t>0,\ Z_t\notin\bar{\mathscr C}_*(\delta_t,\delta_w)\}=0\big]>0$, and thus $\Pb_x\big[\inf\{t>0,\ Z_t\notin\bar{\mathscr C}_*(\delta_t,\delta_w)\}=0\big]=1$ by Blumenthal's zero-one law (the process $Z$ is Feller \cite[Theorem 8.7]{LeG}). 
  Consequently, for every $x_0\in\partial\mathscr C_*(\delta_t,\delta_w)$ and $s>0$,
\begin{equation}\label{eq.regtau}
\lim_{x\to x_0}\Pb_x[\tau_*>s]=0 .
\end{equation}
This holds for the Brownian motion by \cite[Theorem~4.2.12]{KS} and this extends to $Z$ by the Girsanov theorem.
\smallskip

\underline{Step 3}. Continuity up to the boundary.
\smallskip

We use similar arguments as those used in~\cite[Chapter 4.2.B]{KS} (see also the proof of  \cite[Theorem 7.18]{LeG}) that we adapt to our setting.    Let $x_0\in\partial\mathscr C_*(\delta_t,\delta_w)$ and $x_k\to x_0$ with $x_k\in\bar{\mathscr C}_*(\delta_t,\delta_w)$. We claim that $Z_{\tau_*}\to x_0$ in probability under $\Pb_{x_k}$.  To this end, consider $M:=\sup_{\mathscr V_*}|\nabla f+\ell|$. 
Let $\eta>0$ and $s>0$ with $Ms<\eta/4$. For every $k\ge 1$ large enough, $|x_k-x_0|<\eta/2$. Then because  $|Z_r-x_k|\le Mr+\sqrt\eps|B_r|\le Ms+\sqrt\eps\sup_{r'\le s}|B_{r'}|$ for $r\le s\wedge\tau_*$, we deduce that:
$$
\Pb_{x_k}\big[|Z_{\tau_*}-x_0|\ge\eta\big]\le\Pb_{x_k}[\tau_*>s]+\Pb\Big[\sqrt\eps\sup_{r\le s}|B_r|\ge\eta/4\Big].
$$
Letting $k\to\infty$, using \eqref{eq.regtau}, and then $s\to0$, we get the claim. We now write
$$
|u(x_k)-\varphi(x_0)|\le\sup|\varphi|\,\Eb_{x_k}\big[|\mathcal E_{\tau_*}-1|\big]+\Eb_{x_k}\big[|\varphi(Z_{\tau_*})-\varphi(x_0)|\big].
$$
For the first term, $|\mathcal E_{\tau_*}-1|\le e^{\|\dv\ell\|_\infty\tau_*}-1$, which tends to $0$ in probability under $\Pb_{x_k}$ by \eqref{eq.regtau}. Moreover, $|\mathcal E_{\tau_*}-1|^2\le2\,\mathcal E_{\tau_*}^2+2$ is bounded in $L^1(\Pb_{x_k})$ uniformly in $k$ by \eqref{eq.appmom}. therefore,  $|\mathcal E_{\tau_*}-1|$ is thus uniformly integrable, and the first term therefore tends to $0$. On the other hand, since $\varphi$ is continuous and bounded and $Z_{\tau_*}\to x_0$ in probability under $\Pb_{x_k}$,  one has  $\Eb_{x_k}[|\varphi(Z_{\tau_*})-\varphi(x_0)|]\to0$.

In conclusion, we have proved that  $u\in C(\bar{\mathscr C}_*(\delta_t,\delta_w))$, $u=\varphi$ on $\partial\mathscr C_*(\delta_t,\delta_w)$, $u$ is smooth within ${\mathscr C}_*(\delta_t,\delta_w)$ and satisfies there $\mathscr M_\eps u=0$.
\smallskip

\underline{Step 4.} Uniqueness.
\smallskip

  Let $\tilde u\in C^2(\mathscr C_*(\delta_t,\delta_w))\cap C(\bar{\mathscr C}_*(\delta_t,\delta_w))$ be a solution of \eqref{eq.dirQ}, let $(\mathscr U_m)_m$ be an increasing sequence of smooth domains with $\bar{\mathscr U}_m\subset\mathscr C_*(\delta_t,\delta_w)$ exhausting $\mathscr C_*(\delta_t,\delta_w)$, and let $\tau_m$ be the exit time of $\mathscr U_m$ by $Z$. Thanks to It\^o's formula applied to $\mathcal E_s\,\tilde u(Z_s)$ up to $\tau_m$, one has  $\tilde u(x)=\Eb_x[\mathcal E_{\tau_m}\tilde u(Z_{\tau_m})]$. Since $\tau_m\uparrow\tau_*$, $\tilde u$ is continuous on $\bar{\mathscr C}_*(\delta_t,\delta_w)$ and $|\mathcal E_{\tau_m}\tilde u(Z_{\tau_m})|\le\sup|\tilde u|\,e^{\int_0^{\tau_*}|\dv\ell(Z_s)|ds}$, which is integrable by \eqref{eq.appmom}, dominated convergence gives $\tilde u(x)=\Eb_x[\mathcal E_{\tau_*}\varphi(Z_{\tau_*})]=u(x)$. This shows uniqueness. The proof of the proposition  is complete. 
\end{proof}

\subsection{The functions $\mathbf Q_i^\eps$ are $C^1$ up to the boundary of the cylinder}
Recall that by Lemma \ref{le.Q12}(a),  $\mathbf Q_1^\eps$ and $\mathbf Q_2^\eps$  are smooth in ${\mathscr C_*}(\delta_t,\delta_w)$ and continuous up to its boundary. 
We improve on this regularity result.  

 \begin{proposition}\label{pr.C1Q} 
 Assume \hyp{(A)}. Then, $\mathbf Q_1^\eps$ and $\mathbf Q_2^\eps$  are $C^1$ up to   $\partial {\mathscr C_*}(\delta_t,\delta_w)$.  In addition, 
  we have for every $i=1,2$:
\begin{equation}\label{eq.GC1}
\mathbf Q_i^\eps/R^\eps \in C^\infty( {\mathscr C}_*(\delta_t,\delta_w))\quad  \text{ and } \quad  \mathbf Q_i^\eps/R^\eps \in C^1(\bar{\mathscr C}_*(\delta_t,\delta_w)).
\end{equation} 
 \end{proposition}
 
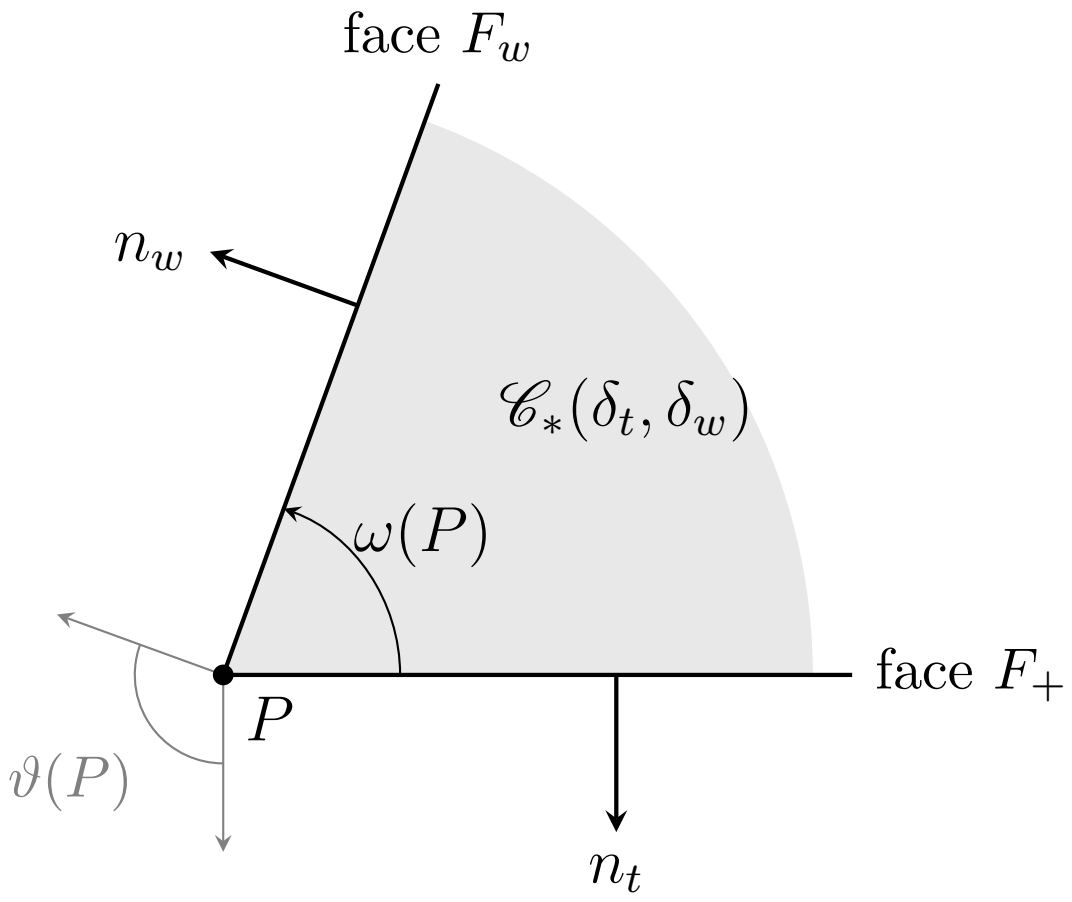
\begin{figure}[ht]
\centering
\begin{tikzpicture}[scale=1.3]
 
  \def\om{70}
  \fill[gray!18] (0,0) -- (3,0) arc (0:\om:3) -- cycle;
  \draw[thick] (0,0) -- (3.2,0) node[right] {\small face $F_+$};
  \draw[thick] (0,0) -- ({3.2*cos(\om)},{3.2*sin(\om)}) node[above] {\small face $F_w$};
 
  \draw[->,>=stealth] (0.9,0) arc (0:\om:0.9);
  \node at ({1.24*cos(\om/2)},{1.24*sin(\om/2)}) {$\omega(P)$};
 
  \draw[->,>=stealth,thick] (2,0) -- (2,-0.8) node[below] {$n_t$};
  \draw[->,>=stealth,thick] ({2*cos(\om)},{2*sin(\om)}) -- ({2*cos(\om)-0.8*sin(\om)},{2*sin(\om)+0.8*cos(\om)}) node[left] {$n_w$};
 
  \draw[->,>=stealth,gray] (0,0) -- (0,-0.9);
  \draw[->,>=stealth,gray] (0,0) -- ({-0.9*sin(\om)},{0.9*cos(\om)});
  \draw[gray] ({0.45*cos(\om+90)},{0.45*sin(\om+90)}) arc ({\om+90}:270:0.45);
  \node[gray] at ({0.95*cos((\om+90+270)/2)},{0.95*sin((\om+90+270)/2)}) {\small $\vartheta(P)$};
  \fill (0,0) circle (1.5pt) node[below right] {$P$};
  \node at (2.05,1.35) {$\mathscr C_*(\delta_t,\delta_w)$};
\end{tikzpicture}
\caption{The section of $\mathscr C_*(\delta_t,\delta_w)$ near an edge point $P\in F_+\cap F_w$, in the plane orthogonal to the edge (shaded). The angle $\omega(P)$ of \cite{Az80} is the opening angle of this sector, measured on the side of the domain, and $\omega(P)=\pi-\vartheta(P)$, where $\vartheta(P)$ is the angle between the outward unit normals $n_t$ and $n_w$ (grey, translated to $P$).}
\label{fig.angle}
\end{figure}

 \begin{proof}
 We start with the first assertion. 
The set  $\partial\mathscr C_*(\delta_t,\delta_w)$ consists of the interiors of the faces $F_\pm$ and $F_w$, and of the edges $F_\pm\cap F_w$ (see \eqref{eq.cylinder} and  Figure \ref{fig.cylinder}). Note that the boundary data $\theta^\star R^\eps$ of $\mathbf Q_1^\eps$ is continuous on $\partial\mathscr C_*(\delta_t,\delta_w)$ and smooth on each face, since $\theta^\star$ is equal to $1$ on $F_+$, to $0$ on $F_-$, and to $\theta\circ t$ on $F_w$.
\smallskip

\begin{itemize}
\item[\textbf 1.] Near a point of the interior of a face, the boundary and the boundary data are smooth. Hence, the function  $\mathbf Q_1^\eps$ is smooth up to the boundary there, by local boundary Schauder estimates \cite[Lemma~6.18]{GT}.
\smallskip

  \item[\textbf 2.] Near an edge of $\mathscr C_*(\delta_t,\delta_w)$, say for instance $F_+\cap F_w$, the faces $F_+$ and $F_w$ are parts of the smooth hypersurfaces $\{t=\delta_t\}$ and $\{|w|_{Q_*}=\delta_w\}$.  Because  moreover $F_+\cap F_-=\emptyset$, we are in the setting of \cite{Az80}. In \cite{Az80}, the angle $\omega(P)$ at $P\in F_+\cap F_w$ is by definition the angle, on the side of the domain, between the tangent hyperplanes to the two faces at $P$, after the principal part of the operator at $P$ has been transformed to canonical form (this angle does not depend on this transformation). Here, the principal part of $\mathscr M^\eps$ is $\frac\eps2\Delta$, which is transformed to canonical form by a simple dilation, and dilations preserve angles. Therefore, $\omega(P)$ is the Euclidean opening angle of the  domain $\{y,\ n_t\cdot y<0,\ n_w\cdot y<0\}$, where $n_t:=\nabla t(P)/|\nabla t(P)|$ and $n_w:=\nabla|w|_{Q_*}(P)/|\nabla|w|_{Q_*}(P)|$ are the outward unit normals  to the   two faces , see  Figure \ref{fig.angle}. 
  Considering this  domain in the plane spanned by $n_t$ and $n_w$, which is orthogonal to the edge,  one has  $\omega(P)=\pi-\vartheta(P)$, where $\vartheta(P)\in[0,\pi]$ is the angle between the vectors  $n_t$ and $n_w$. Since $(t,w)$ are coordinates and $w(P)\neq0$, $n_t$ and $n_w$ are not collinear, which gives $\vartheta(P)\in(0,\pi)$, and thus $\omega(P)<\pi$. Moreover, the coefficients of the operator $\mathscr M^\eps$ are smooth, and the boundary data $\theta^\star R^\eps=(\theta\circ t)R^\eps$ of $\mathbf Q_1^\eps$ on the cylinder is the restriction of a smooth function. It  is thus  continuous on $\partial\mathscr C_*(\delta_t,\delta_w)$ and smooth up to the edges on each face.  Then, using  \cite[Theorem~1]{Az80}, one deduces that  $\mathbf Q_1^\eps\in C^{1,\nu-1}$ up to the edges for some $\nu\in(1,2)$ (see \cite[Theorem~1]{Az81} for an improved value of $\nu$).
  \end{itemize}
  This proves the first assertion in Proposition \ref{pr.C1Q}.
  For the second one, we use the first assertion in Proposition \ref{pr.C1Q}  together with the fact that  $R^\eps$ and $\mathbf Q_i$ are smooth over $\mathbb R^n$  and $\mathscr C_*(\delta_t,\delta_w)$ respectively, and  that $R^\eps$ is lower bounded in a neighborhood of $\bar{\mathscr C}_*(\delta_t,\delta_w)$ (as it is continuous and positive).   
  The proof of the proposition is complete. 
 \end{proof}

\subsection{Schauder-type estimates on $\mathbf Q_i^\eps$}

Recall  \eqref{eq.Q12} for the definitions of $\mathbf Q_i^\eps$, $i=1,2$. 
In addition, thanks to  Proposition \ref{pr.C1Q},  for every $i=1,2$, the function $\mathbf Q_i^\eps$ is $C^1$ on $\bar{\mathscr C}_*(\delta_t,\delta_w)$  and  it is smooth in the open set ${\mathscr C}_*(\delta_t,\delta_w)$ (see Lemma \ref{le.Q12}(a)). 

 \begin{proposition}\label{pr.gradQ}
Assume \hyp{(A)}. Then, there exists a constant $C>0$ such that, for every  $\eps>0$ small enough, the following holds for all $i\in\{1,2\}$.
\begin{enumerate}
\item[(a)] $|\nabla\mathbf Q_i^\eps|\le C\eps^{-1}$ on  $\bar{\mathscr C}_*(\delta_t,\delta_w)$.
\smallskip

\item[(b)] Let $x_0\in\bar{\mathscr C}_*(\delta_t,\delta_w)$. Assume that one of the following conditions holds:
\smallskip

\begin{itemize}
\item[(b1)] ${\rm dist}(x_0,\partial\mathscr C_*(\delta_t,\delta_w))\ge\eps$,
\smallskip

\item[(b2)] $\mathbf Q_i^\eps=0$ on $\partial\mathscr C_*(\delta_t,\delta_w)\cap\mathscr B(x_0,5\eps)$.
\end{itemize}
Then, one has:
$$
|\nabla\mathbf Q_i^\eps(x_0)|\le C\eps^{-1}\sup_{\mathscr C_*(\delta_t,\delta_w)\cap\mathscr B(x_0,5\eps)}\mathbf Q_i^\eps .
$$
\end{enumerate}
\end{proposition}
Note that if $\partial\mathscr C_*(\delta_t,\delta_w)\cap\mathscr B(x_0,5\eps)=\emptyset$, then ${\rm dist}(x_0,\partial\mathscr C_*(\delta_t,\delta_w))\ge5\eps\ge\eps$, so that (b1) holds.

Let us mention that if $\partial\mathscr C_*(\delta_t,\delta_w)$ were smooth, Item (a) in Proposition~\ref{pr.gradQ} would follow directly from the boundary Schauder estimate \cite[Corollary~6.7]{GT}, applied at the scale $\eps$ after a local flattening of the boundary. Here, the set $\partial\mathscr C_*(\delta_t,\delta_w)$ has edges $F_\pm\cap F_w$, where \cite[Corollary~6.7]{GT} does not apply. However, $\mathscr C_*(\delta_t,\delta_w)$ satisfies a uniform exterior sphere condition, including at the edges (see Lemma \ref{le.extsphere}). The idea  then consists in using   the barrier \cite[Eq.~(6.45)]{GT} associated with this condition. It  gives a Lipschitz bound at the boundary when combined with interior Schauder estimates. le su also emphasize that a barrier built from an exterior cone condition \cite[Problem~6.3]{GT} would only give a H\"older bound, which is not sufficient here.


We start with the following lemma.

\begin{lemma}\label{le.extsphere} Assume \hyp{(A)}.
Then, the  cylinder $\mathscr C_*(\delta_t,\delta_w)$ (see \eqref{eq.cylinder}) satisfies a uniform exterior sphere condition, namely, there is $r_0>0$ such that every $x_b\in\partial\mathscr C_*(\delta_t,\delta_w)$, including the points of the edges, lies on the boundary of a ball of radius $r_0$ which does not meet $\mathscr C_*(\delta_t,\delta_w)$.
\end{lemma}

\begin{proof} 
For ease of notation, we set $g(x):=|w(x)|_{Q_*}$ for $x\in\mathscr V_*$. Note that $g$ is smooth on $\mathscr V_*\cap\{w\neq0\}$. In addition,  there exists a constant  $c_0>0$ such that
$$
|\nabla g|=\frac{|({\rm Jac}\, w)^T Q_*w|}{|w|_{Q_*}}\ge c_0\ \text{ on }\mathscr V_*\cap\{w\neq0\}.
$$
To see this note that  $|Q_*w|/|w|_{Q_*}$ is bounded from below by a positive constant and the matrix $({\rm Jac}\, w)^T$ is injective on $T_*$, uniformly on the set $\bar{\mathscr V}_*$.
In addition, $|\nabla t|\ge\sigma_-$ on $\mathscr V_*$ by Lemma~\ref{le.coord}(b). We then set $\sigma_0:=\min(\sigma_-,c_0)>0$. With this choice, we have that  $|\nabla f_*|\ge\sigma_0$ on $\mathscr V_*$  if $f_*=\pm t$, and on $\mathscr V_*\cap\{w\neq0\}$ if $f_*=g$.

Now pick $x_b\in\partial\mathscr C_*(\delta_t,\delta_w)$. We have $t(x_b)=\pm\delta_t$ or $g(x_b)=\delta_w$. We then  take $f_*=\pm t$ if $t(x_b)=\pm\delta_t$ and   $f_*=g$  if $f_*(x_b)=\delta_w$ (at the edges, we choose one).   Moreover, because $\bar{\mathscr C}_*(\delta_t,\delta_w)\subset\mathscr V_*$ is a compact set (recall the discussion just after \eqref{eq.choice}) and $w$ is Lipschitz on $\mathscr V_*$, one deduces that there exist constants $M_0>0$ and $r_0>0$ (which are both independent of $x_b$) such that $\bar{\mathscr B}(x_b,2r_0)\subset\mathscr V_*$, $|w|_{Q_*}\ge\delta_w/2$ on $\bar{\mathscr B}(x_b,2r_0)$ if $f_*=g$, and $|\nabla^2f_*|\le M_0$ on $\bar{\mathscr B}(x_b,2r_0)$. Up to reducing the radius $r_0>0$, these conditions still hold, and in addition $M_0r_0<\sigma_0$.
Consider $\nu(x_b):=\nabla f_*(x_b)/|\nabla f_*(x_b)|$ and $x=x_b+r_0\nu(x_b)+h$ with $|h|<r_0$. Then, setting  $s:=r_0+\nu(x_b)\cdot h>0$, we have $|x-x_b|^2= r_0^2+2r_0 \nu(x_b)\cdot h+|h|^2  <2r_0s$. In addition, thanks to the Taylor's formula, one deduces that (note that $\nabla f_*(x_b)\cdot(x-x_b)= |\nabla f_*(x_b)|s$):
$$
f_*(x)-f_*(x_b)\ge|\nabla f_*(x_b)|\,s-\tfrac{M_0}2|x-x_b|^2>(\sigma_0-M_0r_0) >0.
$$
As a result, one gets that $\mathscr B(x_b+r_0\nu(x_b),r_0)\subset\{f_*>f_*(x_b)\}$. The proof is complete because $\mathscr B(x_b+r_0\nu(x_b),r_0)$ does not meet $\mathscr C_*(\delta_t,\delta_w)\subset\{f_*<f_*(x_b)\}$, and $x_b$ lies on its boundary.
\end{proof}

We now prove Proposition~\ref{pr.gradQ}. 

\begin{proof}(Proposition~\ref{pr.gradQ})
In this proof, the constant  $C>0$ denotes a constant which may change from line to line, and which depends only on $n$, $f$, $\ell$, $\theta$, $\delta_t$ and $\delta_w$, but not on $\eps$, on $i\in\{1,2\}$, nor on the points $x_b$, $x_0$ and $x$ that we considere below.
\smallskip

\underline{Preliminaries}. 
\smallskip

 We collect three facts that we will need.
\begin{itemize}
\item[(P1)] $0\le\mathbf Q_i^\eps\le R^\eps\le C$ on $\bar{\mathscr C}_*(\delta_t,\delta_w)$, by Lemmas~\ref{le.Q12}(a) and \ref{le.integr}(a).
\smallskip

\item[(P2)]  
Recall that    $\theta^\star=\theta\circ t$ on $\partial\mathscr C_*(\delta_t,\delta_w)$ (see \eqref{eq.thetastar}). Note  that the function $\theta\circ t$ is actually well defined and smooth on $\bar{\mathscr V}_*$. Furthermore, by  Lemma~\ref{le.Q12}(a), one has that $\mathbf Q_i^\eps=\hat\varphi_i$ on $\partial\mathscr C_*(\delta_t,\delta_w)$ where:
$$
\hat\varphi_1:=(\theta\circ t)\,R^\eps \ \text{ and  }\ \hat\varphi_2:=(1-\theta\circ t)\,R^\eps  .
$$
The boundary data of $\mathbf Q_1^\eps$ and $\mathbf Q_2^\eps$ are thus the restrictions to $\partial\mathscr C_*(\delta_t,\delta_w)$ of the smooth functions $\hat\varphi_1$ and $\hat\varphi_2$, which are defined on $\bar{\mathscr V}_*$ (which is a neighborhood of $\bar{\mathscr C}_*(\delta_t,\delta_w)$, see indeed the lines after \eqref{eq.choice}).
Recall that  $R^\eps$ solves the equation  $\mathscr M^\eps R^\eps=0$ on $\R^n$ (where $\mathscr M^\eps=\A-\dv\ell$) and is bounded over  $\bar{\mathscr V}_*$.  Take   $x_0\in\mathscr N_*$ where  $\mathscr N_*$ is a fixed compact neighborhood of $\bar{\mathscr C}_*(\delta_t,\delta_w)$ whose closure in included in the open set $\mathscr V_*$.   Note that for every $\eps>0$ small enough   (say  $2\eps<  {\rm dist }(\mathscr N_*,\mathbb R^n\setminus\mathscr V_*)$),  $\mathscr B(x_0,2\eps)\subset \mathscr V_*$.  
Then, thanks to  the interior Schauder estimates   \cite[Theorem~6.2]{GT} applied to the function  $\tilde R^\eps(y):=R^\varepsilon(x_0+\varepsilon y)$ in $\mathscr B(0,2)$, one obtains that  $|\nabla^jR^\eps|\le C\eps^{-j}$ on $\mathscr N_*$  and for any $j\in\{0,1,2\}$. Since $\theta\circ t$ is smooth and does not depend on $\eps$, we thus get on $\mathscr N_*$ (and thus on $\bar{\mathscr C}_*(\delta_t,\delta_w)$): 
$$
|\nabla^j\hat\varphi_i|\le C\eps^{-j},\ \  j\in\{0,1,2\}.
$$

\item[(P3)] The cylinder $\mathscr C_*(\delta_t,\delta_w)$ satisfies a uniform exterior sphere condition, with some radius $r_0>0$ (see Lemma~\ref{le.extsphere}). We assume that $\eps\le\min(r_0,1)$. 
\end{itemize}
\medskip

\underline{Step 1.}  The rescaled equation near a boundary point.
\smallskip

  Let $x_b\in\partial\mathscr C_*(\delta_t,\delta_w)$. Set also:
$$
\tilde{\mathbf Q}_i^\eps(z):=\mathbf Q_i^\eps(x_b+\eps z),\qquad z\in\tilde\Omega:=\{z\in\R^n,\ x_b+\eps z\in\mathscr C_*(\delta_t,\delta_w)\}.
$$
Multiplying the equation $\mathscr M^\eps\mathbf Q_i^\eps=0$ by $\eps$, we get $\tilde L\tilde{\mathbf Q}_i^\eps=0$ in $\tilde\Omega$, where:
$$
\left\{
\begin{aligned}
\tilde L&: =\tilde L_0+\tilde c(z),\\
\tilde L_0&: = \frac12\Delta_z+\tilde b(z)\cdot \nabla_z ,\\
\tilde b(z)&: =-(\nabla f+\ell)(x_b+ \eps z),\\
\tilde c(z)&:=-\eps\,(\dv\ell)( x_b+\eps z).
\end{aligned}
\right.
$$
On $\mathscr B(0,4)$, we have $|\tilde b|\le B$ and $|\tilde c|\le C\eps$, where $B>0$ does not depend on $\eps$ and $x_b$. 
By (P3), applied at the point $x_b$ and rescaled by $\eps$, there exist  $y_0\in\R^n$ and $\rho_\eps:=r_0/\eps\ge1$ such that $|y_0|=\rho_\eps$ and $\mathscr B(y_0,\rho)\cap\tilde\Omega=\emptyset$. Consider  $y:=y_0/\rho_\eps$. Then, one has  $|y|=1$ and $|y-y_0|=\rho_\eps-1$. For $z\in\mathscr B(y,1)$, we have that $|z-y_0|\le|z-y|+|y-y_0|<1+(\rho_\eps-1)=\rho_\eps$, i.e.  $\mathscr B(y,1)\subset\mathscr B(y_0,\rho_\eps)$. Consequently, we obtain:
\begin{equation}\label{eq.extball}
\mathscr B(y,1)\cap\tilde\Omega=\emptyset,\qquad |y|=1.
\end{equation}
Therefore,  $\mathscr B(y,1)$ is an exterior ball at $0\in\partial\tilde\Omega$, whose radius does not depend on $\eps>0$ and $x_b$ (see Figure~\ref{fig.extball} for a schematic representation).
\smallskip

\begin{figure}[ht]
\centering
\begin{tikzpicture}[scale=0.75]
  \fill[gray!12] plot[domain=-4.8:4.8,samples=80] (\x,{-0.08*\x*\x}) -- (4.8,-4.6) -- (-4.8,-4.6) -- cycle;
  \begin{scope}
    \clip (0,0) circle (4);
    \fill[gray!35] plot[domain=-4.8:4.8,samples=80] (\x,{-0.08*\x*\x}) -- (4.8,-4.6) -- (-4.8,-4.6) -- cycle;
  \end{scope}
  \begin{scope}
    \clip plot[domain=-4.8:4.8,samples=80] (\x,{-0.08*\x*\x}) -- (4.8,-4.6) -- (-4.8,-4.6) -- cycle;
    \draw[densely dotted,thick] (0,0) circle (4);
  \end{scope}
  \draw[thick] plot[domain=-4.8:4.8,samples=80] (\x,{-0.08*\x*\x});
  \node at (0,-2.6) {$\tilde\Omega_4$};
  \node at (-4.2,-3.9) {$\tilde\Omega$};
  \node[right] at (4.8,-1.84) {$\partial\tilde\Omega$};
  \node[right] at (3,-3.1) {\small $\partial\mathscr B(0,4)$};
  \draw[dashed] (0,2.6) circle (2.6);
  \fill (0,2.6) circle (1.5pt) node[below] {$y_0$};
  \draw[->,>=stealth,gray] (0,2.6) -- ({2.6*cos(35)},{2.6+2.6*sin(35)}) node[midway,above left,black] {\small $\rho_\eps=r_0/\eps$};
  \draw[thick] (0,1) circle (1);
  \fill (0,1) circle (1.5pt) node[right] {$y$};
  \draw[->,>=stealth,gray] (0,1) -- (-1,1) node[midway,above,black] {\small $1$};
  \fill (0,0) circle (2pt) node[below=2pt] {$0$};
  \node at (1.75,1.6) {\small $\mathscr B(y,1)$};
  \node[left] at (-2.3,4.6) {\small $\mathscr B(y_0,\rho_\eps)$};
\end{tikzpicture}
\caption{The exterior balls at $0\in\partial\tilde\Omega$ in Step 1: $\mathscr B(y_0,\rho_\eps)$ (dashed), given by (P3), and $\mathscr B(y,1)\subset\mathscr B(y_0,\rho_\eps)$ (solid), whose radius does not depend on $\eps$. Dark grey: the set $\tilde\Omega_4=\tilde\Omega\cap\mathscr B(0,4)$ of Step 2, bounded by $\partial\tilde\Omega$ and $\partial\mathscr B(0,4)$ (dotted).}
\label{fig.extball}
\end{figure}
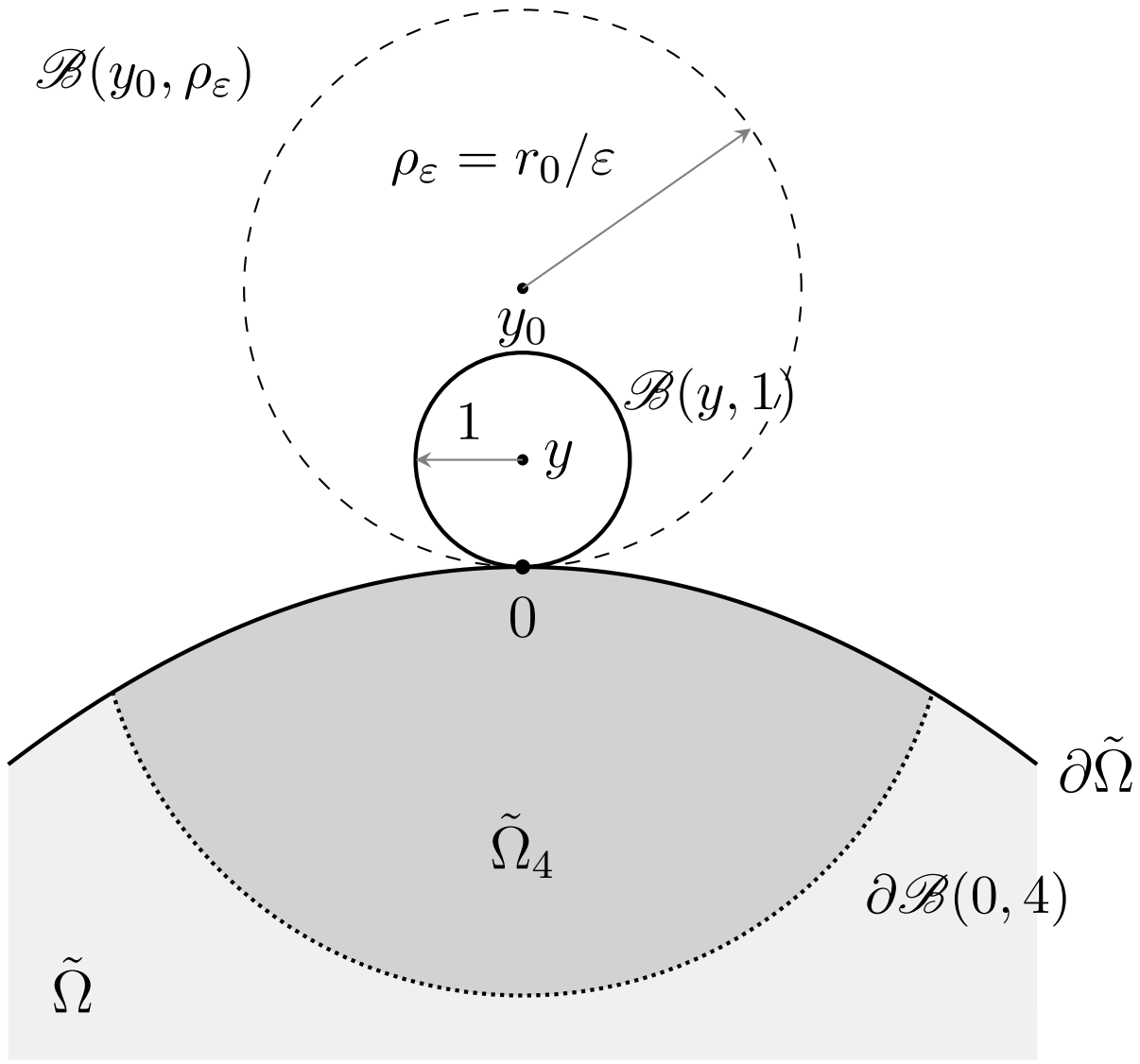

\underline{Step 2.} A Lipschitz bound at the boundary. 
\smallskip

 We use the barrier function $W$ of \cite[Eq.~(6.45)]{GT} at $0$, for the operator $\tilde L_0$, which has no zeroth order term, in $\tilde\Omega_4:=\tilde\Omega\cap\mathscr B(0,4)$, which is given by:
$$
W(z):=\tau\big(1-|z-y|^{-\sigma}\big),
$$
where $y$ is given  by \eqref{eq.extball}. Let $r:=|z-y|$ on $\tilde\Omega_4$. Note that  $1\le r\le5$ on $\tilde\Omega_4$. By the  computations following \cite[Eq.~(6.45)]{GT}, there exist $\tau,\sigma>0$  which only depend   on the  dimension $n$ and $B$ (e.g. take $\sigma=n+10B$ and and then $\tau=5^{\sigma+2}/\sigma$), such that  $\tilde L_0W\le-1$ in $\tilde\Omega_4$. Moreover, we have $W(0)=0$, $W\ge0$ on $\bar{\tilde\Omega}_4$ (because $r^{-\sigma}\le1$ there),  and $W\ge w_0:=\tau(1-3^{-\sigma})>0$ on  $\partial\mathscr B(0,4)\cap\bar{\tilde\Omega}$ (since $r\ge3$ on this set).  Since $r-1\le|z|$, one deduces that 
\begin{equation}\label{eq.Wup}
W(z)\le\tau\sigma(r-1)\le\tau\sigma|z|,\quad \forall z\in\bar{\tilde\Omega}_4 .
\end{equation}
The first inequality above is obtained by the mean value theorem on $[1,r]$ with the  function 
$\varphi(r)=1-r^{-\sigma}$ for  $r\ge1$ (for which $\varphi'(r)=\sigma r^{-\sigma-1}\le\sigma$). 
Set 
$$\tilde\varphi(z):=\hat\varphi_i(x_b+\eps z).$$
We now compare $v:=\tilde{\mathbf Q}_i^\eps-\tilde\varphi$ with a multiple of $W$, as in \cite[Remarks~1 to 3 after Lemma~6.12]{GT}. By (P2), $v=0$ on $\partial\tilde\Omega\cap\mathscr B(0,4)$. Moreover, since $\tilde L\tilde{\mathbf Q}_i^\eps=0$ and the derivatives of order $j\le2$ of $\tilde\varphi$ are bounded by (P2), we have, using also (P1):
$$
|v|\le C \ \text{ and } \ |\tilde L_0v|=|\tilde c\,\tilde{\mathbf Q}_i^\eps+\tilde L_0\tilde\varphi|\le C\quad\text{on }\tilde\Omega_4 .
$$
Let 
$$
K_1:=\max\Big(\sup_{\tilde\Omega_4}|\tilde L_0v|,\ \sup_{\tilde\Omega_4}|v|/w_0\Big).
$$
Then, the function  $u_\pm:=K_1W\pm v\in C^2(\tilde\Omega_4)\cap C^0(\bar{\tilde\Omega}_4)$ satisfies $u_\pm\ge0$ on $\partial\tilde\Omega_4$ and $\tilde L_0u_\pm\le0$ in $\tilde\Omega_4$. Since $\tilde L_0$ has no zeroth order term, thanks to  the weak maximum principle \cite[Theorem~3.1]{GT}, we get that: 
$$
\inf_{\tilde\Omega_4}u_\pm=\inf_{\partial\tilde\Omega_4}u_\pm\ge0 .
$$
 Consequently, one has $|v|\le K_1W$ in $\tilde\Omega_4$. Since $v(0)=0$, we get with \eqref{eq.Wup} that $|\tilde{\mathbf Q}_i^\eps(z)-\tilde{\mathbf Q}_i^\eps(0)|\le|v(z)|+|\tilde\varphi(z)-\tilde\varphi(0)|\le C|z|$. Since $|z|=|x-x_b|/\eps$ for $x=x_b+\eps z$, this implies that:
\begin{equation}\label{eq.Lipb}
|\mathbf Q_i^\eps(x)-\mathbf Q_i^\eps(x_b)|\le C\eps^{-1}|x-x_b|, \  \ \ \forall   x\in\mathscr C_*(\delta_t,\delta_w)\cap\mathscr B(x_b,4\eps).
\end{equation}
If moreover $\mathbf Q_i^\eps=0$ on $\partial\mathscr C_*(\delta_t,\delta_w)\cap\mathscr B(x_b,4\eps)$, we take $v:=\tilde{\mathbf Q}_i^\eps$ instead, and we set $\tilde m_4:=\sup_{\tilde\Omega_4}\tilde{\mathbf Q}_i^\eps$. Then,  $v=0$ on $\partial\tilde\Omega\cap\mathscr B(0,4)$, $\sup_{\tilde\Omega_4}|v|=\tilde m_4$ since $\tilde{\mathbf Q}_i^\eps\ge0$, and $|\tilde L_0v|=|\tilde c\,\tilde{\mathbf Q}_i^\eps|\le C\tilde m_4$ on $\tilde\Omega_4$. Thus, we have  $K_1\le\max(C,1/w_0)\,\tilde m_4$. The weak maximum principle implies  in this case that  $\tilde{\mathbf Q}_i^\eps(z)\le C|z|\,\tilde m_4$ on $\tilde\Omega_4$. Since $\tilde{\mathbf Q}_i^\eps(0)=0$ and $\tilde m_4=\sup_{\mathscr C_*(\delta_t,\delta_w)\cap\mathscr B(x_b,4\eps)}\mathbf Q_i^\eps$, we get
\begin{equation}\label{eq.Lipb0}
\mathbf Q_i^\eps(x)\le C\eps^{-1}|x-x_b|\sup_{\mathscr C_*(\delta_t,\delta_w)\cap\mathscr B(x_b,4\eps)}\mathbf Q_i^\eps ,\  \ \ \forall x\in\mathscr C_*(\delta_t,\delta_w)\cap\mathscr B(x_b,4\eps).
\end{equation}
Note that the constants $C$ in \eqref{eq.Lipb} and \eqref{eq.Lipb0} are independent of $\eps>0$ and $x_b\in \partial\mathscr C_*(\delta_t,\delta_w)$ (indeed $\tau$, $\sigma$, $w_0$, and the bounds on $\tilde b$, $\tilde c$, and $\tilde\varphi$ do not depend on them). 
\smallskip

\underline{Step 3.} The gradient at interior points. 
\smallskip

 We now turn the Lipschitz bounds  \eqref{eq.Lipb} and \eqref{eq.Lipb0}.   To this end, we use the interior the Schauder estimates at the scale $\eps$   far from the boundary and at the scale of the distance to the boundary near it.  In this step, we prove (a) and (b) at every point $x_0$ of the open set $\mathscr C_*(\delta_t,\delta_w)$. Let $x_0\in\mathscr C_*(\delta_t,\delta_w)$, and consider the quantities:
$$
d_0:={\rm dist}(x_0,\partial\mathscr C_*(\delta_t,\delta_w))>0 \ \text{ and } \  m_{5\eps}(x_0):=\sup_{\mathscr C_*(\delta_t,\delta_w)\cap\mathscr B(x_0,5\eps)}\mathbf Q_i^\eps .
$$
We distinguish two cases, according to whether $x_0$ is far from or close to the boundary of $\mathscr C_*(\delta_t,\delta_w)$.
\begin{itemize}
\item[(i)] Assume that $d_0\ge\eps$. Then, $\bar{\mathscr B}(x_0,\eps/2)\subset\mathscr C_*(\delta_t,\delta_w)$. Let $\tilde u(z):=\mathbf Q_i^\eps(x_0+\tfrac\eps2z)$ for $z\in\bar{\mathscr B}(0,1)$. Multiplying $\mathscr M^\eps\mathbf Q_i^\eps=0$ by $\eps/4$, we get
$$
\tfrac12\Delta_z\tilde u-\tfrac12(\nabla f+\ell)\big(x_0+\tfrac\eps2z\big)\cdot\nabla_z\tilde u-\tfrac\eps4(\dv\ell)\big(x_0+\tfrac\eps2z\big)\,\tilde u=0\qquad\text{in }\mathscr B(0,1),
$$
whose coefficients are bounded in $C^1(\bar{\mathscr B}(0,1))$. Using the interior Schauder estimate \cite[Theorem~6.2]{GT}, we deduce that  $|\nabla_z\tilde u(0)|\le C\sup_{\mathscr B(0,1)}|\tilde u|$, i.e.
$$
|\nabla\mathbf Q_i^\eps(x_0)|\le C\eps^{-1}\sup_{\mathscr B(x_0,\eps/2)}\mathbf Q_i^\eps .
$$
Since $0\le\mathbf Q_i^\eps\le C$ by (P1), this gives (a) at $x_0$. Moreover, $\mathscr B(x_0,\eps/2)\subset\mathscr C_*(\delta_t,\delta_w)\cap\mathscr B(x_0,5\eps)$, and thus $\sup_{\mathscr B(x_0,\eps/2)}\mathbf Q_i^\eps\le m_{5\eps}(x_0)$. Since the condition $d_0\ge\eps$ means that (b1) holds at $x_0$, one gets that   (b) holds  at $x_0$ in this case.
\smallskip

\item[(ii)] Assume that $d_0<\eps$. Note that (b1) does not hold in this case. Let $x_b\in\partial\mathscr C_*(\delta_t,\delta_w)$ with $|x_0-x_b|=d_0$. We use the interior Schauder estimate at the scale $d_0$ on $\mathscr B(x_0,d_0/2)$, whose closure is contained in $\mathscr C_*(\delta_t,\delta_w)$. To this end, we set 
$$
\tilde u(z):=\mathbf Q_i^\eps\big(x_0+\tfrac{d_0}2z\big)-\mathbf Q_i^\eps(x_b), \  \ \text{ for }  z\in\bar{\mathscr B}(0,1).
$$
Multiplying $\mathscr M^\eps\mathbf Q_i^\eps=0$ by $d_0^2/(4\eps)$ and writing $x_z:=x_0+\frac{d_0}2z$, we deduce that:
\begin{equation}\label{eq.rescd0}
\begin{aligned}
\tfrac12\Delta_z\tilde u-\tfrac{d_0}{2\eps}(\nabla f+\ell)(x_z)\cdot\nabla_z\tilde u&-\tfrac{d_0^2}{4\eps}(\dv\ell)(x_z)\,\tilde u\\
&=\tfrac{d_0^2}{4\eps}(\dv\ell)(x_z)\,\mathbf Q_i^\eps(x_b)\qquad\text{in }\mathscr B(0,1).
\end{aligned}
\end{equation}
Since $d_0<\eps$, the coefficients of \eqref{eq.rescd0} are bounded in $C^1(\bar{\mathscr B}(0,1))$ by a constant independent of $\eps\in (0,1]$, $d_0$($\in (0,1)$) and $x_0$. In the same way, the right-hand side of \eqref{eq.rescd0} is bounded in $C^1(\bar{\mathscr B}(0,1))$ by $Cd_0^2\eps^{-1}|\mathbf Q_i^\eps(x_b)|\le Cd_0\,|\mathbf Q_i^\eps(x_b)|$. Moreover, every point of $\mathscr B(x_0,d_0/2)$ lies at distance at most $3d_0/2<4\eps$ from $x_b$, and thus: 
\begin{equation}\label{eq.inclu-B}
\mathscr B(x_0,d_0/2)\subset\mathscr C_*(\delta_t,\delta_w)\cap\mathscr B(x_b,4\eps).
\end{equation}
\begin{itemize}
\item[\textbf -] Proof of (a) at $x_0$. By \eqref{eq.Lipb} and \eqref{eq.inclu-B}, we have
$$
\sup_{\mathscr B(0,1)}|\tilde u|=\sup_{x\in\mathscr B(x_0,d_0/2)}|\mathbf Q_i^\eps(x)-\mathbf Q_i^\eps(x_b)|\le C\eps^{-1}d_0 .
$$
The interior Schauder estimate \cite[Theorem~6.2]{GT} then implies that
$$
|\nabla_z\tilde u(0)|\le C\Big(\sup_{\mathscr B(0,1)}|\tilde u|+d_0\,|\mathbf Q_i^\eps(x_b)|\Big)\le C\big(\eps^{-1}d_0+d_0\big)\le C\eps^{-1}d_0 ,
$$
where we used $|\mathbf Q_i^\eps(x_b)|\le C$ (see (P1)) and $\eps\le1$. Since $\nabla\mathbf Q_i^\eps(x_0)=\frac2{d_0}\nabla_z\tilde u(0)$, we get $|\nabla\mathbf Q_i^\eps(x_0)|\le\frac2{d_0}\,C\eps^{-1}d_0=2C\eps^{-1}$. This gives exaclty is (a) at $x_0$.
\smallskip

\item[\textbf -] Proof of (b) at $x_0$ under (b2). Since $\mathscr B(x_b,4\eps)\subset\mathscr B(x_0,5\eps)$, assumption (b2) implies that $\mathbf Q_i^\eps=0$ on $\partial\mathscr C_*(\delta_t,\delta_w)\cap\mathscr B(x_b,4\eps)$, which is the assumption of \eqref{eq.Lipb0}. In particular, we have $\mathbf Q_i^\eps(x_b)=0$. Hence, we have that  $\tilde u(z)=\mathbf Q_i^\eps(x_0+\frac{d_0}2z)$, and in addition, the right-hand side of \eqref{eq.rescd0} vanishes. Set:
$$m_{4\eps}(x_b):=\sup_{\mathscr C_*(\delta_t,\delta_w)\cap\mathscr B(x_b,4\eps)}\mathbf Q_i^\eps\le m_{5\eps}(x_0).$$
 Since $\mathscr B(x_0,d_0/2)\subset\mathscr C_*(\delta_t,\delta_w)\cap\mathscr B(x_b,4\eps)$ (see \eqref{eq.inclu-B}), \eqref{eq.Lipb0} gives $\sup_{\mathscr B(0,1)}|\tilde u|\le C\eps^{-1}d_0\,m_{4\eps}(x_b)$ (recall $|x-x_b|\le 3d_0/2$ for $x\in\mathscr B(x_0,d_0/2)$). In addition, because  the right-hand side of \eqref{eq.rescd0} vanishes, thanks to the  interior Schauder estimate, on gets $|\nabla_z\tilde u(0)|\le C\sup_{\mathscr B(0,1)}|\tilde u|\le C\eps^{-1}d_0\,m_{4\eps}(x_b)$, and thus
\begin{equation}\label{eq.gradmb}
|\nabla\mathbf Q_i^\eps(x_0)|\le C\eps^{-1}m_{4\eps}(x_b)\le C\eps^{-1}m_{5\eps}(x_0) .
\end{equation}
Let us mention that  this argument only uses the fact  that $\mathbf Q_i^\eps=0$ on $\partial\mathscr C_*(\delta_t,\delta_w)\cap\mathscr B(x_b,4\eps)$, and implies   the first inequality in \eqref{eq.gradmb}, i.e. it gives $|\nabla\mathbf Q_i^\eps(x_0)|\le C\eps^{-1}m_{4\eps}(x_b)$.
\end{itemize}
\end{itemize}
\smallskip

\underline{Step 4.} Conclusion: extension to $\bar{\mathscr C}_*(\delta_t,\delta_w)$. 
\smallskip

 By Step 3, Items (a) and (b) hold at every point of $\mathscr C_*(\delta_t,\delta_w)$. Recall that $\mathbf Q_i^\eps$ is $C^1$ up to $\partial\mathscr C_*(\delta_t,\delta_w)$ (see  indeed   Proposition~\ref{pr.C1Q}). In particular, $\nabla\mathbf Q_i^\eps$ is continuous on $\bar{\mathscr C}_*(\delta_t,\delta_w)$.
\begin{itemize}
\item[\textbf -] Extension of (a). Since $|\nabla\mathbf Q_i^\eps|\le C\eps^{-1}$ on $\mathscr C_*(\delta_t,\delta_w)$, this bound extends to $\bar{\mathscr C}_*(\delta_t,\delta_w)$ by continuity.
\smallskip

\item[\textbf -] Extension of (b). Let $x_0\in\partial\mathscr C_*(\delta_t,\delta_w)$. Then,  (b1) does not hold, and for that reason we thus assume (b2). Let $x_0'\in\mathscr C_*(\delta_t,\delta_w)$ such that  $|x_0'-x_0|<\eps/2$. Consider a point  $x_b'\in\partial\mathscr C_*(\delta_t,\delta_w)$ such that $|x_0'-x_b'|={\rm dist}(x_0',\partial\mathscr C_*(\delta_t,\delta_w))$. Then,  $|x_b'-x_0'| \le|x_0'-x_0|$ (indeed $x_0\in\partial\mathscr C_*(\delta_t,\delta_w)$).  Consequently, one has
$$
|x_b'-x_0|\le|x_b'-x_0'|+|x_0'-x_0|\le2|x_0'-x_0|<\eps.
$$ 
As a result, we have  $\mathscr B(x_b',4\eps)\subset\mathscr B(x_0,5\eps)$. Therefore, by (b2), $\mathbf Q_i^\eps=0$ on $\partial\mathscr C_*(\delta_t,\delta_w)\cap\mathscr B(x_b',4\eps)$. Since ${\rm dist}(x_0',\partial\mathscr C_*(\delta_t,\delta_w))\le|x_0'-x_0|<\eps$, the proof of (b) in case (ii) of Step 3 applies at $x_0'$ (instead of $x_0$), see more precisely the discussion just after \eqref{eq.gradmb}, and one has:
$$
|\nabla\mathbf Q_i^\eps(x_0')|\le C\eps^{-1}\sup_{\mathscr C_*(\delta_t,\delta_w)\cap\mathscr B(x_b',4\eps)}\mathbf Q_i^\eps\le C\eps^{-1}\sup_{\mathscr C_*(\delta_t,\delta_w)\cap\mathscr B(x_0,5\eps)}\mathbf Q_i^\eps .
$$
Letting $x_0'\to x_0$ and using the continuity of $\nabla\mathbf Q_i^\eps$, we get (b) at $x_0$. Indeed, take $x_0'(k)\in\mathscr C_*$ such that  $x_0'(k)\to x_0$ as $k\to +\infty$. We have for every $k\ge 0$ large enough  $|x_0'(k)-x_0|<\eps/2$. Then  we  apply the  bound and let $k\to +\infty$ to deduce the desired result, i.e. Item (b) when (b2) holds.
\end{itemize}
The proof of Proposition \ref{pr.gradQ} is complete.
\end{proof}



\subsection{Validity of the integration by parts over the    sets $\mathscr U_1$, $\mathscr U_2$, and $\mathscr U_+$ in \eqref{eq.cap-a2}}

We prove a lemma which is used in the proof of Proposition \ref{pr.capid} to perform an integration by parts in \eqref{eq.cap-a2}. 


\begin{lemma}\label{le.IPP} Assume \hyp{(A)}.
Let $\mathscr U\subset\R^n$ be a bounded open set and let $\mathbf F:\bar{\mathscr U}\to\R^n$.
\begin{enumerate}
\item[(a)] Assume that $\mathbf F\in C^1(\bar{\mathscr U})$ and that every $x\in\partial\mathscr U\cap\mathrm{supp}\,\mathbf F$ has an open neighborhood $\mathscr N_x$ such that $\mathscr U\cap\mathscr N_x=\Omega_x\cap\mathscr N_x$ for some Lipschitz domain $\Omega_x$. Then, it holds that: 
\begin{equation}\label{eq.IPP}
\int_{\mathscr U}\dv \mathbf F\,dx=\int_{\partial\mathscr U}\mathbf F\cdot n_{\mathscr U}\,d\sigma ,
\end{equation}
where $n_{\mathscr U}$ is the outward unit normal to $\mathscr U$.  
\smallskip

\item[(b)] Assume that $\mathbf F\in C^1(\mathscr C_*(\delta_t,\delta_w))\cap C^0(\bar{\mathscr C}_*(\delta_t,\delta_w))$ and that $\dv \mathbf F$ is bounded on $\mathscr C_*(\delta_t,\delta_w)$. Then, it holds that: 
$$
\int_{\mathscr C_*(\delta_t,\delta_w)}\dv \mathbf F\,dx=\int_{\partial\mathscr C_*(\delta_t,\delta_w)}\mathbf F\cdot n_{\mathscr C_*}\,d\sigma .
$$
\end{enumerate}
\end{lemma}

In Lemma~\ref{le.IPP}(a), $\mathscr U$ is only assumed to be open. For that reason, $n_{\mathscr U}$ may not be defined on the whole boundary $\partial\mathscr U$. However, by assumption, $\partial\mathscr U\cap\mathrm{supp}\,\mathbf F$ is covered by   finitely many pieces of Lipschitz boundaries. It thus has finite surface measure,   and $n_{\mathscr U}$ is defined $\sigma$-almost everywhere on it, thanks  to the  Rademacher's theorem. Since $\mathbf F=0$ on the rest of $\partial\mathscr U$, the right-hand side of \eqref{eq.IPP} is understood as an integral over $\partial\mathscr U\cap\mathrm{supp}\,\mathbf F$. In Lemma~\ref{le.IPP}(b), $n_{\mathscr C_*}$ is defined on $\partial\mathscr C_*(\delta_t,\delta_w)$, except on its edges, which have zero surface measure.

\begin{proof}
(a) We use a  partition of unity. Let $\mathscr K_\mathbf F:=\mathrm{supp}\,\mathbf F\subset \bar{\mathscr U}$, which is compact. By compactness, $\mathscr K_\mathbf F$ is covered by $\mathscr N_0:=\mathscr U$ and finitely many neighborhoods $\mathscr N_1,\dots,\mathscr N_N$ as in the statement, with corresponding Lipschitz domains $\Omega_1,\dots,\Omega_N$. Let $\psi_0,\dots,\psi_N\in C^\infty_c(\R^n)$ be such that 
$$\mathrm{supp}\,\psi_j\subset\mathscr N_j \ \text{ and } \ \sum_{j=0}^N\psi_j=1 \text{ on } \mathscr K_\mathbf F.$$
 Then, we have  $\mathbf F=\sum_{j=0}^N\psi_j\mathbf \mathbf F$ on $\bar{\mathscr U}$. The vector field  $\psi_0\mathbf \mathbf F$ is $C^1$ with compact support in $\mathscr U$,  and thus   $\int_{\mathscr U}\dv(\psi_0\mathbf \mathbf F)\,dx=0$ and $\psi_0\mathbf \mathbf F=0$  on $\partial\mathscr U$. For $j\ge1$, $\psi_j\mathbf \mathbf F$ is  supported in $\mathscr N_j$, where $\mathscr U=\Omega_j$, $\partial\mathscr U=\partial\Omega_j$ and $n_{\mathscr U}=n_{\Omega_j}$. Thus, by the divergence theorem on the Lipschitz domain $\Omega_j$, ones  has: 
$$
\int_{\mathscr U}\dv(\psi_j\mathbf \mathbf F)\,dx=\int_{\Omega_j}\dv(\psi_j\mathbf \mathbf F)\,dx=\int_{\partial\Omega_j}\psi_j\mathbf \mathbf F\cdot n_{\Omega_j}\,d\sigma=\int_{\partial\mathscr U}\psi_j\mathbf \mathbf F\cdot n_{\mathscr U}\,d\sigma .
$$
Summing over $j\in\{0,\dots,N\}$  then implies  \eqref{eq.IPP}.

\smallskip

(b)  Let $\Psi$ be the inverse of the diffeomorphism $x\in\mathscr V_*\mapsto(t(x),w(x))$ of Lemma~\ref{le.coord} (see also \eqref{eq.cylinder} and Figure~\ref{fig.cylinder}). For $s\in(0,\delta_w)$ (recall that $\delta_w\le\delta_t$), we consider $\mathscr C_s:=\mathscr C_*(\delta_t-s,\delta_w-s)$, and then define:
$$
\Psi_s:=\Psi\circ\mathbf M_s\circ\Psi^{-1},\qquad \mathbf M_s(t,w):=\Big(\frac{\delta_t-s}{\delta_t}\,t,\ \frac{\delta_w-s}{\delta_w}\,w\Big).
$$
The map $\Psi_s$ is a diffeomorphism from $\bar{\mathscr C}_*(\delta_t,\delta_w)$ onto $\bar{\mathscr C}_s$ and it maps each face of $\mathscr C_*(\delta_t,\delta_w)$ onto the corresponding face of $\mathscr C_s$. In addition,   $\Psi_s\to{\rm id}$ in $C^1(\bar{\mathscr C}_*(\delta_t,\delta_w))$ as $s\to0$. Since $\bar{\mathscr C}_s\subset\mathscr C_*(\delta_t,\delta_w)$, we have $\mathbf F\in C^1(\bar{\mathscr C}_s)$. Moreover, $\mathscr C_s$ is a Lipschitz domain, as the image by the smooth diffeomorphism $\Psi$ of a bounded convex open set, which has a Lipschitz boundary \cite[Corollary~1.2.2.3]{Gri}, and since the Lipschitz property is equivalent to the uniform cone condition \cite[Theorem~1.2.2.2]{Gri}, which is preserved by $C^1$ diffeomorphisms. Consequently, we obtain that:
\begin{equation}\label{eq.eq=s}
\int_{\mathscr C_s}\dv \mathbf F\,dx=\int_{\partial\mathscr C_s}\mathbf F\cdot n_{\mathscr C_s}\,d\sigma=\int_{\partial\mathscr C_*(\delta_t,\delta_w)}(\mathbf F\cdot n_{\mathscr C_s})\circ\Psi_s\,J_s\,d\sigma ,
\end{equation}
where $J_s$ is the Jacobian of $\Psi_s$ restricted to the faces of $\mathscr C_*(\delta_t,\delta_w)$.
When $s\to0$, the left-hand side in \eqref{eq.eq=s} tends to $\int_{\mathscr C_*(\delta_t,\delta_w)}\dv \mathbf F\,dx$ by dominated convergence, since $\dv \mathbf F$ is assumed to be bounded.  
Note that 
$$n_{\mathscr C_s}(\Psi_s(x))=\frac{D\Psi_s(x)^{-T}n_{\mathscr C_*}(x)}{|D\Psi_s(x)^{-T}n_{\mathscr C_*}(x)|} \ \text{ and }  \ J_s(x)=|\det D\Psi_s(x)|\,|D\Psi_s(x)^{-T}n_{\mathscr C_*}(x)| .$$
On ${\rm int}\,F_\pm$ and ${\rm int}\,F_w$ (i.e. the faces of $\mathscr C_*(\delta_t,\delta_w)$ without their edges), $J_s\to1$ and $n_{\mathscr C_s}\circ\Psi_s\to n_{\mathscr C_*}$ uniformly as $s\to 0^+$. Indeed, one has $\Psi_s\to{\rm id}$ in $C^1(\bar{\mathscr C}_*(\delta_t,\delta_w))$ (and thus $D\Psi_s\to I$ uniformly on $\bar{\mathscr C}_*(\delta_t,\delta_w)$ as $s\to 0^+$). Finally, $\mathbf F\circ\Psi_s\to \mathbf F$ uniformly on $\partial\mathscr C_*(\delta_t,\delta_w)$, since $\mathbf F$ is uniformly continuous on the compact set $\bar{\mathscr C}_*(\delta_t,\delta_w)$. Moreover,  the edges $F_\pm\cap F_w$ of $\mathscr C_*(\delta_t,\delta_w)$ are smooth compact submanifolds of  dimension $n-2$. Indeed they are the images by $\Psi$ of the sets $\{\pm\delta_t\}\times\{|w|_{Q_*}=\delta_w\}$. Thus,  they have zero surface measure.
Therefore,  we finally deduce that the right-hand side in \eqref{eq.eq=s}  tends to $\int_{\partial\mathscr C_*(\delta_t,\delta_w)}\mathbf F\cdot n_{\mathscr C_*}\,d\sigma$. The proof of the lemma is complete.
\end{proof}

\section{Regularity of mean hitting times and equilibrium potentials}\label{sec.appreg}
Throughout this appendix, $\eps\in(0,\eps_0]$ is fixed, and $\tau_{\mathscr B(0,R)^c}$ denotes the exit time from $\mathscr B(0,R)$. The results below are expected, but we did not find them in the form we need here. In \cite[Theorems~3.10 and~3.11]{Kh}, the hitting set $U_1$ is a domain, i.e.  connected (the same word is used for $U_1^c\cap\{|x|<n\}$ in the proof of \cite[Theorem~3.11]{Kh}, which is not connected when $U_1$ has holes), and the regularity up to the boundary is not addressed. In \cite[Chapter~2]{Fre}, the coefficients are bounded. Here, the coefficients  of the stochastic differential equation are unbounded, the hitting sets  is not necessarily connected, and we need regularity up to their boundaries. We thus give the proofs. They use the bounded open sets 
$$\mathscr D_R:=\mathscr B(0,R)\setminus\mathscr E,$$
 where $\mathscr E$ is the hitting set ($\mathscr E=\mathscr K$ in Lemma~\ref{le.appu} and $\mathscr E=\mathscr A\cup\mathscr B$ in Lemma~\ref{le.apph} with $\mathscr A\cap \mathscr B=\emptyset$) and $R>0$ is such that $\mathscr E\subset\mathscr B(0,R-1)$. In both cases, we assume that $\mathscr E$ is  a smooth compact subset of $\mathbb R^n$  (i.e. the closure of a smooth open bounded set, see Section \ref{sec.GNo}). The set $\mathscr D_R$ (for $R\gg 1$) is thus an open set with finitely many connected components $\mathscr C_R$, each of them being smooth. 
In the proofs of Lemma~\ref{le.appu} and Lemma~\ref{le.apph}, we  thus reason on each connected component $\mathscr C_R$ of $\mathscr D_R$. On each such set  $C_R$, we solve the Dirichlet problems with \cite[Theorem~6.13]{GT}, we get regularity up to the boundary from \cite[Theorem~6.19]{GT}, and we identify the solutions with the probabilistic quantities by the strong Markov property and It\^o's formula.

\begin{lemma}\label{le.appu}
Assume \hyp{(A)}. 
Let $\mathscr K\subset\R^n$ be a  compact set with smooth boundaries. Then, the function $u(x):=\Eb_x[\tau_{\mathscr K}]$ is finite and continuous on $\R^n$, vanishes on $\mathscr B$, is smooth in $\R^n\setminus\mathscr  K$ and up to $\partial\mathscr K$, and solves $\Lg u=-1$ in $\R^n\setminus\mathscr K$.
\end{lemma}

\noindent
\textbf{Note}. 
The function $u$ is $0$ on  $\mathscr K$. It is thus smooth on $\mathbb R^n\setminus (\partial \mathscr A\cup\partial \mathscr B)$,  continuous over $\mathbb R^n$ and therefore locally Lipschitz over $\mathbb R^n$.


\begin{proof}
The function $u$ is finite by the positive recurrence of \eqref{eq.sde} \cite[Proposition~10]{Nec}, and thus $C^2$ in $\R^n\setminus\mathscr  K$ with $\Lg u=-1$ there, by the proof of \cite[Theorem~3.11]{Kh} applied with $U=\R^n\setminus{\rm int}\,\mathscr B$, whose exit time coincides $\Pb_x$-a.s.\ with $\tau_{\mathscr  K}$, since the points of $\partial\mathscr  K$ are regular (its proof applies on each connected component of $\R^n\setminus\mathscr  K$). Hence $u$ is smooth in $\R^n\setminus\mathscr  K$ \cite[Theorem~6.17]{GT}. Let $R>0$ with $\mathscr  K\subset\mathscr B(0,R-1)$, and $\mathscr D_R:=\mathscr B(0,R)\setminus\mathscr  K$. We have
$$
\tau_{\mathscr B}=\tau_{\mathscr  K}\wedge\tau_{\mathscr B(0,R)^c}+\mathbf 1_{\{\tau_{\mathscr B(0,R)^c}<\tau_{\mathscr  K}\}}\,\tau_{\mathscr  K}\circ\theta_{\tau_{\mathscr B(0,R)^c}},
$$
where we recall that  $(\theta_t)_{t\ge0}$ denotes the shift operators on the path space. 
 Taking expectations and using the strong Markov property at time $\tau_{\mathscr B(0,R)^c}$, we get, for $x\in\mathscr D_R$,
$$
u(x)=u_R(x)+v_R(x),\qquad u_R(x):=\Eb_x\big[\tau_{\mathscr  K}\wedge\tau_{\mathscr B(0,R)^c}\big],\quad v_R(x):=\Eb_x\big[\varphi(X_{\tau_{\mathscr  K}\wedge\tau_{\mathscr B(0,R)^c}})\big],
$$
where $\varphi$ is the function on $\partial\mathscr D_R=\partial\mathscr  K\cup\partial\mathscr B(0,R)$ defined by $\varphi:=0$ on $\partial\mathscr  K$ and $\varphi:=u$ on $\partial\mathscr B(0,R)$, which is smooth since $u$ is smooth in $\R^n\setminus\mathscr  K$. Applying \cite[Theorems~6.13 and~6.19]{GT} on each connected component $\mathscr C_R$ of $\mathscr D_R$, we get solutions in $C^\infty(\overline{\mathscr D}_R)$ of $\Lg v=-1$ in $\mathscr D_R$ with $v=0$ on $\partial\mathscr D_R$, and of $\Lg v=0$ in $\mathscr D_R$ with $v=\varphi$ on $\partial\mathscr D_R$. By It\^o's formula, we show that they coincide on $\mathscr D_R$ with $u_R$ and $v_R$ respectively. Thus, one has that  $u=u_R+v_R$ on $\mathscr D_R$, and also on $\partial\mathscr  K$, where both sides vanish. Consequently, $u$ is smooth up to $\partial\mathscr  K$, and it is continuous on $\R^n$, since $u=0$ on $\mathscr  K$. The proof is complete. 
\end{proof}


\begin{lemma}\label{le.apph} Assume \hyp{(A)}.
Let $\mathscr A,\mathscr B$ be  disjoint smooth compact subsets of $\mathbb R^n$. Set $\boldsymbol\Omega:=\R^n\setminus(\mathscr A\cup\mathscr B)$. Then, $h_{\mathscr A,\mathscr B}$ and $h^*_{\mathscr A,\mathscr B}$ (see Section~\ref{sec.Equili}) are smooth in $\boldsymbol\Omega$ and up to $\partial\boldsymbol\Omega$, and solve $\Lg h_{\mathscr A,\mathscr B}=0$ and $\Lg^*h^*_{\mathscr A,\mathscr B}=0$ in $\boldsymbol\Omega$.
\end{lemma}

\noindent
\textbf{Note}. 
The function $h_{\mathscr A,\mathscr B}$ is $0$ on   $\mathscr B$ and $1$ in   $\mathscr A$. It is thus smooth on $\mathbb R^n\setminus (\partial \mathscr A\cup\partial \mathscr B)$,  continuous over $\mathbb R^n$ and thus locally Lipschitz over $\mathbb R^n$. 


\begin{proof}
Let $R>0$ with $\mathscr A\cup\mathscr B\subset\mathscr B(0,R-1)$, and $\mathscr D_R:=\mathscr B(0,R)\setminus(\mathscr A\cup\mathscr B)$. By \cite[Theorem~6.13]{GT}, applied on each connected component of $\mathscr D_R$, there is a solution in $C^0(\overline{\mathscr D}_R)\cap C^2(\mathscr D_R)$ of $\Lg v=0$ in $\mathscr D_R$ with $v=\mathbf 1_{\partial\mathscr A}$ on $\partial \mathscr D_R$. By It\^o's formula, it coincides with $h_R(x):=\Pb_x[\tau_{\mathscr A}<\tau_{\mathscr B}\wedge\tau_{\mathscr B(0,R)^c}]$. As $R\to\infty$, $h_R\uparrow h_{\mathscr A,\mathscr B}$ pointwise, since \eqref{eq.sde} does not explode. Let $\bar{\mathscr B}(x,2r)\subset\boldsymbol\Omega$. For $R>0$ large, $\bar{\mathscr B}(x,2r)\subset \mathscr D_R$, and, since $0\le h_R\le1$, the interior Schauder estimate \cite[Corollary~6.3]{GT} bounds $\|h_R\|_{C^{2,\alpha}(\bar{\mathscr B}(x,r))}$ uniformly in $R$. By the Arzel\`a-Ascoli theorem, as $R\to +\infty$, $h_R\to h_{\mathscr A,\mathscr B}$ in $C^2(\bar{\mathscr B}(x,r))$, and $h_{\mathscr A,\mathscr B}$ is thus $C^2$ there and solves $\Lg h_{\mathscr A,\mathscr B}=0$. Therefore, $h_{\mathscr A,\mathscr B}$ is smooth in $\boldsymbol\Omega$ \cite[Theorem~6.17]{GT}.

Moreover, by the strong Markov property at time $\sigma_R:=\tau_{\mathscr A}\wedge\tau_{\mathscr B}\wedge\tau_{\mathscr B(0,R)^c}$, we have $h_{\mathscr A,\mathscr B}(x)=\Eb_x[\varphi(X_{\sigma_R})]$ for $x\in \mathscr D_R$, where $\varphi$ is the function on $\partial \mathscr D_R=\partial\mathscr A\cup\partial\mathscr B\cup\partial\mathscr B(0,R)$ defined by $\varphi:=1$ on $\partial\mathscr A$, $\varphi:=0$ on $\partial\mathscr B$ and $\varphi:=h_{\mathscr A,\mathscr B}$ on $\partial\mathscr B(0,R)$, which is smooth since $h_{\mathscr A,\mathscr B}$ is smooth in $\boldsymbol\Omega$. By \cite[Theorems~6.13 and~6.19]{GT}, applied on each connected component of $\mathscr D_R$, there is a solution in $C^\infty(\overline {\mathscr D}_R)$ of $\Lg v=0$ in $\mathscr D_R$ with $v=\varphi$ on $\partial \mathscr D_R$, and, by It\^o's formula, it coincides with $h_{\mathscr A,\mathscr B}$ on $\mathscr D_R$, and thus on $\overline{\mathscr D}_R$, since $h_{\mathscr A,\mathscr B}=\varphi$ on $\partial\mathscr D_R$. Therefore, $h_{\mathscr A,\mathscr B}$ is smooth up to $\partial\boldsymbol\Omega$.

The same proof applies to $h^*_{\mathscr A,\mathscr B}$, with $X^*$ and $\Lg^*$ instead of $X$ and $\Lg$.
\end{proof} 

\section{An example of acceleration and deceleration}\label{sec.example}

In this appendix, we give an example  in $\mathbb R^2$ where, for the same drift, the transitions from one well are accelerated, and those from the other well are decelerated (see the comments after Theorem~\ref{th.main}).
Let $n=2$  and consider the function:
$$J(a,b):=(-b,a), \ (a,b)\in\R^2.$$
Let   $\mathsf c \in\R$. Consider  an even smooth function $\varphi: \mathbb R \to \mathbb R$   with   bounded derivatives of order at least $2$ and such that 
$$
\varphi(s)=\tfrac14(s^2-1)^2\ \text{ for }|s|\le2,\quad \varphi'>0\ \text{ on }(1,+\infty),\ \text{ and } \  \varphi'(s)\ge s\ \text{ for }s\ge2.
$$
Note that $\varphi$ is a double well in dimension $1$, with two local minima at $\pm1$, where $\varphi=0$, and one local maximum at $0$, where $\varphi=\frac14$.
Let $\chi\in C^\infty_c(\R^2)$ be  equal to $1$ near $[-1,1]\times\{0\}$, i.e.  for some $\alpha>0$, $\chi(y_1,y_2)=1$ for $|y_1|\le1+\alpha$ and $|y_2|\le\alpha$.
 We set
$$
f(x):=\varphi(y_1)+\tfrac12y_2^2,\qquad \ell(x):=\mathsf c\,y_2\,\chi(x)\,J\nabla f(x),\qquad x=(y_1,y_2)\in\R^2.
$$
\smallskip
We now check  \hyp{(A)}.
\begin{itemize}
\item[\textbf -] \hyp{(A1)}. Because  $\nabla f\cdot J\nabla f=0$, we have $\nabla f\cdot\ell=0$.
\smallskip

\item[\textbf -] \hyp{(A2)}. By choice of $\varphi$,  $f$ is smooth with bounded derivatives of order at least $2$. Moreover, $\ell$ is smooth with compact support. Consequently, $b=-\nabla f+\ell$ is smooth with bounded derivatives of order at least $1$.
\smallskip

\item[\textbf -] \hyp{(A3)}. We have that  $f(x)\to+\infty$ as $|x|\to\infty$. Moreover, $|\nabla f(x)|^2=\varphi'(y_1)^2+y_2^2$ and $|\varphi'(y_1)|\ge|y_1|$ for $|y_1|\ge2$. Thus, $|\nabla f(x)|\ge1$ for $|x|\ge3$.
\smallskip

\item[\textbf -] \hyp{(A4)}. Since $\nabla f(x)=(\varphi'(y_1),y_2)$, the critical points of $f$ are the points $(s,0)$ with $\varphi'(s)=0$. Since $\varphi'(s)=s^3-s$ for $|s|\le2$, $\varphi'(s)\ge s>0$ for $s\ge2$, and $\varphi'$ is odd, the zeros of $\varphi'$ are $0$ and $\pm1$. Hence the critical points of $f$ are $(0,0)$ and $(\pm1,0)$. Moreover, $\mathscr H(x)={\rm diag}(\varphi''(y_1),1)$, with $\varphi''(\pm1)=2$ and $\varphi''(0)=-1$. Thus $x_1:=(1,0)$ and $x_2:=(-1,0)$ are non-degenerate minima, and $z_*:=0$ is a non-degenerate saddle point of index one of the function $f$. In addition,  $\Hz={\rm diag}(-1,1)$. Finally, $f(y_1)=f(y_2)=0<\frac14=f(z_*)$.

\end{itemize}
\smallskip
In particular, the negative eigenvalue of $\Hz$ is $\lambda_*=1$. 
Recall that 
$L_*={\rm Jac}\,\ell(z_*)$ and that $-\nu_*$ is the negative eigenvalue of $\Hz+L_*$. 
Since $\ell(x)=O(|x|^2)$ near $0$, we get that  $L_*=0$. Thus, one has  $\nu_*=\lambda_*=1$.
\smallskip

We now compute $\Psi_1^\star$ and $\Psi_2^\star$ (see \eqref{eq.Psistar}).
On the axis $\{y_2=0\}$, we have $\ell=0$ and $\nabla f=(\varphi'(y_1),0)$.  Consequently, on this axis, the vector field $-(\nabla f+\ell)=(-\varphi'(y_1),0)$ is horizontal, namely tangent to the axis $\{y_2=0\}$.  By uniqueness of the solutions of $\dot{\phi}_t(x) =-(\nabla f+\ell)(\phi_t(x))$, the axis $\{y_2=0\}$ is therefore invariant by the flow $(\phi_t)_{t\in\R}$ of $-(\nabla f+\ell)$ (see above \eqref{eq.Psistar}). Note that, since $\ell=0$ on this axis, this flow coincides there with the flow of $b=-\nabla f+\ell$. The flow of $-(\nabla f+\ell)$ reduces on $\{y_2=0\}$  to the one-dimensional equation
$$
\dot y_1=-\varphi'(y_1)=y_1-y_1^3\qquad\text{for }|y_1|\le1 .
$$
Since $y_1-y_1^3>0$ on $(0,1)$, the solution of $\dot{\phi}_t(x) =-(\nabla f+\ell)(\phi_t(x))$ starting from any point of $(0,1)\times\{0\}$ increases, tends to $1$ as $t\to+\infty$, and tends to $0$ as $t\to-\infty$. Thus,  $(0,1)\times\{0\}$ is an orbit from $z_*$ to $x_1$. Since the unstable manifold of the saddle point $z_*$ is one-dimensional, this orbit is the heteroclinic orbit $\gamma_1$. Similarly, since $y_1-y_1^3<0$ on $(-1,0)$, $\gamma_2$ is the orbit $(-1,0)\times\{0\}$, from $z_*$ to $y_2$.
In addition, because $\dv(J\nabla f)=0$, we deduce that   $\dv\ell=\mathsf c \nabla(y_2\chi)\cdot J\nabla f$. Thus, one has:
$$
\dv\ell=\mathsf c\,(y_1^3-y_1)\quad\text{on }[-1,1]\times\{0\}.
$$
Therefore, since $\dv\ell(\gamma_i(t))=\mathsf c\,(y_1^3-y_1)=-\mathsf c\,\dot y_1$ along $\gamma_i$, and since $y_1$ goes from $0$ to $1$ along $\gamma_1$, and from $0$ to $-1$ along $\gamma_2$, we get
$$
\int_{\R}\dv\ell(\gamma_1(t))\,dt=-\mathsf c \quad \text{ and } \quad  \int_{\R}\dv\ell(\gamma_2(t))\,dt=\mathsf c .
$$
Therefore, by \eqref{eq.Psistar}, we finally get: 
$$
\Psi_1^\star=e^{\mathsf c} \quad \text{ and } \quad  \Psi_2^\star=e^{-\mathsf c}.
$$
By \eqref{eq.EK}, compared with the reversible case $\ell=0$, the mean transition time from $x_1$ is multiplied by $e^{-\mathsf c}$, and the one from $x_2$ by $e^{\mathsf c}$. For $\mathsf c>0$, the transitions from $x_1$ are thus accelerated whereas  those from $y_2$ are decelerated.


\section{Main notation}\label{sec.notation}

We list  the main notation used in this work.   They are given in the order in which they appear in the work.

\begin{itemize}
\item[\textbf -] $\tau_{\mathscr E}$: the hitting time of the set $\mathscr E$ by the process \eqref{eq.sde}, see \eqref{eq.hitt}.
\smallskip

\item[\textbf -] $(\phi_t)_{t\in\R}$, $\mathscr D_i$ and $\Gamma$: the flow, the basin of attraction of $x_i$ and the separatrix, see Section~\ref{sec.setting}.
\smallskip

\item[\textbf -] $\gamma_i$ and $\Psi_i^\star$: the heteroclinic orbit from $z_*$ to $x_i$, and the factor which measures the non-Gibbsianness of the process along it, see \eqref{eq.Psistar}.
\smallskip

\item[\textbf -] $\mathscr W_i^*$: the connected component of $\{f<f(z_*)\}$ which contains $x_i$, see Section~\ref{sec.setting} and \eqref{eq.W_i}.
\smallskip

\item[\textbf -] $\mu^\eps$, $p^\eps$ and $R^\eps$: the invariant probability measure of the process, its density, and the renormalized density $R^\eps=\eps^{n/2}e^{2f/\eps}p^\eps$ (see Theorem~\ref{th.input}).
\smallskip

\item[\textbf -] $c^\eps$: the vector field $\ell-\frac\eps2\nabla\log R^\eps$, which satisfies $\dv(p^\eps c^\eps)=0$, see \eqref{eq.ceps}.
\smallskip

\item[\textbf -] $\A$: the operator $\frac\eps2\Delta-(\nabla f+\ell)\cdot\nabla$, see \eqref{eq.Lstar}.
\smallskip

\item[\textbf -] $R_0$: the limit of $R^\eps$ when $\eps\to0$, see \eqref{eq.R0}.
\smallskip

\item[\textbf -] $\nu_*$, $e_*$, $u_*$, and $T_*$: the eigenvalue $-\nu_*$ of $\Hz+L_*$, its associated right and left eigenvectors, and the hyperplane $T_*=\ker u_*^T$, see Section~\ref{sec.Lalgb}.
\smallskip

\item[\textbf -] $Z$ and $\tau_*$: the diffusion with generator $\A$, see \eqref{eq.Zproc}, and its first exit time of the cylinder $\mathscr C_*(\delta_t,\delta_w)$ (see \eqref{eq.cylinder}).
\smallskip

\item[\textbf -] $(t,w)$, $\mathscr C_*(\delta_t,\delta_w)$, $F_\pm$ and $F_w$: the coordinates near $z_*$, the cylinder at the saddle point and its faces, see Lemma~\ref{le.coord} and \eqref{eq.cylinder}.
\smallskip

\item[\textbf -] $h_{\mathscr A,\mathscr B}$, $h^*_{\mathscr A,\mathscr B}$ and $\cp(\mathscr A,\mathscr B)$: the equilibrium potential, the adjoint equilibrium potential and the capacity, see \eqref{eq.Capp}.

\item[\textbf -] $\nu^*_{\mathscr A,\mathscr B}$: the adjoint equilibrium measure on $\partial\mathscr A$, see Proposition~\ref{pr.magic}.
\smallskip

\item[\textbf -] $\mathscr K_*$: the compact set $\{f\le f(z_*)+1\}$, see \eqref{eq.K*}.
\smallskip

\item[\textbf -] $\mathscr A_i^\eps$ and $\mathscr B_i(r)$: the small neighborhood of $x_i$ of size $\sqrt\eps$, and the closed ball $\bar{\mathscr B}(x_i,r)$, see \eqref{eq.AB}.
\smallskip

\item[\textbf -] $r_\star$: the radius of the ball $\bar{\mathscr B}(x_i,r_\star)$ in the definition of $\mathscr A_i^\eps$.   It is chosen small, and it only depends on $f$, see the discussion below \eqref{eq.AB}.
\smallskip

\item[\textbf -] $K_\star$: the parameter in the definition of $\mathscr A_i^\eps$ (chosen large and independent of $\eps>0$ and it is fixed once and for all in the proof of Proposition~\ref{pr.points}, see \eqref{eq.Kstar2} and \eqref{eq.Kstar}).
\smallskip

 \item[\textbf -] $t_0$, $\theta$ and $\theta^\star$: the parameter $t_0=\mathsf c_0\delta_w$, see \eqref{eq.c3}, the smooth non-decreasing function $\theta$ which goes from $0$ to $1$ on $[-t_0/2,t_0/2]$, and the boundary data $\theta^\star=\theta\circ t$ on $\partial\mathscr C_*(\delta_t,\delta_w)$, see \eqref{eq.thetastar}.
 \smallskip

\item[\textbf -] $\mathcal E_{\tau_*}$, $\mathbf Q_1^\eps$ and $\mathbf Q_2^\eps$: the Feynman-Kac weight, and the two functions which split $R^\eps$ in the cylinder, see \eqref{eq.c3} and \eqref{eq.Q12}.
\smallskip

\item[\textbf -] $G_\eps$ and $g_\eps$: the test function in the cylinder, and the test function used to compute the capacity, see \eqref{eq.gtest}.
\smallskip

\item[\textbf -] $\mathscr C_i(r)$: the set $\{x\in\mathscr W_i^*,\ f(x)-f(x_i)<r\}$, for $r\in(0,r_\star]$, which is a small neighborhood of $x_i$, see \eqref{eq.Cistar}.
\end{itemize}


\medskip

\noindent
\textbf{Acknowledgements}
The author acknowledges the support of the French National Research Agency (ANR) through the project DySLoS \textit{Dynamique en temps long de systèmes stochastiques'} (ANR-25-CE40-6875).



%

\end{document}